\documentclass[a4paper,reqno]{amsart}
\usepackage[english]{babel}
\usepackage{amsmath,amsthm,amssymb,amsfonts}
\usepackage{bbm}

\usepackage{tikz}

\usepackage[T3,OT1]{fontenc}
\DeclareSymbolFont{tipa}{T3}{cmr}{m}{n}
\DeclareMathAccent{\invbreve}{\mathalpha}{tipa}{16}

\usepackage{xcolor}

\usepackage{array}

\usepackage{enumitem}
\setlist[enumerate]{leftmargin=*}
\setlist[itemize]{leftmargin=*}

\usepackage{graphicx}

\usepackage{hyperref}
\hypersetup{colorlinks = true, urlcolor = magenta, linkcolor = blue, citecolor = red}

\newcommand{\arXivlink}[1]{\href{https://arxiv.org/abs/#1}{\texttt{arXiv:#1}}}

\newtheorem{thm}{Theorem}[section]
\newtheorem{prp}[thm]{Proposition}
\newtheorem{lem}[thm]{Lemma}
\newtheorem{cor}[thm]{Corollary}
\theoremstyle{definition}
\newtheorem{df}[thm]{Definition}
\newtheorem{rem}[thm]{Remark}
\newtheorem{cnv}[thm]{Convention}

\newtheorem{ass}{Assumption}
\makeatletter
\newcommand{\setasstag}[1]{
  \let\oldtheass\theass
  \renewcommand{\theass}{#1}
  \g@addto@macro\endass{
    \addtocounter{ass}{-1}
    \global\let\theass\oldtheass}
  }
\makeatother

\numberwithin{equation}{section}

\newcommand\ringring[1]{%
  {
   \mathop{\kern0pt #1}\limits^{
     \vbox to-1.85ex{
       \kern-2ex 
       \hbox to 0pt{\hss\normalfont\kern.1em \r{}\kern-.45em \r{}\hss}%
       \vss 
     }
   }
  }
}

\newcommand{\jr}{\mathfrak{r}}

\newcommand{\smallo}{\mathfrak{o}}

\newcommand{\Symb}{\underline{S}}

\newcommand{\dist}{\mathop{\mathrm{dist}}}

\newcommand{\trn}{\mathsf{T}}
\DeclareMathOperator{\Span}{span}

\DeclareMathOperator{\spec}{spec}

\renewcommand{\mho}{\mathring{\Lambda}}
\newcommand{\mhoI}{\ringring{\Lambda}}

\newcommand{\Rad}{\mathfrak{R}}

\newcommand{\lie}{\mathfrak}

\newcommand{\RR}{\mathbb{R}}
\newcommand{\CC}{\mathbb{C}}
\newcommand{\ZZ}{\mathbb{Z}}
\newcommand{\NN}{\mathbb{N}}

\newcommand{\dil}{\mathfrak{D}}

\newcommand{\opL}{\mathcal{L}}

\newcommand{\Sz}{\mathcal{S}}

\newcommand{\Four}{\mathcal{F}}

\newcommand{\Rnon}{\RR^+_0}
\newcommand{\Rpos}{\RR^+}
\newcommand{\Npos}{\NN^+}

\newcommand{\chr}{\mathbf{1}}

\newcommand{\Den}{\mathfrak{d}}

\DeclareMathOperator{\supp}{supp}

\newcommand{\xisupp}{\mathop{\bxi\text{-}\supp}}

\DeclareMathOperator{\tr}{tr}

\DeclareMathOperator{\rk}{rank}

\newcommand{\tc}{\,:\,}

\newcommand{\defeq}{\mathrel{:=}}
\newcommand{\eqdef}{\mathrel{=:}}

\newcommand{\Ham}{\mathcal{H}}

\newcommand{\cV}{\mathcal{V}}
\newcommand{\cQ}{\mathcal{Q}}

\newcommand{\cA}{\mathcal{A}}
\newcommand{\cB}{\mathcal{B}}

\newcommand{\bx}{\boldsymbol{x}}
\newcommand{\bxi}{\boldsymbol{\xi}}

\newcommand{\by}{\boldsymbol{y}}

\newcommand{\bj}{\mathbbm{j}}

\newcommand{\bm}{\mathbbm{m}}
\newcommand{\bM}{\boldsymbol{M}}

\newcommand{\bv}{\mathbbm{v}}

\newcommand{\SD}{\mathrm{SD}}

\newcommand{\tN}{\mathsf{N}}
\newcommand{\tZ}{\mathsf{Z}}

\newcommand{\pT}{\tau}
\newcommand{\pD}{\varrho}
\newcommand{\pX}{\varpi}

\renewcommand{\Re}{\mathop{\mathfrak{Re}}}
\renewcommand{\Im}{\mathop{\mathfrak{Im}}}

\title[Wave equation on products of M\'etivier and abelian groups]{An FIO-based approach to $L^p$-bounds for\\ the wave equation on two-step Carnot groups:\\
the case of a direct product of multiple M\'etivier groups and abelian groups}

\author{Alessio Martini and Detlef M\"uller}

\address[A. Martini]{Dipartimento di Scienze Matematiche \\ Politecnico di Torino \\ Corso Duca degli Abruzzi, 24 \\ 10129 Torino \\ Italy}
\email{alessio.martini@polito.it}
\address[D. M\"uller]{Mathematisches Seminar \\ C.-A.-Universit\"at zu Kiel \\ Heinrich-Hecht-Platz 6 \\ 24118 Kiel \\ Germany}
\email{mueller@math.uni-kiel.de}

\thanks{The first-named author is a member of Gruppo Nazionale per l'Analisi Matematica, la Probabilit\`a e le loro Applicazioni (GNAMPA) of Istituto Nazionale di Alta Matematica (INdAM)}


\begin{document}
\begin{abstract}
We prove sharp fixed-time $L^p$-bounds with loss of derivatives of Miyachi--Peral type for the wave equation driven by a sub-Laplacian on a direct product $2$-step Carnot group, whose factors are abelian groups or M\'etivier groups.
This demonstrates the applicability beyond the class of M\'etivier groups of the FIO-based approach developed in our previous work. Even for this wider class of groups, the sharp critical $L^p$ loss of derivatives is confirmed to be $(d-1)|1/2-1/p|$, where $d$ is the topological dimension of the group, i.e., it coincides with that for the classical wave equation on $\RR^d$. This is despite the lack of ellipticity of the sub-Laplacian, as well as the degeneracy of the group structure due to the failure of the M\'etivier condition, which dramatically influence the structure of caustics for the geodesic flow.
\end{abstract}

\maketitle

\tableofcontents

\section{Introduction}

\subsection{Statement of the results}

Let $G$ be a $2$-step stratified Lie group. In other words, $G$ is a connected, simply connected nilpotent Lie group, whose Lie algebra is equipped with a $2$-step stratification $\lie{g} = \lie{g}_1 \oplus \lie{g}_2$, so that $[\lie{g}_1,\lie{g}_1] = \lie{g}_2$ and $[\lie{g}_2,\lie{g}] = \{0\}$. Via the exponential map, $G$ can be identified as a manifold with its Lie algebra $\lie{g}$, and Lebesgue measure on $\lie{g}$ corresponds to a left and right Haar measure on $G$. The choice of an inner product on the first layer $\lie{g}_1$ of $\lie{g}$ determines a left-invariant sub-Riemannian structure and a homogeneous left-invariant sub-Laplacian $\opL$ on $G$ (see Section \ref{ss:carnot} below for more details). We shall refer to the group $G$ equipped with this sub-Riemannian structure as a 2-step \emph{Carnot group}.

For any $\mu$ in the dual $\lie{g}_2^*$ of the second layer, let
\begin{equation}\label{eq:radical}
\Rad_\mu \defeq \{ x \in \lie{g}_1 \tc \mu[x,\cdot] = 0 \}
\end{equation}
be the \emph{radical} of the skewsymmetric bilinear form $\mu[\cdot,\cdot] : \lie{g}_1 \times \lie{g}_1 \to \RR$.
The group $G$ is said to be a \emph{M\'etivier group} \cite{Met} if it satisfies the following nondegeneracy condition:
\begin{equation}\label{eq:metivier}
\Rad_\mu = \{0\} \text{ for all nonzero } \mu \in \lie{g}_2^*.
\end{equation}
The simplest examples of M\'etivier groups are the Heisenberg groups $H_m$, where $\dim\lie{g}_1 = 2m$ and $\dim\lie{g}_2 = 1$; further examples are provided by the groups of Heisenberg type \cite{Kap}, showing that $\dim\lie{g}_2$ may be arbitrarily large for a M\'etivier group. On the other hand, an arbitrary $2$-step stratified Lie group may be far from being M\'etivier, as the free models for the class of $2$-step groups demonstrate (see \cite[Example 1.1.5]{CG}).

\begin{figure}

\begin{tabular}{m{.45\textwidth}@{}m{.45\textwidth}}
{\small\begin{tikzpicture}
\node[draw=none,fill=none] at (0,0){\includegraphics[width=.4\textwidth]{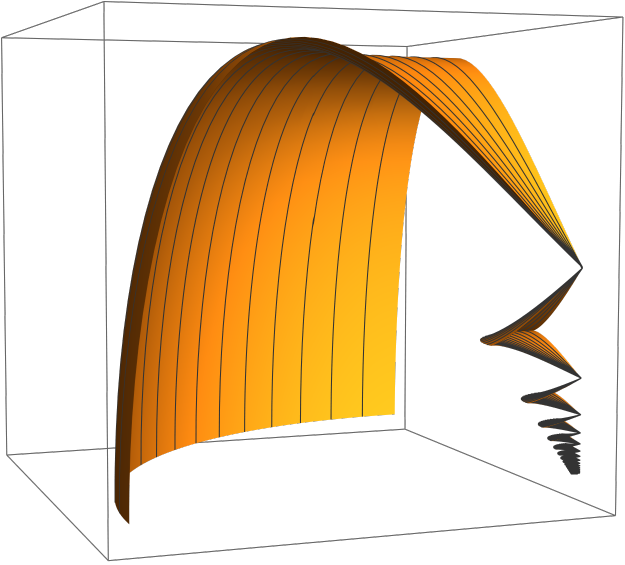}};
\node[draw=none,fill=none] at (-2.3,-1.9){$x_1$};
\node[draw=none,fill=none] at (0.4,-2.25){$x_2$};
\node[draw=none,fill=none] at (2.65,.15){$u$};
\end{tikzpicture}} &
{\small\begin{tikzpicture}
\node[draw=none,fill=none] at (0,0){\includegraphics[width=.4\textwidth]{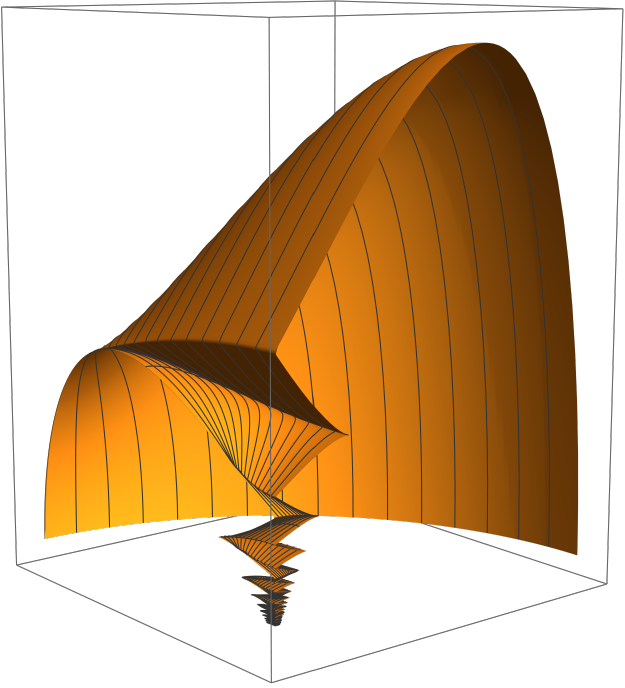}};
\node[draw=none,fill=none] at (1.4,-2.6){$|(x_1,x_2)|$};
\node[draw=none,fill=none] at (-1.85,-2.5){$|(x_3,x_4)|$};
\node[draw=none,fill=none] at (2.65,.15){$u$};
\end{tikzpicture}} \\
\multicolumn{2}{c}{\small\begin{tikzpicture}
\node[draw=none,fill=none] at (0,0){\includegraphics[width=.6\textwidth]{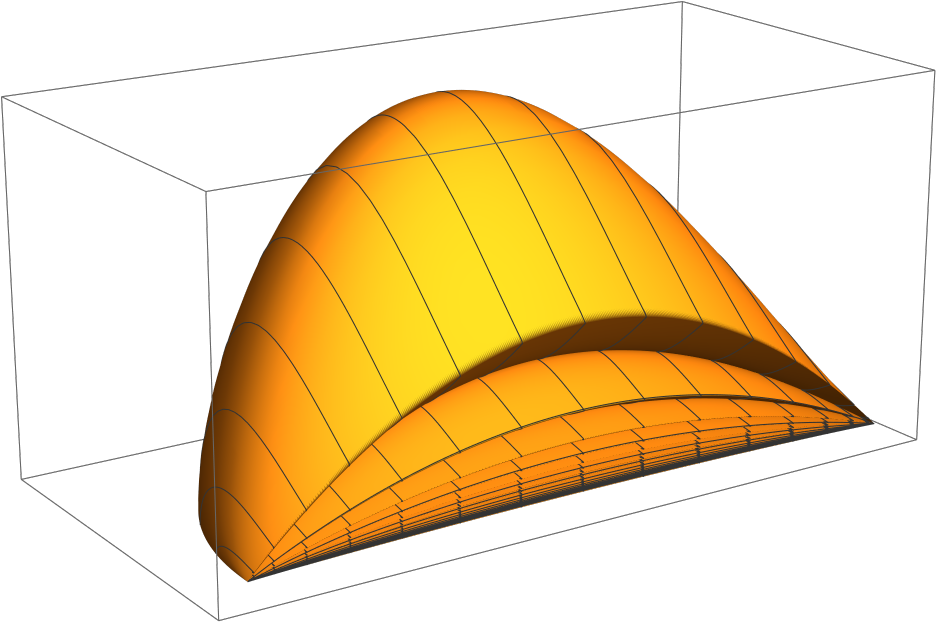}};
\node[draw=none,fill=none] at (1,-1.9){$x^{(0)}$};
\node[draw=none,fill=none] at (-3.3,-2.1){$|x^{(1)}|$};
\node[draw=none,fill=none] at (3.9,.5){$u$};
\end{tikzpicture}}
\end{tabular}

\caption{Wave front profiles on the isotropic Heisenberg group $H_1$ (top left), a nonisotropic Heisenberg group (top right), and the direct product $\RR \times H_1$ (bottom). The folds visible in the pictures correspond to caustics.
 The wave front on the isotropic Heisenberg group is radial in the first-layer variable $x$, while first-layer radiality is lost in the other two cases. Both the nonisotropic Heisenberg group and the direct product group have dimension larger than $3$; the pictures above are 3D profiles obtained by exploiting radiality in appropriate components of $x$.}
\label{f:wavefronts}
\end{figure}

Notice that the M\'etivier condition is independent of the choice of an inner product $\langle \cdot,\cdot\rangle$ on $\lie{g}_1$. Indeed, a Heisenberg group with $\dim\lie{g}_1 > 2$, beside the usual isotropic structure (where $\lie{g}_1$ has an orthonormal basis for $\langle \cdot,\cdot \rangle$ that is also a symplectic basis for $[\cdot,\cdot]$), admits infinitely many other pairwise non-isomorphic Carnot group structures, often referred to as \emph{non-isotropic Heisenberg groups} (see, e.g., \cite[Section 13.2]{ABB} and Figure \ref{f:wavefronts}).

\smallskip

\begin{figure}

\begin{tabular}{@{}m{.49\textwidth}@{}m{.49\textwidth}@{}}
{\small\begin{tikzpicture}
\node[draw=none,fill=none] at (0,0){\includegraphics[width=.475\textwidth]{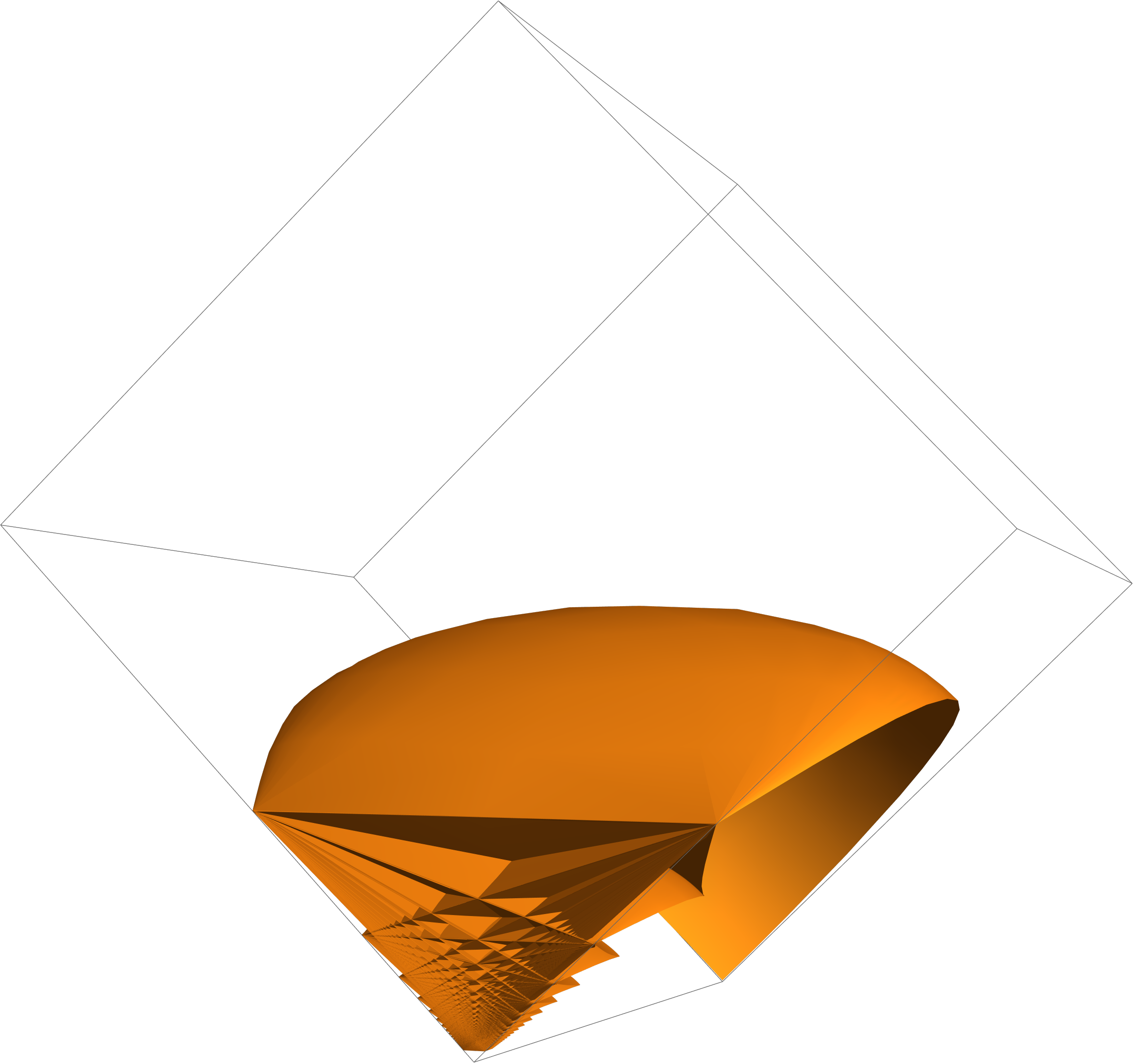}};
\node[draw=none,fill=none] at (0.3,-2.9){$|x|$};
\node[draw=none,fill=none] at (-2.1,-1.5){$u^{(2)}$};
\node[draw=none,fill=none] at (2.3,-1.4){$u^{(1)}$};
\end{tikzpicture}} &
{\small\begin{tikzpicture}
\node[draw=none,fill=none] at (0,0){\includegraphics[width=.475\textwidth]{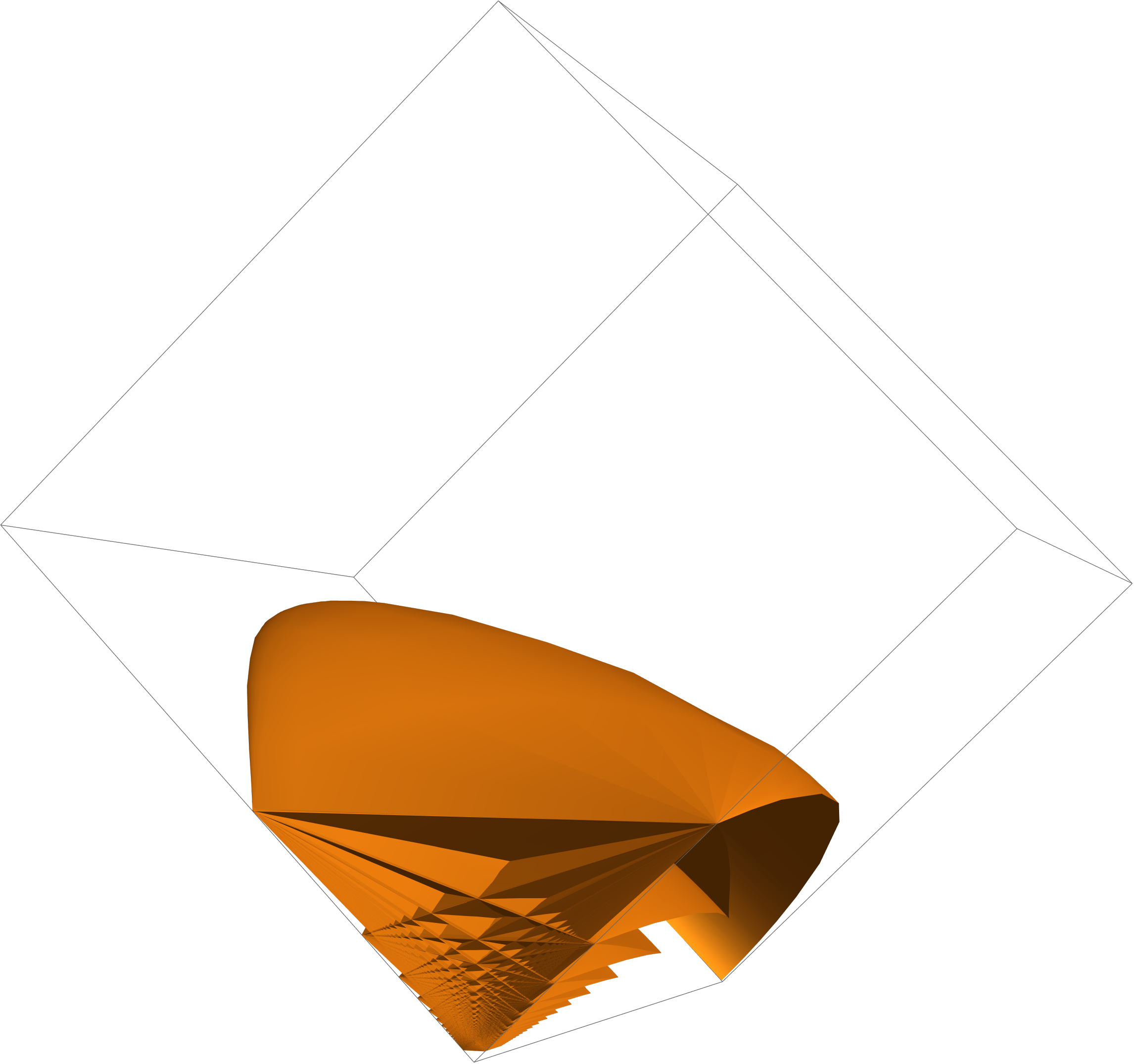}};
\node[draw=none,fill=none] at (0.3,-2.9){$|x|$};
\node[draw=none,fill=none] at (-2.1,-1.5){$u^{(2)}$};
\node[draw=none,fill=none] at (2.3,-1.4){$u^{(1)}$};
\end{tikzpicture}}
\end{tabular}

\caption{Sections of the wave front profile on the direct product $H_1 \times H_1$, corresponding to different first layer directions. While the group $H_1 \times H_1$ has dimension $6$, by using radiality in suitable components of the first-layer variable one may reduce to a 4D profile in the coordinates $(|x^{(1)}|,|x^{(2)}|,u^{(1)},u^{(2)})$. Above are 3D sections of this 4D profile along hyperplanes $\{ (|x^{(1)}|,|x^{(2)}|) \in \RR (\cos\alpha,\sin\alpha) \}$ for $\alpha=\pi/4$ (left) and $\alpha=4\pi/5$ (right).}
\label{f:wavefronts_prod}
\end{figure}

In this work, we shall focus on the case where the $2$-step Carnot group $G$ is the direct product $G^{(0)} \times G^{(1)} \times \dots \times G^{(n)}$ of finitely many M\'etivier groups $G^{(\jr)}$, $\jr = 1,\dots,n$, and an abelian group $G^{(0)}$; the abelian factor may be absent, or equivalently, zero-dimensional. The simplest examples with more than one factor are therefore groups of the form $\RR^k \times H_m$ or $H_{m_1} \times H_{m_2}$ (see Figures \ref{f:wavefronts} and \ref{f:wavefronts_prod}). Here the sub-Riemannian structure on $G$ is the natural product structure induced by the factors, and therefore the sub-Laplacian $\opL$ on $G$ is the sum of the sub-Laplacians on the factors $G^{(\jr)}$. 

For $m \in \RR$, let us denote by $S^m(\RR^k)$ the standard \emph{symbol class of order $m$}, i.e., the Fr\'echet space of the smooth functions $a : \RR^k \to \CC$ such that
\begin{equation}\label{eq:classicalSm_intro}
\sup_{\zeta \in \RR^k} (1+|\zeta|)^{|\alpha|-m} |\partial_\zeta^\alpha a(\zeta)| < \infty \qquad\text{for all } \alpha \in \NN^k.
\end{equation}

As our main result we shall prove the following essentially sharp $L^p$-estimates for the wave equation driven by the sub-Laplacian $\opL$ on $G$.

Here and in what follows, for two nonnegative quantities $A$ and $B$, we write $A \lesssim B$ to indicate that the inequality $A \leq C B$ holds for some unspecified constant $C$, while $A \simeq B$ stands for the conjunction of $A \lesssim B$ and $B \lesssim A$; variants such as $\lesssim_{p}$ and $\simeq_p$ indicate that the implicit constants may depend on the parameter $p$.

\begin{thm}\label{thm:main}
Let the $2$-step Carnot group $G$ be the direct product of finitely many M\'etivier groups and (possibly) an abelian group. Let $d$ be the topological dimension of $G$. Let $p \in [1,\infty]$ and
\begin{equation}\label{eq:s_cond}
s > (d-1)|1/p-1/2|.
\end{equation}
\begin{enumerate}[label=(\roman*)]
\item\label{en:main_splocest} For all $\chi \in C^\infty_c(0,\infty)$ and all $\lambda \geq 1$,
\begin{equation}\label{eq:Lpwavebds}
\sup_{t \in \RR}\|\exp(i t \sqrt{\opL}) \chi(|t|\sqrt{\opL}/\lambda) \|_{p \to p} \lesssim_{\chi,p,s} \lambda^s.
\end{equation}
\item\label{en:main_symbol} Let $\cA$ and $\cB$ be bounded subsets of $S^{-s}(\RR)$ and $S^{1-s}(\RR)$.
Then the operators
\[
a(t\sqrt{\opL}) \exp(it\sqrt{\opL}), \qquad a(t\sqrt{\opL}) \cos(t\sqrt{\opL}), \qquad b(t\sqrt{\opL}) \frac{\sin(t\sqrt{\opL})}{t\sqrt{\opL}}
\]
are $L^p$-bounded uniformly in $a \in \cA$, $b \in \cB$ and $t \in \RR$.
\item\label{en:main_cauchy} The solution $u = u(t,\bx)$ of the initial value problem
\begin{equation}\label{eq:ivproblem}
\begin{cases}
\partial_t^2 u = -\opL u \\
u|_{t=0} = f \\
\partial_t u|_{t=0} = g
\end{cases}
\end{equation}
for the wave equation driven by the sub-Laplacian $\opL$ on $G$ satisfies
\[
\|u(t,\cdot)\|_{p} \lesssim_{s,p} \|(1+t^2\opL)^{s/2} f\|_{p} + \|t(1+t^2\opL)^{(s-1)/2} g\|_{p}
\]
for all $t \in \RR$.
\end{enumerate}
\end{thm}

Item \ref{en:main_cauchy} in Theorem \ref{thm:main} is a fixed-time $L^p$-bound with \emph{loss of derivatives} for the wave equation driven by the sub-Laplacian $\opL$: indeed, if we define the Sobolev spaces $L^p_s(G)$ adapted to the sub-Laplacian $\opL$ by setting
\[
\|h\|_{L^p_s(G)} \defeq \|(1+\opL)^{s/2} h\|_p
\]
(see, e.g., \cite{Fo} for details), then Theorem \ref{thm:main}\ref{en:main_cauchy} shows that, if the initial data $f,g$ are sufficiently smooth, i.e., $f \in L^p_s(G)$ and $g \in L^p_{s-1}(G)$ for some $s$ satisfying \eqref{eq:s_cond}, then the solution $u(t,\cdot)$ of the initial value problem \eqref{eq:ivproblem} remains in $L^p(G)$ for all times $t \in \RR$. The index $s$ thus quantifies the loss of derivatives in the estimate. As the solution of the initial value problem can be written as
\[
u(t,\cdot) = \cos(t\sqrt{\opL}) f + \frac{\sin(t\sqrt{\opL})}{\sqrt{\opL}} g,
\]
item \ref{en:main_cauchy} can be deduced from the estimates for the wave propagators $\cos(t\sqrt{\opL})$ and $\sin(t\sqrt{\opL})$ in item \ref{en:main_symbol}. Finally, item \ref{en:main_splocest} in Theorem \ref{thm:main} is a spectrally localised $L^p$-bound for the half-wave propagator $\exp(it\sqrt{\opL})$, to which items \ref{en:main_symbol} and \ref{en:main_cauchy} can be reduced.

As shown in \cite{MMNG}, the condition \eqref{eq:s_cond} on the index $s$ in the above estimates is sharp, up to possibly the endpoint, and matches the range of validity of the analogous estimates for the classical wave equation on $\RR^d$ \cite{Miy,Per} and for the wave equation driven by an elliptic Laplacian on a compact $d$-manifold \cite{SSS}. Crucially, the sub-Laplacian $\opL$ on $G$ is \emph{not} elliptic. This lack of ellipticity influences in a dramatic way the local structure of the underlying sub-Riemannian geometry, particularly in relation to the geodesic flow, resulting in substantial challenges in investigating the fine properties of wave propagation in this setting.

In these regards, notice that the Hausdorff dimension associated with the sub-Riemannian metric on a $2$-step Carnot group $G$ is the so-called \emph{homogeneous dimension} $Q = \dim\lie{g}_1 + 2 \dim\lie{g}_2$ of $G$, which is strictly larger than the topological dimension $d = \dim \lie{g}_1 + \dim \lie{g}_2$. Thus, it is a priori nonobvious that the sharp range \eqref{eq:s_cond} for $L^p$-bounds for the wave equation driven by the sub-Laplacian $\opL$ should be determined by the topological dimension, much as in the Euclidean and elliptic cases, and not by the homogeneous dimension.

In the case of a single factor (i.e., $n=1$ and $\dim G^{(0)} = 0$), the result in Theorem \ref{thm:main} is already known. More precisely, when $G$ is an isotropic Heisenberg group, the above estimates were first obtained in \cite{MSt}. Those results were sharpened in \cite{MSe}, where endpoint estimates for $s=(d-1)|1/p-1/2|$ were also obtained, in the more general context of (isotropic) Heisenberg-type groups. 
A different, arguably more robust and geometric approach was then developed in \cite{MMwave}, which covers all M\'etivier groups in the non-endpoint case $s>(d-1)|1/p-1/2|$.

One of the reasons of interest of Theorem \ref{thm:main} is that it shows that the M\'etivier condition in itself is not necessary to obtain the above-stated sharp $L^p$-bounds for the wave equation. Indeed, when more than one factor is present, the direct product groups $G = G^{(0)} \times G^{(1)} \times \dots \times G^{(n)}$ considered in Theorem \ref{thm:main} are \emph{not} M\'etivier groups.
More precisely, if $\lie{g}_1^{(\jr)}$ denotes the $G^{(\jr)}$-component of the first layer $\lie{g}_1$, and $\mu^{(\jr)}$ denotes the $G^{(\jr)}$-component of $\mu \in \lie{g}_2^*$, then the radical $\Rad_\mu$ defined in \eqref{eq:radical} is given by
\[
\Rad_\mu = \lie{g}_1^{(0)} \oplus \bigoplus_{\jr \tc \mu^{(\jr)} = 0} \lie{g}_1^{(\jr)}.
\]
Thus, when the abelian factor $G^{(0)}$ is present, $\Rad_\mu$ is nontrivial for all $\mu \in \lie{g}_2^*$; when $\dim G^{(0)} = 0$, instead, $\Rad_{\mu}$ is nontrivial whenever a component of $\mu$ along any of the factors $G^{(\jr)}$ vanishes. 
The failure of the M\'etivier condition \eqref{eq:metivier} has important consequences on the geometry of the $2$-step Carnot group $G$, as it is equivalent to the existence of abnormal length-minimisers (see, e.g., \cite[Proposition 3.6]{MonMor}).
By ``breaking the M\'etivier barrier'', the proof of Theorem \ref{thm:main} may therefore pave the way for the analysis of more general $2$-step Carnot groups, where the behaviour of the radical $\Rad_\mu$ as a function of $\mu$ may be more complicated.

Homogeneous left-invariant sub-Laplacians on Carnot groups serve as local models for more general sub-Laplacians on sub-Riemannian manifolds, much as the Euclidean Laplacian on $\RR^d$ is a local model for second-order elliptic operators (see, e.g., \cite{Bel,NRS,RS}). Since $L^p$-bounds for the wave equation on a manifold transfer to the corresponding local model (see, e.g., \cite[Section 5]{Mkn}), understanding the case of Carnot groups is a prerequisite step for the study of the wave equation on more general sub-Riemannian manifolds, and the present work can be thought of as a contribution to this programme. In particular, since we allow for nontrivial abelian factors, the direct product groups considered in Theorem \ref{thm:main} include, among others, the local models for \emph{quasi-contact} sub-Riemannian manifolds \cite{BBCN,BNR,Cha,Sav}.

The sharp $L^p$-bounds for the wave equation on the direct product group $G$ in Theorem \ref{thm:main} do not immediately reduce to the analogous bounds for the factors $G^{(\jr)}$, much as the study of the classical wave equation on $\RR^n$ does not simply reduce to that of the wave equation on $\RR^1$. This is also clear when looking at the underlying geometry: in the Euclidean case, the ``wave fronts'' (sets of endpoints of geodesics of a fixed length emanating from a given point) are spheres, which have no product structure; similarly, the structure of the sub-Riemannian geodesic flow and the associated wave fronts on direct product groups change considerably, compared to the case of a single M\'etivier group (see Figures \ref{f:wavefronts} and \ref{f:wavefronts_prod}). Indeed, our proof of Theorem \ref{thm:main}, while based on the geometric approach developed in \cite{MMwave}, presents a number of additional challenges compared to the single-factor case.

We remark that, if one is not aiming for the optimal range \eqref{eq:s_cond}, the validity of $L^p$-bounds of the form \eqref{eq:Lpwavebds} for a sufficiently large $s$ can be established with more elementary methods and in greater generality. For example, the classical spectral multiplier theorem of \cite{Ch,MaMe} implies that \eqref{eq:Lpwavebds} holds for $s > Q|1/p-1/2|$ on \emph{any} Carnot group (of arbitrary step), where $Q$ is the homogeneous dimension of $G$. Sharper multiplier theorems are actually known for certain classes of $2$-step Carnot groups, including M\'etivier groups and direct products thereof \cite{Heb,MSt} but not limited to those \cite{Mhr,MMnew}, which imply the bounds \eqref{eq:Lpwavebds} for $s > d|1/p-1/2|$. However, while the multiplier theorems in \cite{Heb,MSt,Mhr,MMnew} are sharp on their own (see \cite{MMgafa}), they do not directly imply the wave equation bounds \eqref{eq:Lpwavebds} in the sharp range \eqref{eq:s_cond}. Instead, the sharp wave equation bound in Theorem \ref{thm:main} can be used to recover, via subordination \cite{Mu}, the sharp multiplier theorems contained in \cite{Heb,MSt}, even in a slightly refined form (see \cite[Corollary 1.2]{MMwave}).

\subsection{Proof strategy}\label{ss:strategy}
Let us fix a nontrivial cutoff $\chi \in C^\infty_c(0,\infty)$, and let us denote by $\overline{B}(\bx,r)$ the closed sub-Riemannian ball with radius $r\geq 0$ centred at $\bx \in G$.
By standard arguments (see \cite{MMwave,MSe}), the proof of Theorem \ref{thm:main} can be reduced to that of the following spatially and spectrally localised $L^1$-estimate for the convolution kernel of the half-wave propagator $\exp(t\sqrt{\opL})$ at time $t =\pm 1$:
\begin{equation}\label{eq:basic_l1est}
\|\chr_{\overline{B}(0,2)} \exp(\pm i \sqrt{\opL}) \chi(\sqrt{\opL}/\lambda) \delta_0 \|_{1} \lessapprox \lambda^{(d-1)/2}
\end{equation}
for all $\lambda \gg 1$, where $A \lessapprox B$ means $A \lesssim_\epsilon \lambda^{\epsilon} B$ for any $\epsilon>0$, while $\delta_0$ is the Dirac delta at the identity element $0 \in G$.

Our proof of \eqref{eq:basic_l1est} makes fundamental use of the technique that we developed in \cite{MMwave}, which hinges on the construction of a Fourier integral operator (FIO) representation for (part of) the wave propagator associated to $\opL$, where the phase function is complex-valued and explicitly given in terms of the sub-Riemannian geodesic flow.
The introduction in \cite{MMwave} includes a detailed summary of the proof strategy used there, to which we refer the interested reader.

Here we shall limit ourselves to a brief outline of the main steps, in order to highlight the new challenges brought by the direct product setup, and the new techniques needed to address them.

\smallskip

The approach of \cite{MMwave} is inspired by that used in \cite{SSS} to obtain sharp $L^p$-bounds for the wave propagator driven by an elliptic Laplacian on a compact manifold, which is also based on a FIO representation. 
However, the classical construction used in \cite{SSS}, based on a real-valued phase function, 
does not allow one to obtain a FIO representation beyond the first conjugate locus; the latter is a critical obstruction in the sub-Riemannian case, as conjugate points may be arbitrarily close to the initial point and occur at arbitrarily small times (cf.\ \cite[Theorem 12.16]{ABB} and Figure~\ref{f:wavefronts}).

This is why in \cite{MMwave} we adapt to the sub-Riemannian setting of $2$-step Carnot groups the construction of a global FIO representation for the wave propagator given in \cite{LSV,SV}, which instead is based on a complex-valued phase function and remains valid beyond caustics.
Once such a FIO representation is achieved, a variation of the method from \cite{SSS} can eventually be employed to obtain the desired $L^1$-bounds. 

\smallskip

Recall that $G$ can be identified via the exponential map to its Lie algebra $\lie{g} = \lie{g}_1 \oplus \lie{g}_2$ and therefore to $\RR^d = \RR^{d_1} \times \RR^{d_2}$, where $d_1$ and $d_2$ are the dimensions of the first and second layers of $\lie{g}$.
Let us write
\[
\bx = (x,u) \qquad\text{and}\qquad \bxi = (\xi,\mu)
\]
for the space and frequency variables on $G$, each split into first and second layer components. One of the basic observations in \cite{MMwave} is that, by homogeneity considerations, one may prove that the spectral localisation $\sqrt{\opL} \simeq \lambda$ in \eqref{eq:basic_l1est} essentially corresponds to the frequency localisation
\begin{equation}\label{eq:spectrumvsfrequency}
\max\{|\xi|,|\mu|^{1/2}\} \approx \lambda,
\end{equation}
where $A \approx B$ means the conjunction of $A \lessapprox B$ and $B \lessapprox A$. On the other hand, the analysis in \cite{MMwave} shows that, already in the case of a single (M\'etivier) factor, the FIO representation for the wave propagator is only achievable for a part of the frequency region \eqref{eq:spectrumvsfrequency}, the so-called ``FIO region''. For the remaining frequency region, dubbed the ``anti-FIO region'', a different method must be employed.

To appreciate the distinction between FIO and anti-FIO regions at a heuristic level, recall that, when working at the frequency scale $\lambda \gg 1$, according to the uncertainty principle the corresponding space scale would be $1/\lambda$. On the other hand, by looking at the wave front on a Heisenberg group (see Figure \ref{f:wavefronts}), one sees that part of it consists of a sequence of ``zig-zags'' becoming denser and denser; so, when working at a space resolution $1/\lambda$, when the distance between the folds becomes too small, one can no longer distinguish between them. The anti-FIO region corresponds to this ``blurred'' portion of the wave front at a given scale, which cannot be tackled via FIO techniques. Instead, in \cite{MMwave} the anti-FIO region is dealt with by means of ``weighted Plancherel estimates'', which are a classical tool in the proof of sharp spectral multiplier theorems for sub-Laplacians \cite{Heb,MSt_mult} and effectively allow one to take advantage of the limited spatial propagation of the corresponding geodesics.

\begin{figure}

{\small\begin{tikzpicture}
\node[draw=none,fill=none] at (0,0){\includegraphics[width=.5\textwidth]{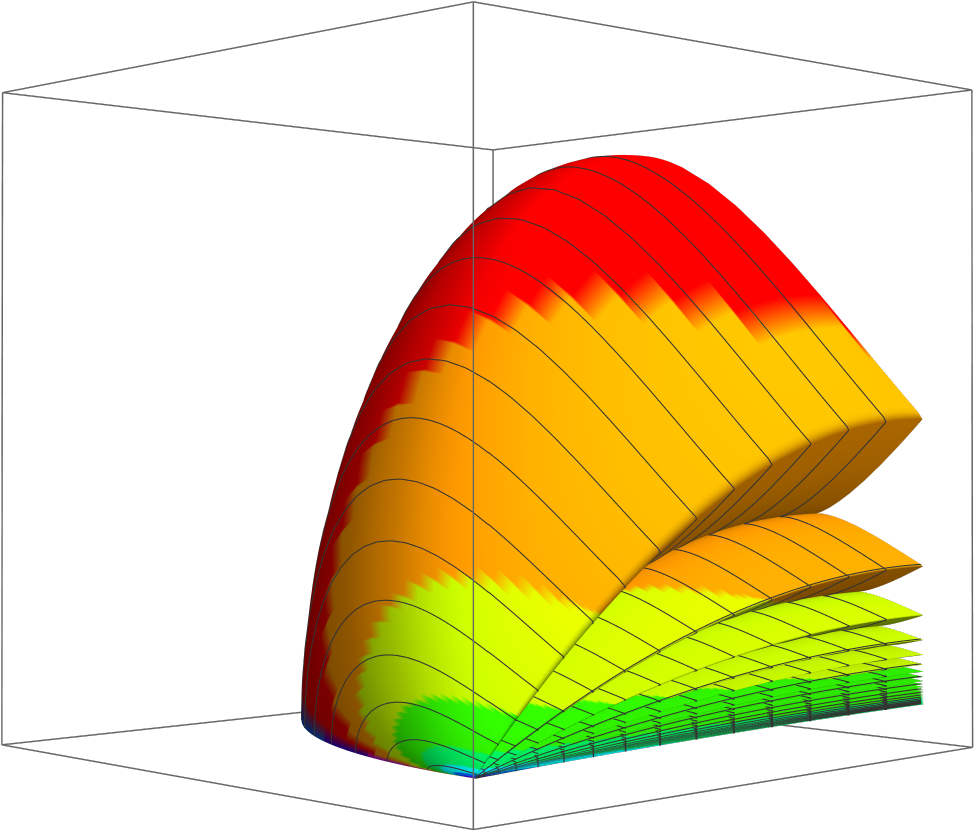}};
\node[draw=none,fill=none] at (-2,-2.6){$|x^{(1)}|$};
\node[draw=none,fill=none] at (1.5,-2.6){$x^{(0)}$};
\node[draw=none,fill=none] at (3.3,0.1){$u$};
\end{tikzpicture}}

\caption{Wave front profile on $\RR \times H_1$. The colouring indicates how the part of the wave front corresponding to the FIO region grows as the spectral parameter $\lambda$ grows. Indeed, recall that points on the wave front are parametrized by the initial covectors $\bxi$ of the corresponding geodesics. Moreover, the FIO condition \eqref{eq:convergence_FIOparametrix} is equivalent to $\sigma_*(\bxi) |\xi| \lll \max\{ |\xi|,|\mu|^{1/2} \}$, which, in light of \eqref{eq:spectrumvsfrequency}, turns into $\sigma_*(\bxi) |\xi| \lesssim \lambda$ if we ignore small powers $\lambda^\varepsilon$. The picture is coloured according to the value of $\sigma_*(\bxi) |\xi|$ --- each colour corresponds to a dyadic size --- and shows that, as $\lambda$ grows, the region where $\sigma_*(\bxi) |\xi| \lesssim \lambda$ includes denser and denser folds.}
\label{f:FIOregion}
\end{figure}

In the case of direct products, the splitting between FIO region and anti-FIO region, and the method to deal with the latter, turn out to be considerably more complicated.
Indeed, let $\langle \cdot,\cdot \rangle$ be the inner product on $\lie{g}_1$ associated with the sub-Riemannian structure on $G$, and define for any $\mu \in \lie{g}_2^*$ the skewsymmetric linear endomormphism $J_\mu : \lie{g}_1 \to \lie{g}_1$ by
\begin{equation}\label{eq:Jmu}
\langle J_\mu x, x' \rangle = \mu[x,x'] \qquad \forall x,x' \in \lie{g}_1.
\end{equation}
 Then the iterative construction of the FIO representation from \cite{MMwave} (applied in solving the corresponding transport equations for the amplitude) effectively involves, at each iteration step, a multiplication by the quantity
\[
\sigma_*(\bxi) \defeq \frac{|\mu|^2}{\langle |J_\mu| \xi, \xi\rangle},
\]
where $|J_\mu| \defeq \sqrt{J_\mu^* J_\mu}$ (see Propositions \ref{prp:FIO_repn_wave} and \ref{prp:Lambda_SmF}\ref{en:Lambda_SmF_LambdaI} below). Thus, to ensure the convergence of the iterative construction, we need to require that
\begin{equation}\label{eq:convergence_FIOparametrix}
\sigma_*(\bxi) \lll 1,
\end{equation}
where $A \lll B$ means $A \lesssim \lambda^{-\epsilon} B$ for some $\epsilon > 0$. If $G$ is M\'etivier, then
\[
\sigma_*(\bxi) \simeq \frac{|\mu|}{|\xi|^2}
\]
and the FIO region simply corresponds to the frequencies where $|\mu| \lll |\xi|^2$. However, in the direct product case considered in Theorem \ref{thm:main}, we have
\[
\sigma_*(\bxi) \simeq \frac{|\mu|^2}{\sum_{\jr=1}^n |\mu^{(\jr)}| |\xi^{(\jr)}|^2},
\]
and therefore the condition $|\mu| \lll |\xi|^2$ is not enough to guarantee \eqref{eq:convergence_FIOparametrix}.
In other words, here we have a larger anti-FIO region, for which we need to devise a different approach.
One of the contributions of the present paper is showing that this larger anti-FIO region can be dealt with by a more sophisticated use of ``product-type weighted Plancherel estimates''; this approach, developed in Section \ref{s:antiFIO} below, eventually allows us to reduce to the region where 
\begin{equation}\label{eq:FIOprod}
|\mu^{(\jr)}| \lll |\xi^{(\jr)}|^2 \quad\text{ for all } \jr =1,\dots,n
\end{equation}
(see Figure \ref{f:FIOregion}), 
which is amenable to the FIO parametrix construction because \eqref{eq:convergence_FIOparametrix} holds there.

\smallskip 
Further important differences from the single-factor case considered in \cite{MMwave} arise in the treatment of the FIO region. Namely, in \cite{MMwave} the FIO region was further split into an ``elliptic region'' (where $|\mu| \ll |\xi|$) and a ``nonelliptic region'' (where $|\xi| \lesssim |\mu| \lll |\xi|^2$); the latter region corresponds to, roughly speaking, the inital covectors for which the associated normalised geodesics cross the caustic sets at some time $t \in (0,1]$. The difference between the two regions may be appreciated by looking at the formulas for the geodesic flow (see Proposition \ref{prp:flow_alt} below), which involve expressions such as $\exp(J_{t\mu/|\xi|})$ and have therefore an oscillating behaviour when $\mu/|\xi|$ is large (recall that $J_{\mu}$ is skewsymmetric and depends linearly on $\mu$). While the elliptic region could be treated in \cite{MMwave} by closely following the approach of \cite{SSS}, for the nonelliptic region a nontrivial modification of that approach was employed, requiring an extra decomposition and a nonlinear change of variables in frequency, and exploiting in an essential way a sharper spatial localisation given by the ``Gaussian decay'' provided by the imaginary part of the phase function.

In the case of direct products considered here, due to the more complicated structure of the geodesic flow, it does not seem possible to have a simple splitting of the FIO region \eqref{eq:FIOprod} into two regions (elliptic and nonelliptic). Indeed, 
the oscillating behaviour of the component of the flow along the $\jr$th factor is governed by the ratio $\mu^{(\jr)}/|\xi|$ (see Corollary \ref{cor:flow_prod} below). Thus, depending on the frequency, the components of the flow along some factors may present an elliptic behaviour, while the components along other factors may present a nonelliptic behaviour, according to whether $|\mu^{(\jr)}| \ll |\xi|$ or $|\mu^{(\jr)}| \gtrsim |\xi|$ for a given $\jr \in \{1,\dots,n\}$. Hence we need to develop a sufficiently robust approach, allowing us to deal with mixed behaviours as well.
The appearance of such mixed behaviours is but one instance of the intrinsically multi-scale nature of the problem at hand, which already exists in the single-factor setting, but presents substantial new challenges in the case of direct products.

Specifically, in the case of a single factor, for the analysis of the nonelliptic region $|\xi| \lesssim |\mu| \lll |\xi|^2$, one needs to deal with the fact that the two components $\xi$ and $\mu$ of the frequency variable may have substantially different magnitudes, and moreover the supposedly ``leading'' scale $|\xi| \approx \lambda$ (i.e., the one corresponding to the spectral scale of $\sqrt{\opL}$ that appears in \eqref{eq:basic_l1est} and should govern the overall estimate) is actually the smaller one.
To address this issue, one of the key ideas in \cite{MMwave}, following dyadic decompositions in $\xi$ and in $\mu$, is that of implementing an \emph{automorphic scaling}, i.e., a parabolic scaling $(\xi,\mu) \mapsto (\xi/T,\mu/T^2)$ by an appropriate parameter $T \geq 1$, aimed at reducing to a single-scale frequency region (where $1 \lll |\xi| \simeq |\mu| \lessapprox \lambda$ after scaling).

That approach, however, does not appear to be viable in the direct product case: even when each factor is in the nonelliptic range $|\xi| \lesssim |\mu^{(\jr)}| \lll |\xi^{(\jr)}|^2$, one needs to deal with the multiple possible scales of the various components $\xi^{(\jr)}$ and $\mu^{(\jr)}$ of the frequency variable, and a (one-parameter) automorphic scaling can no longer be used to reduce to a single scale.

\smallskip

This is why here we devise a different approach to effectively deal with these multiple scales. 
First of all, in Section \ref{s:FIOconstr} below, we develop a multi-scale analysis of the FIO representation construction from \cite{MMwave}, showing that product-type frequency localisations (corresponding to a dyadic decomposition of each of the components $\xi^{(\jr)}$ and $\mu^{(\jr)}$) are compatible with such construction.
Once the FIO representation is established, in Section \ref{ss:scaling} we implement a \emph{multi-parameter, non-automorphic scaling} of the frequency variable, so that, after the scaling, all the components $\xi^{(\jr)}$ and $\mu^{(\jr)}$ have the same scale $|\xi| \approx \lambda$; notice that, differently from the approach of \cite{MMwave}, here the scaling does not reduce the overall size of $|\xi|$, which remains comparable with the spectral scale $\lambda$. Beside this scaling, much as in \cite{MMwave}, an additional decomposition and a nonlinear change of variables are implemented, focusing on the components $\mu^{(\jr)}$ along the factors in the nonelliptic range; this allows us to take advantage of the ``almost-periodicity'' properties of the oscillating expressions appearing in the geodesic flow.

Most importantly, in Section \ref{ss:multiscale_SSS} below we develop a multi-scale variant of the frequency decomposition used in \cite{SSS} to prove sharp $L^1$-bounds for FIOs. One of the basic ideas in \cite{SSS} is that of decomposing a single-scale frequency region $|\bxi| \simeq \lambda$ into ``frequency boxes'', in each of which the phase function can effectively be linearised, so $L^1$-bounds can be proved by means of repeated integration by parts and summing the contributions from the various boxes. 
While the classical, tube-shaped frequency boxes used in \cite{SSS} have just two sizes (a longer radial size $\lambda$ and a shorter transversal size $\lambda^{1/2}$), the multi-scale boxes that we use here may also have intermediate sizes in certain transversal directions, according to how the phase function depends on the various components of the frequency variable.

A similar idea was used in \cite{BDIM_FIOcone} for the analysis of FIO-cone multipliers in $\RR^3$; much as in \cite{BDIM_FIOcone}, we shall refer to our multi-scale frequency boxes as \emph{L-boxes}, as they are suitable for linearising the phase function. Crucially, the use of larger transversal sizes in certain directions effectively reduces the number of boxes in the frequency decomposition. This smaller number of boxes leads to a sharpening of the resulting estimate, which turns out to be essential to prove Theorem \ref{thm:main} in full generality (see Remark \ref{rem:final_computation_analysis} below).

\smallskip

We point out that, differently from \cite{SSS} and much as in \cite{MMwave}, in order to control the contribution of these L-boxes in certain ``non-elliptic'' first-layer directions, we shall exploit the ``Gaussian decay'' stemming from the imaginary part of the phase function, while integrations by parts will only be used to deal with the remaining directions.
As a consequence, while in \cite{SSS} the focus is on the nondegeneracy of the mixed (space-frequency) Hessian of the phase function (which naturally appears, after linearising the phase, as the change-of-variable map used to obtain $L^1$-estimates for the various pieces), here we are led to considering certain square submatrices of the mixed Hessian (or rather its real part), corresponding to the directions in which we do integrate by parts.

A further issue, already present in \cite{MMwave}, is the fact that our FIOs include a density term (namely, the square root of the determinant of the mixed Hessian $\partial_{\bxi} \nabla_{\bx} \phi$ of the phase function $\phi$, see formulas \eqref{eq:fio_Iq} and \eqref{eq:den} below), whose potential blow-up must also be controlled.

In our product setting, tackling both issues requires a more sophisticated argument than in \cite{MMwave}, due to the presence of mixed elliptic-nonelliptic regimes. This leads to a delicate analysis of the mixed Hessian $\partial_{\bxi} \nabla_{\bx} \Re \phi$ of the real part of the phase function, aimed at identifying appropriate square submatrices thereof, whose determinant is comparable in modulus to that of the full mixed Hessian $\partial_{\bxi} \nabla_{\bx} \phi$ (see Proposition \ref{prp:lowerbd_det} and Remark \ref{rem:mixedhessian} below).

\smallskip

We remark that the multi-scale method devised here for the FIO region may also be used in the single-factor case; this yields an alternative approach to the analysis of the FIO region on a M\'etivier group, which is arguably conceptually simpler than that based on the automorphic scaling presented in \cite{MMwave}.
The approach of \cite{MMwave} indeed leads to a somewhat ``artificial'' change of the overall size $|\bxi|$ of the frequency variable, making it smaller than the spectral size $\lambda$, while simultaneously enlarging the size of the space variables and moving to a time $T$ larger than $1$. By not implementing the automorphic scaling, here we avoid some of the technical complications arising in \cite{MMwave} due to large space-time scales. The new method appears anyway to be indispensable to tackle the intrinsically multi-scale nature of the problem on direct products, which in turn reflects the considerably more complicated structure of $2$-step Carnot groups beyond the M\'etiver class.

\subsection{Notation}
We write $\chr_S$ for the characteristic function of a set $S$. We also write $\#S$ for the number of elements of a finite set $S$. 
We denote by $\Rnon$ and $\Rpos$ the sets $[0, \infty)$ and $(0, \infty)$ of nonnegative and positive real numbers
respectively. We write $\NN$ for the set of natural numbers (including 0) and $\Npos$ for
the set $\NN \setminus \{0\}$ of positive integers. Furthermore, we write $\dot\RR^k$ for $\RR^k \setminus \{0\}$ (not to be confused with $(\dot\RR)^k$).
We denote by $\Sz(\RR^k)$ the Schwartz class of rapidly decaying smooth functions on $\RR^k$.

Unless otherwise specified, elements of $\RR^k$ or $\CC^k$ are thought of as column vectors.
For a scalar-valued function $f = f(x)$ with variable $x \in \RR^k$, we write $\nabla_x f$ for the column vector of partial derivatives $(\partial_{x_j} f)_j$, and $\partial_x f = (\nabla_x f)^\trn$ for the corresponding row vector. Correspondingly, if $v = v(x)$ is a (column) vector-valued function, then $\partial_x v$ is a matrix, whose columns are the partial derivatives $\partial_{x_j} v$.
The hessian matrix of a scalar-valued function $f = f(x)$ is therefore denoted by $\partial_x \nabla_x f$.

\smallskip

As already mentioned, if $A$ and $B$ are two nonnegative numbers, we write $A \lesssim B$ to indicate that there
exists a constant $C \in (0, \infty)$ such that $A \leq CB$. We also write $A \simeq B$ to denote
the conjunction of $A \lesssim B$ and $B \lesssim A$. Subscripted variants such as $\lesssim_p$ and $\simeq_p$ are
used to indicate that the implicit constants may depend on a parameter $p$.

Many estimates below will depend on a spectral parameter $\lambda \gg 1$. We shall write $A \lessapprox B$ to denote that $A \lesssim_\epsilon \lambda^\epsilon B$ for all $\epsilon > 0$; $A \approx B$ means the conjunction of $A \lessapprox B$ and $B \lessapprox A$. We shall instead write $A \lll B$ to denote that $A \lesssim \lambda^{-\epsilon} B$ for some $\epsilon > 0$.

\section{Preliminaries}

\subsection{Carnot groups and sub-Laplacians}\label{ss:carnot}
In this paper we shall almost exclusively consider $2$-step Carnot groups, as described in the introduction. Nevertheless, as we occasionally mention Carnot groups of step other than $2$, we briefly recall here some basic definitions and results that apply to Carnot groups of arbitrary step, while referring to \cite{ABB,FoSt,VSC} for more details.

A stratified Lie group $G$ is a connected, simply connected nilpotent Lie group, whose Lie algebra is equipped with a stratification $\lie{g} = \bigoplus_{j \in \Npos} \lie{g}_j$, i.e., a direct sum decomposition into linear subspaces $\lie{g}_j$, called layers, such that $[\lie{g}_1,\lie{g}_j] = \lie{g}_{j+1}$ for all $j \in \Npos$. As $\lie{g}$ is nilpotent, only finitely many layers are nontrivial; so there is a maximum $s \in \Npos$ such that $\lie{g}_s \neq \{0\}$, and in this case we say that $G$ is $s$-step. Notice that $1$-step groups are abelian, i.e., they are isomorphic to the additive group $\RR^d$, where $d = \dim \lie{g}$ is the topological dimension of $G$. In general, as $G$ is nilpotent, it can be identified as a manifold with $\lie{g}$ via the exponential map, and Lebesgue measure on $\lie{g}$ corresponds to a left and right Haar measure on $G$, which we shall use to define the Lebesgue spaces $L^p(G)$.

Recall that, as a vector space, the Lie algebra $\lie{g}$ is the tangent space $T_0 G$ at the identity element $0 \in G$. Thus, the choice of an inner product $\langle \cdot,\cdot \rangle$ on the first layer $\lie{g}_1$ uniquely determines a left-invariant sub-Riemannian structure on $G$: here the horizontal distribution $HG$ is the left-invariant subbundle of the tangent bundle $TM$ whose fibre $H_0 G$ at the identity element is the first layer $\lie{g}_1$, and the metric tensor along the fibres of $HG$ is obtained from $\langle \cdot,\cdot \rangle$ by left translations. The associated left-invariant sub-Laplacian $\opL$ can be written as
\[
\opL = -\sum_{j=1}^{d_1} X_j^2,
\]
where $d_1 = \dim\lie{g}_1$ and $X_1,\dots,X_{d_1}$ is any system of left-invariant vector fields that constitute an orthonormal frame for $HG$, i.e., whose values at $0$ give an orthonormal basis of $\lie{g}_1$. The left-invariant vector fields $X_j$ are formally skew-adjoint with respect to the Haar measure on $G$, and therefore $\opL$ is formally self-adjoint.

As $\lie{g}_1$ bracket-generates the whole Lie algebra $\lie{g}$, the vector fields $X_1,\dots,X_{d_1}$ satisfy H\"ormander's condition and therefore $\opL$ is hypoelliptic. Correspondingly, any pair of points of $G$ can be joined by a horizontal curve (i.e., a curve that is tangent to the horizontal distribution), and the sub-Riemannian distance $\dist(\bx,\by)$ between two points $\bx,\by \in G$ is the infimum of the lengths of the horizontal curves joining $\bx$ to $\by$.
By left-invariance, $\dist(\bx,\by) = \dist(\by^{-1} \bx, 0)$ and moreover, by homogeneity considerations, it is not difficult to check that
\[
\dist(\bx,0) \simeq \max_{j=1,\dots,s} |\pi_j \bx|^{1/j},
\]
where $\pi_j\bx$ is the component of $\bx \in G \cong \lie{g} = \lie{g}_1 \oplus \dots \oplus \lie{g}_s$ along the $j$th layer $\lie{g}_j$. Correspondingly, the Hausdorff dimension of the metric space $(G,\dist)$ is the homogeneous dimension $Q$ of $G$, given by
\[
Q = \sum_{j=1}^s j d_j, \qquad\text{where } d_j = \dim \lie{g}_j.
\]

We refer to a stratified Lie group $G$ equipped with the above-described sub-Riemannian structure and sub-Laplacian $\opL$ as a Carnot group.

\subsection{The direct product assumption}

Recall the definition of M\'etivier group from \eqref{eq:metivier}.
Unless otherwise specified, throughout the paper we make the following structural assumption on the group $G$ and the sub-Laplacian $\opL$ thereon.

\setasstag{MP}
\begin{ass}\label{ass:prodmetivier}
The $2$-step Carnot group $G = G^{(0)} \times G^{(1)} \times \dots \times G^{(n)}$ is the direct product of an abelian group $G^{(0)}$ and M\'etivier groups $G^{(1)},\dots,G^{(n)}$, and the sub-Laplacian $\opL$ decomposes as a sum 
\begin{equation}\label{eq:subldecomp}
\opL = \opL_0 + \opL_1 + \dots + \opL_n
\end{equation}
of the ``partial'' sub-Laplacians $ \opL_\jr$ on the factors $G^{(\jr)}$.
\end{ass}

Under Assumption \ref{ass:prodmetivier}, we shall denote by $d^{(\jr)}$ and $Q^{(\jr)}$ the topological and homogeneous dimensions of the factor $G^{(\jr)}$; thus 
\[
d^{(\jr)} = d_1^{(\jr)} + d_2^{(\jr)} \qquad\text{and}\qquad Q^{(\jr)} = d_1^{(\jr)} + 2 d_2^{(\jr)}
\]
for $\jr=0,\dots,n$, where $d_1^{(\jr)}$ and $d_2^{(\jr)}$ are the dimensions of the first and second layers of $G^{(\jr)}$ respectively; notice that $d_1^{(0)} = d^{(0)}$ and $d_2^{(0)} = 0$.

As mentioned in the introduction, we shall write $\bx = (x,u)$ and $\bxi =(\xi,\mu)$ for the space and frequency variables on $G$, each split into first and second layer components. 
Under Assumption \ref{ass:prodmetivier}, 
with appropriate choices of coordinates,
\begin{gather*}
x = (x^{(0)},x^{(1)},\dots,x^{(n)}), \qquad u = (u^{(1)},\dots,u^{(n)}),\\
\xi = (\xi^{(0)},\xi^{(1)},\dots,\xi^{(n)}), \qquad \mu = (\mu^{(1)},\dots,\mu^{(n)}),
\end{gather*}
and we shall also write
\[
\bx^{(0)} = x^{(0)}, \qquad \bx^{(\jr)} = (x^{(\jr)},u^{(\jr)}), \qquad
\bxi^{(0)} = \xi^{(0)}, \qquad \bxi^{(\jr)} = (\xi^{(\jr)},\mu^{(\jr)})
\]
($\jr=1,\dots,n$) for the coordinates on the separate factors.

In the above coordinates, the skewsymmetric endomorphism $J_\mu$ from \eqref{eq:Jmu} can be written as
\[
J_\mu x = (0,J^{(1)}_{\mu^{(1)}} x^{(1)},\dots,J^{(n)}_{\mu^{(n)}} x^{(n)}),
\]
where the $J^{(\jr)}_{\mu^{(\jr)}} : \lie{g}_1^{(\jr)} \to \lie{g}_1^{(\jr)}$ are the skewsymmetric endomorphisms associated to the factors $G^{(\jr)}$ for $\jr =1,\dots,n$. 
In other words,
\[
J_\mu = \begin{pmatrix}
0 & 0 & \hdots & 0\\
0 & J^{(1)}_{\mu^{(1)}} & \hdots & 0\\
\vdots & \vdots & \ddots & \vdots \\
0 & 0 & \hdots & J^{(n)}_{\mu^{(n)}} 
\end{pmatrix}.
\]
Further, due to the M\'etivier condition,
\begin{equation}\label{eq:metivier_J}
\left|J^{(\jr)}_{\mu^{(\jr)}} x^{(\jr)}\right| \simeq \left|\mu^{(\jr)}\right| \left|x^{(\jr)}\right|
\end{equation}
and moreover
\begin{equation}\label{eq:metivier_dim}
d_1^{(\jr)} \in 2\Npos \text{ and } d_2^{(\jr)} \leq d_1^{(\jr)} -1
\end{equation}
for $\jr=1,\dots,n$.

We shall admit the case where $d^{(0)} = 0$, i.e., the group $G^{(0)}$ is trivial and $G = G^{(1)} \times \dots \times G^{(n)}$. This simply means that, in the above formulas, one needs to ignore the components that refer to the factor $G^{(0)}$.

In order to streamline the following discussion, we introduce the notation
\begin{equation}\label{eq:tN_def}
\tN \defeq \{1,\dots,n\}, \qquad \tN_0 \defeq \begin{cases}
\tN &\text{if } d^{(0)} = 0,\\
\{0\} \cup \tN &\text{if } d^{(0)} > 0.
\end{cases}
\end{equation}
Notice that, by using the above coordinates, the group $G$ is identified, as a manifold, with the product $\prod_{\jr \in \tN_0} \RR^{d_1^{(\jr)}} \times \prod_{\jr \in \tN} \RR^{d_2^{(\jr)}}$.

For brevity, we introduce the notation $\vec d_1 \defeq (d_1^{(\jr)})_{\jr \in \tN_0}$, $\vec d_2 \defeq (d_2^{(\jr)})_{\jr \in \tN}$, and set
\[
\RR^{\vec d_1} \defeq \prod_{\jr \in \tN_0} \RR^{d_1^{(\jr)}}, \quad \RR^{\vec d_2} \defeq \prod_{\jr \in \tN} \RR^{d_2^{(\jr)}}, \quad
\ddot\RR^{\vec d_1} \defeq \prod_{\jr \in \tN_0} \dot\RR^{d_1^{(\jr)}}, \quad \ddot\RR^{\vec d_2} \defeq \prod_{\jr \in \tN} \dot\RR^{d_2^{(\jr)}}.
\]
We shall also use the notation 
\begin{equation}\label{eq:diff_x_u}
\begin{gathered}
D_{x^{(\jr)}} \defeq (-i\partial_{x^{(\jr)}_k})_{k = 1}^{d_1^{(\jr)}}, \qquad D_{u^{(\jr)}} \defeq (-i\partial_{u^{(\jr)}_k})_{k = 1}^{d_2^{(\jr)}},
\\
D_x \defeq (D_{x^{(\jr)}})_{\jr \in \tN_0}, \qquad D_u \defeq (D_{u^{(\jr)}})_{\jr \in \tN}
\end{gathered}
\end{equation}
for the vectors of partial derivatives in $x$ and $u$.

\subsection{Hulanicki's theorem and finite propagation speed}

As is well-known, the sub-Laplacian $\opL$ is essentially self-adjoint on $L^2(G)$, so it admits a Borel functional calculus and, for any bounded Borel function $F : [0,\infty) \to \CC$, the operator $F(\opL)$ is $L^2(G)$-bounded. By left-invariance and the Schwartz kernel theorem, such operators $F(\opL)$ can be represented as convolution operators,
\[
F(\opL) f = f* k_{F(\opL)},
\]
where $*$ is the group convolution on $G$, while the convolution kernel $k_{F(\opL)}$ in general is just a tempered distribution on $G$. By homogeneity, for all $\lambda \in \Rpos$ one has
\begin{equation}\label{eq:dil_kFopL}
k_{F(\opL/\lambda^2)} = \lambda^Q k_{F(\opL)} \circ \dil_\lambda,
\end{equation}
where $Q$ is the homogeneous dimension of $G$, while
\[
\dil_\lambda(x,u) \defeq (\lambda x, \lambda^2 u)
\]
are automorphic dilations on $G$.

Additional information on the regularity of $k_{F(\opL)}$ can be obtained under suitable size and smoothness assumptions on $F$; a general result in this direction is Hulanicki's theorem \cite{Hul}, a version of which (taken from \cite[Proposition 2.1]{MMwave}) we state below for the reader's convenience.
Here we write $\Sz(\Rnon)$ for the space of the restrictions to $\Rnon$ of Schwartz class functions on $\RR$, while $\Sz_e(\Rnon)$ denotes the subspace of the restrictions of \emph{even} Schwartz class functions, equipped with the natural Fr\'echet structures induced by $\Sz(\RR)$. The following result does not depend on Assumption \ref{ass:prodmetivier} and is actually true on Carnot groups of arbitrary step.

\begin{prp}\label{prp:hulanicki}
The linear mapping $F \mapsto k_{F(\sqrt{\opL})}$ is continuous
\begin{enumerate}[label=(\roman*)]
\item\label{en:hulanicki_Sz} from $\Sz_e(\Rnon)$ to $\Sz(G)$, and
\item\label{en:hulanicki_L1} from $\Sz(\Rnon)$ to $L^1(G)$.
\end{enumerate}
\end{prp}

Another important result for our discussion is the so called \emph{finite propagation speed} property for the wave equation driven by the sub-Laplacian $\opL$ \cite{Mel,Si}, which can be stated as follows. Here $\dist$ denotes the sub-Riemannian distance on $G$, while $\overline{B}(\bx,r)$ denotes the closed sub-Riemannian ball centred at $\bx \in G$ of radius $r\geq 0$. The following result is true on Carnot groups of arbitrary step (irrespective of Assumption \ref{ass:prodmetivier}).

\begin{prp}\label{prp:fps}
For all $t \in \RR$,
\[
\supp k_{\cos(t\sqrt{\opL})} \subseteq \overline{B}(0,|t|).
\]
As a consequence, for any sufficiently nice function $f$ on $G$,
\[
\supp (\cos(t\sqrt{\opL}) f) \subseteq \{ \bx \in G \tc \dist(\bx,\supp f) \leq |t| \}.
\]
\end{prp}

We record here an estimate that is contained in the proof of \cite[Proposition 7.1]{MMwave} and is a consequence of the finite propagation speed property for $\opL$, combined with Hulanicki's theorem. Again, this estimate does not depend on Assumption \ref{ass:prodmetivier} and is valid on any Carnot group of arbitrary step.

\begin{prp}\label{prp:drop_spec_loc}
For all $\lambda \geq 1$, $N \in \NN$, and $f \in \Sz(G)$,
\begin{multline*}
\|\chr_{\overline{B}(0,2)} \exp(\pm i\sqrt{\opL}) \chi_1(\sqrt{\opL}/\lambda) f \|_1 
\\\lesssim_N 
\|\chr_{\overline{B}(0,4)} \cos(\sqrt{\opL}) f \|_1 + 
\lambda^{-1} \|\chr_{\overline{B}(0,4)} \sqrt{\opL} \sin(\sqrt{\opL}) f \|_1 
+ \lambda^{-N} (\|f\|_2 + \|\opL f\|_2).
\end{multline*}
\end{prp}

Another consequence of Hulanicki's theorem is the following estimate, which does not depend on Assumption \ref{ass:prodmetivier} and is valid on any $2$-step Carnot group.

\begin{prp}\label{prp:pl_mu}
Let $F \in \Sz(\RR)$. Then, for all $\eta \in \Sz(\RR^{d_2})$ and $\lambda > 0$,
\[
\|k_{F(\opL/\lambda^2) \eta(D_u)}\|_{L^2(G)} \lesssim_F \lambda^{d_1/2} \|\eta\|_{L^2(\RR^{d_2})}.
\]
\end{prp}
\begin{proof}
By homogeneity considerations, much as in \eqref{eq:dil_kFopL},
\[
k_{F(\opL/\lambda^2) \eta(D_u)}(\bx) = \lambda^Q k_{F(\opL) \eta(\lambda^2 D_u)}(\dil_\lambda \bx),
\]
and therefore
\[
\|k_{F(\opL/\lambda^2) \eta(D_u)}\|_{L^2(G)}= \lambda^{Q/2} \|k_{F(\opL) \eta(\lambda^2 D_u)}\|_{L^2(G)} = \lambda^{Q/2} \|\eta(\lambda^2 D_u) k_{F(\opL)}\|_{L^2(G)}.
\]
By Proposition \ref{prp:hulanicki}\ref{en:hulanicki_Sz}, $k_{F(\opL)} \in \Sz(G)$, so its partial Fourier transform $\widehat k_{F(\opL)}$ in the variable $u$ satisfies $|\widehat k_{F(\opL)}(x,\mu)| \lesssim_F (1+|x|)^{-d_1}$, and therefore, by the Euclidean Plancherel formula,
\[\begin{split}
\|\eta(\lambda^2 D_u) k_{F(\opL)}\|_{L^2(G)}^2
&\simeq \int_{\RR^{d_2}} \int_{\RR^{d_1}} |\eta(\lambda^2\mu)|^2 |\widehat k_{F(\opL)}(x,\mu)|^2 \,dx \,d\mu \\
&\lesssim_F \int_{\RR^{d_2}} |\eta(\lambda^2\mu)|^2 \,d\mu = \lambda^{-2d_2} \|\eta\|_{L^2(\RR^{d_2})}^2,
\end{split}\]
and the desired estimate follows by combining the previous ones, also taking into account that $Q = d_1+2d_2$.
\end{proof}

\subsection{Weighted Plancherel estimates}\label{ss:wPe}

The sub-Laplacian $\opL$ and the central derivatives $D_u$ on $G$ commute strongly and admit a joint functional calculus on $L^2(G)$.
The joint $L^2$-spectrum $\spec(\opL,D_u) \subseteq \Rnon \times \RR^d$ of $\opL$ and $D_u$ on an arbitrary $2$-step Carnot group $G$ can be explicitly computed (see \cite[Section 2]{MMnew}), whence one can see that
\begin{equation}\label{eq:spectral_bound}
|\mu| \lesssim \lambda \qquad \forall (\lambda,\mu) \in \spec(\opL,D_u).
\end{equation}
Under Assumption \ref{ass:prodmetivier}, we have the following ``weighted Plancherel estimate'' for the joint functional calculus of $\opL$ and $D_u$, which can be proved arguing as in \cite[proof of Proposition 2.5]{MPl}.

\begin{prp}\label{prp:wpl}
Under Assumption \ref{ass:prodmetivier}, for all $H \in C^\infty_c(\RR \times \ddot\RR^{\vec d_2})$ and all $\vec\alpha = (\alpha_\jr)_{\jr \in \tN} \in [0,\infty)^\tN$,
\[
\int_G |k_{H(\opL,D_u)}(\bx)|^2 \prod_{\jr \in \tN} |x^{(\jr)}|^{2\alpha_\jr} \,d\bx \lesssim_{\vec\alpha} \left\| \frac{\opL^{|\vec\alpha|/2}}{\prod_{\jr \in \tN} |D_{u^{(\jr)}}|^{\alpha_\jr}} k_{H(\opL,D_u)}\right\|_2^2,
\]
where $|\vec\alpha| = \sum_{\jr \in \tN} \alpha_\jr$.
\end{prp}

By taking the ``tensor product'' of weighted Plancherel estimates on the factors $G^{(\jr)}$, one can actually obtain
the following variant of the above, involving the partial sub-Laplacians $\opL_{\jr}$.

\begin{prp}\label{prp:wpl_prod}
Under Assumption \ref{ass:prodmetivier}, for all $H \in C^\infty_c(\RR^{\tN_0} \times \ddot\RR^{\vec d_2})$ and all $(\alpha_\jr)_{\jr \in \tN} \in [0,\infty)^{\tN}$,
\[
\int_G |k_{H((\opL_{\jr})_{\jr \in \tN_0},D_u)}(\bx)|^2 \prod_{\jr\in \tN} |x^{(\jr)}|^{2\alpha_\jr} \,d\bx 
\lesssim_{\vec\alpha} \left\| \prod_{\jr \in \tN} \frac{\opL_\jr^{\alpha_\jr/2}}{|D_{u^{(\jr)}}|^{\alpha_\jr}} k_{H((\opL_{\jr})_{\jr \in \tN_0},D_u)} \right\|_2^2.
\]
\end{prp}

\subsection{Vanishing moments}\label{ss:moments}

We say that a function $F \in \Sz(\RR^k)$ has \emph{all moments vanishing} if $\int_{\RR^k} F(x) \, p(x)\, dx = 0$ for all polynomials $p$; the same definition makes sense for functions $F \in \Sz(G)$, due to our identification of $G$ with $\RR^d$. 

We recall from \cite[Proposition 2.4]{MMwave} the following elementary fact about the functional calculus for the sub-Laplacian $\opL$, which does not require Assumption \ref{ass:prodmetivier} and is valid on Carnot groups of arbitrary step.

\begin{prp}\label{prp:moments_opL}
For any $F \in C^\infty_c(\Rpos)$, the kernel $k_{F(\opL)}$ has all moments vanishing.
\end{prp}

We also record here two estimates that are obtained in the proof of \cite[Proposition 4.1]{MMwave}, and are valid on an arbitrary $2$-step Carnot group $G$ (irrespective of Assumption \ref{ass:prodmetivier}).

\begin{prp}\label{prp:moments}
Let $S \in \Sz(G)$, $F^1 \in \Sz(\RR^{d_1})$, $F^2 \in \Sz(\RR^{d_2})$, and set
\[
S_\lambda(\bx) = \lambda^Q S(\dil_\lambda \bx), \quad F^1_\ell(x) = 2^{\ell d_1} F^1(2^\ell x), \quad F^2_m(u) = 2^{m d_2} F^2(2^m u)
\]
for all $\lambda \in (0,\infty)$, $\ell,m \in \ZZ$.
\begin{enumerate}[label=(\roman*)]
\item\label{en:moments1} If $F^1$ has all moments vanishing, then
\[
\| (F^1_\ell \otimes F^2_m) * S_\lambda \|_{L^1(G)} \lesssim_{S,F^1,N} (2^{-\ell} \lambda)^N \|F^2\|_{L^1(\RR^{d_2})}
\]
for all $\lambda >0$, $\ell,m \in \ZZ$, $N \in \NN$; the implicit constant remains bounded as long as $N$ remains bounded and $F^1$ and $S$ belong to bounded subsets of $\Sz(\RR^{d_1})$ and $\Sz(G)$ respectively.

\item\label{en:moments2} If $S$ has all moments vanishing, then
\[
\| (F^1_\ell \otimes F^2_m) * S_\lambda \|_{L^1(G)} \lesssim_{S,F^1,N} (\lambda^{-1} 2^{\ell} + \lambda^{-1} 2^{m-\ell} + \lambda^{-2} 2^{m})^N \max_{|\alpha| \leq N} \|\partial_u^\alpha F^2\|_{L^1(\RR^{d_2})}
\]
for all $\lambda >0$, $\ell,m \in \ZZ$, $N \in \NN$; the implicit constant remains bounded as long as $N$ remains bounded and $F^1$ and $S$ belong to bounded subsets of $\Sz(\RR^{d_1})$ and $\Sz(G)$ respectively.
\end{enumerate}
\end{prp}
\begin{proof}
The estimate \ref{en:moments1} can be proved much as in \cite[display before (4.12)]{MMwave}. For the estimate \ref{en:moments2}, see \cite[display before (4.16)]{MMwave}.
\end{proof}

\subsection{Geodesic flow}
We record here some basic properties of the geodesic flow on a $2$-step Carnot group; for a more extensive discussion we refer to \cite[Section 5]{MMwave} and references therein. We point out that our use of the term ``geodesic flow'', referring to a Hamiltonian flow on the cotangent bundle, is consistent with that in the literature on sub-Riemannian geometry (see, e.g., \cite{ABB}). The analogue in Riemannian geometry is sometimes named ``cogeodesic flow'', while ``geodesic flow'' usually refers to a Lagrangian flow on the tangent bundle, corresponding to the former via the Legendre transform (see, e.g., \cite[Chapter 3, in particular Example 3.6.10]{AM}). However, on a genuinely sub-Riemannian manifold the (co)metric tensor may degenerate and the tangent bundle approach is generally not viable.

Recall the notation \eqref{eq:Jmu}, and let
\begin{equation}\label{eq:HamH}
\Ham(\bx,\bxi) \defeq |\xi + J_\mu x/2|
\end{equation}
be the square root of the symbol of the sub-Laplacian $\opL$. We shall denote by
\begin{equation}\label{eq:flow_def}
t\mapsto \bx^t(\bxi) = (x^t(\bxi),u^t(\bxi)), \qquad t\mapsto \bxi^t(\bxi) = (\xi^t(\bxi),\mu^t(\bxi)) = (\xi^t(\bxi),\mu)
\end{equation}
the solution of the Hamiltonian system of equations
\[
\frac{d}{dt} \bx^t = \partial_{\bxi} \Ham(\bx^t,\bxi^t), \quad \frac{d}{dt} \bxi^t = -\partial_{\bx} \Ham(\bx^t,\bxi^t)
\]
with Hamiltonian $\Ham$ and initial conditions
\[
\bx^0(\bxi) = 0, \quad \bxi^0(\bxi) = \bxi.
\]
We shall refer to $(\bx^t,\bxi^t)$ as the \emph{geodesic flow} on the Carnot group $G$ emanating from the identity element $0 \in G$; the curve $t \mapsto \bx^t(\bxi)$ is the sub-Riemannian geodesic curve on $G$ with unit speed starting from $0$ with initial covector $\bxi$.

As $\Ham(\bx,\bxi)$ is even in $\bxi$, one obtains the following relation
\begin{equation}\label{eq:flow_negtime}
\bx^{-t}(\bxi) = \bx^t(-\bxi), \qquad \bxi^{-t}(\bxi) = -\bxi^t(-\bxi)
\end{equation}
between the flow for positive and negative times. Moreover, from \cite[Lemma 5.3, eq.\ (5.17)]{MMwave} we recall the following property, which is due to the preservation by the Hamiltonian flow of the canonical symplectic form:
\begin{equation}\label{eq:symplectic_preservation}
(\partial_{\bxi} \bx^t(\bxi))^{\trn} \bxi^t(\bxi) \equiv 0.
\end{equation}

We recall from \cite[Corollary 5.2]{MMwave} the following explicit formulas for the functions $\bx^t$ and $\bxi^t$, valid on an arbitrary $2$-step Carnot group.

\begin{prp}\label{prp:flow_alt}
Assume that $\bxi \in \dot\RR^{d_1} \times \dot\RR^{d_2}$.
If we set
\begin{equation}\label{eq:theta_mu_xi}
\theta \defeq \frac{t|\mu|}{2|\xi|}, \qquad \bar\mu \defeq \frac{\mu}{|\mu|}, \qquad \bar\xi \defeq \frac{\xi}{|\xi|},
\end{equation}
then
\begin{equation}\label{eq:flow_2step}
\begin{aligned}
x^t &= \frac{1}{|\mu|} \frac{\exp(2\theta J_{\bar\mu}) - I}{J_{\bar\mu}} \xi = t \exp(\theta J_{\bar\mu}) \frac{\sinh(\theta J_{\bar\mu})}{\theta J_{\bar\mu}} \bar\xi, \\
\xi^t &= \frac{1}{2}(\exp(2\theta J_{\bar\mu})+I) \xi = \exp(\theta J_{\bar\mu}) \cosh(\theta J_{\bar\mu}) \xi,\\
u^t &= \frac{t^2}{4} \int_0^1 \left[\frac{\exp(2 \tau \theta J_{\bar\mu}) - I}{\theta J_{\bar\mu}} \bar\xi, \exp(2\tau \theta J_{\bar\mu}) \bar\xi \right] \,d\tau,\\
\mu \cdot u^t &= \frac{t|\xi|}{2} \left[ 1 - \left\langle \frac{\sinh(\theta J_{\bar\mu})}{\theta J_{\bar\mu}} \cosh(\theta J_{\bar\mu}) \bar\xi, \bar\xi \right\rangle \right] ,\\
\mu^t &= \mu .
\end{aligned}
\end{equation}
Note that here $\theta J_{\bar\mu}=J_{t\mu/(2|\xi|)}$.
\end{prp}

Under Assumption \ref{ass:prodmetivier}, the above formulas can be readily rewritten in a form that reflects the direct product structure.

\begin{cor}\label{cor:flow_prod}
Under Assumption \ref{ass:prodmetivier},
suppose that $\bxi \in \ddot\RR^{\vec d_1} \times \ddot\RR^{\vec d_2}$.
If we set, for $\jr \in \tN$,
\begin{equation}\label{eq:theta_mu_xi_r}
\vartheta_{\jr} \defeq \frac{t \mu^{(\jr)}}{|\xi|}, \qquad \bar\mu_{\jr} \defeq \frac{\mu^{(\jr)}}{|\mu^{(\jr)}|}, \qquad \bar\xi_\jr \defeq \frac{\xi^{(\jr)}}{|\xi^{(\jr)}|},
\end{equation}
then
\begin{equation}\label{eq:flow_2step_prod}
\begin{aligned}
(x^t)^{(0)} &= t \frac{\xi^{(0)}}{|\xi|},\\
(\xi^t)^{(0)} &= \xi^{(0)},\\
(x^t)^{(\jr)} &= t \frac{\exp(J^{(\jr)}_{\vartheta_\jr}) - I}{J^{(\jr)}_{\vartheta_\jr}} \frac{\xi^{(\jr)}}{|\xi|}, \\
(\xi^t)^{(\jr)} &= \frac{1}{2}(\exp(J^{(\jr)}_{\vartheta_\jr})+I) \xi^{(\jr)} ,\\
\mu^{(\jr)} \cdot (u^t)^{(\jr)} &= \frac{t|\xi^{(\jr)}|^2}{2|\xi|} \left[ 1 - \left\langle \frac{\sinh(J^{(\jr)}_{\vartheta_\jr})}{J^{(\jr)}_{\vartheta_\jr}} \bar\xi_\jr, \bar\xi_\jr \right\rangle \right] , \\
(\mu^t)^{(\jr)} &= \mu^{(\jr)}
\end{aligned}
\end{equation}
for all $\jr\in\tN$.
\end{cor}

We also record here a consequence of \cite[Lemma 10.2]{MMwave}, applied to each M\'etivier factor $G^{(\jr)}$ separately, expressing an ``almost-periodicity'' property of certain expressions appearing in the formulas \eqref{eq:flow_2step_prod} for the geodesic flow, as well as in the formulas for the phase function \eqref{eq:phi_sum} and the density \eqref{eq:den_prod} introduced below. We recall that the notation $\left|J^{(\jr)}_{\mu^{(\jr)}}\right|$ stands for $\sqrt{\left(J_{\mu^{(\jr)}}^{(\jr)}\right)^* \, J_{\mu^{(\jr)}}^{(\jr)}}$.

\begin{lem}\label{lem:der_modJmu}
Under Assumption \ref{ass:prodmetivier}, let $\jr \in \tN$.
\begin{enumerate}[label=(\roman*)]
\item\label{en:der_modJmu_nonmod} For any $v,\mu^{(\jr)} \in \RR^{d_2^{(\jr)}}$ and all $\alpha \in \NN^{d_2^{(\jr)}}$,
\[
\left\|\partial_{\mu^{(\jr)}}^\alpha \exp(J^{(\jr)}_{v+\mu^{(\jr)}})\right\| \lesssim_\alpha 1,\qquad
\left\|\partial_{\mu^{(\jr)}}^\alpha \sinh(J^{(\jr)}_{v+\mu^{(\jr)}})\right\| \lesssim_\alpha 1,
\]
where the implicit constants are independent of $\mu^{(\jr)}$ and $v$.
\item\label{en:der_modJmu_mod} For any $v,\mu^{(\jr)} \in \RR^{d_2^{(\jr)}}$ with $v+\mu^{(\jr)} \neq 0$ and all $\alpha \in \NN^{d_2^{(\jr)}}$,
\begin{align*}
\left\|\partial_{\mu^{(\jr)}}^\alpha \left|J^{(\jr)}_{v+\mu^{(\jr)}}\right|\right\| &\lesssim_{\alpha} |v+\mu^{(\jr)}|^{1-|\alpha|},\\
\left|\partial_{\mu^{(\jr)}}^{\alpha} \exp\left(\pm i\tr\left|J^{(\jr)}_{v+\mu^{(\jr)}}\right|\right)\right| &\lesssim_{\alpha} 1 + \min\{1,|v+\mu^{(\jr)}|\}^{1-|\alpha|},
\end{align*}
where the implicit constants are independent of $\mu^{(\jr)}$ and $v$.
\end{enumerate}
\end{lem}

\subsection{Real versus complex phases}
The arguments in this section can be thought of as a more robust (and somewhat simplified) version of those in the proof of \cite[Proposition 7.2]{MMwave}, and we will make essential use of them in Section \ref{ss:intro_cph} below.
In the present section Assumption \ref{ass:prodmetivier} is not required.

Let $Q = Q(\mu,x) : \dot\RR^{d_2} \times \RR^{d_1} \to [0,\infty)$ be a positive semidefinite quadratic form in $x$, which is smooth and $1$-homogeneous in $\mu$.

\begin{prp}\label{prp:realvscomplex}
Let $\kappa \in (1,\infty)$. Let $\eta \in C^\infty_c(\RR^{d})$ satisfy
\[
\supp \eta \subseteq \{ \bxi \in \RR^d \tc |\xi| \leq \kappa, \ \kappa^{-1} \leq |\mu| \leq \kappa \},
\]
and define, for all $\sigma \geq 0$,
\begin{equation}\label{eq:FourQsigma}
\Four_Q^\sigma \eta(\bx) \defeq \int_{\RR^d} e^{i \bxi \cdot \bx} e^{-\sigma Q(\mu,x)} \eta(\bxi) \,d\bxi.
\end{equation}
Then, for any $\sigma >0$ and $M \in \NN$, we can write
\begin{equation}\label{eq:FQeta_exp}
\Four_Q^0 \eta = \sum_{h=0}^M \sigma^h \Four_Q^\sigma \eta_h + R^\sigma_{Q,M} \eta,
\end{equation}
where the functions $\eta_h \in C^\infty_c(\RR^d)$ satisfy $\supp \eta_h \subseteq \supp \eta$ for all $h \in \NN$, and moreover
\begin{equation}\label{eq:est_FQsigma_etah}
\sup_{\bx \in \RR^d} (1+|\bx|)^\ell \max_{|\alpha|\leq \ell} |\partial_{\bx}^\alpha \Four_Q^\sigma \eta_h(\bx)| \lesssim_{Q,\kappa,\eta,h,\ell} 1
\end{equation}
for all $h,\ell \in \NN$ and $\sigma \in [0,1]$.
In addition, for all $N,\ell \in \NN$, there exists $M_0 = M_0(N,\ell)$ such that, for all $M \geq M_0$ and all $\sigma \in (0,1]$,
\begin{equation}\label{eq:est_RQMsigma}
\sup_{\bx \in \RR^d} (1+|\bx|)^\ell \max_{|\alpha|\leq \ell} |\partial_{\bx}^\alpha R^\sigma_{Q,M} \eta(\bx)| \lesssim_{Q,\kappa,\eta,M,\ell} \sigma^N.
\end{equation}
\end{prp}
\begin{proof}
By Taylor's expansion, we can write
\[
e^t = \sum_{h=0}^M \frac{t^h}{h!} + t^{M+1} r_M(t)
\]
for some $r_M \in C^\infty(\RR)$. Thus
\[\begin{split}
\Four_Q^0 \eta (\bx) 
&= \int_{\RR^d} e^{i \bxi \cdot \bx} e^{-\sigma Q(\mu,x)} e^{\sigma Q(\mu,x)} \eta(\bxi) \,d\bxi \\
&= \sum_{h=0}^M \sigma^h \int_{\RR^d} e^{i \bxi \cdot \bx} e^{-\sigma Q(\mu,x)} \frac{Q(\mu,x)^h}{h!} \eta(\bxi) \,d\bxi \\
&\quad + \int_{\RR^d} e^{i \bxi \cdot \bx} e^{-\sigma Q(\mu,x)} (\sigma Q(\mu,x))^{M+1} r_M(\sigma Q(\mu,x)) \, \eta(\bxi) \,d\bxi.
\end{split}\]
Repeated integration by parts in $\xi$ thus shows that we obtain the desired decomposition \eqref{eq:FQeta_exp} by setting
\begin{equation}\label{eq:etah_remainder_formulas}
\begin{aligned}
\eta_h(\bxi) &= \frac{1}{h!} Q(\mu,-D_\xi) \eta(\bxi),\\
R^\sigma_{Q,M} \eta(\bx) &= \int_{\RR^d} e^{i \bxi \cdot \bx} e^{-\sigma Q(\mu,x)} (\sigma Q(\mu,x))^{M+1} r_M(\sigma Q(\mu,x)) \, \eta(\bxi) \,d\bxi.
\end{aligned}
\end{equation}
As $\eta$ is supported away from $\mu = 0$, we have $\eta_h \in C^\infty_c(\RR^d)$ and $\supp \eta_h \subseteq \supp \eta$. 

\smallskip
Next, to prove \eqref{eq:est_FQsigma_etah}, observe that from \eqref{eq:FourQsigma} it is not difficult to see that, for any $\sigma \geq 0$,
\[
\partial_u^{\tilde\beta} \partial_x^{\tilde\alpha} \Four^\sigma_Q \eta_h(\bx) 
= \sum_{\tilde\alpha_1+\tilde\alpha_2=\tilde\alpha} C^{\tilde\alpha}_{\tilde\alpha_1,\tilde\alpha_2} \sum_{b=\lceil |\tilde\alpha_1|/2 \rceil}^{|\tilde\alpha_1|} \sigma^b
 \int_{\RR^d} e^{i \bxi \cdot \bx} e^{-\sigma Q(\mu,x)} \eta_{h,b,\tilde\alpha_1,\tilde\alpha_2,\tilde\beta}(\bxi) \,d\bxi,
\]
where, with the notation $D_\xi = -i\partial_\xi$,
\begin{align}
\label{eq:etahbta1ta2tb}
\eta_{h,b,\tilde\alpha_1,\tilde\alpha_2,\tilde\beta}(\bxi) &= \tilde P_{\tilde\alpha_1,b}(\mu,-D_\xi) \, (i\mu)^{\tilde\beta} (i\xi)^{\tilde\alpha_2} \eta_h(\bxi),\\
\label{eq:derx_expQ}
e^{Q(\mu,x)} \partial_x^{\tilde\alpha_1} e^{-Q(\mu,x)} &= \sum_{b=\lceil |\tilde\alpha_1|/2 \rceil}^{|\tilde\alpha_1|} \tilde P_{\tilde\alpha_1,b}(\mu,x),
\end{align}
and where moreover $\tilde P_{\tilde\alpha_1,b}(\mu,x)$ is a $b$-homogeneous function in $\mu$ and a $(2b-|\tilde\alpha_1|)$-homogeneous polynomial in $x$.

 Indeed, the validity of \eqref{eq:derx_expQ} is readily checked by induction. Thus, when one applies $\partial_u^{\tilde\beta} \partial_x^{\tilde\alpha}$ to the expression in \eqref{eq:FourQsigma}, $u$-derivatives only hit the factor $e^{i \bxi \cdot \bx}$ and produce powers of $i\mu$. Instead, by the Leibniz rule, $x$-derivatives may hit either the factor $e^{i \bxi \cdot \bx}$ (thus producing powers of $i\xi$) or the factor $e^{-\sigma Q(\mu,x)} = e^{-Q(\sigma\mu,x)}$ (thus producing by \eqref{eq:derx_expQ} a sum of terms of the form $\tilde P_{\tilde\alpha_1,b}(\sigma\mu,x) = \sigma^b \tilde P_{\tilde\alpha_1,b}(\mu,x)$). Finally, integration by parts in $\xi$ allows one to turn multiplication by $\tilde P_{\tilde\alpha_1,b}(\mu,x)$ into differentiation by $\tilde P_{\tilde\alpha_1,b}(\mu,-D_\xi)$, leading eventually to \eqref{eq:etahbta1ta2tb}.

In much a similar way, one can then check that
\begin{multline}\label{eq:weight_der_FQsigmaetah}
(-iu)^\beta (-ix)^\alpha \partial_u^{\tilde\beta} \partial_x^{\tilde\alpha} \Four^\sigma_Q \eta_h(\bx) 
= \sum_{\beta_1+\beta_2=\beta} C^\beta_{\beta_1,\beta_2} 
\sum_{\tilde\alpha_1+\tilde\alpha_2=\tilde\alpha} C^{\tilde\alpha}_{\tilde\alpha_1,\tilde\alpha_2} \\
\times \sum_{b=\lceil |\tilde\alpha_1|/2 \rceil}^{|\tilde\alpha_1|} \sum_{a=0}^{|\beta_1|} \sigma^{b+a} \int_{\RR^d} e^{i \bxi \cdot \bx -\sigma Q(\mu,x)} \eta_{h,a,b,\alpha,\beta_1,\beta_2,\tilde\alpha_1,\tilde\alpha_2,\tilde\beta}(\bxi) \,d\bxi,
\end{multline}
where
\begin{align}
\label{eq:etahabab1b2ta1ta2tb}
\eta_{h,a,b,\alpha,\beta_1,\beta_2,\tilde\alpha_1,\tilde\alpha_2,\tilde\beta}(\bxi) &= P_{\beta_1,a}(\mu,-D_\xi) \partial_\mu^{\beta_2} \partial_\xi^\alpha \eta_{h,b,\tilde\alpha_1,\tilde\alpha_2,\tilde\beta}(\bxi),\\
e^{Q(\mu,x)} \partial_\mu^{\beta_1} e^{-Q(\mu,x)} &= \sum_{a=0}^{|\beta_1|} P_{\beta_1,a}(\mu,x)
\end{align}
and $P_{\beta_1,a}(\mu,x)$ is a $2a$-homogeneous polynomial in $x$ and an $(a-|\beta_1|)$-homogeneous function in $\mu$.

Now, as $\eta$ is supported away from $\mu = 0$, from \eqref{eq:etahabab1b2ta1ta2tb} and \eqref{eq:etahbta1ta2tb} we see that each $\eta_{h,a,b,\alpha,\beta_1,\beta_2,\tilde\alpha_1,\tilde\alpha_2,\tilde\beta}$ is in $C^\infty_c(\RR^d)$ and has support contained in $\supp \eta$.
Therefore, if $\sigma \in [0,1]$, then from \eqref{eq:weight_der_FQsigmaetah} we see that
\begin{align}
\label{eq:FsiQest}
|u^{\beta} x^\alpha \partial_u^{\tilde \beta} \partial_x^{\tilde \alpha} \Four_Q^\sigma \eta_h(\bx)| 
 \lesssim_{\alpha,\beta,\tilde\alpha,\tilde\beta,\kappa,Q,\eta,h} 1.
\end{align}
This proves \eqref{eq:est_FQsigma_etah}.

\smallskip
Finally, to prove \eqref{eq:est_RQMsigma}, assume that $\sigma \in (0,1]$. We first observe that, by homogeneity considerations,
\begin{equation}\label{eq:Qest}
0 \leq Q(\mu,x) \lesssim_Q |\mu| |x|^2.
\end{equation}

Moreover, by \eqref{eq:etah_remainder_formulas} we can write
\[
R^\sigma_{Q,M} \eta(\bx) = \int_{\RR^d} e^{i \bxi \cdot \bx} \, \tilde r_M(Q(\sigma \mu,x)) \, \eta(\bxi) \,d\bxi,
\]
where $\tilde r_M \in C^\infty(\RR)$ vanishes of order $M+1$ at $0$. As $Q(\mu,x)$ is a homogeneous polynomial of degree $2$ in $x$, by the product rule and and the chain rule we deduce that
\begin{multline}\label{eq:der_RsigmaQM}
\partial_{\bx}^\alpha R^\sigma_{Q,M} \eta(\bx) = \sum_{\alpha_1+\alpha_2=\alpha} \sum_{k=0}^{|\alpha_1|} C_{\alpha_1,\alpha_2}^\alpha \\
\times \int_{\RR^d} e^{i \bxi \cdot \bx} f_{\alpha_1,k}(\nabla_x Q(\sigma \mu,x),\nabla_x^2 Q(\sigma \mu,x)) \, \tilde r_{M}^{(k)}(Q(\sigma \mu,x)) (i\bxi)^{\alpha_2} \eta(\bxi) \,d\bxi,
\end{multline}
for certain polynomials $f_{\alpha_1,k}$. Notice that $\tilde r_{M}^{(k)}$ vanishes of order $(M+1-k)_+$ at $0$, and moreover, by homogeneity
\[
|\nabla_x Q(\mu,x)| \lesssim |\mu| |x|, \qquad |\nabla_x^2 Q(\mu,x)| \lesssim |\mu|.
\]

Assume first that $x \in \RR^{d_1}$ satisfies $|x| \leq \sigma^{-1/4}$. Then $\sigma |x|^2 \leq \sigma^{1/2} \leq 1$ and $\sigma|x| \leq \sigma^{3/4} \leq 1$. Thus, if in addition $|\mu| \leq \kappa$, then
\begin{gather*}
0 \leq Q(\sigma \mu,x) \lesssim_{Q,\kappa} \sigma |x|^2 \leq \sigma^{1/2} \leq 1,\\
|\nabla_x Q(\sigma \mu,x)| \lesssim_{Q,\kappa} \sigma |x| \leq 1, \quad |\nabla_x^2 Q(\sigma \mu,x)| \lesssim_{Q,\kappa} \sigma \leq 1,
\end{gather*}
so from \eqref{eq:der_RsigmaQM} we see that
\begin{equation}\label{eq:vanish_R}
|\partial_{\bx}^\alpha R^\sigma_{Q,M} \eta(\bx)| \lesssim_{\eta,M,\kappa,Q,\alpha} \sigma^{(M+1-|\alpha|)_+/2} \qquad \text{whenever } |x| \leq \sigma^{-1/4}.
\end{equation}

In order to also cover the region where $|x| > \sigma^{-1/4}$, we write, according to \eqref{eq:FQeta_exp},
\[
R^\sigma_{Q,M} \eta=\Four_Q^0 \eta - \sum_{h=0}^M \sigma^h \Four_Q^\sigma \eta_h.
\]

Applying the estimate \eqref{eq:est_FQsigma_etah} to the terms on the right-hand side, we see that, for any $\tilde\ell,M \in \NN$,
\begin{equation}\label{eq:schwartz_R}
\sup_{\bx \in \RR^d} (1+|\bx|)^{\tilde\ell} \max_{|\alpha| \leq \tilde \ell} |\partial_{\bx}^\alpha R^\sigma_{Q,M} \eta(\bx)| \lesssim_{Q,\tilde\ell,\kappa,\eta,M} 1,
\end{equation}
where the implicit constant is independent of $\sigma \in (0,1]$.

Combining the two above bounds, namely, \eqref{eq:vanish_R} for $|x| \leq \sigma^{-1/4}$ and \eqref{eq:schwartz_R} for $|x| > \sigma^{-1/4}$, gives the desired estimate \eqref{eq:est_RQMsigma} for $R^\sigma_{Q,M} \eta$.
\end{proof}

We can now scale the construction in Proposition \ref{prp:realvscomplex} to bring it into the form that will be used later.

\begin{cor}\label{cor:realvscomplex}
With the same notation and assumptions of Proposition \ref{prp:realvscomplex}, define
\[
\eta_{j,k}(\xi,\mu) = \eta(2^{-j} \xi,2^{-k} \mu), \qquad \eta_{h,j,k}(\xi,\mu) = \eta_h(2^{-j} \xi,2^{-k} \mu)
\]
for all $j,k \in \ZZ$. Then, for all $h\in \NN$, $j,k \in \ZZ$, $\alpha\in \NN^{d_1}$ and $\beta \in \NN^{d_2}$,
\begin{equation}\label{eq:homog_der_est}
\begin{aligned}
|\partial_\xi^\alpha \partial_\mu^\beta \eta_{j,k}(\xi,\mu)| &\lesssim_{\eta,\alpha,\beta} |\xi|^{-|\alpha|} |\mu|^{-|\beta|}, \\
|\partial_\xi^\alpha \partial_\mu^\beta \eta_{h,j,k}(\xi,\mu)| &\lesssim_{\eta,h,\alpha,\beta} |\xi|^{-|\alpha|} |\mu|^{-|\beta|}.
\end{aligned}
\end{equation}
Moreover, for any $j,k \in \ZZ$ and $M \in \NN$, we can write
\begin{equation}\label{eq:FQeta_exp_scaled}
\Four_Q^0 \eta_{j,k} = \sum_{h=0}^M 2^{(k-2j)h} \Four_Q^1 \eta_{h,j,k} + R_{Q,\eta,M,j,k}.
\end{equation}
In addition, let $K_0 \in \NN$ and $\epsilon \in (0,1]$; then, for all $N,\ell \in \NN$ there exists $M_0 = M_0(K_0,\epsilon,N,\ell)$ such that, for all $\lambda \geq 1$ and $j,k \in \ZZ$ satisfying
\begin{equation}\label{eq:kjphasebds}
2^{|j|}, 2^{|k|} \leq \lambda^{K_0}, \qquad 2^{k/2-j} \leq \lambda^{-\epsilon},
\end{equation}
and for all $h \in \NN$ and $M \geq M_0$, we have the estimates
\begin{align*}
\sup_{\bx \in \RR^n} (1+|\bx|)^\ell \max_{|\alpha|\leq \ell} |\partial_{\bx}^\alpha \Four_Q^1 \eta_{h,j,k}(\bx)| &\lesssim_{Q,\eta,\kappa,K_0,h,\ell} \lambda^{K_0(d+2\ell)},\\
\sup_{\bx \in \RR^n} (1+|\bx|)^\ell \max_{|\alpha|\leq \ell} |\partial_{\bx}^\alpha R_{Q,\eta,M,j,k}(\bx)| &\lesssim_{Q,\eta,\kappa,K_0,\epsilon,M,\ell} \lambda^{-N}.
\end{align*}
\end{cor}
\begin{proof}
The estimates \eqref{eq:homog_der_est}, which are uniform in $j,k \in \ZZ$, simply follow by scaling the analogous ones for $\eta$ and $\eta_h$.

If we apply the decomposition \eqref{eq:FQeta_exp} with $\sigma = 2^{k-2j}$ and scale, then we obtain the decomposition \eqref{eq:FQeta_exp_scaled}, with
\begin{align*}
\Four_Q^1 \eta_{h,j,k}(\bx) &= 2^{jd_1+k d_2} \Four_Q^{2^{k-2j}} \eta_h(2^j x, 2^k u),\\
R_{Q,\eta,M,j,k}(\bx) &= 2^{jd_1+k d_2} R_{Q,M}^{2^{k-2j}} \eta(2^j x, 2^k u).
\end{align*}
In particular, under the assumptions \eqref{eq:kjphasebds}, from the bounds in Proposition \ref{prp:realvscomplex} we see that
\begin{multline*}
\sup_{\bx \in \RR^n} (1+|\bx|)^\ell \max_{|\alpha|\leq \ell} |\partial_{\bx}^\alpha \Four_Q^1 \eta_{h,j,k}(\bx)| 
\\
\lesssim_\ell \lambda^{K_0(d+2\ell)} \sup_{\bx \in \RR^n} (1+|\bx|)^\ell \max_{|\alpha|\leq \ell} |\partial_{\bx}^\alpha \Four_Q^{2^{k-2j}} \eta_h(\bx)| \lesssim_{Q,\kappa,\eta,h,\ell} \lambda^{K_0(d+2\ell)}
\end{multline*}
and
\begin{multline*}
\sup_{\bx \in \RR^n} (1+|\bx|)^\ell \max_{|\alpha|\leq \ell} |\partial_{\bx}^\alpha R_{Q,\eta,M,j,k}(\bx)| 
\\
\lesssim_\ell \lambda^{K_0(d+2\ell)} \sup_{\bx \in \RR^n} (1+|\bx|)^\ell \max_{|\alpha|\leq \ell} |\partial_{\bx}^\alpha R_{Q,M}^{2^{k-2j}}(\bx)| \lesssim_{Q,\kappa,\eta,M,\ell} \lambda^{K_0(d+2\ell)-2N\epsilon}
\end{multline*}
whenever $M \geq M_0(N,\ell)$.
\end{proof}

\subsection{Integration by parts}
We record here an elementary bound for oscillatory integrals obtained via repeated integration by parts (cf.\ \cite[Lemma 1.1]{Sh}).

\begin{prp}\label{prp:intbyparts}
Let $\Omega \subseteq \RR^d$ be open. Let $\phi \in C^\infty(\Omega)$ be real-valued and $A \in C^\infty_c(\Omega)$. Let $N \in \NN$ and $\kappa \in [1,\infty)$ be such that
\[
\max_{1 \leq |\alpha| \leq N+1} \sup_{\bxi \in \supp A} |\partial^\alpha \phi(\bxi)| \leq \kappa, \quad \inf_{\bxi \in \supp A} |\nabla \phi(\bxi)| \geq 1/\kappa.
\]
Then, for all $s \in \RR$,
\[
\left| \int_{\Omega} e^{is\phi(\bxi)} A(\bxi) \,d\bxi \right| \lesssim_{N,\kappa} (1+|s|)^{-N} \max_{|\alpha| \leq N} \|\partial^\alpha A\|_1 ,
\]
where the implicit constant is independent of $\Omega,\phi,A$.
\end{prp}
\begin{proof}
Up to modifying $\phi$ outside $\supp A$, we may assume that $\phi$ vanishes nowhere.
If we set $E f \defeq i \frac{\nabla \phi \cdot \nabla f}{|\nabla \phi|^2}$, then $E$ is a first-order differential operator with smooth coefficients on $\Omega$, with the property that $E\phi = i$, and therefore $E e^{-is\phi} = s e^{-is\phi}$. Repeated integration by parts then gives, when $s \neq 0$,
\[
\int_{\Omega} e^{is\phi(\bxi)} A(\bxi) \,d\bxi = s^{-N} \int_{\Omega} e^{is\phi(\bxi)} (E^+)^N A(\bxi) \,d\bxi,
\]
where $E^+$ is the formal adjoint of $E$.

It is not difficult to check that
\[
E^+ f = Ef + i \left(\frac{\Delta \phi}{|\nabla \phi|^2} - \frac{\nabla\phi \cdot \nabla|\nabla\phi|^2}{|\nabla \phi|^4}\right) f;
\]
thus, iteratively, one checks that $(E^+)^N$ is an $N$th order smooth differential operator on $\Omega$, whose coefficients are polynomials in the derivatives of $\nabla\phi$ (up to order $N$), divided by some power of $|\nabla \phi|^2$. Hence, under our assumption on $\phi$, we obtain the pointwise estimate
\[
|(E^+)^N A(\bxi)| \lesssim_{N,\kappa} \max_{|\alpha| \leq N} |\partial^\alpha A(\bxi)| \qquad\text{for } \bxi \in \Omega,
\]
and therefore, as $\phi$ is real-valued,
\[
\left| \int_{\Omega} e^{is\phi(\bxi)} A(\bxi) \,d\bxi \right| \lesssim_{N,\kappa} |s|^{-N} \max_{|\alpha| \leq N} \|\partial^\alpha A\|_1.
\]
By combining this estimate with the analogous one for $N=0$, we obtain the claimed bound.
\end{proof}

\subsection{Homogeneous partitions of unity}

We record here the properties of the $0$-homogeneous partition of unity used for the ``second dyadic decomposition'' in \cite{SSS}; see also \cite[\S IX.4]{St} and \cite[Lemma 14]{MMnew}.

\begin{prp}\label{prp:hompartunity}
Let $\varepsilon \in (0,1]$. Then, there exists a finite set $Z \subseteq \dot\RR^d$ of unit vectors and a family $\{ \chi_{\breve\bxi} \}_{\breve\bxi \in Z}$ of $0$-homogeneous smooth nonnegative functions on $\dot\RR^d$ such that
\[
\# Z \simeq \varepsilon^{1-d}, \qquad
\sum_{\breve\bxi \in Z} \chi_{\breve\bxi}(\bxi) = 1 \ \forall \bxi \in \dot\RR^d,
\]
and moreover, for all $\breve\bxi \in Z$,
\[
\supp \chi_{\breve\bxi} \subseteq \left\{ \bxi \in \dot\RR^{d} \tc \left|\bxi/|\bxi| - \breve\bxi \right| \leq \varepsilon \right\},
\]
and, for all $N \in \NN$, $\alpha \in \NN^{d}$,
\[
|\partial_{\bxi}^\alpha (\breve\bxi \cdot \nabla_{\bxi})^N \chi_{\breve\bxi}(\bxi)| \lesssim_{\alpha,N} \varepsilon^{-|\alpha|} |\bxi|^{-N-|\alpha|} \qquad\forall \bxi \in \dot\RR^d,
\]
where the implicit constants are independent of $\varepsilon$ and $\breve\bxi$.
\end{prp}

Later we shall need a multi-scale variant of the above construction. In what follows, we shall use the multi-index notation
\[
\partial_{\mu}^{\vec{\beta}} = \partial_{\mu^{(1)}}^{\beta_1} \cdots \partial_{\mu^{(n)}}^{\beta_n}
\]
for all $\vec\beta = (\beta_1,\dots,\beta_n) \in \NN^{\vec{d_2}} \defeq \NN^{d_2^{(1)}} \times \dots \times \NN^{d_2^{(n)}}$.

\begin{prp}\label{prp:noniso_hompartunity}
Let $\varepsilon_0,\varepsilon_1,\dots,\varepsilon_n \in (0,1]$ be such that $\varepsilon_0 \leq \varepsilon_\jr$ for all $\jr \in \tN$. Let $\kappa \geq 1$, and set
\[
V_\kappa = \left\{ \bxi \in \dot\RR^d \tc \max_{\jr \in \tN} |\mu^{(\jr)}| \leq \kappa |\xi| \right\}.
\]
Then, there exists a finite set $Z \subseteq \dot\RR^{d_1} \times \RR^{d_2}$ of unit vectors and a family $\{ \chi_{\breve\bxi} \}_{\breve\bxi \in Z}$ of $0$-homogeneous smooth nonnegative functions on $\dot\RR^d$ such that
\[
\# Z \simeq_\kappa \varepsilon_0^{1-d_1} \prod_{\jr \in \tN} \varepsilon_\jr^{-d_2^{(\jr)}},\qquad
\sum_{\breve\bxi \in Z} \chi_{\breve\bxi}(\bxi) = 1 \ \forall \bxi \in V_\kappa,
\]
and moreover, for all $\breve\bxi = (\breve\xi,\breve\mu) \in Z$,
\[\begin{split}
\supp \chi_{\breve\bxi} \subseteq \biggl\{ \bxi \in \dot\RR^{d_1} \times \RR^{d_2} \tc &\left|\xi/|\xi| - \breve\xi/|\breve\xi| \right| \leq \varepsilon_0, \\
& \left|\mu^{(\jr)}/|\xi| - \breve\mu^{(\jr)}/|\breve\xi| \right| \leq \varepsilon_\jr \ \forall \jr \in \tN \biggr\}
\end{split}\]
and, for all $N \in \NN$, $\alpha \in \NN^{d_1}$, $\vec\beta \in \NN^{\vec d_2}$
\[
|\partial_{\xi}^\alpha \partial_{\mu}^{\vec\beta} (\breve\bxi \cdot \nabla_{\bxi})^N \chi_{\breve\bxi}(\bxi)| \lesssim_{\kappa,\alpha,\beta,N} |\bxi|^{-N-|\alpha|-|\beta|} \varepsilon_0^{-|\alpha|} \prod_{\jr \in \tN} \varepsilon_\jr^{-|\beta_\jr|} \qquad\forall \bxi \in \dot\RR^d,
\]
where the implicit constants are independent of $\varepsilon_0,\varepsilon_1,\dots,\varepsilon_n$ and $\breve\bxi$.
\end{prp}
\begin{proof}
We begin by observing that, on $V_\kappa$, we have $|\bxi|\simeq_{\kappa} |\xi|$.

Now, by applying Proposition \ref{prp:hompartunity} with $\RR^{d_1}$ in place of $\RR^d$ and $\varepsilon_0/4$ in place of $\varepsilon$, we obtain a $0$-homogeneous partition of unity $\{ \chi^{(0)}_{v} \}_{v \in Z_0}$ on $\dot\RR^{d_1}$, where $Z_0 \subseteq \dot\RR^{d_1}$ is a finite set of unit vectors with $\# Z_0 \simeq \varepsilon_0^{1-d_1}$, satisfying, for all $v \in Z_0$, $N \in \NN$ and $\alpha \in \NN^{d_1}$,
\begin{gather}
\label{eq:chi0_supp}
\supp \chi^{(0)}_v \subseteq \left\{ \xi \in \dot\RR^{d_1} \tc \left|\xi/|\xi|-v\right| \leq \varepsilon_0 \right\},\\
\label{eq:chi0_derbds}
|\partial_\xi^\alpha (v \cdot \nabla_{\xi})^N \chi^{(0)}_{v}(\xi)| \lesssim_{\alpha,N} \varepsilon_0^{-|\alpha|} |\xi|^{-N-|\alpha|} \qquad\forall \xi \in \dot\RR^{d_1}.
\end{gather}

Let us fix an even nonnegative cutoff $\chi_+ \in C^\infty_c(\RR)$ with $\supp \chi_+ \subseteq [-1,1]$ and 
\begin{equation}\label{eq:chiplus}
\sum_{\ell \in \ZZ} \chi_+(\cdot+\ell) \equiv 1,
\end{equation}
and define, for any $\jr \in \tN$, the function $\chi_+^{(\jr)} \in C^\infty_c(\RR^{d_2^{(\jr)}})$ as the $d_2^{(\jr)}$-fold tensor product of $\chi_+$ with itself, so that
\[
\sum_{\ell \in \ZZ^{d_2^{(\jr)}}} \chi_+^{(\jr)}(\cdot+\ell) \equiv 1, \qquad \supp \chi_+^{(\jr)} \subseteq [-1,1]^{d_2^{(\jr)}}.
\]
Then, we clearly have
\[
\sum_{w_\jr \in Z_\jr} \chi_+^{(\jr)}(\varepsilon_\jr^{-1} (\mu^{(\jr)}/|\xi|-w_\jr)) = 1 \qquad\forall \bxi \in V_\kappa
\]
for a suitable finite set $Z_\jr \subseteq (\varepsilon_\jr \ZZ)^{d_2^{(\jr)}}$ satisfying $\# Z_{\jr} \simeq_\kappa \varepsilon_\jr^{-d_2^{(\jr)}}$ and $|w_\jr| \leq \varepsilon_\jr+\kappa$ for all $w_\jr \in Z_\jr$. Let us now set, for all $w_\jr \in Z_\jr$,
\[
\chi^{(\jr)}_{w_\jr}(\xi,\mu^{(\jr)}) \defeq \chi_+^{(\jr)}(\varepsilon_\jr^{-1} (\mu^{(\jr)}/|\xi|-w_\jr)).
\]
Then $\chi^{(\jr)}_{w_\jr}$ is nonnegative, smooth and $0$-homogeneous on $\dot\RR^{d_1} \times \RR^{d_2^{(\jr)}}$, and clearly satisfies, for all $\gamma \in \NN^{d_1+d_2^{(\jr)}}$,
\begin{gather}
\begin{split}
\label{eq:chijr_supp}
\supp \chi^{(\jr)}_{w_\jr} &\subseteq \{ (\xi,\mu^{(\jr)}) \in \dot\RR^{d_1} \times \RR^{d_2^{(\jr)}} \tc |\mu^{(\jr)}/|\xi| - w_\jr| \leq \varepsilon_\jr\} \\
&\subseteq \{ (\xi,\mu^{(\jr)}) \in \dot\RR^{d_1} \times \RR^{d_2^{(\jr)}} \tc |\mu^{(\jr)}| \leq (2\varepsilon_\jr + \kappa) |\xi| \},
\end{split}
\\
\label{eq:chijr_derbds_elem}
|\partial_{(\xi,\mu^{(\jr)})}^{\gamma} \chi^{(\jr)}_{w_\jr}(\xi,\mu^{(\jr)})| \lesssim_{\gamma,\kappa} \varepsilon_\jr^{-|\gamma|} |\xi|^{-|\gamma|} \qquad\forall (\xi,\mu^{(\jr)}) \in \dot\RR^{d_1} \times \RR^{d_2^{(\jr)}}.
\end{gather}
In particular, for all $v \in Z_0$ and $w_\jr \in Z_\jr$, if $(\xi,\mu^{(\jr)}) \in \supp \chi^{(\jr)}_{w_r} \cap (\supp \chi^{(0)}_v \times \RR^{d_2^{(\jr)}})$, then from \eqref{eq:chi0_supp} and \eqref{eq:chijr_supp} we deduce that
\begin{equation}\label{eq:supp_chi0chijr}
\left| \frac{(\xi,\mu^{(\jr)})}{|(\xi,\mu^{(\jr)})|} - \frac{(v,w_r)}{|(v,w_r)|}\right| 
\leq \frac{2 |v|}{|(v,w_r)|} \left| \frac{(\xi,\mu^{(\jr)})}{|\xi|} - \frac{(v,w_r)}{|v|} \right| \leq 4\varepsilon_\jr;
\end{equation}
the first inequality is due to the fact that, for any $a,b \in \dot\RR^k$,
\[
\left|\frac{a}{|a|} - \frac{b}{|b|}\right| = \frac{1}{|b|} \left| \frac{|b|}{|a|} a - b\right| \leq \frac{1}{|b|} \left| \frac{|b|}{|a|} - 1 \right| |a| + \frac{1}{|b|} |a - b| \leq \frac{2}{|b|} |a - b|.
\]
Thus, much as in \cite[proof of Lemma 14(iii)]{MMnew}, an inductive argument, starting from \eqref{eq:chijr_derbds_elem} and using the homogeneity of $\chi^{(\jr)}_{w_\jr}$ and the support condition \eqref{eq:supp_chi0chijr}, shows that, for all $N \in \NN$ and $\gamma \in \NN^{d_1+d_2^{(\jr)}}$,
\begin{equation}\label{eq:chijr_derbds_enh}
|\partial_{(\xi,\mu^{(\jr)})}^\gamma ((v,w_r) \cdot \nabla_{(\xi,\mu^{(\jr)})})^N \chi^{(\jr)}_{w_r}(\xi,\mu^{(\jr)})| \lesssim_{\kappa,\gamma,N} \varepsilon_\jr^{-|\gamma|} |\xi|^{-N-|\gamma|}
\end{equation}
for all $(\xi,\mu^{(\jr)}) \in \supp \chi^{(\jr)}_{w_r} \cap (\supp \chi^{(0)}_v \times \RR^{d_2^{(\jr)}})$; the basic idea is that radial derivatives vanish due to $0$-homogeneity, so in the directional derivative in \eqref{eq:chijr_derbds_enh} one may effectively replace the vector $(v,w_r)$ by $|(v,w_r)| \left[ \frac{(v,w_r)}{|(v,w_r)|} - \frac{(\xi,\mu^{(\jr)})}{|(\xi,\mu^{(\jr)})|}\right]$ and gain, by \eqref{eq:supp_chi0chijr}, a factor $\varepsilon_\jr^N$.

Let us now define $\tilde Z \defeq Z_0 \times Z_1 \times \dots \times Z_n$ and
\begin{equation}\label{eq:partu_prod}
\tilde\chi_{\bv}(\bxi) \defeq \chi^{(0)}_v(\xi) \prod_{\jr \in \tN} \chi^{(\jr)}_{w_\jr}(\xi,\mu^{(\jr)})
\end{equation}
for all $\bv \defeq (v,w_1,\dots,w_n) \in \tilde Z$. From the above discussion, we then see that
\[
\# \tilde Z \simeq_\kappa \varepsilon_0^{1-d_1} \prod_{\jr \in \tN} \varepsilon_{\jr}^{-d_2^{(\jr)}}, \qquad \sum_{\bv \in \tilde Z} \tilde\chi_{\bv}(\bxi) = 1 \ \forall \bxi \in V_\kappa;
\]
moreover, for all $\bv \in \tilde Z$, we have $|\bv| \simeq_\kappa 1$ and
\[\begin{split}
\supp \tilde\chi_{\bv} \subseteq \biggl\{ \bxi \in \dot\RR^{d_1} \times \RR^{d_2} \tc &\left|\xi/|\xi| - v \right| \leq \varepsilon_0/4, 
\ \left|\mu^{(\jr)}/|\xi| - w_r \right| \leq \varepsilon_\jr \ \forall \jr \in \tN, \\
&\ |\mu^{(\jr)}| \leq (2\varepsilon_\jr + \kappa) |\xi| \ \forall \jr \in \tN
\biggr\}.
\end{split}\]
Furthermore, as $\varepsilon_\jr \geq \varepsilon_0$ for all $\jr \in \tN$, from \eqref{eq:chi0_derbds}, \eqref{eq:chijr_derbds_enh}, \eqref{eq:partu_prod} and the Leibniz rule, we deduce that, for all $\alpha \in \NN^{d_1}$, $\vec\beta \in \NN^{\vec d_2}$, $N \in \NN$,
\begin{equation}\label{eq:der_est_prod}
|\partial_{\xi}^\alpha \partial_{\mu}^{\vec\beta} (\bv \cdot \nabla_{\bxi})^N \tilde\chi_{\bv}(\bxi)| \lesssim_{\kappa,\alpha,\beta,N} |\xi|^{-N-|\alpha|-|\beta|} \varepsilon_0^{-|\alpha|} \prod_{\jr \in \tN} \varepsilon_\jr^{-|\beta_\jr|} \qquad\forall \bxi \in \dot\RR^d.
\end{equation}
Thus, if we relabel the functions $\tilde\chi_{\bv}$ as $\chi_{\bv/|\bv|}$ and set $Z \defeq \{ \bv/|\bv| \tc \bv \in \tilde Z\}$, then the family $\{ \chi_{\breve\bxi} \}_{\breve\bxi \in Z}$ has the desired properties.
\end{proof}

\section{Frequency localisation: reduction to the FIO region}\label{s:antiFIO}

From now on, we shall assume that $G$ is a $2$-step Carnot group satisfying Assumption \ref{ass:prodmetivier} and $\opL$ is the sub-Laplacian thereon. 

Much as in \cite[Section 2.1]{MMwave}, we fix an even nonnegative function $\chi_1 \in C_c^\infty(\dot\RR)$ such that 
\[
\supp\chi_1|_{\Rpos} \subseteq [1/2,2] \qquad\text{and} \qquad \sum_{k \in \ZZ} \chi_1(2^k \cdot) = 1 \text{ on } \Rpos.
\]
We also set
\begin{equation}\label{eq:chi0chi1}
\chi_0 \defeq \sum_{k>0} \chi_1(2^k \cdot),
\end{equation}
so that
\[
\chi_0 \in C^\infty_c(\RR), \qquad \supp \chi_0 \subseteq [-1,1], \qquad \chi_0 + \sum_{k \in \NN} \chi_1(2^{-k} \cdot) = 1 \text{ on } \RR.
\]
Further, we choose even nonnegative functions $\tilde\chi_0 \in C^\infty_c(\RR)$ and $\tilde\chi_1 \in C^\infty_c(\dot\RR)$ such that
\begin{equation}\label{eq:chi_tildechi}
\chi_0 \tilde\chi_0 = \chi_0, \qquad \chi_1 \tilde\chi_1 = \chi_1.
\end{equation}

As discussed in \cite[Sections 3 and 11]{MMwave}, the proof of Theorem \ref{thm:main} can be reduced to that of the estimate \eqref{eq:Lpwavebds} for $\chi = \chi_1$; moreover, by means of interpolation, finite propagation speed, left-invariance and homogeneity, the latter can be reduced to proving, for $\lambda \gg 1$, the spatially and spectrally localised $L^1$-estimate
\begin{equation}\label{eq:target_est}
\|\chr_{\overline{B}(0,2)} \exp(\pm i \sqrt{\opL}) \chi_1(\sqrt{\opL}/\lambda) \delta_0\|_1 \lessapprox \lambda^{(d-1)/2}
\end{equation}
at time $t = \pm 1$. The rest of the paper is devoted to the proof of the estimate \eqref{eq:target_est}.

The purpose of this section is to relate the spectral localisation $\sqrt{\opL} \simeq \lambda$ in \eqref{eq:target_est} to an appropriate frequency localisation. More precisely, we shall introduce a product-type dyadic decomposition with respect to the frequency variable $\bxi = (\xi,\mu)$, and show that certain frequency ranges in this decomposition can be dealt with by a combination of weighted Plancherel estimates and moments vanishing considerations (see Sections \ref{ss:wPe} and \ref{ss:moments}). The remaining frequency range is what we referred to as the FIO region in the introduction, which shall be dealt with by means of FIO techniques in the following sections.

Let $\tZ_1$ and $\tZ_2$ denote the sets
\begin{equation}\label{eq:tZ_def}
\tZ_1 = \begin{cases}
\ZZ^n &\text{if } d_0 = 0,\\
\ZZ \times \ZZ^n &\text{if } d_0>0,
\end{cases}
\qquad
\tZ_2 = \begin{cases}
\ZZ^n &\text{if } d_0 = 0,\\
\{0\} \times \ZZ^n &\text{if } d_0 > 0.
\end{cases}
\end{equation}
In other words, with the notation \eqref{eq:tN_def}, we have $\tZ_2 \subseteq \tZ_1 = \ZZ^{\tN_0}$, and the elements $k = (k_\jr)_{\jr \in \tN_0} \in \tZ_2$ are characterized by the condition $k_0 = 0$ in the case $0 \in \tN_0$. We shall also write $\tZ \defeq \tZ_1 \times \tZ_2$. The sets $\tZ_1$, $\tZ_2$ and $\tZ$ will be used as sets of indices for the following decompositions.

\subsection{Preliminary second-layer localisation}
Recall the notation \eqref{eq:diff_x_u}. To prove \eqref{eq:target_est}, we first introduce the decomposition
\[
\delta_0 = \sum_{k \in \tZ_2} \chi_1(2^{-k_1} |D_{u^{(1)}}|) \cdots \chi_1(2^{-k_n} |D_{u^{(n)}}|) \delta_0,
\]
i.e., a product-type dyadic decomposition in the second-layer frequency variable $\mu$.

When plugging this decomposition into \eqref{eq:target_est}, some parts of the sum are readily dealt with, thanks to the weighted Plancherel estimate from Proposition \ref{prp:wpl}.
This is shown in the following proposition, which will allow us to reduce to frequencies $\mu$ such that
\[
1\lll |\mu^{(\jr)}|\lll \lambda^2\qquad \forall \jr=1,\dots, n
\]
(compare \eqref{eq:range_k} below).

\begin{prp}
For all $\epsilon \in (0,1)$, $\lambda \geq 1$,
\begin{multline}\label{eq:kmax_large}
\sum_{\substack{k \in \tZ_2 \\ \max\limits_{\jr \in \tN} 2^{k_\jr} \geq \lambda^{2-\epsilon}}} 
\left\|\chr_{\overline{B}(0,2)} \exp(\pm i \sqrt{\opL}) \chi_1(\sqrt{\opL}/\lambda) \prod_{\jr \in \tN} \chi_1(2^{-k_\jr} |D_{u^{(\jr)}}|) \delta_0\right\|_1 \\
\lesssim_\epsilon \lambda^{(d-1)/2+d_1 \epsilon/2}
\end{multline}
and
\begin{multline}\label{eq:kmin_small}
\sum_{\substack{k \in \tZ_2 \\ \min\limits_{\jr \in \tN} 2^{k_\jr} \leq \lambda^{\epsilon}}} 
\left\|\chr_{\overline{B}(0,2)} \exp(\pm i \sqrt{\opL}) \chi_1(\sqrt{\opL}/\lambda) \prod_{\jr \in \tN} \chi_1(2^{-k_\jr} |D_{u^{(\jr)}}|) \delta_0 \right\|_1 \\
\lesssim_\epsilon \lambda^{(d-1)/2+d_2 \epsilon/2}.
\end{multline}
\end{prp}
\begin{proof}
Let $A \subseteq \tN$ and set $A^c \defeq \tN \setminus A$.
By the Cauchy--Schwarz inequality and Propositions \ref{prp:wpl} and \ref{prp:pl_mu}, for all $k \in \tZ_2$ and $\delta \in (0,1)$,
\[\begin{split}
&\left\|\chr_{\overline{B}(0,2)} \exp(\pm i \sqrt{\opL}) \chi_1(\sqrt{\opL}/\lambda) \prod_{\jr\in \tN} \chi_1(2^{-k_\jr} |D_{u^{(\jr)}}|) \delta_0\right\|_1 \\
&\lesssim_\delta \left( \int_G |k_{\exp(\pm i \sqrt{\opL}) \chi_1(\sqrt{\opL}/\lambda) \prod_{\jr\in\tN} \chi_1(2^{-k_\jr} |D_{u^{(\jr)}}|) }(\bx)|^2 \prod_{\jr\in A} |x^{(\jr)}|^{d^{(\jr)}_1-\delta} \,d\bx \right)^{1/2} \\
&\lesssim_\delta \left\| \prod_{\jr \in A} (\sqrt{\opL}/|D_{u^{(\jr)}}|)^{(d^{(\jr)}_1-\delta)/2} k_{\exp(\pm i \sqrt{\opL}) \chi_1(\sqrt{\opL}/\lambda) \prod_{\jr\in\tN} \chi_1(2^{-k_\jr} |D_{u^{(\jr)}}|) } \right\|_2 \\
&\lesssim_\delta \prod_{\jr \in A} (\lambda/2^{k_\jr})^{(d^{(\jr)}_1-\delta)/2} \left\| k_{\chi_1(\sqrt{\opL}/\lambda) \prod_{\jr\in\tN} \chi_1(2^{-k_\jr} |D_{u^{(\jr)}}|) } \right\|_2 \\
&\simeq \left(\prod_{\jr \in A} (\lambda/2^{k_\jr})^{(d^{(\jr)}_1-\delta)/2}\right) \lambda^{d_1/2} \left(\prod_{\jr\in\tN} 2^{k_\jr d^{(\jr)}_2/2}\right) \\
&= \lambda^{d/2} \left(\prod_{\jr\in A} (\lambda/2^{k_\jr})^{(d^{(\jr)}_1-d^{(\jr)}_2-\delta)/2}\right)\left( \prod_{\jr \in A^c} (2^{k_\jr}/\lambda)^{d^{(\jr)}_2/2} \right).
\end{split}\]
By taking the minimum over all choices of $A \subseteq \tN$, we thus obtain that, for all $k \in \tZ_2$ and $\delta \in (0,1)$,
\begin{equation}\label{eq:wPe_prelim_est_prod}
\begin{split}
&\left\|\chr_{\overline{B}(0,2)} \exp(\pm i \sqrt{\opL}) \chi_1(\sqrt{\opL}/\lambda) \prod_{\jr=1}^n \chi_1(2^{-k_\jr} |D_{u^{(\jr)}}|) \delta_0\right\|_1 \\
&\lesssim_\delta \lambda^{d/2} \prod_{\jr \in \tN} \min\{ (\lambda/2^{k_\jr})^{(d^{(\jr)}_1-d^{(\jr)}_2-\delta)/2} , (2^{k_\jr}/\lambda)^{d^{(\jr)}_2/2} \}.
\end{split}
\end{equation}
Notice that, by \eqref{eq:metivier_dim}, for all $\jr \in \tN$,
\[
d_1^{(\jr)} \geq d_2^{(\jr)}+1 > d_2^{(\jr)}+\delta.
\]
Thus, each $\min$ factor in the right-hand side of \eqref{eq:wPe_prelim_est_prod} is bounded by $1$.
Now, for any fixed $\jr \in \tN$ and $\ell \in \ZZ$, we can sum the estimates \eqref{eq:wPe_prelim_est_prod} and obtain that
\begin{equation}\label{eq:wPe_prelim_est_prod_sum}
\begin{split}
&\sum_{\substack{k \in \tZ_2 \\ k_\jr = \ell}}
\left\|\chr_{\overline{B}(0,2)} \exp(\pm i \sqrt{\opL}) \chi_1(\sqrt{\opL}/\lambda) \prod_{\jr\in\tN} \chi_1(2^{-k_\jr} |D_{u^{(\jr)}}|) \delta_0\right\|_1 \\
&\lesssim_\delta \lambda^{d/2} \min\{ (\lambda/2^{\ell})^{(d^{(\jr)}_1-d^{(\jr)}_2-\delta)/2} , (2^{\ell}/\lambda)^{d^{(\jr)}_2/2} \}.
\end{split}
\end{equation}

In particular, for any $\jr \in \tN$ and $\epsilon \in (0,1)$, if we sum the estimates \eqref{eq:wPe_prelim_est_prod_sum} for all values of $\ell$ with $2^\ell \geq \lambda^{2-\epsilon}$, we get
\[\begin{split}
&\sum_{\substack{k \in \tZ_2 \\ 2^{k_\jr} \geq \lambda^{2-\epsilon}}}
\left\|\chr_{\overline{B}(0,2)} \exp(\pm i \sqrt{\opL}) \chi_1(\sqrt{\opL}/\lambda) \prod_{\jr\in\tN} \chi_1(2^{-k_\jr} |D_{u^{(\jr)}}|) \delta_0\right\|_1 \\
&\lesssim_\delta \lambda^{d/2} \lambda^{-(1-\epsilon)(d^{(\jr)}_1-d^{(\jr)}_2-\delta)/2} \\
&= \lambda^{d/2} \lambda^{-(d^{(\jr)}_1-d^{(\jr)}_2)/2} \lambda^{\epsilon(d^{(\jr)}_1-d^{(\jr)}_2)/2+(1-\epsilon)\delta/2} \leq \lambda^{(d-1)/2} \lambda^{\epsilon d^{(\jr)}_1/2},
\end{split}\]
if we take $\delta = \epsilon$, and use that $d_1^{(\jr)} \geq d_2^{(\jr)} + 1$ and $d_2^{(\jr)} \geq 1$, see \eqref{eq:metivier_dim}. As $\jr \in \tN$ was arbitrary, this gives \eqref{eq:kmax_large}.

In a similar way, for any fixed $\jr \in \tN$ and $\epsilon \in (0,1)$, by summing the estimates \eqref{eq:wPe_prelim_est_prod_sum} where $2^\ell \leq \lambda^\epsilon$, we obtain that
\[\begin{split}
&\sum_{\substack{k \in \tZ_2 \\ 2^{k_\jr} \leq \lambda^{\epsilon}}}
\left\|\chr_{\overline{B}(0,2)} \exp(\pm i \sqrt{\opL}) \chi_1(\sqrt{\opL}/\lambda) \prod_{\jr\in\tN} \chi_1(2^{-k_\jr} |D_{u^{(\jr)}}|) \delta_0\right\|_1 \\
&\lesssim_\delta \lambda^{d/2} \lambda^{-(1-\epsilon)d^{(\jr)}_2/2} = \lambda^{d/2} \lambda^{-d^{(\jr)}_2/2} \lambda^{\epsilon d^{(\jr)}_2/2} \leq \lambda^{(d-1)/2} \lambda^{\epsilon d^{(\jr)}_2/2},
\end{split}\]
where we used that $d_2^{(\jr)} \geq 1$. As $\jr \in \tN$ was arbitrary, this gives \eqref{eq:kmin_small}.
\end{proof}

It thus remains, for any fixed $\epsilon',\epsilon'' \in (0,1)$, to consider the contribution of the summands corresponding to the indices $k \in \tZ_2$ such that
\begin{equation}\label{eq:range_k}
\lambda^{\epsilon'} \leq \min_{\jr\in\tN} 2^{k_\jr} \quad\text{and}\quad \max_{\jr\in\tN} 2^{k_\jr} \leq \lambda^{2-\epsilon''}.
\end{equation}
As the number of such summands is $\lesssim_{\epsilon',\epsilon''} (1+\log \lambda)^n$, we can simply consider each summand separately; in other words, in place of \eqref{eq:target_est}, it will be enough to prove
\begin{equation}\label{eq:targetest_mured}
\left\|\chr_{\overline{B}(0,2)} \exp(\pm i \sqrt{\opL}) \chi_1(\sqrt{\opL}/\lambda) \prod_{\jr\in\tN} \chi_1(2^{-k_\jr} |D_{u^{(\jr)}}|) \delta_0\right\|_1 
\lesssim_{\epsilon',\epsilon''} \lambda^{(d-1)/2 + \smallo(\epsilon',\epsilon'')} 
\end{equation}
for all $k \in \tZ_2$ satisfying \eqref{eq:range_k}. Here $\smallo(\epsilon',\epsilon'')$ denotes a positive quantity that tends to zero as $(\epsilon',\epsilon'') \to 0$.

\subsection{Preliminary first-layer localisation}
We now introduce a further dyadic decomposition:
\[
\delta_0 = \sum_{j \in \tZ_1} \left(\prod_{\jr\in\tN_0} \chi_1(2^{-j_\jr} |D_{x^{(\jr)}}|) \right)\delta_0,
\]
i.e., a product-type decomposition in the frequency variable $\xi$.

We first show that, after plugging this decomposition into \eqref{eq:targetest_mured}, some ranges in the sum over $j$ are negligible for our purposes, due to vanishing moments (see Proposition \ref{prp:moments}). 
This will allow us to reduce to frequencies $\bxi=(\xi,\mu)$ such that
\[
|\xi| \approx \lambda \quad \text{ and } \quad 1 \lll |\mu^{(\jr)}|\lll \lambda^2 \qquad \forall \jr \in \tN
\]
(compare \eqref{eq:maxj_redest} and \eqref {eq:ellkrg} below).

\begin{prp}
For all $k \in \tZ_2$, $\epsilon \in (0,1)$, $\lambda \geq 1$, $N \in \NN$,
\[
\left\| \chi_1(\sqrt{\opL}/\lambda) \sum_{\substack{j \in \tZ_1 \\ \max\limits_{\jr\in \tN_0} 2^{j_{\jr}} \geq \lambda^{1+\epsilon} }} \prod_{\jr\in \tN_0} \chi_1(2^{-j_\jr} |D_{x^{(\jr)}}|) \prod_{\jr\in\tN} \chi_1(2^{-k_\jr} |D_{u^{(\jr)}}|) \delta_0 \right\|_1 \lesssim_{\epsilon,N} \lambda^{-N};
\]
moreover, if $k$ satisfies
\begin{equation}\label{eq:k_ass}
\max_{\jr\in\tN} 2^{k_\jr} \leq \lambda^{2-\epsilon-\delta}
\end{equation}
for some $\delta>0$, then
\[
\left\| \chi_1(\sqrt{\opL}/\lambda) \sum_{\substack{j \in \tZ_1 \\ \max\limits_{\jr\in\tN_0} 2^{j_{\jr}} \leq \lambda^{1-\epsilon} }} \prod_{\jr\in\tN_0} \chi_1(2^{-j_\jr} |D_{x^{(\jr)}}|) \prod_{\jr\in\tN} \chi_1(2^{-k_\jr} |D_{u^{(\jr)}}|) \delta_0 \right\|_1 \lesssim_{\epsilon,\delta,N} \lambda^{-N}.
\]
Analogous estimates hold if the term $\chi_1(\sqrt{\opL}/\lambda)$ in the left-hand sides is replaced by $\exp(\pm i \sqrt{\opL}) \chi_1(\sqrt{\opL}/\lambda)$.
\end{prp}
\begin{proof}
For any $\ell \in \ZZ$, $k \in \tZ_2$, by \eqref{eq:dil_kFopL}, we can write
\[
\chi_1(\sqrt{\opL}/\lambda) \sum_{\substack{j \in \tZ_1 \\ \max\limits_{\jr \in \tN_0} 2^{j_{\jr}} = 2^\ell }} \prod_{\jr\in\tN_0} \chi_1(2^{-j_\jr} |D_{x^{(\jr)}}|) \prod_{\jr\in\tN} \chi_1(2^{-k_\jr} |D_{u^{(\jr)}}|) \delta_0 = (F^1_\ell \otimes F^2_k) * S_\lambda,
\]
where $*$ is the convolution on $G$,
\[
F^1_\ell(x) = 2^{\ell d_1} F^1(2^\ell x), \quad F^2_k(u) = \prod_{\jr=1}^n 2^{k_\jr d_2^{(\jr)}} F^{2,\jr}(2^{k_\jr} u_\jr), \quad S_\lambda(\bx) = \lambda^Q S(\dil_\lambda \bx)
\]
and $F^1$, $F^{2,\jr}$, $S$ are suitable Schwartz functions on $\RR^{d_1}$, $\RR^{d_2^{(\jr)}}$, $G$ respectively, whose moments all vanish (see Propositions \ref{prp:hulanicki} and \ref{prp:moments_opL}); more precisely,
\[
F^1 = \mathring\chi_1(D_x) \delta_0, \qquad F^{2,\jr} = \chi_1(|D_{u^{(\jr)}}|)\delta_0, \qquad S = \chi_1(\sqrt{\opL}) \delta_0
\]
where, by \eqref{eq:chi0chi1},
\[
\mathring\chi_1(\xi) = \sum_{\jr\in\tN} \chi_1(|\xi_\jr|) \prod_{\substack{\jr' \in\tN \\ \jr' \neq \jr}} \chi_0(|\xi_{\jr'}|).
\]
By Proposition \ref{prp:moments}\ref{en:moments1} (applied with $m=0$), since the $F^2_k$ have all the same $L^1$-norm, while $F^1$ has all moments vanishing, one then obtains that
\[
\|(F^1_\ell \otimes F^2_k) * S_\lambda\|_1 \lesssim_N (2^{-\ell} \lambda)^{N}
\]
for all $\ell \in \ZZ$, $k \in \tZ_2$, $\lambda \geq 1$ and $N \in \NN$, and therefore
\[\begin{split}
&\left\| \chi_1(\sqrt{\opL}/\lambda) \sum_{\substack{j \in \tZ_1 \\ \max\limits_{\jr\in\tN_0} 2^{j_{\jr}} \geq \lambda^{1+\epsilon} }} \prod_{\jr\in\tN_0} \chi_1(2^{-j_\jr} |D_{x^{(\jr)}}|) \prod_{\jr\in\tN} \chi_1(2^{-k_\jr} |D_{u^{(\jr)}}|) \delta_0 \right\|_1 \\
&\leq \sum_{\substack{\ell \in \ZZ \\ 2^\ell \geq \lambda^{1+\epsilon}}} \|(F^1_\ell \otimes F^2_k) * S_\lambda\|_1 \lesssim_{\epsilon,N} \lambda^{-\epsilon N}.
\end{split}\]
This proves the first estimate.

As for the second one, much as above, we can also write
\[
\chi_1(\sqrt{\opL}/\lambda) \sum_{\substack{j \in \tZ_1 \\ \max\limits_{\jr \in\tN_0} 2^{j_{\jr}} \leq 2^\ell }} \prod_{\jr\in\tN_0} \chi_1(2^{-j_\jr} |D_{x^{(\jr)}}|) \prod_{\jr\in\tN} \chi_1(2^{-k_\jr} |D_{u^{(\jr)}}|) \delta_0 = (\tilde F^1_\ell \otimes \tilde F^2_{k,m}) * S_\lambda,
\]
where $m = \max \{ k_1,\dots,k_n\}$, 
\begin{gather*}
\tilde F^1_\ell(x) = 2^{\ell d_1} \tilde F^1(2^\ell x), \\
\tilde F^2_{k,m}(u) = F^2_k(u) = 2^{m d_2} \tilde F^2_{(k_1-m,\dots,k_n-m)}(2^{m} u)
\end{gather*}
and $\tilde F^1$ is again a Schwartz function on $\RR^{d_1}$ (which however need not have all moments vanishing), namely,
\[
\tilde F^1 = \mathring\chi_0(D_x) \delta_0, \qquad \mathring\chi_0(\xi) = \prod_{\jr\in\tN} \chi_0(|\xi_\jr|).
\]

Let us denote by $W^{N,1}(\RR^{d_2})$ the $L^1$-based Sobolev space of order $N$, equipped with the norm $\|f\|_{W^{1,N}(\RR^{d_2})} \defeq \max_{|\alpha| \leq N} \|\partial_u^\alpha f\|_{L^1(\RR^{d_2})}$.
Notice that $\{F^2_{k'}\}_{k'_1,\dots,k'_n \leq 0}$ is a bounded subset of $W^{N,1}(\RR^{d_2})$ for any $N \in \NN$. 
Since $k_\jr-m\le 0$ for every $\jr=1,\dots,n$, and since $S$ has all moments vanishing, from Proposition \ref{prp:moments}\ref{en:moments2} we obtain that
\[
\|(\tilde F^1_\ell \otimes \tilde F^2_{k,m}) * S_\lambda\|_1 \lesssim_N (\lambda^{-1} 2^{\ell} + \lambda^{-1} 2^{m-\ell} + \lambda^{-2} 2^{m})^N.
\]
In particular, as $2^m \leq \lambda^{2-\epsilon-\delta}$ under the assumption \eqref{eq:k_ass}, if we choose for $\ell$ the unique integer such that $2^{-1} \lambda^{1-\epsilon} < 2^\ell \leq \lambda^{1-\epsilon}$, then also $2^{m-\ell} \leq 2 \lambda^{1-\delta}$, and therefore the above estimate implies that, under the assumption \eqref{eq:k_ass},
\[\begin{split}
&\left\| \chi_1(\sqrt{\opL}/\lambda) \sum_{\substack{j \in \tZ_1 \\ \max\limits_{\jr\in\tN_0} 2^{j_{\jr}} \leq \lambda^{1-\epsilon} }} \prod_{\jr\in\tN_0} \chi_1(2^{-j_\jr} |D_{x^{(\jr)}}|) \prod_{\jr\in\tN} \chi_1(2^{-k_\jr} |D_{u^{(\jr)}}|) \delta_0 \right\|_1 \\
&\lesssim_N (\lambda^{-\epsilon} + 2 \lambda^{-\delta} + \lambda^{-\epsilon-\delta})^N \lesssim_N \lambda^{-\min\{\delta,\epsilon\} N}
\end{split}\]
for all $\lambda \geq 1$. This proves the second estimate.

Finally, we observe that, by \eqref{eq:chi_tildechi},
\[
\exp(\pm i \sqrt{\opL}) \chi_1(\sqrt{\opL}/\lambda) = [\exp(\pm i \sqrt{\opL}) \tilde\chi_1(\sqrt{\opL}/\lambda)] \chi_1(\sqrt{\opL}/\lambda),
\]
and that moreover, by Hulanicki's theorem (Proposition \ref{prp:hulanicki}\ref{en:hulanicki_L1}),
\begin{equation}\label{eq:brutal_est_exp}
\|\exp(\pm i \sqrt{\opL}) \tilde\chi_1(\sqrt{\opL}/\lambda)\|_{1 \to 1} \lesssim \lambda^{N_0}
\end{equation}
for some $N_0 \in \NN$ and all $\lambda \geq 1$; thus, the term $\chi_1(\sqrt{\opL}/\lambda)$ in the above estimates can indeed be replaced by $\exp(\pm i \sqrt{\opL}) \chi_1(\sqrt{\opL}/\lambda)$.
\end{proof}

Thus, in place of \eqref{eq:targetest_mured}, we are reduced to proving, for all $\vec\epsilon \defeq (\epsilon_1,\dots,\epsilon_4) \in (0,1/2)^4$, estimates of the form
\begin{equation}\label{eq:maxj_redest}
\begin{split}
&\left\|\chr_{\overline{B}(0,2)} \exp(\pm i \sqrt{\opL}) \chi_1(\sqrt{\opL}/\lambda) 
 \sum_{\substack{j \in \tZ_1 \\ \max\limits_{\jr\in \tN_0} 2^{j_{\jr}} = 2^\ell}}
\prod_{\jr\in\tZ_1} \chi_1\left(\frac{|D_{x^{(\jr)}}|}{2^{j_\jr}}\right) 
\prod_{\jr\in\tZ_2} \chi_1\left(\frac{|D_{u^{(\jr)}}|}{2^{k_\jr}}\right) 
 \delta_0 \right\|_1\\
&\lesssim_{\vec\epsilon} \lambda^{(d-1)/2 + \smallo(\vec\epsilon)} 
\end{split}
\end{equation}
for all $\lambda \gg 1$, $\ell \in \ZZ$, $k \in \tZ_2$ satisfying the assumptions
\begin{equation}\label{eq:ellkrg}
\lambda^{1-\epsilon_1} \leq 2^\ell \leq \lambda^{1+\epsilon_2}, \qquad \lambda^{\epsilon_3} \leq \min_{\jr \in \tN} 2^{k_\jr}, \qquad \max_{\jr\in\tN} 2^{k_\jr} \leq \lambda^{2-2\epsilon_1-2\epsilon_4}.
\end{equation}
Indeed, there are $\lesssim_{\vec\epsilon} (1+\log \lambda)^{1+n}$ indices $(\ell,k)$ satisfying \eqref{eq:ellkrg}, so we may consider them separately.

\subsection{Factor-wise localisation}
Notice that, under the conditions \eqref{eq:ellkrg}, if $j \in \tZ_1$ satisfies $\max_{\jr\in\tN_0} 2^{j_\jr} = 2^\ell$ as in \eqref{eq:maxj_redest}, then
\[
\max_{\jr\in\tN_0} 2^{k_\jr/2} \leq \lambda^{1-\epsilon_1-\epsilon_4} \leq \lambda^{-\epsilon_4} 2^\ell = \lambda^{-\epsilon_4} \max_{\jr\in\tN_0} 2^{j_\jr},
\]
in the case $d^{(0)}>0$ we can trivially include $\jr=0$ in the $\max$ in the left-hand side, as $k_0=0$ and $2^{k_0/2} = 1 \leq \lambda^{1-\epsilon_1-\epsilon_4}$ for all $k \in \tZ_2$ (see \eqref{eq:tZ_def}).

In a next step, we shall show that, in addition to \eqref{eq:ellkrg}, we can further implement the factor-wise restrictions
\begin{equation}\label{eq:further_jk}
2^{k_{\jr}/2} \leq \lambda^{-\epsilon_4} 2^{j_\jr} \qquad \forall\jr\in\tN_0.
\end{equation}
To this purpose, we now deal with the complementary range to \eqref{eq:further_jk}; as we shall see, the estimates in this range follow by a combination of weighted Plancherel estimates and vanishing moments considerations, focusing on each factor separately.

\begin{prp}\label{prp:wpe_product_range}
For all $\vec\epsilon \in (0,1/2)^4$,
for all $\lambda \geq 1$ and all $\ell \in \ZZ$ and $k \in \tZ_2$ satisfying \eqref{eq:ellkrg}, if
\[
J(\lambda,\ell,k,\epsilon_4) \defeq 
\left\{ j \in \tZ_1 \tc \max_{\jr\in \tN_0} 2^{j_\jr} = 2^\ell, \ 
\min_{\jr\in\tN_0} 2^{j_\jr-k_\jr/2} < \lambda^{\epsilon_4} \right\},
\]
then
\[\begin{split}
&\Biggl\|\chr_{\overline{B}(0,2)} \exp(\pm i \sqrt{\opL}) \chi_1(\sqrt{\opL}/\lambda) 
\sum_{j \in J(\lambda,\ell,k,\epsilon_4)}
\prod_{\jr\in\tN_0} \chi_1\left(\frac{|D_{x^{(\jr)}}|}{2^{j_\jr}}\right)
\prod_{\jr\in\tN} \chi_1\left(\frac{|D_{u^{(\jr)}}|}{2^{k_\jr}}\right)
\delta_0 \Biggr\|_1\\
&\lesssim_{\vec\epsilon} 
\lambda^{(d-1)/2 + 2\epsilon_4 d_1}. 
\end{split}\]
\end{prp}
\begin{proof}
Fix $\ell \in \ZZ$ and $k \in \tZ_2$ satisfying \eqref{eq:ellkrg}.

So, for any $j \in \tZ_1$ and $\jr \in \tN_0$,
\begin{equation}\label{eq:condjk_estj}
\text{if } 2^{j_\jr-k_\jr/2} < \lambda^{\epsilon_4} \text{ then } 2^{j_\jr}< 2^{k_\jr/2} \lambda^{\epsilon_4}\le \lambda^{1-\epsilon_1} \le 2^\ell;
\end{equation}
in particular, if $\max_{\jr\in \tN_0} 2^{j_\jr} = 2^\ell$, then the inequality $2^{j_\jr-k_\jr/2} < \lambda^{\epsilon_4}$ cannot hold for all $\jr \in \tN_0$, i.e., there is at least one $\jr \in \tN_0$ such that $2^{j_\jr-k_\jr/2} \geq \lambda^{\epsilon_4}$.

For any nonempty proper subset $B$ of $\tN_0$, set $B^c \defeq \tN_0 \setminus B$, and let
\[
J_B(\lambda,\ell,k,\epsilon_4) 
\defeq 
\left\{ j \in J(\lambda,\ell,k,\epsilon_4) \tc 
\max_{\jr \in B} 2^{j_\jr-k_\jr/2} < \lambda^{\epsilon_4}, \ \min_{\jr \in B^c} 2^{j_\jr-k_\jr/2} \geq \lambda^{\epsilon_4} \right\}.
\]
Then $J(\lambda,\ell,k,\epsilon_4)$ is the disjoint union of the sets $J_B(\lambda,\ell,k,\epsilon_4)$ and
\begin{equation}\label{eq:part_J_JB}
\begin{split}
&\Biggl\|\chr_{\overline{B}(0,2)} \exp(\pm i \sqrt{\opL}) \chi_1(\sqrt{\opL}/\lambda) 
\sum_{j \in J(\lambda,\ell,k,\epsilon_4)}
\prod_{\jr\in\tN_0} \chi_1\left(\frac{|D_{x^{(\jr)}}|}{2^{j_\jr}}\right) 
\prod_{\jr\in\tN} \chi_1\left(\frac{|D_{u^{(\jr)}}|}{2^{k_\jr}}\right) 
\delta_0 \Biggr\|_1 \\
&\leq \sum_{\substack{B \subseteq \tN_0 \\ \emptyset \neq B \neq \tN_0}}
\Biggl\|\chr_{\overline{B}(0,2)} \exp(\pm i \sqrt{\opL}) \chi_1(\sqrt{\opL}/\lambda) \\
&\qquad\qquad\qquad\qquad\times \sum_{j \in J_B(\lambda,\ell,k,\epsilon_4)}
\prod_{\jr\in\tN_0} \chi_1\left(\frac{|D_{x^{(\jr)}}|}{2^{j_\jr}}\right) 
\prod_{\jr\in\tN} \chi_1\left(\frac{|D_{u^{(\jr)}}|}{2^{k_\jr}}\right) 
\delta_0 \Biggr\|_1.
\end{split}
\end{equation}

Fix a nonempty proper subset $B$ of $\tN_0$. From \eqref{eq:condjk_estj} we also deduce that, if $j \in \tZ_1$ satisfies $\max_{\jr \in B} 2^{j_\jr-k_\jr/2} < \lambda^{\epsilon_4}$, then the condition $\max_{\jr \in \tN_0} 2^{j_\jr} = 2^\ell$ is equivalent to $\max_{\jr \in B^c} 2^{j_\jr} = 2^\ell$.
Thus,
\begin{multline}\label{eq:new_JB_def}
J_B(\lambda,\ell,k,\epsilon_4) \\
=
\left\{ j \in \tZ_1 \tc \max_{\jr \in B^c} 2^{j_\jr} = 2^\ell, \ 
\max_{\jr \in B} 2^{j_\jr-k_\jr/2} < \lambda^{\epsilon_4}, \ 
\min_{\jr \in B^c} 2^{j_\jr-k_\jr/2} \geq \lambda^{\epsilon_4} \right\}.
\end{multline}

Define now, for any $\jr\in \tN_0$,
\[
j_\jr^\circ \defeq j_\jr^\circ(k_\jr,\lambda,\epsilon_4) \defeq 1+\max \{\iota \in \ZZ \tc 2^{\iota - k_\jr/2} < \lambda^{\epsilon_4} \},
\]
so that
\begin{equation}\label{eq:jstark}
\lambda^{\epsilon_4} 2^{k_\jr/2} \leq 2^{j_\jr^\circ} < 2\lambda^{\epsilon_4} 2^{k_\jr/2} \qquad \forall\jr\in \tN_0.
\end{equation}
Then, by \eqref{eq:chi0chi1} and \eqref{eq:new_JB_def},
\begin{multline}\label{eq:sum_chi1_chi_0}
\sum_{j \in J_B(\lambda,\ell,k,\epsilon_4)}
\prod_{\jr\in\tN_0} \chi_1\left(\frac{|D_{x^{(\jr)}}|}{2^{j_\jr}}\right) 
\prod_{\jr\in\tN} \chi_1\left(\frac{|D_{u^{(\jr)}}|}{2^{k_\jr}}\right) 
\delta_0 \\
=
\sum_{\substack{(j_\jr)_{\jr \in B^c} \in \ZZ^{B^c} \\ 
2^{j_\jr} \geq \lambda^{\epsilon_4} 2^{k_\jr/2} \ \forall \jr \in B^c \\
\max\limits_{\jr \in B^c} 2^{j_\jr} = 2^\ell}}
\prod_{\jr \in B^c} \chi_1\left(\frac{|D_{x^{(\jr)}}|}{2^{j_\jr}}\right) 
\prod_{\jr \in B} \chi_0\left(\frac{|D_{x^{(\jr)}}|}{2^{j_\jr^\circ}}\right) 
\prod_{\jr\in\tN} \chi_1\left(\frac{|D_{u^{(\jr)}}|}{2^{k_\jr}}\right) \delta_0.
\end{multline}

By applying the identity $\chi_1 = \chi_0(2^{-1}\cdot) - \chi_0$ to each factor $\chi_1(|D_{x^{(\jr)}}|/2^{j_\jr})$ with $\jr \in B^c$ in the right-hand side of \eqref{eq:sum_chi1_chi_0}, for our estimations we can effectively turn $\chi_1$ into $\chi_0$, up to possibly incrementing by $1$ the corresponding index $j_\jr$. Thus, from \eqref{eq:part_J_JB} and \eqref{eq:sum_chi1_chi_0} we eventually see that
\begin{equation}\label{eq:est_Wljk}
\begin{split}
\Biggl\|\chr_{\overline{B}(0,2)} \exp(\pm i \sqrt{\opL}) \chi_1(\sqrt{\opL}/\lambda) 
\sum_{j \in J(\lambda,\ell,k,\epsilon_4)}
\prod_{\jr\in\tN_0} \chi_1\left(\frac{|D_{x^{(\jr)}}|}{2^{j_\jr}}\right) 
\prod_{\jr\in\tN} \chi_1\left(\frac{|D_{u^{(\jr)}}|}{2^{k_\jr}}\right) 
\delta_0 \Biggr\|_1 \\
\lesssim
\sum_{\substack{B \subseteq \tN_0 \\ \emptyset \neq B \neq \tN_0}} \sum_{\substack{(j_\jr)_{\jr \in B^c} \in \ZZ^{B^c} \\ 
2^{\ell+1} \geq 2^{j_\jr} \geq \lambda^{\epsilon_4} 2^{k_\jr/2} \ \forall \jr \in B^c 
}}
\| W(\lambda,(j_\jr^\circ)_{\jr \in B} \cup (j_\jr)_{\jr \in B^c},k) \|_1,
\end{split}
\end{equation}
where 
\[
W(\lambda,j,k) 
\defeq 
\chr_{\overline{B}(0,2)} \exp(\pm i \sqrt{\opL}) \chi_1(\sqrt{\opL}/\lambda) 
\prod_{\jr\in\tN_0} \chi_0\left(\frac{|D_{x^{(\jr)}}|}{2^{j_\jr}}\right) 
\prod_{\jr\in\tN} \chi_1\left(\frac{|D_{u^{(\jr)}}|}{2^{k_\jr}}\right) 
 \delta_0,
\]
and where we denote by $(j'_\jr)_{\jr \in B} \cup (j''_\jr)_{\jr \in B^c}$ the index $j \in \tZ_1$ such that $j_\jr = j'_\jr$ for $\jr \in B$ and $j_\jr = j''_\jr$ for $\jr \in B^c$.

By \eqref{eq:ellkrg} the number of summands in the right-hand side of \eqref{eq:est_Wljk} is $\lesssim_{\vec\epsilon} (1+\log \lambda)^{n}$; moreover, by \eqref{eq:jstark}, in the sum only terms of the form $\|W(\lambda,j,k)\|_1$ with 
$\lambda^{\epsilon_4} \leq \min\limits_{\jr \in \tN_0} 2^{j_\jr-k_\jr/2} < 2\lambda^{\epsilon_4}$ appear.
Thus, the desired result is a consequence of the following Proposition \ref{prp:appl_wPe_singlefactors}.
\end{proof}

\begin{prp}\label{prp:appl_wPe_singlefactors}
For all $\epsilon \in (0,1)$,
for all $\lambda \geq 1$, $j \in \tZ_1$, $k \in \tZ_2$ satisfying
\begin{equation}\label{eq:assjkeps}
\min_{\jr\in\tN} 2^{k_\jr} \geq 1, \qquad 1 \leq \min_{\jr\in\tN_0} 2^{j_\jr-k_\jr/2} \leq 2 \lambda^{\epsilon}
\end{equation}
we have
\[\begin{split}
&\Biggl\| \chr_{\overline{B}(0,2)} \exp(\pm i \sqrt{\opL}) \chi_1(\sqrt{\opL}/\lambda) 
\prod_{\jr\in\tN_0} \chi_0(2^{-j_\jr} |D_{x^{(\jr)}}|)
\prod_{\jr\in\tN} \chi_1(2^{-k_\jr} |D_{u^{(\jr)}}|) \delta_0 \Biggr\|_1\\
&\lesssim_{\epsilon} \lambda^{(d-1)/2+2\epsilon (d_1-1/2)}.
\end{split}\]
\end{prp}
\begin{proof}
We introduce a further dyadic decomposition associated to the spectral decomposition of each of the partial sub-Laplacians $\opL_1,\dots,\opL_n$ from \eqref{eq:subldecomp}:
\begin{multline*}
\chi_1(\sqrt{\opL}/\lambda) \prod_{\jr\in\tN} \chi_1(2^{-k_{\jr}} |D_{u^{(\jr)}}|) \\
= \sum_{\substack{m \in \ZZ^n \\ 2^{k_{\jr}/2} \lesssim 2^{m_\jr} \lesssim \lambda \ \forall \jr}} 
 \chi_1(\sqrt{\opL}/\lambda) \prod_{\jr=1}^n \chi_1(\sqrt{\opL_{\jr}}/2^{m_\jr}) \chi_1(2^{-k_{\jr}} |D_{u^{(\jr)}}|);
\end{multline*}
the restriction in the summation indices is due to the fact that, spectrally,
\[
|D_{u^{(\jr)}}| \lesssim \opL_{\jr} \leq \opL \qquad\forall \jr \in \tN,
\]
see \eqref{eq:spectral_bound}.
Combined with the assumption $1 \leq \min\limits_{\jr \in \tN} 2^{k_\jr}$ from \eqref{eq:assjkeps}, the restriction implies that the number of multi-indices $m$ in the summation range is $\lesssim (1+\log\lambda)^n$. Thus, we are reduced to proving that, under the assumptions \eqref{eq:assjkeps},
\begin{equation}\label{eq:est_Wlkjm}
\|W(\lambda,j,k,m)\|_1 \lesssim_{\epsilon} \lambda^{(d-1)/2 + 2\epsilon (d_1-3/4)},
\end{equation}
where
\begin{multline}\label{eq:Wljkm}
W(\lambda,j,k,m) 
\defeq \chr_{\overline{B}(0,2)} \exp(\pm i \sqrt{\opL}) \chi_1(\sqrt{\opL}/\lambda) 
\prod_{\jr\in\tN} \chi_1(\sqrt{\opL_\jr}/2^{m_\jr}) \\
\times \prod_{\jr\in\tN_0} \chi_0(2^{-j_\jr} |D_{x^{(\jr)}}|)
\prod_{\jr\in\tN} \chi_1(2^{-k_\jr} |D_{u^{(\jr)}}|) \delta_0 .
\end{multline}

In what follows, in the case $d^{(0)} > 0$, we shall set $m_0 \defeq j_0$; this way, we can consider $m_\jr$ for any $\jr \in \tN_0$. With this notation, and recalling that $|D_{x^{(0)}}| = \sqrt{\opL_0}$ when $d^{(0)}>0$,
we deduce that, by spectral considerations, the term $W(\lambda,j,k,m)$ vanishes identically unless
\begin{equation}\label{eq:spec_constr_jkm}
\begin{gathered}
2^{k_\jr/2} \lesssim 2^{m_\jr} \qquad \forall \jr\in \tN,\\
2^{m_\jr} \lesssim \lambda \qquad \forall \jr\in \tN_0.
\end{gathered}
\end{equation}
From these constraints and \eqref{eq:assjkeps} we deduce in particular that
\begin{equation}\label{eq:lwbjr}
2^{-j_\jr} \leq 2^{-k_\jr/2} \lesssim 2^{m_\jr-k_\jr} \qquad \forall\jr\in\tN.
\end{equation}

Let us also set
\[
\check\chi_\jr \defeq \begin{cases}
\chi_1 &\text{if } \jr \in \tN,\\
\tilde\chi_0 &\text{if } \jr = 0.
\end{cases}
\]
With this notation, by using \eqref{eq:chi_tildechi} and the fact that $j_0 = m_0$ and $|D_{x^{(0)}}| = \sqrt{\opL_0}$ when $d^{(0)}>0$, we see that
\begin{equation}\label{eq:hatchifactor}
\prod_{\jr\in\tN} \chi_1(\sqrt{\opL_\jr}/2^{m_\jr}) \\
 \prod_{\jr\in\tN_0} \chi_0(2^{-j_\jr} |D_{x^{(\jr)}}|)
= \prod_{\jr\in\tN_0} \check\chi_\jr(\sqrt{\opL_\jr}/2^{m_\jr}) \\
 \prod_{\jr\in\tN_0} \chi_0(2^{-j_\jr} |D_{x^{(\jr)}}|).
\end{equation}

Fix $A \subseteq \tN$ and $\delta \in (0,1)$. Then, by \eqref{eq:Wljkm}, \eqref{eq:hatchifactor} and the Cauchy--Schwarz inequality,
\begin{equation}\label{eq:West_CS}
\begin{split}
\| W(\lambda,j,k,m) \|_1 
&\lesssim_\delta
\Biggl\|\prod_{\jr \in A} |x^{(\jr)}|^{(d_1^{(\jr)}-\delta)/2} \exp(\pm i \sqrt{\opL}) \chi_1(\sqrt{\opL}/\lambda) 
\prod_{\jr\in\tN_0} \check\chi_\jr(\sqrt{\opL_\jr}/2^{m_\jr}) \\
&\qquad\times 
\prod_{\jr\in\tN_0} \chi_0(2^{-j_\jr} |D_{x^{(\jr)}}|)
\prod_{\jr\in\tN} \chi_1(2^{-k_\jr} |D_{u^{(\jr)}}|) \delta_0 \Biggr\|_2.
\end{split}
\end{equation}
Notice now that, again by \eqref{eq:chi_tildechi},
\[
\prod_{\jr\in\tN} \chi_1(2^{-k_\jr} |D_{u^{(\jr)}}|) = \prod_{\jr\in\tN} \tilde\chi_1(2^{-k_\jr} |D_{u^{(\jr)}}|) \prod_{\jr\in\tN} \chi_1(2^{-k_\jr} |D_{u^{(\jr)}}|).
\]
Moreover, for the each of the weights $w_{\jr,\delta}(\bx) \defeq |x^{(\jr)}|^{(d_1^{(\jr)}-\delta)/2}$ one has the approximate subadditivity property
\[
w_{\jr,\delta}(\bx \cdot_G \by) = |x^{(\jr)}+y^{(\jr)}|^{(d_1^{(\jr)}-\delta)/2} \lesssim_\delta w_{\jr,\delta}(\bx)+w_{\jr,\delta}(\by)
\]
for all $\bx = (x,u)$ and $\by = (y,v)$ in $G$.
From \eqref{eq:West_CS} and Young's convolution inequality we then obtain that
\begin{equation}\label{eq:Wljkm_leibniz}
\begin{split}
&\| W(\lambda,j,k,m) \|_1 \\
&\lesssim_\delta
\sum_{B \subseteq A}
\Biggl\|\prod_{\jr \in B} |x^{(\jr)}|^{(d_1^{(\jr)}-\delta)/2} \exp(\pm i \sqrt{\opL}) \chi_1(\sqrt{\opL}/\lambda) \\ 
&\qquad\qquad\qquad\times 
\prod_{\jr\in\tN_0} \check\chi_\jr(\sqrt{\opL_\jr}/2^{m_\jr}) 
\prod_{\jr\in\tN} \tilde\chi_1(2^{-k_\jr} |D_{u^{(\jr)}}|) \delta_0 \Biggr\|_2 \\ 
&\qquad\times 
\Biggl\|\prod_{\jr \in A \setminus B} |x^{(\jr)}|^{(d_1^{(\jr)}-\delta)/2}
\prod_{\jr\in\tN_0} \chi_0(2^{-j_\jr} |D_{x^{(\jr)}}|)
\prod_{\jr\in\tN} \chi_1(2^{-k_\jr} |D_{u^{(\jr)}}|) \delta_0 \Biggr\|_1.
\end{split}
\end{equation}

We now estimate each of the terms in the right-hand side of \eqref{eq:Wljkm_leibniz}, corresponding to a choice of $B \subseteq A$.
By scaling considerations and \eqref{eq:lwbjr}, it is easily seen that
\begin{multline}\label{eq:wL1est_scaling}
\Biggl\|\prod_{\jr \in A \setminus B} |x^{(\jr)}|^{(d_1^{(\jr)}-\delta)/2}
\prod_{\jr\in\tN_0} \chi_0(2^{-j_\jr} |D_{x^{(\jr)}}|)
\prod_{\jr\in\tN} \chi_1(2^{-k_\jr} |D_{u^{(\jr)}}|) \delta_0 \Biggr\|_1 \\
\lesssim_\delta \prod_{\jr \in A \setminus B} 2^{-j_\jr (d_1^{(\jr)}-\delta)/2}
\lesssim_\delta \prod_{\jr \in A \setminus B} 2^{(m_\jr-k_\jr) (d_1^{(\jr)}-\delta)/2}.
\end{multline}
On the other hand, 
we can use the weighted Plancherel estimate (Proposition \ref{prp:wpl_prod}) together with the uniform $L^2$-boundedness of $\exp(\pm i \sqrt{\opL})$ and $\chi_1(\sqrt{\opL}/\lambda)$ and Proposition \ref{prp:pl_mu} (applied to each factor $G^{(\jr)}$ separately), to obtain that
\begin{equation}\label{eq:wPe_product}
\begin{split}
&\Biggl\|\prod_{\jr \in B} |x^{(\jr)}|^{(d_1^{(\jr)}-\delta)/2} \exp(\pm i \sqrt{\opL}) \chi_1(\sqrt{\opL}/\lambda) 
 \\
&\qquad\times \prod_{\jr\in\tN_0} \check\chi_\jr(\sqrt{\opL_\jr}/2^{m_\jr}) 
\prod_{\jr\in\tN} \tilde\chi_1(2^{-k_\jr} |D_{u^{(\jr)}}|) \delta_0 \Biggr\|_2\\
&\lesssim_\delta 
\Biggl\|\prod_{\jr \in B} (\sqrt{\opL_\jr}/|D_{u^{(\jr)}}|)^{(d_1^{(\jr)}-\delta)/2} 
\exp(\pm i \sqrt{\opL}) \chi_1(\sqrt{\opL}/\lambda) \\
&\qquad\times \prod_{\jr\in\tN_0} \check\chi_\jr(\sqrt{\opL_\jr}/2^{m_\jr}) 
\prod_{\jr\in\tN} \tilde\chi_1(2^{-k_\jr} |D_{u^{(\jr)}}|) \delta_0 \Biggr\|_2 \\
&\lesssim_\delta \prod_{\jr \in B} 2^{(m_\jr-k_\jr)(d_1^{(\jr)}-\delta)/2} 
\Biggl\|\prod_{\jr\in\tN_0} \check\chi_\jr(\sqrt{\opL_\jr}/2^{m_\jr}) 
\prod_{\jr\in\tN} \tilde\chi_1(2^{-k_\jr} |D_{u^{(\jr)}}|) \delta_0 \Biggr\|_2 \\
&\lesssim \prod_{\jr \in B} 2^{(m_\jr-k_\jr)(d_1^{(\jr)}-\delta)/2} \prod_{\jr\in\tN_0} 2^{(m_\jr d_1^{(\jr)} + k_\jr d_2^{(\jr)})/2};
\end{split}
\end{equation}
notice that $k_0 = d_2^{(0)} = 0$ in the case $d^{(0)}>0$.

By combining \eqref{eq:Wljkm_leibniz}, \eqref{eq:wL1est_scaling} and \eqref{eq:wPe_product}, we thus obtain that
\begin{equation}\label{eq:prelim_Wljkm_est_A}
\begin{split}
& \| W(\lambda,j,k,m) \|_1 \\
&\lesssim_\delta
\prod_{\jr \in A} 2^{(m_\jr-k_\jr)(d_1^{(\jr)}-\delta)/2} 
\prod_{\jr\in\tN_0} 2^{(m_\jr d_1^{(\jr)} + k_\jr d_2^{(\jr)})/2} \\
&=
\prod_{\jr \in A} 2^{(m_\jr-k_\jr)(d_1^{(\jr)}-d_2^{(\jr)}-\delta)/2} \prod_{\jr \in A^c} 2^{-(m_\jr-k_\jr)d_2^{(\jr)}/2}
\prod_{\jr\in\tN_0} 2^{m_\jr d^{(\jr)}/2} ,
\end{split}
\end{equation}
where $A^c \defeq \tN \setminus A$, and we used that $k_0 = 0$ and $d^{(0)} = d_1^{(0)}$ in the case $d^{(0)} > 0$.

By taking the minimum of the right-hand side of \eqref{eq:prelim_Wljkm_est_A} over all possible choices of $A \subseteq \tN$, we finally deduce that, for any $\delta \in (0,1)$,
\begin{equation}\label{eq:prelim_Wljkm_est}
\| W(\lambda,j,k,m) \|_1
\lesssim_\delta 
\prod_{\jr\in\tN} \min\{ 2^{(m_\jr-k_\jr)(d_1^{(\jr)}-d_2^{(\jr)}-\delta)/2}, 2^{-(m_\jr-k_\jr)d_2^{(\jr)}/2}\} 
\prod_{\jr\in\tN_0} 2^{m_\jr d^{(\jr)}/2} .
\end{equation}
Notice that each of the $\min$ factors in the first product in the right-hand side of \eqref{eq:prelim_Wljkm_est} is bounded by $1$, as $d_1^{(\jr)} \geq d_2^{(\jr)} + 1$ for $\jr \in\tN$ by \eqref{eq:metivier_dim}.

\smallskip
In particular, under the condition
\begin{equation}\label{eq:rgj0}
d^{(0)} \geq 1 \qquad\text{and}\qquad 2^{j_0} \leq 2\lambda^\epsilon,
\end{equation}
since $m_0 = j_0$, from \eqref{eq:prelim_Wljkm_est} and \eqref{eq:spec_constr_jkm} we deduce that
\[
\| W(\lambda,j,k,m) \|_1
\lesssim_\delta
\prod_{\jr\in\tN_0} 2^{m_\jr d^{(\jr)}/2} \lesssim \lambda^{(d-d^{(0)})/2} \lambda^{d^{(0)} \epsilon/2},
\]
which implies the desired estimate \eqref{eq:est_Wlkjm} in the range \eqref{eq:rgj0}.

\smallskip
Moreover, under the condition
\begin{equation}\label{eq:mkrange}
2^{k_\jr/2} \geq \lambda^{-2\epsilon} 2^{m_\jr} \qquad\text{for some } \jr \in \tN,
\end{equation}
from \eqref{eq:prelim_Wljkm_est} and \eqref{eq:spec_constr_jkm} we obtain the estimate
\[\begin{split}
\| W(\lambda,j,k,m)\|_1
&\lesssim \min_{\jr\in\tN} 2^{(m_\jr-k_\jr)(d_1^{(\jr)}-d_2^{(\jr)}-\delta)/2} 2^{m_\jr d^{(\jr)}/2} \lambda^{(d-d^{(\jr)})/2} \\
&\lesssim_\delta \max_{\jr \in \tN}
(\lambda^{4\epsilon} 2^{-m_\jr})^{(d_1^{(\jr)}-d_2^{(\jr)}-\delta)/2} 2^{m_\jr d^{(\jr)}/2} \lambda^{(d-d^{(\jr)})/2} \\
&= \max_{\jr\in \tN} 
\lambda^{2\epsilon (d_1^{(\jr)}-d_2^{(\jr)}-\delta)} 2^{m_\jr (d_2^{(\jr)}+\delta/2)} \lambda^{(d-d^{(\jr)})/2}\\
&\lesssim_\delta 
\max_{\jr\in \tN}
\lambda^{2\epsilon (d_1^{(\jr)}-d_2^{(\jr)}-\delta)+\delta/2} \lambda^{(d-d_1^{(\jr)}+d_2^{(\jr)})/2} \\
&\leq \lambda^{2\epsilon (d_1-1)+\delta /2} \lambda^{(d-1)/2},
\end{split}\]
where we also used that $d_1^{(\jr)} -d_2^{(\jr)} \geq 1$ for $\jr\in\tN$, see \eqref{eq:metivier_dim}. If we take $\delta = \epsilon$, this gives the desired estimate \eqref{eq:est_Wlkjm} in the range \eqref{eq:mkrange}.
\smallskip

It remains to treat the range where neither \eqref{eq:rgj0} nor \eqref{eq:mkrange} holds, i.e., where both conditions
\begin{gather}
\label{eq:rgj0comp} d^{(0)} = 0 \qquad\text{or}\qquad 2^{j_0} > 2 \lambda^{\epsilon}, \\
\label{eq:mkrangecomp} 2^{k_\jr/2} < \lambda^{-2\epsilon} 2^{m_\jr} \qquad\forall \jr \in \tN
\end{gather}
hold at the same time. Here we observe that, by \eqref{eq:brutal_est_exp} and \eqref{eq:Wljkm},
\[\begin{split}
& \| W(\lambda,j,k,m)\|_1 \\
&\lesssim 
\lambda^{N_0} \prod_{\jr\in\tN} \| \chi_1(\sqrt{\opL_\jr}/2^{m_\jr}) \chi_0(2^{-j_\jr} |D_{x^{(\jr)}}|) \chi_1(2^{-k_\jr} |D_{u^{(\jr)}}|) \delta_0 \|_{L^1(G^{(\jr)})} \\
&\lesssim 
\lambda^{N_0} \min_{\jr\in\tN} \| \chi_1(\sqrt{\opL_\jr}/2^{m_\jr}) \chi_0(2^{-j_\jr} |D_{x^{(\jr)}}|) \chi_1(2^{-k_\jr} |D_{u^{(\jr)}}|) \delta_0 \|_{L^1(G^{(\jr)})}.
\end{split}\]
Now, by the assumptions \eqref{eq:assjkeps} and \eqref{eq:rgj0comp},
\[
1 \leq 2^{j_\jr-k_\jr/2} \leq 2\lambda^{\epsilon} \qquad\text{for some } \jr \in \tN.
\]
Thus, by Proposition \ref{prp:moments}\ref{en:moments2} and \eqref{eq:mkrangecomp}, for all $N \in \NN$,
\[\begin{split}
&\min_{\jr\in\tN} \| \chi_1(\sqrt{\opL_\jr}/2^{m_\jr}) \chi_0(2^{-j_\jr} |D_{x^{(\jr)}}|) \chi_1(2^{-k_\jr} |D_{u^{(\jr)}}|) \delta_0 \|_{L^1(G^{(\jr)})} \\
&\lesssim_N \min_{\jr\in\tN} (2^{j_\jr-m_\jr} + 2^{k_\jr-j_\jr-m_\jr} + 2^{k_\jr-2m_\jr})^{N}\\
&\lesssim_N \max_{\jr\in\tN} (\lambda^{\epsilon} 2^{k_\jr/2-m_\jr} + 2^{k_\jr/2-m_\jr} + 2^{k_\jr-2m_\jr})^{N}\\
&\lesssim_N \lambda^{-\epsilon N}.
\end{split}\]
This shows that, in the range \eqref{eq:rgj0comp}-\eqref{eq:mkrangecomp},
for all $N \in \NN$,
\[
\| W(\lambda,j,k,m)\|_1
\lesssim_{\epsilon,N} \lambda^{-N},
\]
so the desired estimate \eqref{eq:est_Wlkjm} also holds in this range.
\end{proof}

In light of Proposition \ref{prp:wpe_product_range}, we can restrict in \eqref{eq:maxj_redest} the sum in $j$ to the range where the condition \eqref{eq:further_jk} holds; as we have $\lesssim_{\vec\epsilon} (1+\log\lambda)^{1+n}$ summands after this restriction, we can consider each summand separately. In conclusion, recalling also the conditions \eqref{eq:ellkrg}, we are reduced to proving, for all $\vec\epsilon \in (0,1/2)^4$, estimates of the form
\begin{multline}\label{eq:est_sploc_singlejk}
\Biggl\|\chr_{\overline{B}(0,2)} \exp(\pm i \sqrt{\opL}) \chi_1(\sqrt{\opL}/\lambda) 
\prod_{\jr\in\tN_0} \chi_1(2^{-j_\jr} |D_{x^{(\jr)}}|) \prod_{\jr\in\tN} \chi_1(2^{-k_\jr} |D_{u^{(\jr)}}|) \delta_0 \Biggr\|_1 \\
\lesssim_{\vec\epsilon} 
\lambda^{(d-1)/2 + \smallo(\vec\epsilon)} 
\end{multline}
for all $\lambda \gg 1$ and $\bj \defeq (j,k) \in \tZ$ satisfying
the assumptions
\begin{equation}\label{eq:lastjkrange}
\begin{gathered}
\lambda^{1-\epsilon_1} \leq \max_{\jr\in\tN_0} 2^{j_\jr} \leq \lambda^{1+\epsilon_2}, \qquad
\lambda^{\epsilon_3} \leq \min_{\jr\in\tN} 2^{k_\jr}, \qquad 
\max_{\jr\in\tN} 2^{k_\jr} \leq \lambda^{2-2\epsilon_1-2\epsilon_4},\\
\lambda^{\epsilon_4} \leq \min_{\jr\in\tN_0} 2^{j_\jr - k_{\jr}/2} .
\end{gathered}
\end{equation}

\subsection{Dropping the spectral localisation}
For convenience we introduce, for $\lambda \geq 1$ and $\vec\epsilon \in (0,1/2)^4$, the notation $\tZ(\vec\epsilon,\lambda)$ to denote the set of all $\bj \in \tZ$ satisfying \eqref{eq:lastjkrange}. We point out that, for any $\lambda \geq 1$ and $\vec\epsilon \in (0,1/2)^4$, we have
\begin{equation}\label{eq:tZplus_def}
\tZ(\vec\epsilon,\lambda) \subseteq \tZ^+ \defeq \{ \bj \in \tZ \tc j_\jr \geq k_\jr/2 \geq 0 \ \ \forall \jr \in \tN_0 \}.
\end{equation}

Notice that, if we set, for all $\bj = (j,k) \in \tZ$,
\begin{equation}\label{eq:Hjk_def}
H_{\bj} \defeq \prod_{\jr\in\tN_0} \chi_1(2^{-j_\jr} |D_{x^{(\jr)}}|) \prod_{\jr\in\tN} \chi_1(2^{-k_\jr} |D_{u^{(\jr)}}|) \delta_0,
\end{equation}
then, by scaling considerations, for any $\vec\epsilon \in (0,1/2)^4$, $\lambda \geq 1$ and $\bj \in \tZ(\vec\epsilon,\lambda)$,
\[
\|H_{\bj}\|_2 + \|\opL H_{\bj} \|_2 \lesssim \lambda^{\kappa(\vec\epsilon)}
\]
for some $\kappa(\vec\epsilon) \geq 0$.
Thus, by Proposition \ref{prp:drop_spec_loc}, we can effectively drop the spectral localisation $\chi_1(\sqrt{\opL}/\lambda)$ in the above estimate \eqref{eq:est_sploc_singlejk}, and reduce to proving, 
for all $\vec\epsilon \in (0,1/2)^4$, $\lambda \geq 1$ and $\bj \in \tZ(\vec\epsilon,\lambda)$,
the estimate
\begin{equation}\label{eq:est_nosploc_singlejk}
\|\chr_{\overline{B}(0,4)} \cos(\sqrt{\opL}) H_{\bj} \|_1
+\lambda^{-1} \|\chr_{\overline{B}(0,4)} \sqrt{\opL} \sin(\sqrt{\opL}) H_{\bj} \|_1\\
 \lesssim_{\vec\epsilon} 
\lambda^{(d-1)/2 + \smallo(\vec\epsilon)}.
\end{equation}

We remark that, according to \eqref{eq:lastjkrange}, the frequencies $\bxi=(\xi,\mu)$ appearing in $H_{\bj}$ with $\bj \in \tZ(\vec\epsilon,\lambda)$ effectively lie in a region where 
\begin{equation}\label{eq:formerconds}
|\xi|\approx \lambda, \qquad |\mu| \lll |\xi|^2,
\end{equation}
and moreover
\begin{equation}\label{eq:latterconds}
 1 \lll |\xi_0| \text{ if } 0\in \tN_0, \qquad 1\lll |\mu^{(\jr)}|\lll |\xi_\jr|^2 \ \forall \jr \in \tN.
\end{equation}
As explained in Section \ref{ss:strategy}, the conditions \eqref{eq:formerconds} describe what we called the FIO region in \cite{MMwave} for the case of a single M\'etivier group, while the conditions \eqref{eq:latterconds} are additional conditions which further reduce the FIO region in the case of a genuine product group $G$.

\section{The approximate FIO parametrix}\label{s:FIOconstr}

\subsection{Introduction of the complex phase at time zero}\label{ss:intro_cph}

In order to prove the estimate \eqref{eq:est_nosploc_singlejk}, we would like to obtain a more explicit description of the action of the ``wave propagators'' $\cos(\sqrt{\opL})$ and $\sqrt{\opL} \sin(\sqrt{\opL})$ on the frequency cutoffs $H_{\bj}$ from \eqref{eq:Hjk_def}. We shall achieve this in Section \ref{ss:FIOparametrix} below, by means of an ``approximate FIO parametrix'' for the wave equation driven by $\opL$, expressed in terms of certain Fourier integral operators associated with the complex phase function $\phi = \phi(t,\bx,\bxi)$ given in \eqref{eq:phase} below.

The following proposition is aimed at ``preparing'' the initial data $H_{\bj}$ so that they are amenable to the FIO parametrix construction; namely, we shall write them, up to a negligible remainder, in the form given in \eqref{eq:complexphaseHM} below, where the phase function $\bx \cdot \bxi + \frac{i}{4} \langle |J_{\mu}|x,x\rangle$ in the integral in the right-hand side coincides with the phase function $\phi(t,\bx,\bxi)$ from \eqref{eq:phase} at time $t = 0$, while the new ``amplitudes'' $\eta_{\bj}^M$ preserve the frequency localisation information from \eqref{eq:Hjk_def}.

Let us set $\NN^{\vec d_1} \defeq \prod_{\jr \in \tN_0} \NN^{d_1^{(\jr)}}$ and $\NN^{\vec d_2} \defeq \prod_{\jr \in \tN} \NN^{d_2^{(\jr)}}$. We shall employ the usual multi-index notation for derivatives:
\[
\partial_\xi^{\vec\alpha} = \prod_{\jr \in \tN_0} \partial_{\xi^{(\jr)}}^{\alpha_\jr}, \qquad \partial_\mu^{\vec\beta} = \prod_{\jr \in \tN} \partial_{\mu^{(\jr)}}^{\beta_\jr}
\]
for any $\vec\alpha = (\alpha_\jr)_{\jr \in \tN_0} \in \NN^{\vec d_1}$ and $\vec\beta = (\beta_{\jr})_{\jr \in \tN} \in \NN^{\vec d_2}$.

\begin{prp}
For all $\bj \in \tZ^+$ and $M \in \NN$, we can write the function $H_{\bj}$ from \eqref{eq:Hjk_def} as 
\begin{equation}\label{eq:Hjr_prod_dec}
H_{\bj} = H_{\bj}^M + R_{\bj}^M
\end{equation}
where
\begin{equation}\label{eq:complexphaseHM}
H^{M}_{\bj}(\bx) \defeq (2\pi)^{-d} \int_{\RR^{d}} e^{i \bx\cdot \bxi - \frac{1}{4} \langle |J_{\mu}| \, x, x \rangle} \eta^{M}_{\bj}(\bxi) \,d\bxi
\end{equation}
for some $\eta^{M}_{\bj} \in C^\infty_c(\RR^{d^{(\jr)}})$ with $\supp\eta^{M}_{\bj} \subseteq W_{\bj}$, where
\begin{equation}\label{eq:Wjk}
W_{\bj} \defeq \{ \bxi \in \dot\RR^d \tc |2^{-j_\jr} \xi^{(\jr)}| \in [1/2,2] \ \forall\jr\in\tN_0, \ |2^{-k_\jr} \mu^{(\jr)}| \in [1/2,2] \ \forall\jr\in\tN\},
\end{equation}
and, for all multi-indices $\vec\alpha \in \NN^{\vec d_1}$ and $\vec\beta \in \NN^{\vec d_2}$,
\begin{equation}\label{eq:etaMjk_ders}
|\partial_\xi^{\vec\alpha} \partial_\mu^{\vec\beta} \eta^{M}_{\bj}(\bxi)| \lesssim_{\vec\alpha,\vec\beta,M} \prod_{\jr\in \tN_0} |\xi^{(\jr)}|^{-|\alpha_\jr|} \prod_{\jr\in\tN} |\mu^{(\jr)}|^{-|\beta_\jr|}.
\end{equation}
Moreover, for all $\vec\epsilon \in (0,1/2)^4$ and $\ell,N \in \NN$, there exists $M_0 = M_0(\vec\epsilon,\ell,N)$ such that, for all $M \geq M_0$, $\lambda \geq 1$, and $\bj \in \tZ(\vec\epsilon,\lambda)$,
\begin{equation}\label{eq:est_RMjk}
\sup_{\bx \in \RR^{d}} (1+|\bx|)^\ell \max_{|\alpha| \leq \ell} |\partial_{\bx}^\alpha R^{M}_{\bj}(\bx)| \lesssim_{M,\ell,N} \lambda^{-N}.
\end{equation}
The implicit constants in \eqref{eq:etaMjk_ders} and \eqref{eq:est_RMjk} are independent of $\bj$.
\end{prp}
\begin{proof}
Notice that, for all $\bj = (j,k) \in \tZ^+$, we can rewrite the definition of $H_{\bj}$ in \eqref{eq:Hjk_def} in the form
\begin{equation}\label{eq:Hbj_prod}
H_{\bj}(\bx) = \prod_{\jr \in \tN_0} H^{\jr}_{\bj_\jr}(\bx^{(\jr)}) ,
\end{equation}
where $\bj_\jr \defeq (j_\jr,k_\jr)$ and, for $\jr\in\tN$,
\[
H^{\jr}_{\bj_\jr}(\bx^{(\jr)}) \defeq (2\pi)^{-d^{(\jr)}} \int_{\RR^{d^{(\jr)}}} e^{i \bx^{(\jr)} \cdot \bxi^{(\jr)}} \chi_1(2^{-j_\jr} |\xi^{(\jr)}|) \, \chi_1(2^{-k_\jr} |\mu^{(\jr)}|) \,d\bxi^{(\jr)},
\]
while, if $d^{(0)}>0$,
\[
H^{0}_{\bj_0}(x^{(0)}) \defeq (2\pi)^{-d^{(0)}} \int_{\RR^{d^{(0)}}} e^{i x^{(0)} \cdot \xi^{(0)}} \chi_1(2^{-j_0} |\xi^{(0)}|) \,d\xi^{(0)}.
\]

Thanks to Assumption \ref{ass:prodmetivier}, we can write
\[
\langle |J_\mu| \, x,x \rangle = \sum_{\jr\in\tN} \langle |J^{(\jr)}_{\mu^{(\jr)}}| \, x^{(\jr)}, x^{(\jr)} \rangle
\]
and each $Q_\jr(\mu^{(\jr)},x^{(\jr)}) \defeq \frac{1}{4} \langle |J^{(\jr)}_{\mu^{(\jr)}}| \, x^{(\jr)}, x^{(\jr)} \rangle$ is a positive definite quadratic form in $x^{(\jr)}$ whenever $\mu^{(\jr)} \neq 0$.
We can now apply Corollary \ref{cor:realvscomplex}, with $\sigma=1$, to obtain that,
for all $M \in \NN$ and $\jr\in\tN$, we can decompose
\begin{equation}\label{eq:Hjr_dec}
H^{\jr}_{\bj_\jr} = H^{\jr,M}_{\bj_\jr} + R^{\jr,M}_{\bj_\jr},
\end{equation}
where
\[
H^{\jr,M}_{\bj_\jr}(\bx^{(\jr)}) \defeq (2\pi)^{-d^{(\jr)}} \int_{\RR^{d^{(\jr)}}} e^{i \bx^{(\jr)}\cdot \bxi^{(\jr)} - \frac{1}{4} \langle |J^{(\jr)}_{\mu^{(\jr)}}| \, x^{(\jr)}, x^{(\jr)} \rangle} \eta^{\jr,M}_{\bj_\jr}(\bxi^{(\jr)}) \,d\bxi^{(\jr)}
\]
for some $\eta^{\jr,M}_{\bj_\jr} \in C^\infty_c(\RR^{d^{(\jr)}})$ with
\[
\supp\eta^{\jr,M}_{\bj_\jr} \subseteq \{ \bxi^{(\jr)} \tc 1/2 \leq |2^{-j_\jr} \xi^{(\jr)}| \leq 2, \ 1/2 \leq |2^{-k_\jr} \mu^{(\jr)}| \leq 2 \}
\]
and, for all $\alpha \in \NN^{d_1^{(\jr)}}$ and $\beta \in \NN^{d_2^{(\jr)}}$,
\begin{equation}\label{eq:etaMjk_factor_ders}
|\partial_{\xi^{(\jr)}}^\alpha \partial_{\mu^{(\jr)}}^\beta \eta^{\jr,M}_{\bj_\jr}(\bxi^{(\jr)})| \lesssim_{\alpha,\beta,M} |\xi^{(\jr)}|^{-|\alpha|} |\mu^{(\jr)}|^{-|\beta|}.
\end{equation}
Moreover, for all $\vec\epsilon \in (0,1/2)^4$ and $\ell \in \NN$, there exists $K_0 = K_0(\ell)$ such that, for all $M \in \NN$, $\lambda \geq 1$, and $\bj \in \tZ(\vec\epsilon,\lambda)$,
\begin{equation}\label{eq:est_HMjk_factor}
\sup_{\bx^{(\jr)} \in \RR^{d^{(\jr)}}} (1+|\bx^{(\jr)}|)^\ell \max_{|\alpha| \leq \ell} |\partial_{\bx^{(\jr)}}^\alpha H^{\tau,M}_{\bj_\jr}(\bx^{(\jr)})| \lesssim_{M,\ell} \lambda^{K_0(\ell)},
\end{equation}
while, for all $\ell,N \in \NN$, there exists $M_0 = M_0(\vec\epsilon,\ell,N)$ such that, for all $M \geq M_0$, $\lambda \geq 1$, and $\bj \in \tZ(\vec\epsilon,\lambda)$,
\begin{equation}\label{eq:est_RMjk_factor}
\sup_{\bx^{(\jr)} \in \RR^{d^{(\jr)}}} (1+|\bx^{(\jr)}|)^\ell \max_{|\alpha| \leq \ell} |\partial_{\bx^{(\jr)}}^\alpha R^{\tau,M}_{\bj_\jr}(\bx^{(\jr)})| \lesssim_{M,\ell,N} \lambda^{-N}.
\end{equation}
Notice that, in order to obtain the decomposition \eqref{eq:Hjr_dec}
from the expression \eqref{eq:FQeta_exp_scaled} in Corollary \ref{cor:realvscomplex},
here we are simply putting together all the summands in \eqref{eq:FQeta_exp_scaled} for $h=0,\dots,M$, and using the fact that $2^{k_\jr-2j_\jr} \leq 1$ by \eqref{eq:tZplus_def}. Crucially, the implicit constants in the estimates \eqref{eq:etaMjk_factor_ders}, \eqref{eq:est_HMjk_factor} and \eqref{eq:est_RMjk_factor} are independent of $\bj_\jr$, due to the analogous property of the estimates from Corollary \ref{cor:realvscomplex}.

We can now take the ``tensor product'' of these decompositions, 
i.e., plug into \eqref{eq:Hbj_prod} the decompositions \eqref{eq:Hjr_dec} of the factors,
in order to obtain the decomposition \eqref{eq:Hjr_prod_dec} of $H_{\bj}$ with the stated properties.
We point out that the remainder term $R_{\bj}^M$ in \eqref{eq:Hjr_prod_dec} is a sum of tensor products, each of whose factors is (apart from the factor $H^0_{\bj_0}$ in the case $d^{(0)} > 0$) either $H^{\jr,M}_{\bj_\jr}$ or $R^{\jr,M}_{\bj_\jr}$, but at least one factor is of the latter type; thus, in order to obtain the estimate \eqref{eq:est_RMjk} for the remainder, we exploit both estimates \eqref{eq:est_HMjk_factor} and \eqref{eq:est_RMjk_factor}.
\end{proof}

As $\opL$ is a second-order operator with polynomial coefficients, the estimate \eqref{eq:est_RMjk} implies that,
for all $\vec\epsilon \in (0,1/2)^4$ and $N \in \NN$, there exists $M_0 = M_0(\vec\epsilon,N)$ such that, for all $M \geq M_0$, $\lambda \geq 1$ and $\bj \in \tZ(\vec\epsilon,\lambda)$,
\[
\|R^{M}_{\bj}\|_2 + \|\opL R^{M}_{\bj}\|_2 \lesssim_{M,N} \lambda^{-N};
\]
thus, by the Cauchy--Schwarz inequality and the $L^2$-boundedness of $\cos(\sqrt{\opL})$ and $\sin(\sqrt{\opL})/\sqrt{\opL}$, we also have
\[
\|\chr_{\overline{B}(0,4)} \cos(\sqrt{\opL}) R^{M}_{\bj}\|_1 + \|\chr_{\overline{B}(0,4)} \sqrt{\opL} \sin(\sqrt{\opL}) R^{M}_{\bj}\|_1 \lesssim_{M,N} \lambda^{-N}.
\]
In other words, the contribution of the ``remainder term'' $R^{M}_{\bj}$ can be made negligible by choosing $M$ sufficiently large.

As a consequence, in place of \eqref{eq:est_nosploc_singlejk}, we are reduced to proving that, for all $\vec\epsilon \in (0,1/2)^4$, for all $\lambda \geq 1$ and $\bj \in \tZ(\vec\epsilon,\lambda)$,
for all $M \in \NN$,
\begin{equation}\label{eq:est_HMjk}
\|\chr_{\overline{B}(0,4)} \cos(\sqrt{\opL}) H^M_{\bj} \|_1
+\lambda^{-1} \|\chr_{\overline{B}(0,4)} \sqrt{\opL} \sin(\sqrt{\opL}) H^M_{\bj} \|_1
 \lesssim_{\vec\epsilon,M} 
\lambda^{(d-1)/2 + \smallo(\vec\epsilon)}.
\end{equation}

\subsection{Construction of the FIO representation}\label{ss:FIOparametrix}

In order to prove \eqref{eq:est_HMjk}, we shall use the construction discussed in \cite[Section 9]{MMwave}, whence we recall some notation and terminology.

Recall first the definition of \emph{FIO kernel} associated with a symbol $q = q(t,\bxi)$:
\begin{equation}\label{eq:fio_Iq}
I[q](t,\bx) \defeq (2\pi)^{-d} \int_{\RR^d} e^{i\phi(t,\bx,\bxi)} \, q(t,\bxi) \, \Den_\phi(t,\bx,\bxi) \,d\bxi.
\end{equation}
Here $\phi$ is the phase function given by
\begin{equation}\label{eq:phase}
\begin{split}
\phi(t,\bx,\bxi) 
&\defeq (\bx-\bx^t(\bxi))\cdot \bxi^t(\bxi) + \frac{i}{4} \langle |J_\mu| (x-x^t(\bxi)), x-x^t(\bxi) \rangle \\
&= (x-x^t(\bxi))\cdot \xi^t(\bxi) + (u-u^t(\bxi)) \cdot \mu + \frac{i}{4} \langle |J_\mu| (x-x^t(\bxi)), x-x^t(\bxi) \rangle
\end{split}
\end{equation}
and defined in terms of the geodesic flow \eqref{eq:flow_def} associated with $\opL$; moreover, the density $\Den_\phi$ in \eqref{eq:fio_Iq} is given by	
\begin{equation}\label{eq:den}
\Den_\phi(t,\bx,\bxi) \defeq \sqrt{\det \partial_{\bxi} \nabla_{\bx} \phi(t,\bx,\bxi)}.
\end{equation}
From \cite[Proposition 2.5]{MMwave} we know that, if we set
\[
\Omega \defeq \{ \mu \in \lie{g}_2^* \tc \rk J_\mu \text{ is maximal} \},
\]
then $\Omega$ is a Zariski-open subset of $\RR^{d_2}$ and $\mu \mapsto |J_\mu|$ is smooth on $\Omega$.
Moreover, by \cite[Lemma 9.2]{MMwave}, with the notation of Proposition \ref{prp:flow_alt}, for any $\bxi \in \dot\RR^{d_1} \times \Omega$,
\begin{equation}\label{eq:den_1}
\Den_\phi(t,\bx,\bxi) = \Den_\phi(t,\bxi) = \exp(-i\theta \tr|J_{\bar\mu}|/2) \sqrt{1+i\theta \langle |J_{\bar\mu}| \bar\xi,\bar\xi \rangle} ;
\end{equation}
the square root above is defined in terms of the principal branch of the logarithm.

\begin{rem}\label{rem:FIO_timeinversion}
From \eqref{eq:flow_negtime} and the above formulas, one sees that
\[
\phi(-t,\bx,-\bxi) = - \overline{\phi(t,\bx,\bxi)}, \qquad \Den_\phi(-t,\bx,-\bxi) = \overline{\Den_\phi(t,\bx,\bxi)};
\]
therefore, from \eqref{eq:fio_Iq} we deduce that
\[
I[q](-t,\bx) = \overline{I[q^*](t,\bx)},
\]
where $q^*(t,\bxi) \defeq \overline{q(-t,-\bxi)}$.
\end{rem}

The above discussion is valid on an arbitrary $2$-step group. Here, under Assumption \ref{ass:prodmetivier}, we have
\[
\Omega = \ddot\RR^{\vec d_2},
\]
and moreover, for all $\bxi \in \ddot\RR^{\vec d_1} \times \ddot\RR^{\vec d_2}$, the formula for $\Den_\phi$ can be rewritten as
\begin{equation}\label{eq:den_prod}
\Den_\phi(t,\bxi) = \exp\left(-\frac{i}{4} \sum_{\jr\in\tN} \tr\left|J^{(\jr)}_{\vartheta_\jr}\right| \right) \sqrt{1+\frac{i}{2} \sum_{\jr\in\tN} \left\langle \left|J^{(\jr)}_{\vartheta_\jr}\right| \bar\xi_\jr,\bar\xi_\jr \right\rangle \frac{|\xi^{(\jr)}|^2}{|\xi|^2}} ,
\end{equation}
where we also used the notation of Corollary \ref{cor:flow_prod}. Similarly, the phase function from \eqref{eq:phase} under Assumption \ref{ass:prodmetivier} takes the form
\begin{equation}\label{eq:phi_sum}
\phi(t,\bx,\bxi) = \sum_{\jr\in\tN_0} \phi_\jr(t,\bx,\bxi),
\end{equation}
where (if $d^{(0)} > 0$)
\[
\phi_0(t,\bx,\bxi) = (x^{(0)}-(x^t(\bxi))^{(0)}) \cdot (\xi^t(\bxi))^{(0)}
\]
and, for all $\jr\in\tN$,
\[\begin{split}
\phi_\jr(t,\bx,\bxi) &= (x^{(\jr)}-(x^t(\bxi))^{(\jr)}) \cdot (\xi^t(\bxi))^{(\jr)} + (u^{(\jr)} - (u^t(\bxi))^{(\jr)}) \cdot \mu^{(\jr)} \\
&\quad+ \frac{i}{4} \left\langle \left|J^{(\jr)}_{\mu^{(\jr)}}\right| (x^{(\jr)}-(x^t(\bxi))^{(\jr)}), x^{(\jr)}-(x^t(\bxi))^{(\jr)} \right\rangle.
\end{split}\]

The following result, which is contained in \cite[Propositions 9.11 and 9.13]{MMwave}, gives explicit expressions for the operators involved in the construction of the approximate FIO parametrix. Here we shall use the notation
\[
\xisupp q \defeq \bigcup_{t \in \RR} \supp q(t,\cdot)
\]
for a function $q = q(t,\bxi)$.

\begin{prp}\label{prp:dal2}
For any smooth symbol $q = q(t,\bxi)$ with $\xisupp q \Subset \dot\RR^{d_1} \times \Omega$,
\begin{align*}
(\partial_t^2 + \opL) I[q] &= I[-2i|\xi|\partial_t q + \Lambda q] , \\
\partial_t I[q] &= I[-i|\xi| q + \mho q],
\end{align*}
where
\begin{align}
\label{eq:opLambda_2step}
\Lambda q 
&= \sum_{j=0}^2 \Lambda_{j0} \partial_t^j q + \sum_{j=0}^1 (\partial_{\xi} \partial_t^j q) \Lambda_{j1} + \tr(\Lambda_{02} \partial_\xi \nabla_\xi q),\\
\label{eq:opMho_2step}
\mho q 
&= \sum_{j=0}^1 2^{j-1} \Lambda_{(j+1)0} \partial_t^j q + 2^{-1} (\partial_{\xi} q) \Lambda_{11},
\end{align}
and, with the notation of Proposition \ref{prp:flow_alt},
{\allowdisplaybreaks\begin{align*}\label{eq:opLambda_coeff_2step}
\Lambda_{00} &=
-\frac{|\mu|^2}{16|\xi|^2} \frac{1}{(1+ i\theta \langle |J_{\bar\mu}| \bar\xi,\bar\xi \rangle)^2} 
\Biggl[ 
 \tr^2|J_{\bar\mu}| - 6 \langle|J_{\bar\mu}|\bar\xi,\bar\xi\rangle \tr|J_{\bar\mu}| \\
&\quad -12\langle|J_{\bar\mu}|^2 \bar\xi,\bar\xi\rangle + 21\langle|J_{\bar\mu}|\bar\xi,\bar\xi\rangle^2
- 4i\theta \tr|J_{\bar\mu}| \frac{2\langle|J_{\bar\mu}|^2\bar\xi,\bar\xi\rangle-3\langle|J_{\bar\mu}|\bar\xi,\bar\xi\rangle^2}{1+i\theta\langle|J_{\bar\mu}|\bar\xi,\bar\xi\rangle}\\
&\quad- 2i\theta \frac{4\langle|J_{\bar\mu}|^3\bar\xi,\bar\xi\rangle-30\langle|J_{\bar\mu}|^2\bar\xi,\bar\xi\rangle \langle|J_{\bar\mu}|\bar\xi,\bar\xi\rangle+33\langle|J_{\bar\mu}|\bar\xi,\bar\xi\rangle^3}{1+i\theta\langle|J_{\bar\mu}|\bar\xi,\bar\xi\rangle}\\
&\quad+ 5(i\theta)^2 \frac{(2\langle|J_{\bar\mu}|^2\bar\xi,\bar\xi\rangle-3\langle|J_{\bar\mu}|\bar\xi,\bar\xi\rangle^2)^2}{(1+i\theta\langle|J_{\bar\mu}|\bar\xi,\bar\xi\rangle)^2} 
+ 2 \frac{2\langle|J_{\bar\mu}|^2\bar\xi,\bar\xi\rangle-3\langle|J_{\bar\mu}|\bar\xi,\bar\xi\rangle^2}{1+i\theta\langle|J_{\bar\mu}|\bar\xi,\bar\xi\rangle}
\Biggr],\\
\Lambda_{01} &= 
 -\frac{|\mu|^2}{4|\xi|^2} \frac{1}{(1+i\theta\langle|J_{\bar\mu}| \bar\xi,\bar\xi\rangle)^2}\\
&\quad\times \Biggl[ \left[ \tr|J_{\bar\mu}| -3 \langle |J_{\bar\mu}| \bar\xi, \bar\xi \rangle +2i\theta \frac{3\langle |J_{\bar\mu}| \bar\xi, \bar\xi \rangle^2 - 2\langle |J_{\bar\mu}|^2 \bar\xi,\bar\xi\rangle}{1+i\theta \langle |J_{\bar\mu}| \bar\xi, \bar\xi \rangle} \right] I + 2|J_{\bar\mu}| \Biggr]\\ 
&\quad\times \left(|J_{\bar\mu}|+iJ_{\bar\mu}\right) \xi ,\\
\Lambda_{02} &= - \frac{|\mu|^2}{4|\xi|^2} \frac{1}{(1+i\theta\langle|J_{\bar\mu}| \bar\xi,\bar\xi\rangle)^2} [\left(|J_{\bar\mu}|+iJ_{\bar\mu}\right) \xi] [\left(|J_{\bar\mu}| +iJ_{\bar\mu}\right) \xi]^T,\\
\Lambda_{10} &= \frac{i|\mu|}{2|\xi|} \frac{1}{1+i\theta \langle |J_{\bar\mu}| \bar\xi, \bar\xi \rangle} \left[ \tr|J_{\bar\mu}| - \langle |J_{\bar\mu}| \bar\xi, \bar\xi \rangle +i\theta \frac{ 3\langle |J_{\bar\mu}| \bar\xi, \bar\xi \rangle^2 - 2\langle |J_{\bar\mu}|^2 \bar\xi,\bar\xi\rangle }{1+i\theta \langle |J_{\bar\mu}| \bar\xi, \bar\xi \rangle} \right],\\
\Lambda_{11} &= i\frac{|\mu|}{|\xi|} \frac{1}{1+ i\theta \langle |J_{\bar\mu}| \bar\xi,\bar\xi\rangle} (|J_{\bar\mu}| + i J_{\bar\mu}) \xi,\\
\Lambda_{20} &= 1.
\stepcounter{equation}\tag{\theequation}
\end{align*}}
\end{prp}

For a symbol $q = q(t,\bxi)$, we introduce the notation
\[
I_0[q](\bx) \defeq I[q](0,\bx)
\]
for the FIO kernel with symbol $q$ at time $t=0$.
Notice that, according to \eqref{eq:complexphaseHM}, the functions $H_{\bj}^M$ appearing in \eqref{eq:est_HMjk} have the form $I_0[\eta_{\bj}^M]$ for certain $t$-independent symbols $\eta_{\bj}^M$ with $\supp \eta_{\bj}^M \subseteq W_{\bj}$.

We also define 
\begin{align}
\label{eq:opLambda_int}
\Lambda_I q(t,\bxi) &\defeq \frac{1}{2i|\xi|} \int_0^t \Lambda q(\tau,\bxi) \,d\tau,\\
\label{eq:opMho_int}
\mhoI q(t,\bxi) &\defeq |\xi| q(t,\bxi) +i \mho q(t,\bxi),
\end{align}
where $\Lambda$ and $\mho$ are as in \eqref{eq:opLambda_2step}-\eqref{eq:opMho_2step}. The following result, contained in \cite[Proposition 9.12]{MMwave}, describes the parametrix construction.

\begin{prp}\label{prp:FIO_repn_wave}
Assume that the symbol $q = q(\bxi)$ is smooth, $t$-independent and compactly supported in $\dot\RR^{d_1} \times \Omega$.
Then, for all $N \in \NN$,
\begin{multline}\label{eq:FIO_repn_wave}
\cos(t\sqrt{\opL}) I_0[q](\bx) = \frac{1}{2} \sum_{\ell=0}^N ( I[\Lambda_I^\ell q](t,\bx) + I[\Lambda_I^\ell q](-t,\bx)) \\
- \frac{1}{2} \int_0^t \int_0^{t-\tau} \cos(s \sqrt{\opL}) \left(I[\Lambda \Lambda_I^N q](\tau,\bx) + I[\Lambda \Lambda_I^N q](-\tau,\bx)\right) \,ds\,d\tau,
\end{multline}
where $\Lambda_I^\ell$ denotes the $\ell$th compositional power of $\Lambda_I$.
In addition,
\begin{multline}\label{eq:FIO_repn_wave_der}
\sqrt{\opL} \sin(t\sqrt{\opL}) I_0[q](\bx) = -\frac{1}{2i} \sum_{\ell=0}^N ( I[ \mhoI \Lambda_I^\ell q](t,\bx) - I[\mhoI \Lambda_I^\ell q](-t,\bx)) \\
+ \frac{1}{2} \int_0^t \cos((t-\tau) \sqrt{\opL}) \left( I[\Lambda \Lambda_I^N q](\tau,\bx) + I[\Lambda \Lambda_I^N q](-\tau,\bx) \right) \,d\tau.
\end{multline}
\end{prp}

\subsection{Making the iterative construction effective by introducing adapted symbol classes}

Both Propositions \ref{prp:dal2} and \ref{prp:FIO_repn_wave} are valid on arbitrary $2$-step groups $G$. However, in order for the approximate parametrix construction from Proposition \ref{prp:FIO_repn_wave} to be effective, we must ensure that the symbols $\Lambda_I^\ell q$ and $\mhoI \Lambda_I^\ell q$ appearing in the developments \eqref{eq:FIO_repn_wave}-\eqref{eq:FIO_repn_wave_der} satisfy uniform estimates, and that moreover the ``remainder terms'', corresponding to the integrals in \eqref{eq:FIO_repn_wave}-\eqref{eq:FIO_repn_wave_der}, give negligible contributions, provided $N$ is taken sufficiently large. The rest of this section aims at showing how to achieve this under Assumption \ref{ass:prodmetivier}.

\begin{df}
A function $q = q(\bxi)$ on $\ddot\RR^{\vec d_1} \times \ddot\RR^{\vec d_2}$ shall be called \emph{multihomogeneous} if it is separately homogeneous in each variable $\xi^{(\jr)}$ and $\mu^{(\jr)}$; specifically, we shall say that $q$ is multihomogeneous of degree $(\vec a,\vec b) \in \RR^{\tN_0} \times \RR^{\tN}$ if $q$ is $a_\jr$-homogeneous in $\xi^{(\jr)}$ for all $\jr \in \tN_0$ and $b_\jr$-homogeneous in $\mu^{(\jr)}$ for all $\jr \in \tN$.
\end{df}

\begin{df}
A nowhere vanishing function $q = q(\bxi)$ in $C^\infty(\ddot\RR^{\vec d_1} \times \ddot\RR^{\vec d_2})$ is called \emph{self-dominating}, and we write $q \in \SD$, if the function $q$ satisfies, for all multi-indices $\vec\alpha \in \NN^{\vec d_1}$ and $\vec\beta \in \NN^{\vec d_2}$,
\[
|\partial_{\xi}^{\vec\alpha} \partial_{\mu}^{\vec\beta} q(\bxi)| 
\lesssim_{q,\vec\alpha,\vec\beta} \prod_{\jr\in \tN_0} |\xi^{(\jr)}|^{-|\alpha_\jr|} \prod_{\jr\in \tN} |\mu^{(\jr)}|^{-|\beta_\jr|} |q(\bxi)|.
\]
\end{df}

The following lemma collects some elementary properties of self-dominating functions (compare \cite[Lemmas 10 and 13]{MMnew}).

\begin{lem}\label{lem:SD}
The following hold.
\begin{enumerate}[label=(\roman*)]
\item Nonzero constants are in $\SD$.
\item If $q \in C^\infty(\ddot\RR^{\vec d_1} \times \ddot\RR^{\vec d_2})$ is nowhere vanishing and multihomogeneous, then $q \in \SD$. In particular, the functions $\bxi \mapsto |\xi^{(\jr)}|$ for $\jr \in\tN_0$ and $\bxi \mapsto |\mu^{(\jr)}|$ for $\jr \in \tN$ are in $\SD$.
\item If $q_1,q_2 \in \SD$, then $q_1 q_2, q_1/q_2, \overline{q_1} \in \SD$.
\item If $q_1,q_2 \in \SD$ are positive, then $q_1+q_2 \in \SD$ and $q_1^z \in \SD$ for all $z \in \CC$.
\end{enumerate}
\end{lem}

We record here a few useful consequences of the above properties under Assumption \ref{ass:prodmetivier}.

\begin{cor}\label{cor:SDcor}
The following hold.
\begin{enumerate}[label=(\roman*)]
\item\label{en:SDcor_modximu} The functions $\bxi \mapsto |\xi|$ and $\bxi \mapsto |\mu|$ are self-dominating.
\item\label{en:SDcor_modJmuxixi} For any $\ell \in \NN$, the function $\bxi \mapsto \langle |J_{\mu}|^\ell \, \xi,\xi \rangle$ is self-dominating.
\item\label{en:SDcor_sigmaell} For any $\ell \in \NN$, the function $\sigma_\ell$ given by
\begin{equation}\label{eq:sigmaell_def}
\sigma_\ell(\bxi) \defeq \frac{|\mu|}{2|\xi|} \langle |J_{\bar\mu}|^\ell \bar\xi,\bar\xi\rangle 
\end{equation}
is self-dominating, and moreover
\begin{equation}\label{eq:sigmaell_dom}
\sigma_{\ell'}(\bxi) \lesssim_{\ell,\ell'} \sigma_\ell(\bxi) \lesssim_\ell \sigma_0(\bxi) = \frac{|\mu|}{2|\xi|} \text{ whenever } \ell' \geq \ell \geq 0.
\end{equation}
\item\label{en:SDcor_trJmu} The functions $\bxi \mapsto \tr|J_\mu|$ and $\bxi \mapsto \tr|J_{\bar\mu}|$ are self-dominating.
\end{enumerate}
\end{cor}
\begin{proof}
As $|\xi| = \sqrt{\sum_{\jr\in\tN_0} |\xi^{(\jr)}|^2}$ and $|\mu| = \sqrt{\sum_{\jr\in\tN} |\mu^{(\jr)}|^2}$, part \ref{en:SDcor_modximu} follows immediately from Lemma \ref{lem:SD}.

As for part \ref{en:SDcor_modJmuxixi}, we observe that, by Assumption \ref{ass:prodmetivier}, for any $\ell \in \NN$, we can write
\[
\langle |J_{\mu}|^\ell \, \xi,\xi \rangle = \sum_{\jr\in\tN} \langle |J^{(\jr)}_{\mu^{(\jr)}}|^\ell \,\xi^{(\jr)},\xi^{(\jr)} \rangle
\]
and each summand is smooth, positive and multihomogeneous; indeed, one has
\[
\langle |J^{(\jr)}_{\mu^{(\jr)}}|^\ell \,\xi^{(\jr)},\xi^{(\jr)} \rangle \simeq_\ell |\mu^{(\jr)}|^\ell |\xi^{(\jr)}|^2
\qquad\forall \jr\in\tN
\]
by the M\'etivier condition. So again we can apply Lemma \ref{lem:SD}.

We now prove part \ref{en:SDcor_sigmaell}. As
\[
\sigma_\ell(\bxi) = \frac{|\mu|}{2|\xi|} \langle |J_{\bar\mu}|^\ell \bar\xi,\bar\xi\rangle = \frac{|\mu|^{1-\ell}}{2|\xi|^3} \langle |J_{\mu}|^\ell \xi,\xi\rangle,
\]
from parts \ref{en:SDcor_modximu} and \ref{en:SDcor_modJmuxixi} we deduce, via Lemma \ref{lem:SD}, that $\sigma_\ell$ is self-dominating, while \eqref{eq:sigmaell_dom} immediately follows via functional calculus from the uniform bound $\|J_{\bar\mu}\| \lesssim 1$.

Finally, much as in part \ref{en:SDcor_modJmuxixi}, one sees that
\[
\tr|J_\mu| = \sum_{\jr=1}^n \tr |J^{(\jr)}_{\mu^{(\jr)}}|
\]
is self-dominating, so the same is true for
\[
\tr|J_{\bar\mu}| = |\mu|^{-1} \tr|J_\mu|;
\]
this proves part \ref{en:SDcor_trJmu}.
\end{proof}

We now introduce classes of symbols that are adapted to the structure of the coefficients $\Lambda_{j,k}$ from \eqref{eq:opLambda_coeff_2step} and the density $\Den_\phi$ from \eqref{eq:den_1} under Assumption \ref{ass:prodmetivier}. One of the key features that we want to model is their time dependency through the expression $1+ i\theta \langle |J_{\bar\mu}| \bar\xi,\bar\xi\rangle = 1+it\sigma_1(\bxi)$.

\begin{df}\label{df:SmF}
Let $F = F(\bxi)$ be a continuous function on $\ddot\RR^{\vec d_1} \times \ddot\RR^{\vec d_2}$ and let $\omega \in \RR$. Recall from \eqref{eq:sigmaell_def} the definition of the function $\sigma_1$. We say that a function $q = q(t,\bxi)$ in $C^\infty(\RR \times \ddot\RR^{\vec d_1} \times \ddot\RR^{\vec d_2})$ is in the symbol class $\Symb^\omega(F)$ if $q$ satisfies the estimates
\begin{multline}\label{eq:SmF_def}
|\partial_{\xi}^{\vec\alpha} \partial_{\mu}^{\vec\beta} \partial_t^\ell q(t,\bxi)| \\
\lesssim_{q,\vec\alpha,\vec\beta,\ell} \sigma_1(\bxi)^\ell (1+|t| \,\sigma_1(\bxi))^{\omega-\ell} |F(\bxi)| \prod_{\jr\in\tN_0} |\xi^{(\jr)}|^{-|\alpha_\jr|} \prod_{\jr\in\tN} |\mu^{(\jr)}|^{-|\beta_\jr|}.
\end{multline}
for all $\ell \in \NN$, $\vec\alpha = (\alpha_\jr)_{\jr \in \tN_0} \in \NN^{\vec d_1}$ and $\vec\beta = (\beta_\jr)_{\jr\in\tN} \in \NN^{\vec d_2}$.
\end{df}

We will sometimes apply the above definition to time-independent symbols too, hence we shall adopt the following convention.

\begin{cnv}\label{cnv:timeindepdentsymbols}
With a slight abuse of notation, here we shall identify functions $q = q(\bxi)$ on $\ddot\RR^{\vec d_1} \times \ddot\RR^{\vec d_2}$ with functions $q = q(t,\bxi)$ on $\RR \times \ddot\RR^{\vec d_1} \times \ddot\RR^{\vec d_2}$ that are constant in the time variable $t$.
\end{cnv}

The following lemma collects a few elementary properties of the above-defined symbol classes $\Symb^\omega(F)$. 

\begin{lem}\label{lem:SmF}
The following hold.
\begin{enumerate}[label=(\roman*)]
\item\label{en:SmF_vs} $\Symb^\omega(F)$ is a $\CC$-vector space, and it is actually a Fr\'echet space with the natural seminorms corresponding to the conditions \eqref{eq:SmF_def}.
\item\label{en:SmF_incl} If $\omega_1 \leq \omega_2$ and $|F_1| \lesssim |F_2|$ pointwise, then $\Symb^{\omega_1}(F_1) \subseteq \Symb^{\omega_2}(F_2)$, with continuous inclusion.
\item\label{en:SmF_prod} If $q_1 \in \Symb^{\omega_1}(F_1)$ and $q_2 \in \Symb^{\omega_2}(F_2)$, then $q_1 q_2 \in \Symb^{\omega_1+\omega_2}(F_1 F_2)$, and the bilinear map $(q_1,q_2) \mapsto q_1 q_2$ from $\Symb^{\omega_1}(F_1) \times \Symb^{\omega_2}(F_2)$ to $ \Symb^{\omega_1+\omega_2}(F_1 F_2)$ is continuous.
\item\label{en:SmF_SD} If $q \in \SD$, then $q \in \Symb^0(q)$.
\item\label{en:SmF_homog} If $q = q(\bxi)$ in $C^\infty(\ddot\RR^{\vec d_1} \times \ddot\RR^{\vec d_2})$ is multihomogeneous of degree $(\vec a,\vec b) \in \RR^{\tN_0} \times \RR^{\tN}$, then $q \in \Symb^0(\prod_{\jr\in \tN_0} |\xi^{(\jr)}|^{a_\jr} \prod_{\jr\in\tN} |\mu^{(\jr)}|^{b_\jr})$.
\item\label{en:SmF_freqder} If $q \in \Symb^\omega(F)$, then, for all multi-indices $\vec\alpha \in \NN^{\vec d_1}$ and $\vec\beta \in \NN^{\vec d_2}$, we have $\partial_{\xi}^{\vec\alpha} \partial_{\mu}^{\vec\beta} q \in \Symb^\omega(\prod_{\jr\in\tN_0} |\xi^{(\jr)}|^{-|\alpha_\jr|} \prod_{\jr\in\tN} |\mu^{(\jr)}|^{-|\beta_\jr|} F)$; moreover, the map $q \mapsto \partial_{\xi}^{\vec\alpha} \partial_{\mu}^{\vec\beta} q$ from $\Symb^\omega(F)$ to 
$\Symb^\omega (\prod_{\jr\in\tN_0} |\xi^{(\jr)}|^{-|\alpha_\jr|} \prod_{\jr\in\tN} |\mu^{(\jr)}|^{-|\beta_\jr|} F)$ is continuous.
\item\label{en:SmF_timeder} If $q \in \Symb^\omega (F)$, then $\partial_t q \in \Symb^{\omega-1}(\sigma_1 F)$, and the map $q \mapsto \partial_t q$ from $\Symb^\omega (F)$ to $\Symb^{\omega-1}(\sigma_1 F)$ is continuous.
\item\label{en:SmF_sigma1} For any $\omega \in \RR$, the function $(t,\bxi) \mapsto (1+it\sigma_1(\bxi))^\omega$ is in $\Symb^\omega (1)$. Here, $(1+it\sigma_1(\bxi))^\omega$ is defined by means of the principal branch of the logarithm.
\item\label{en:SmF_sigmaell} For any $\ell \in \Npos$, the function $(t,\bxi) \mapsto t \sigma_\ell(\bxi)$ is in $\Symb^1(1)$.
\item\label{en:SmF_timeint} If $q \in \Symb^{-1-\epsilon}(F)$ for some $\epsilon>0$, and if we set $Iq(t,\bxi) \defeq \int_0^t q(\tau,\bxi) \,d\tau$, then $Iq \in \Symb^0(F/\sigma_1)$; moreover, the map $q \mapsto I q$ from $\Symb^{-1-\epsilon}(F)$ to $\Symb^0(F/\sigma_1)$ is continuous.
\end{enumerate}
\end{lem}
\begin{proof}
Properties \ref{en:SmF_vs}-\ref{en:SmF_timeder} follow immediately from the definitions, so we only discuss the remaining parts.

\ref{en:SmF_sigma1}. Notice first that
\[
\partial_t^\ell (1+it\sigma_1(\bxi))^\omega = C_{\omega,\ell} \, \sigma_1(\bxi)^\ell (1+it\sigma_1(\bxi))^{\omega-\ell}.
\]
Moreover, as $\sigma_1 \in \SD$ by Corollary \ref{cor:SDcor}, we have
\[
|\partial_{\xi}^{\vec\alpha} \partial_{\mu}^{\vec\beta} \sigma_1(\bxi)| \lesssim_{\vec\alpha,\vec\beta} \prod_{\jr\in\tN_0} |\xi^{(\jr)}|^{-|\alpha_\jr|} \prod_{\jr\in\tN} |\mu^{(\jr)}|^{-|\beta_\jr|} \sigma_1(\bxi)
\]
and also
\[
|\partial_{\xi}^{\vec\alpha} \partial_{\mu}^{\vec\beta} (1+it\sigma_1(\bxi))| \lesssim_{\vec\alpha,\vec\beta} \prod_{\jr\in\tN_0} |\xi^{(\jr)}|^{-|\alpha_\jr|} \prod_{\jr\in\tN} |\mu^{(\jr)}|^{-|\beta_\jr|} (1+|t|\sigma_1(\bxi)).
\]
By the chain rule and the Leibniz rule we finally conclude that
\begin{multline*}
|\partial_{\xi}^{\vec\alpha} \partial_{\mu}^{\vec\beta} \partial_t^\ell (1+it\sigma_1(\bxi))^\omega| \\
\lesssim_{\vec\alpha,\vec\beta,\omega,\ell} \prod_{\jr\in\tN_0} |\xi^{(\jr)}|^{-|\alpha_\jr|} \prod_{\jr\in\tN} |\mu^{(\jr)}|^{-|\beta_\jr|}\sigma_1(\bxi)^\ell (1+|t|\sigma_1(\bxi))^{\omega-\ell},
\end{multline*}
as required.

\ref{en:SmF_sigmaell}. Here we only need to consider zeroth- or first-order $t$-derivatives. On the other hand, as $\sigma_\ell \in \SD$,
\begin{align*}
\prod_{\jr\in\tN_0} |\xi^{(\jr)}|^{|\alpha_\jr|} \prod_{\jr\in\tN} |\mu^{(\jr)}|^{|\beta_\jr|} \
|\partial_{\xi}^{\vec\alpha} \partial_{\mu}^{\vec\beta} (t\sigma_\ell(\bxi))| 
&\lesssim_{\vec\alpha,\vec\beta} |t|\sigma_\ell(\bxi) 
\lesssim_\ell (1+|t|\sigma_1(\bxi)), \\
\prod_{\jr\in\tN_0} |\xi^{(\jr)}|^{|\alpha_\jr|} \prod_{\jr\in\tN} |\mu^{(\jr)}|^{|\beta_\jr|} \
|\partial_{\xi}^{\vec\alpha} \partial_{\mu}^{\vec\beta} \partial_t (t\sigma_\ell(\bxi))| 
&\lesssim_{\vec\alpha,\vec\beta} \sigma_\ell(\bxi)
\lesssim_\ell \sigma_1(\bxi)|,
\end{align*}
where we used \eqref{eq:sigmaell_dom}.

\ref{en:SmF_timeint}. If $\ell \in \Npos$, then, by the fundamental theorem of calculus,
\[\begin{split}
&|\partial_{\xi}^{\vec\alpha} \partial_{\mu}^{\vec\beta} \partial_t^\ell Iq(t,\bxi)| \\
&= |\partial_{\xi}^{\vec\alpha} \partial_{\mu}^{\vec\beta} \partial_t^{\ell-1} q(t,\bxi)| \\
&\lesssim_{q,\vec\alpha,\vec\beta,\ell} \sigma_1(\bxi)^{\ell-1} (1+|t| \,\sigma_1(\bxi))^{-\ell-\epsilon} |F(\bxi)| \prod_{\jr\in\tN_0} |\xi^{(\jr)}|^{-|\alpha_\jr|} \prod_{\jr\in\tN} |\mu^{(\jr)}|^{-|\beta_\jr|}\\
&\leq \sigma_1(\bxi)^{\ell} (1+|t| \,\sigma_1(\bxi))^{-\ell} \frac{|F(\bxi)|}{\sigma_1(\bxi)} \prod_{\jr\in\tN_0} |\xi^{(\jr)}|^{-|\alpha_\jr|} \prod_{\jr\in\tN} |\mu^{(\jr)}|^{-|\beta_\jr|}.
\end{split}\]
For $\ell = 0$, instead, by differentiation under the integral sign,
\[\begin{split}
&|\partial_{\xi}^{\vec\alpha} \partial_{\mu}^{\vec\beta} Iq(t,\bxi)| \\
&= \left|\int_0^t \partial_{\xi}^{\vec\alpha} \partial_{\mu}^{\vec\beta} q(\tau,\bxi) \,d\tau \right| \\
&\lesssim_{q,\vec\alpha,\vec\beta} 
|F(\bxi)| \prod_{\jr\in\tN_0} |\xi^{(\jr)}|^{-|\alpha_\jr|} \prod_{\jr\in\tN} |\mu^{(\jr)}|^{-|\beta_\jr|} \int_0^{|t|} (1+\tau \,\sigma_1(\bxi))^{-1-\epsilon} \,d\tau\\
&\lesssim_\epsilon \frac{|F(\bxi)|}{\sigma_1(\bxi)} \prod_{\jr\in\tN_0} |\xi^{(\jr)}|^{-|\alpha_\jr|} \prod_{\jr\in\tN} |\mu^{(\jr)}|^{-|\beta_\jr|}.
\end{split}\]
The above estimates also prove the boundedness of the linear operator $q \mapsto Iq$.
\end{proof}

Recall the notation $\tZ^+$ from \eqref{eq:tZplus_def} and the notation $W_{\bj}$ from \eqref{eq:Wjk}. We now define certain families of symbols in the classes $\Symb^\omega(F)$ from Definition \ref{df:SmF}, with appropriate boundedness and support properties.

\begin{df}\label{df:properclassSmF}
Let $\omega \in \RR$ and let $F = F(\bxi)$ be a continuous function on $\ddot\RR^{\vec d_1} \times \ddot\RR^{\vec d_2}$. Let us call a \emph{proper class of symbols in $\Symb^\omega(F)$} an indexed collection $\cQ = (\cQ_{\bj})_{\bj \in \tZ^+}$ of families $\cQ_{\bj} \subseteq \Symb^\omega(F)$ of symbols such that:
\begin{itemize}
\item $\bigcup_{\bj \in \tZ} \cQ_{\bj}$ is a bounded subset of the Fr\'echet space $\Symb^\omega(F)$;
\item $\xisupp q \subseteq W_{\bj}$ for all $\bj \in \tZ^+$ and $q \in \cQ_{\bj}$.
\end{itemize}
\end{df}

\begin{rem}\label{rem:bdd_symbols_timezero}
Let $\eta^{M}_{\bj}$ be the functions constructed in Section \ref{ss:intro_cph}, so that
\[
H^M_{\bj} = I_0[\eta^{M}_{\bj}]
\]
by \eqref{eq:complexphaseHM} and \eqref{eq:fio_Iq}.
By comparison of \eqref{eq:SmF_def} and \eqref{eq:etaMjk_ders}, we see that the collection $(\{\eta^{M}_{\bj}\})_{\bj \in \tZ^+}$ is a proper class of symbols in $\Symb^0(1)$, for any fixed $M \in \NN$.
Thus, in light of the parametrix construction in Proposition \ref{prp:FIO_repn_wave}, it becomes relevant to look at how the operators $\Lambda,\mho,\mhoI,\Lambda_I$ act on the symbol classes $\Symb^\omega(F)$ and whether these operators preserve supports.
\end{rem}

\begin{prp}\label{prp:Lambda_SmF}
The following hold.
\begin{enumerate}[label=(\roman*)]
\item\label{en:Lambda_SmF_supp}
$\supp(\Lambda q) \cup \supp(\mho q) \cup \supp(\mhoI q) \subseteq \supp q$, while $\xisupp(\Lambda_I q) \subseteq \xisupp q$.
\item\label{en:Lambda_SmF_Lambda}
Let $\omega \in \RR$. If $q \in \Symb^\omega(F)$, then $\Lambda q \in \Symb^{\omega-2}(\sigma_0^2 F)$ and $\mho q \in \Symb^{\omega-1}(\sigma_0 F)$, while $\mhoI q \in \Symb^\omega(\sigma_\bullet F)$, where
\begin{equation}\label{eq:sigmabullet}
\sigma_\bullet(\bxi) \defeq |\xi|(1+|\mu|/|\xi|^2).
\end{equation}
In addition, the linear operators
\[
\Lambda : \Symb^\omega(F) \to \Symb^{\omega-2}(\sigma_0^2 F), \ \mho : \Symb^\omega(F) \to \Symb^{\omega-1}(\sigma_0 F), \ \mhoI : \Symb^\omega(F) \to \Symb^\omega(\sigma_\bullet F)
\]
are bounded.
\item\label{en:Lambda_SmF_LambdaI}
If $q \in \Symb^0(F)$, then $\Lambda_I q \in \Symb^0(\sigma_* F)$, where
\begin{equation}\label{eq:sigmastar}
\sigma_*(\bxi) \defeq \frac{|\mu|^2}{\langle |J_\mu| \xi,\xi\rangle}.
\end{equation}
In addition, the linear operator $\Lambda_I : \Symb^0(F) \to \Symb^0(\sigma_* F)$ is bounded.
\end{enumerate}
\end{prp}
\begin{proof}
\ref{en:Lambda_SmF_supp}. This follows immediately from the definitions of the operators $\Lambda,\mho,\mhoI,\Lambda_I$ in \eqref{eq:opLambda_2step}, \eqref{eq:opMho_2step}, \eqref{eq:opLambda_int}, \eqref{eq:opMho_int}.

\ref{en:Lambda_SmF_Lambda}.
From the expression for $\Lambda_{00}$ in \eqref{eq:opLambda_coeff_2step}, it is not difficult to see that $\Lambda_{00} \in \Symb^{-2}(\sigma_0^2)$. Indeed, the factor in front of the square brackets equals $-\frac{\sigma_0(\bxi)^2}{4(1+it\sigma_1(\bxi))^2}$, which is in $\Symb^{-2}(\sigma_0^2)$ by Corollary \ref{cor:SDcor}\ref{en:SDcor_sigmaell}, and by parts \ref{en:SmF_prod}, \ref{en:SmF_SD} and \ref{en:SmF_sigma1} of Lemma \ref{lem:SmF}. In light of Lemma \ref{lem:SmF}\ref{en:SmF_prod}, it remains to show that the term within the square brackets is in $\Symb^{0}(1)$; however, that expression is a polynomial in terms of the form
\[
\tr |J_{\bar\mu}|, \qquad \langle |J_{\bar\mu}|^\ell \bar\xi, \bar\xi \rangle, \qquad \frac{\theta \langle |J_{\bar\mu}|^\ell \bar\xi,\bar\xi\rangle}{1+i\theta\langle |J_{\bar\mu}| \bar\xi,\bar\xi\rangle} = \frac{t \sigma_\ell(\bxi)}{1+it\sigma_0(\bxi)}
\]
for $\ell \in \Npos$, each of which is in $\Symb^{0}(1)$ by Corollary \ref{cor:SDcor} and Lemma \ref{lem:SmF} (the first two functions are self-dominating and bounded, while the third one is a product of functions discussed in Lemma \ref{lem:SmF}\ref{en:SmF_sigma1}-\ref{en:SmF_sigmaell}).

In much the same way one shows that $\Lambda_{10} \in \Symb^{-1}(\sigma_0)$ and $\Lambda_{20} \in \Symb^0(1)$. Thus, $\Lambda_{j0} \in \Symb^{j-2}(\sigma_0^{2-j})$ for $j=0,1,2$, and by Lemma \ref{lem:SmF} we see that, if $q \in \Symb^\omega(F)$, then
\begin{equation}\label{eq:SmF_Lambda0}
\partial_t^j q \in \Symb^{\omega-j}(\sigma_1^j F), \qquad \Lambda_{j0} \partial_t^j q \in \Symb^{\omega-2}(\sigma_0^{2-j} \sigma_1^j F) \subseteq \Symb^{\omega-2}(\sigma_0^2 F),
\end{equation}
where we also used \eqref{eq:sigmaell_dom}. Similarly, for $j=0,1$,
\begin{equation}\label{eq:SmF_mho0}
\Lambda_{(j+1)0} \partial_t^j q \in \Symb^{\omega-1}(\sigma_0^{1-j} \sigma_1^j F) \subseteq \Symb^{\omega-1}(\sigma_0 F).
\end{equation}

On the other hand, from \eqref{eq:opLambda_coeff_2step} we see that
\begin{gather*}
\Lambda_{01} = \sum_{\ell=0}^1 \tilde\Lambda_{01\ell} |J_{\bar\mu}|^\ell (|J_{\bar\mu}| + i J_{\bar\mu}) \xi, 
\quad \Lambda_{11} = \tilde \Lambda_{11} (|J_{\bar\mu}| + i J_{\bar\mu}) \xi, \\
\Lambda_{02} = \tilde \Lambda_{02} [(|J_{\bar\mu}| + i J_{\bar\mu}) \xi] [(|J_{\bar\mu}| + i J_{\bar\mu}) \xi]^T
\end{gather*}
for some scalar-valued functions $\tilde\Lambda_{01\ell},\tilde\Lambda_{02},\tilde\Lambda_{11}$,
and, arguing much as before, we see that $\tilde\Lambda_{01\ell},\tilde\Lambda_{02} \in \Symb^{-2}(\sigma_0^2)$ and $\tilde\Lambda_{11} \in \Symb^{-1}(\sigma_0)$. Observe now that, by Assumption \ref{ass:prodmetivier}, for all $\ell \in \NN$,
\[
(\partial_\xi q) |J_{\bar\mu}|^\ell (|J_{\bar\mu}|+iJ_{\bar\mu}) \xi = |\mu|^{-1-\ell} \sum_{\jr\in\tN} (\partial_{\xi^{(\jr)}} q) |J^{(\jr)}_{\mu^{(\jr)}}|^\ell (|J^{(\jr)}_{\mu^{(\jr)}}|+iJ^{(\jr)}_{\mu^{(\jr)}}) \xi^{(\jr)}
\]
and
\begin{multline*}
\tr([\left(|J_{\bar\mu}|+iJ_{\bar\mu}\right) \xi] [\left(|J_{\bar\mu}| +iJ_{\bar\mu}\right) \xi]^T \partial_\xi \nabla_\xi q) \\
= |\mu|^{-2} \sum_{\jr\in\tN} \tr([(|J^{(\jr)}_{\mu^{(\jr)}}|+iJ^{(\jr)}_{\mu^{(\jr)}}) \xi^{(\jr)}] [(|J^{(\jr)}_{\mu^{(\jr)}}| +iJ^{(\jr)}_{\mu^{(\jr)}}) \xi^{(\jr)}]^T \partial_{\xi^{(\jr)}} \nabla_{\xi^{(\jr)}} q).
\end{multline*}
From Lemma \ref{lem:SmF} and homogeneity considerations, we then see that, if $q \in \Symb^\omega(F)$, then
\[
(\partial_\xi \partial_t^j q) |J_{\bar\mu}|^\ell (|J_{\bar\mu}|+iJ_{\bar\mu}) \xi, \, \tr([\left(|J_{\bar\mu}|+iJ_{\bar\mu}\right) \xi] [\left(|J_{\bar\mu}| +iJ_{\bar\mu}\right) \xi]^T \partial_\xi \nabla_\xi \partial_t^j q) \in \Symb^{\omega-j}(\sigma_1^j F),
\]
and therefore
\begin{equation}\label{eq:SmF_Lambda1}
\begin{gathered}
(\partial_{\xi} \partial_t^j q) \Lambda_{j1} \in \Symb^{\omega-2}(\sigma_0^{2-j} \sigma_1^j F) \subseteq \Symb^{\omega-2}(\sigma_0^{2} F), \\
 \tr(\Lambda_{02} \partial_\xi \nabla_\xi q) \in \Symb^{\omega-2}(\sigma_0^2 F), \quad 
(\partial_{\xi} q) \Lambda_{11} \in \Symb^{\omega-1}(\sigma_0 F).
\end{gathered}
\end{equation}

In light of \eqref{eq:opLambda_2step}-\eqref{eq:opMho_2step}, by combining \eqref{eq:SmF_Lambda0}, \eqref{eq:SmF_mho0} and \eqref{eq:SmF_Lambda1} we obtain that $\Lambda q \in \Symb^{\omega-2}(\sigma_0^2 F)$ and $\mho q \in \Symb^{\omega-1}(\sigma_0 F)$, whenever $q \in \Symb^\omega(F)$. As
\[
|\xi| + \sigma_0(\bxi) \simeq \sigma_\bullet(\bxi)
\]
by \eqref{eq:sigmaell_dom} and \eqref{eq:sigmabullet}, we also see from \eqref{eq:opMho_int} that $\mhoI q \in \Symb^\omega (\sigma_\bullet F)$.

Finally, the continuity of the operators $\Lambda,\mho,\mhoI$ follows from that of the multiplication, derivation and inclusion operators discussed in Lemma \ref{lem:SmF}.

\ref{en:Lambda_SmF_LambdaI}. From part \ref{en:Lambda_SmF_Lambda}, we see that, if $q \in \Symb^0(F)$, then $\Lambda q \in \Symb^{-2}(\sigma_0^2 F)$. Hence, from Lemma \ref{lem:SmF}\ref{en:SmF_timeint}, we also have $I \Lambda q \in \Symb^0(\sigma_1^{-1} \sigma_0^2 F)$. As
\[
\frac{\sigma_0^2(\bxi)}{|\xi| \sigma_1(\bxi)} = \frac{|\mu|}{2|\xi|^2 \langle |J_{\bar\mu}| \bar\xi,\bar\xi \rangle} \simeq \sigma_*(\bxi)
\]
by \eqref{eq:sigmaell_def} and \eqref{eq:sigmastar},
we conclude by \eqref{eq:opLambda_int} and Lemma \ref{lem:SmF}\ref{en:SmF_incl}-\ref{en:SmF_prod} that $\Lambda_I q = \frac{1}{2i|\xi|} I \Lambda q \in \Symb^0(\sigma_* F)$. Finally, the continuity properties of $\Lambda_I$ follow from those of the operators $\Lambda$ and $I$ and the multiplication and inclusion operators discussed in part \ref{en:Lambda_SmF_Lambda} and in Lemma \ref{lem:SmF}.
\end{proof}

By using the above results, we can finally show that, under Assumption \ref{ass:prodmetivier}, the symbols appearing in the approximate parametrix construction from Proposition \ref{prp:FIO_repn_wave} satisfy uniform bounds, and that moreover the remainder terms can be made negligible.

\begin{prp}\label{prp:propersymbols_parametrix}
Let $\cQ = (\cQ_{\bj})_{\bj \in \tZ^+}$ be a proper class of symbols in $\Symb^0(1)$. For $N \in \NN$, let
\begin{align*}
\cQ^{(N)}_{\bj} &= \{ \Lambda_I^\ell q \tc q \in \cQ_{\bj}, \ \ell \in \{0,\dots,N\} \}, \\
\tilde\cQ^{(N)}_{\bj} &= \{ \mhoI \Lambda_I^\ell q \tc q \in \cQ_{\bj}, \ \ell \in \{0,\dots,N\} \}
\end{align*}
for all $\bj \in \tZ^+$, and set
\[
\cQ^{(N)} = (\cQ^{(N)}_{\bj})_{\bj \in \tZ^+}, \qquad \tilde\cQ^{(N)} = (\tilde\cQ^{(N)}_{\bj})_{\bj \in \tZ^+}.
\]
Then, $\cQ^{(N)}$ is a proper class of symbols in $\Symb^0(1)$, while $\tilde \cQ^{(N)}$ is a proper class of symbols in $\Symb^0(|\xi|)$, for all $N \in \NN$. In addition, for all $\vec\epsilon \in (0,1/2)^4$ and all $N \in \NN$, there exists $M_0 = M_0(\vec\epsilon,N)$, such that, for all $M \geq M_0$, $\lambda \geq 1$, $\bj \in \tZ(\vec\epsilon,\lambda)$, and $q \in \cQ_{\bj}$,
\begin{equation}\label{eq:duhamel_remainder_estimate}
\sup_{s,\tau \in [-1,1]} \|\chr_{\overline{B}(0,4)} \cos(s\sqrt{\opL}) I[\Lambda \Lambda_I^M q](\tau,\cdot) \|_1 \lesssim_{\cQ,\vec\epsilon,M,N} \lambda^{-N}
\end{equation}
\end{prp}
\begin{proof}
From Proposition \ref{prp:Lambda_SmF} we know that, if $q \in \Symb^0(1)$, then $\Lambda_I^\ell q \in \Symb^0(\sigma_*^\ell)$ and $\Lambda \Lambda_I^\ell q \in \Symb^{-2}(\sigma_0^2\sigma_*^\ell)$, while $\mhoI \Lambda_I^\ell q \in \Symb^0(\sigma_\bullet \sigma_*^\ell)$; moreover, the linear operators $\Lambda_I^N$, $\Lambda \Lambda_I^N$, $\mhoI \Lambda_I^\ell$ are bounded between the mentioned classes of symbols and preserve $\bxi$-supports.

As $\cQ = (\cQ_{\bj})_{\bj \in \tZ^+}$ is a proper class of symbols in $\Symb^0(1)$, from these facts we immediately deduce that, for any $\ell \in \NN$, the collection $(\Lambda_I^\ell(\cQ_{\bj}))_{\bj \in \tZ^+}$ is a proper class of symbols in $\Symb^0(\sigma_*^\ell)$, while $(\mhoI \Lambda_I^\ell(\cQ_{\bj}))_{\bj \in \tZ^+}$ is a proper class of symbols in $\Symb^0(\sigma_\bullet \sigma_*^\ell)$, and $(\Lambda \Lambda_I^\ell(\cQ_{\bj}))_{\bj \in \tZ^+}$ is a proper class of symbols in $\Symb^{-2}(\sigma_0^2 \sigma_*^\ell)$.

Notice now that, by Assumption \ref{ass:prodmetivier} and \eqref{eq:sigmastar},
\begin{equation}\label{eq:equiv_sigmastar}
\sigma_*(\bxi) \simeq \frac{|\mu|^2}{\sum_{\jr\in\tN} |\mu^{(\jr)}| |\xi^{(\jr)}|^2};
\end{equation}
in particular, by \eqref{eq:tZplus_def} and \eqref{eq:Wjk}, for all $\bj \in \tZ^+$ and $\bxi \in W_{\bj}$, we have
\[
|\mu^{(\jr)}| \simeq 2^{k_{\jr}} \leq 2^{2j_\jr} \simeq |\xi^{(\jr)}|^2 \qquad\forall \jr \in \tN
\]
and therefore
\[
\sigma_*(\bxi) \lesssim \frac{|\mu|^2}{\sum_{\jr\in\tN} |\mu^{(\jr)}|^2} = 1 \qquad\forall \bxi \in \bigcup_{\bj \in \tZ^+} W_{\bj}.
\]
Similarly, from \eqref{eq:sigmabullet} we see that
\[
\sigma_\bullet(\bxi) \simeq |\xi| \qquad\forall \bxi \in \bigcup_{\bj \in \tZ^+} W_{\bj}.
\]
whenever $|\mu| \lesssim |\xi|^2$.

Due to the support condition in Definition \ref{df:properclassSmF}, we conclude that, for any $\ell \in \NN$, the collection $(\Lambda_I^\ell(\cQ_{\bj}))_{\bj \in \tZ^+}$ is a proper class of symbols in $\Symb^0(1)$, while $(\mhoI \Lambda_I^\ell(\cQ_{\bj}))_{\bj \in \tZ^+}$ is a proper class of symbols in $\Symb^0(|\xi|)$. By taking finite unions (for $\ell \in \{0,\dots,N\}$), we deduce the analogous properties for $\cQ^{(N)}$ and $\tilde\cQ^{(N)}$.

Notice now that, if $\vec\epsilon \in (0,1/2)^4$, $\lambda \geq 1$, $\bj \in \tZ(\vec\epsilon,\lambda)$ and $\bxi \in W_{\bj}$, we have, by \eqref{eq:lastjkrange} and \eqref{eq:Wjk}, the sharper estimate
\[
|\mu^{(\jr)}| \simeq 2^{k_{\jr}} \leq \lambda^{-2\epsilon_4} 2^{2j_\jr} \simeq \lambda^{-2\epsilon_4} |\xi^{(\jr)}|^2 \qquad\forall \jr \in \tN,
\]
so from \eqref{eq:equiv_sigmastar} we see that
\[
\sigma_*(\bxi) \lesssim \lambda^{-2\epsilon_4} \qquad\forall \bxi \in \bigcup_{\bj \in \tZ(\vec\epsilon,\lambda)} W_{\bj}.
\]
Similarly, by \eqref{eq:lastjkrange}, \eqref{eq:Wjk} and the equality in \eqref{eq:sigmaell_dom},
\[
\sigma_0(\bxi) = \frac{|\mu|}{2|\xi|} \lesssim \lambda^{1-\epsilon_1-2\epsilon_4} \leq \lambda \qquad\forall \bxi \in \bigcup_{\bj \in \tZ(\vec\epsilon,\lambda)} W_{\bj},
\]
and moreover, by \eqref{eq:den_1}, \eqref{eq:sigmaell_def} and \eqref{eq:sigmaell_dom},
\[
|\Den_\phi(t,\bxi)| = |1+it\sigma_1(\bxi)|^{1/2} \lesssim \lambda \qquad\forall t \in [-1,1], \ \bxi \in \bigcup_{\bj \in \tZ(\vec\epsilon,\lambda)} W_{\bj}.
\]

Recall that, for any $M \in \NN$, the collection $(\Lambda \Lambda_I^M(\cQ_{\bj}))_{\bj \in \tZ^+}$ is a proper class of symbols in $\Symb^{-2}(\sigma_0^2 \sigma_*^M)$.
From this and the above estimates we deduce that, for all $\bj \in \tZ(\vec\epsilon,\lambda)$ and $q \in \cQ_{\bj}$, by Definition \ref{df:SmF},
\[
|\Den_\phi(t,\bxi) \, \Lambda \Lambda_I^M q(t,\bxi)| \lesssim_{\cQ,M} \lambda^{3-2\epsilon_4 M} \qquad \forall t \in [-1,1], \ \bxi \in \RR^d,
\]
and therefore, by \eqref{eq:fio_Iq} and \eqref{eq:Wjk},
\[
|I[\Lambda \Lambda_I^M q](t,\bx)| \lesssim_{\cQ,M} |W_{\bj}| \, \lambda^{3- 2\epsilon_4 M} \lesssim \lambda^{3+2d- 2\epsilon_4 M} \qquad\forall t \in [-1,1], \ \bx \in \RR^d.
\]
Thus, for all $s,\tau \in [-1,1]$, by the finite propagation speed (Proposition \ref{prp:fps}), the Cauchy--Schwarz inequality, and the uniform $L^2$-boundedness of $\cos(s\sqrt{\opL})$,
\[\begin{split}
\|\chr_{\overline{B}(0,4)} \cos(s\sqrt{\opL}) I[\Lambda \Lambda_I^M q](\tau,\cdot) \|_1
&= \left\|\chr_{\overline{B}(0,4)} \cos(s\sqrt{\opL}) \left(\chr_{\overline{B}(0,5)} I[\Lambda \Lambda_I^M q](\tau,\cdot)\right) \right\|_1 \\
&\lesssim \|\chr_{\overline{B}(0,5)} I[\Lambda \Lambda_I^M q](\tau,\cdot)\|_2 \\
&\lesssim_{\cQ,M} \lambda^{3+2d-2\epsilon_4 M},
\end{split}\]
and the estimate \eqref{eq:duhamel_remainder_estimate} follows.
\end{proof}

In light of \eqref{eq:est_HMjk}, Proposition \ref{prp:FIO_repn_wave}, Remark \ref{rem:bdd_symbols_timezero} and Proposition \ref{prp:propersymbols_parametrix}, we are reduced to proving, for all $\vec\epsilon \in (0,1/2)^2$, estimates of the form
\begin{align}
\label{eq:est_FIOkernel}
\|\chr_{\overline{B}(0,4)} I[q](\pm 1,\cdot)\|_1 &\lesssim_{\cQ,\vec\epsilon} \lambda^{(d-1)/2 + \smallo(\vec\epsilon)},\\
\label{eq:est_FIOkernel_der}
\|\chr_{\overline{B}(0,4)} I[\tilde q](\pm 1,\cdot)\|_1 &\lesssim_{\tilde\cQ,\vec\epsilon} \lambda^{1+(d-1)/2 + \smallo(\vec\epsilon)}
\end{align}
for all $\lambda \gg 1$ and $\bj = (j,k) \in \tZ(\vec\epsilon,\lambda)$, and for all $q \in \cQ_{\bj}$ and $\tilde q \in \tilde\cQ_{\bj}$, where $\cQ = (\cQ_{\bj})_{\bj \in \tZ^+}$ is a proper class of symbols in $\Symb^0(1)$, while $\tilde\cQ = (\tilde\cQ_{\bj})_{\bj \in \tZ^+}$ is a proper class of symbols in $\Symb^0(|\xi|)$.

As a matter of fact, for all $\vec\epsilon \in (0,1/2)^4$ and $\lambda \geq 1$, by \eqref{eq:lastjkrange} and \eqref{eq:Wjk} we have
\[
|\xi| \simeq \max_{\jr \in \tN_0} 2^{j_\jr} \leq \lambda^{1+\varepsilon_2} \quad\text{for } \bxi \in W_{\bj} \text{ and } \bj \in \tZ(\vec\epsilon,\lambda).
\]
For this reason, the estimate \eqref{eq:est_FIOkernel_der} can be derived by applying \eqref{eq:est_FIOkernel} to $q = \lambda^{-1-\epsilon_2} \tilde q$. Thus, we only need to prove the estimate \eqref{eq:est_FIOkernel}. Moreover, from Remark \ref{rem:FIO_timeinversion}, it is clear that the estimate for $t=-1$ can be deduced by that for $t=1$, so we shall only discuss the case $t=1$ below.

\section{Estimates for FIO kernels}

This final section is aimed at proving the estimates \eqref{eq:est_FIOkernel} for $t=1$.
To this purpose, much as in \cite{MMwave}, we shall employ a modification of the basic technique from \cite{SSS} to obtain $L^1$-bounds for Fourier integral operators.

\subsection{Reduction to standard symbols}\label{ss:scaling}

Recall from \eqref{eq:classicalSm_intro} the definition of the standard symbol class $S^m(\RR^d)$; in other words,
$a \in C^\infty(\RR^d)$ is in the symbol class $S^m(\RR^d)$ if it satisfies the estimates
\begin{equation}\label{eq:classicalSm}
|\partial_{\bxi}^\alpha a(\bxi)| \lesssim_{a,\alpha} (1+|\bxi|)^{m-|\alpha|} \qquad\text{for } \bxi \in \RR^d
\end{equation}
for all multi-indices $\alpha \in \NN^d$. 
The isotropic nature of the conditions \eqref{eq:classicalSm} matches the set-up of \cite{SSS}, where (after an appropriate dyadic decomposition in the frequency variable) one is reduced to studying oscillatory integral operators whose amplitudes have a fixed, isotropic frequency localisation $|\bxi| \simeq \lambda \gg 1$.

On the other hand, the symbols $q \in \Symb^0(1)$ appearing in \eqref{eq:est_FIOkernel} satisfy a somewhat different condition. Indeed, by looking at Definition \ref{df:SmF} we see that, if $q \in \Symb^0(1)$, then
\begin{equation}\label{eq:S01_fixedtime}
|\partial_{\xi}^{\vec\alpha} \partial_{\mu}^{\vec\beta} q(1,\bxi)| \lesssim_{q,\vec\alpha,\vec\beta} \prod_{\jr \in \tN_0} |\xi^{(\jr)}|^{-|\alpha_\jr|} \prod_{\jr \in \tN} |\mu^{(\jr)}|^{-|\beta_\jr|}
\end{equation}
for all $\vec\alpha \in \NN^{\vec d_1}$ and $\vec\beta \in \NN^{\vec d_2}$;
the latter condition has some resemblance to \eqref{eq:classicalSm} in the case $m=0$ and $a=q(1,\cdot)$, though with a multihomogeneous, product-type flavour. As a matter of fact, \eqref{eq:S01_fixedtime} implies \eqref{eq:classicalSm} for $m=0$ and $a=q(1,\cdot)$, provided the following ``isotropic support'' condition is satisfied:
\begin{equation}\label{eq:iso_support}
|\xi^{(\jr)}| \simeq |\mu^{(\jr')}| \simeq |\bxi| \gtrsim 1 \quad \forall \jr \in \tN_0, \, \jr' \in \tN \qquad\text{for } \bxi \in \supp q(1,\cdot).
\end{equation}

This isotropic support condition need not be directly satisfied by the symbols $q$ in \eqref{eq:est_FIOkernel}. Indeed, recall from Definition \ref{df:properclassSmF} that, if $\cQ = (\cQ_{\bj})_{\bj \in \tZ^+}$ is a proper class of symbols in $\Symb^0(1)$ as considered in \eqref{eq:est_FIOkernel}, and if $q\in \cQ_{\bj}$, then $\supp q(1,\cdot) \subseteq W_{\bj}$, where $W_{\bj}$ is the anisotropic ``multi-annulus'' given by \eqref{eq:Wjk}, so that
\[
|\xi^{(\jr)}| \simeq 2^{j_\jr} \ \forall\jr\in\tN_0, \qquad |\mu^{(\jr)}| \simeq 2^{k_\jr} \ \forall\jr\in\tN \qquad\text{for } \bxi \in W_{\bj}.
\]

\subsubsection*{Anisotropic scaling}
In order to enforce \eqref{eq:iso_support}, we shall implement a $\bj$-dependent change of variables in $\bxi$ by means of anisotropic scalings. 
Namely, given $\bj = (j,k) \in \tZ^+$, we set 
\begin{equation}\label{eq:jstar_max}
\begin{gathered}
j_* \defeq \max_{\jr \in \tN_0} j_{\jr}, \\
\pD_{j,\jr} \defeq 2^{j_\jr-j_*} \quad\text{for } \jr \in \tN_0,\\
\pT_{\bj,\jr} \defeq 2^{k_\jr-j_*} \quad\text{for } \jr \in \tN,\\
\bj^* \defeq ((j_*, \dots,j_*),(j_*, \dots,j_*)) \in \tZ^+ .
\end{gathered}
\end{equation}
Notice that, by \eqref{eq:tZplus_def} and \eqref{eq:jstar_max},
\begin{equation}\label{eq:jstar_rhoj_prop}
j_* \geq 0 \qquad\text{and}\qquad \max_{\jr \in \tN_0} \pD_{j,\jr} = 1.
\end{equation}
We then define the linear, multiparameter scaling map $S_{\bj} : \RR^d \to \RR^d$ by
\begin{equation}\label{eq:Sbj_chv}
S_{\bj} \bx \defeq ((\pD_{j,\jr} \, x^{(\jr)})_{\jr\in\tN_0},(\pT_{\bj,\jr} \, u^{(\jr)})_{\jr\in\tN}) \qquad\forall \bx = (x,u) \in \RR^d,
\end{equation}
so that $S_{\bj} W_{\bj^*} = W_{\bj}$.

Thus, for a given symbol $q \in \cQ_{\bj}$, if we change from the coordinates $\bxi$ to the linear coordinates $\tilde\bxi = (\tilde\xi,\tilde\mu)$ given by $\bxi = S_{\bj} \tilde\bxi$, then in these coordinates the symbol $q$ is given by $\tilde q(t, \tilde \bxi)\defeq q(t,S_{\bj} \tilde\bxi)$; in particular, $\supp \tilde q(1,\cdot) \subseteq W_{\bj^*}$ and
\[
|\tilde\xi^{(\jr)}| \simeq 2^{j_*} \ \forall\jr\in\tN_0, \qquad |\tilde \mu^{(\jr)}| \simeq 2^{j_*} \ \forall\jr\in\tN \qquad\text{for } \tilde\bxi \in W_{\bj^*}.
\]
So in these re-scaled coordinates \eqref{eq:iso_support} holds true.

Moreover, if we regard $q(1,S_{\bj} \cdot)$ as a time-independent symbol according to Convention \ref{cnv:timeindepdentsymbols}, the invariance of the conditions \eqref{eq:S01_fixedtime} under multiparameter scalings shows that $q(1,S_{\bj} \cdot) \in \Symb^0(1)$ too, and therefore (thanks to the isotropic support) also $q(1,S_{\bj} \cdot) \in S^0(\RR^d)$.

\subsubsection*{Further decomposition and a nonlinear change of variables}
Besides the anisotropy of the frequency localisation, there is a further obstruction to directly implementing the technique from \cite{SSS}. Indeed the latter technique is essentially based (after a suitable decomposition and linearisation of the phase function) on repeated integration by parts in the frequency variables; for this one needs, among others, suitable bounds on the derivatives of the phase function under consideration, which effectively correspond to it behaving (in the frequency variables) like a symbol in the class $S^1(\RR^d)$ on the support of the amplitude.

On the other hand, the phase function $\phi = \phi(t,\bx,\bxi)$ from \eqref{eq:phase}, which appears in the FIO kernels $I[q](1,\cdot)$, is defined in terms of the geodesic flow, and, by Corollary \ref{cor:flow_prod}, for $\jr \in \tN$, the oscillating behaviour of the $\jr$th component of the flow is steered, for $t=1$, by the quantity
\begin{equation}\label{eq:steering_theta}
\vartheta_\jr = \vartheta_\jr(\bxi) = \frac{\mu^{(\jr)}}{|\xi|}.
\end{equation}

Notice that, with the notation \eqref{eq:jstar_max}, for $\bxi \in W_{\bj}$ we have
\[
|\xi| \simeq 2^{j_*}, \qquad |\vartheta_\jr(\bxi)| \simeq \pT_{\bj,\jr} \ \forall \jr\in\tN.
\]
In particular, the size $|\vartheta_\jr(\bxi)|$ of each steering quantity for $\bxi \in W_{\bj}$ may be small or large, depending on $\bj \in \tZ^+$ and $\jr \in \tN$ (more precisely, when $\bj \in \tZ(\vec\epsilon,\lambda)$, we have $\lambda^{-1 - \epsilon_2 + \epsilon_3} \leq \pT_{\bj,\jr} \leq \lambda^{1-\epsilon_1-2\epsilon_4}$ by \eqref{eq:lastjkrange}; so, if we ignore small powers of $\lambda$, the size of $|\vartheta_\jr(\bxi)|$ effectively ranges between $\lambda^{-1}$ and $\lambda$ for $\lambda \gg 1$). In the case $|\vartheta_\jr(\bxi)| \gg 1$, 
after the linear change of variables $\bxi = S_{\bj} \tilde\bxi$, this large quantity would produce a ``blow-up'' in the $\tilde\bxi$-derivatives of the phase function $\phi$, and consequently of the estimates obtained by repeated integration by parts in the integrals \eqref{eq:fio_Iq}.

In order to ``neutralise'' the potentially harmful effect of large values of $|\vartheta_\jr(\bxi)|$, much as in \cite{MMwave} we shall perform a further $\bj$-dependent decomposition and a nonlinear change of variables in $\tilde\bxi$, which will allow us to exploit the ``almost-periodicity'' properties from Lemma \ref{lem:der_modJmu}.
Differently from \cite{MMwave}, however, due to the product structure under consideration, here we need to take into consideration which of the indices $\jr \in \tN$ correspond to large sizes $\pT_{\bj,\jr}$ of the steering quantities $\vartheta_\jr(\bxi)$ and thus require the extra decomposition.
This is the reason for the $\bj$-dependent partition $\tN = E_{\bj} \cup E_{\bj}^c$ in \eqref{eq:Ebj_def} below; the index set $E_{\bj}$ corresponds to the ``elliptic'' factors, where $\pT_{\bj,\jr} \ll 1$ and for which no extra decomposition is needed.

\subsubsection*{Implementation}
The following proposition simultaneously implements the afore discussed $\bj$-dependent scaling and decomposition; the multiparameter scaling taking care of the anisotropy is described by \eqref{eq:Sbj_chv} above, while the nonlinear change of variables is expressed by \eqref{eq:tildemubjm} below.

\begin{prp}\label{prp:chvar}
Let $\cQ = (\cQ_{\bj})_{\bj \in \tZ^+}$ be a proper class of symbols in $\Symb^0(1)$.
For every $\bj = (j,k) \in \tZ^+$, with the notation \eqref{eq:jstar_max}, let $S_{\bj} : \RR^d \to \RR^d$ denote the linear scaling map defined by \eqref{eq:Sbj_chv}, and set moreover, for all $\xi \in \RR^{d_1}$,
\begin{equation}\label{eq:scaled_norm_xij}
\|\xi\|_j \defeq \left( \sum_{\jr\in\tN_0} |\pD_{j,\jr} \, \xi^{(\jr)}|^2 \right)^{1/2}.
\end{equation}
Let $\varkappa \in (0,1]$ be a small constant to be fixed later, and define
\begin{equation}\label{eq:Ebj_def}
E_{\bj} \defeq \{ \jr \in \tN \tc \pT_{\bj,\jr} \leq 16\varkappa \sqrt{\#\tN_0}\}, \quad E_{\bj}^c \defeq \tN \setminus E_{\bj}
\end{equation}
and
\begin{equation}\label{eq:Dbj_def}
D_{\bj} \defeq 1 + \sum_{\jr \in E_{\bj}^c} \pD_{j,\jr} \pT_{\bj,\jr}^{1/2} .
\end{equation}
For all $\bj \in \tZ^+$ and $q \in \cQ_{\bj}$,
we can write
\begin{equation}\label{eq:chvar_dec}
(\det S_{\bj} )^{-1} I[q](1,\bx) = \frac{D_{\bj}}{\# \bM_{\bj}} \sum_{\bm \in \bM_{\bj}} I_{\bj,\bm}[q_{\bm}](S_{\bj} \bx),
\end{equation}
where:
\begin{enumerate}[label=(\alph*)]
\item\label{en:chvar_Mbj} $\bM_{\bj} \subseteq \prod_{\jr \in E_{\bj}^c} \varkappa\ZZ^{d_2^{(\jr)}}$ is finite and nonempty and, for all $\bm = (\bm_{\jr})_{\jr \in E_{\bj}^c} \in \bM_{\bj}$,
\begin{equation}\label{eq:Mbj_prop}
|\bm_{\jr}| \geq 3\varkappa \text{ and } |\bm_\jr| \simeq \pT_{\bj,\jr} \quad \forall \jr \in E_{\bj}^c;
\end{equation}
\item the notation $I_{\bj,\bm}$ refers to oscillatory integrals of the form
\begin{equation}\label{eq:Ibjm_def}
I_{\bj,\bm}[A](\bx) \defeq \int e^{i\phi_{\bj,\bm}(\bx,\bxi)} A(\bxi) \,d\bxi,
\end{equation}
associated with the phase functions
\begin{equation}\label{eq:phi_bjm}
\phi_{\bj,\bm}(\bx,\bxi) \defeq \phi(1,S_{\bj}^{-1} \bx, S_{\bj} (\xi,\tilde\mu_{\bj,\bm}(\bxi))),
\end{equation}
where $\tilde\mu_{\bj,\bm}(\bxi) \defeq (\tilde\mu_{\bj,\bm}^{(\jr)}(\bxi))_{\jr \in \tN}$ and, for all $\jr\in\tN$,
\begin{equation}\label{eq:tildemubjm}
\tilde\mu_{\bj,\bm}^{(\jr)}(\bxi) \defeq \begin{cases}
\mu^{(\jr)} &\text{if } \jr \in E_{\bj},\\
\pT_{\bj,\jr}^{-1} \left[ \|\xi\|_j \, \bm_\jr + \mu^{(\jr)} \right] &\text{if } \jr \in E_{\bj}^c;
\end{cases}
\end{equation}
\item the $q_{\bm}= q_{\bm}(\bxi)$, $\bm \in \bM_{\bj}$, are symbols in $S^0(\RR^d)$ with $\supp q_{\bm} \subseteq \widetilde W_{\bj} \Subset \dddot W_{\bj}$, where
\begin{equation}\label{eq:tWbj_def}
\begin{split}
\widetilde W_{\bj} \defeq \{ \bxi \in \dot\RR^d \tc \, &2^{-j_*} |\xi^{(\jr)}| \in [1/2,2] \ \forall \jr\in\tN_0, \\
&2^{-j_*} |\mu^{(\jr)}| \in [1/2,2] \ \forall\jr \in E_{\bj}, \ |\mu^{(\jr)}| \leq \varkappa \|\xi\|_j \ \forall \jr \in E_{\bj}^c \}
\end{split}
\end{equation}
and
\begin{equation}\label{eq:dWbj_def}
\begin{split}
\dddot W_{\bj} \defeq \{ \bxi \in \dot\RR^d \tc \, &\max(\{|\xi^{(\jr)}|\}_{\jr \in \tN_0} \cup \{|\mu^{(\jr)}|\}_{\jr \in E_{\bj}}) \\
&\leq 5 \min(\{|\xi^{(\jr)}|\}_{\jr \in \tN_0} \cup \{|\mu^{(\jr)}|\}_{\jr \in E_{\bj}}) \\
&\text{and } |\mu^{(\jr)}| \leq 2 \varkappa \|\xi\|_j \ \forall \jr \in E_{\bj}^c \}.
\end{split}
\end{equation}
\end{enumerate}
Moreover, $\bigcup_{\bj \in \tZ^+} \{ q_{\bm} \tc q \in \cQ_{\bj},\ \bm \in \bM_{\bj} \}$ is a bounded subset of $S^0(\RR^d)$.
\end{prp}

\begin{rem}\label{rem:Wtripledot}
For any $\bj \in \tZ^+$, the set $\dddot W_{\bj}$ defined in \eqref{eq:dWbj_def} is a conic subset of $\dot\RR^d$ on which all components $\xi^{(\jr)}$ of a vector $\bxi \in \dddot W_{\bj}$ are of a comparable size; moreover, by \eqref{eq:scaled_norm_xij} and \eqref{eq:jstar_rhoj_prop}, this size is also comparable to $\|\xi\|_j$. Since the size of any component $\mu^{(\jr)}$ of $\bxi \in \dddot W_{\bj}$ is then also either comparable to or bounded by a multiple of $\|\xi\|_j$, one easily sees that
\begin{equation}\label{eq:scaled_norm_xij_ders}
\|\xi\|_j \simeq |\bxi| \simeq |\xi|, \qquad |\partial_{\bxi}^\alpha \|\xi\|_j | \lesssim_\alpha |\bxi|^{1-|\alpha|} \quad \forall \alpha \in \NN^d, \qquad \text{for } \bxi \in \dddot W_{\bj},
\end{equation}
uniformly in $\bj \in \tZ^+$. Notice that, as $\varkappa \in (0,1]$, the implicit constants in the estimates \eqref{eq:scaled_norm_xij_ders} can be chosen independently of $\varkappa$.

The set $\dddot W_{\bj}$ will serve as a conic neighbourhood of the compact set $\widetilde W_{\bj}$ defined in \eqref{eq:tWbj_def}, whose elements have a specific size; indeed, as $j_* \geq 1$ by \eqref{eq:jstar_rhoj_prop},
\begin{equation}\label{eq:size_bxi}
\begin{gathered}
1+|\bxi| \simeq |\bxi| \simeq |\xi| \simeq 2^{j_*} \qquad\text{for } \bxi \in \widetilde W_{\bj},\\
|\widetilde W_{\bj}| \simeq 2^{d j_*},
\end{gathered}
\end{equation}
uniformly in $\bj \in \tZ^+$.
\end{rem} 

\begin{proof}[Proof of Proposition \ref{prp:chvar}]
Let $\bj \in \tZ^+$ and $q \in \cQ_{\bj}$.
The change of variables $\bxi \mapsto S_{\bj} \bxi$ in the integral \eqref{eq:fio_Iq} defining $I[q](1,\bx)$ gives
\begin{equation}\label{eq:firstchvS}
(\det S_{\bj})^{-1} I[q](1,\bx) = (2\pi)^{-d} \int e^{i \phi(1,\bx,S_{\bj} \bxi)} q(1,S_{\bj} \bxi) \, \Den_\phi(1,S_{\bj} \bxi) \,d\bxi.
\end{equation}
Here, as we have already seen, the time-independent symbol $q(1,S_{\bj} \cdot)$ lies in $\Symb^0(1)$ and is supported in
\begin{equation}\label{eq:Vbj_def}
W_{\bj^*} = \{ \bxi \in \dot\RR^d \tc 2^{-j_*} |\xi^{(\jr)}| \in [1/2,2] \ \forall\jr\in\tN_0, \ 2^{-j_*} |\mu^{(\jr)}| \in [1/2,2] \ \forall\jr\in\tN \};
\end{equation}
moreover, the collection of all functions $q(1,S_{\bj} \cdot)$ is a bounded subset of $\Symb^0(1)$.

After this change of variable, the steering quantities \eqref{eq:steering_theta} take the form
\begin{equation}\label{eq:thetajr_scaled}
\vartheta_\jr(S_{\bj}\bxi) = \pT_{\bj,\jr} \frac{\mu^{(\jr)}}{\|\xi\|_{j}},
\end{equation}
where we use the notation \eqref{eq:scaled_norm_xij}.
In particular, for all $\bxi \in W_{\bj^*}$,
\[
\begin{gathered}
|\mu^{(\jr)}|\in 2^{j_*} \cdot [1/2,2], \qquad \|\xi\|_j \in 2^{j_*} \cdot [1/2,2\sqrt{\# \tN_0}],
\\ |\vartheta_\jr(S_{\bj}\bxi)| \in \pT_{\bj,\jr} \cdot [1/(4\sqrt{\#\tN_0}),4] 
\end{gathered}
\]

Recall the definition \eqref{eq:Ebj_def}. For each $\jr \in E_{\bj}^c$, we now implement a further splitting, so that, after the splitting, the corresponding steering quantity $\vartheta_\jr(S_{\bj}\bxi)$ ranges in a 
cube of fixed sidelength.
Namely, much as in the proof of Proposition \ref{prp:noniso_hompartunity}, let us fix an even nonnegative cutoff $\chi_+ \in C^\infty_c(\RR)$ with $\supp \chi_+ \subseteq [-1,1]$ and satisfying \eqref{eq:chiplus}. If we define $\chi_{+,\jr} \in C^\infty_c(\RR^{d_2^{(\jr)}})$ as the $d_2^{(\jr)}$-fold tensor product $\chi_+ \otimes \dots \otimes \chi_+$, then $\supp \chi_{+,\jr} \subseteq [-1,1]^{d_2^{(\jr)}}$ and
\[
\sum_{\ell \in \ZZ^{d_2^{(\jr)}}} \chi_{+,\jr}(\cdot+\ell) \equiv 1.
\]
Since $\pT_{\bj,\jr} > 16\varkappa\sqrt{\#\tN_0}$ and $|\mu^{(\jr)}|/\|\xi\|_j \in [1/(4\sqrt{\#\tN_0}),4]$ on $W_{\bj^*}$, we have
\[
\sum_{\bm_\jr \in \bM_{\bj,\jr}} \chi_{+,\jr}(\varkappa^{-1} (\pT_{\bj,\jr} \, \mu^{(\jr)}/\|\xi\|_j-\bm_\jr)) = 1 \quad \text{for all } \bxi \in W_{\bj^*} 
\]
for a suitable finite subset $\bM_{\bj,\jr} \subseteq \varkappa \ZZ^{d_2^{(\jr)}}$ such that 
\begin{equation}\label{eq:Mjr_prop}
\# \bM_{\bj,\jr} \simeq_\varkappa \pT_{\bj,\jr}^{d_2^{(\jr)}} \qquad\text{and}\qquad |\bm_\jr| \simeq \pT_{\bj,\jr}, \ |\bm_{\jr}| \geq 3\varkappa \ \ \forall \bm_{\jr} \in \bM_{\bj,\jr}.
\end{equation}

We now set $\bM_{\bj} \defeq \prod_{\jr\in E_{\bj}^c} \bM_{\bj,\jr}$. Thus, $\bM_{\bj}$ has the properties stated in \ref{en:chvar_Mbj}, and we can decompose the right-hand side of \eqref{eq:firstchvS} as
\begin{multline*}
(\det S_{\bj})^{-1} I[q](1,\bx) = (2\pi)^{-d} \sum_{\bm \in \bM_{\bj}} \int e^{i \phi(1,\bx,S_{\bj} \bxi)} q(1,S_{\bj} \bxi) \, \Den_\phi(1,S_{\bj} \bxi) \\
\quad\times \prod_{\jr \in E_{\bj}^c} \chi_{+,\jr}(\varkappa^{-1} ( \pT_{\bj,\jr} \, \mu^{(\jr)}/\|\xi\|_j-\bm_\jr)) \,d\bxi.
\end{multline*}

In each summand, we now make the further $\xi$-dependent change of variables $\mu \mapsto \tilde\mu_{\bj,\bm}(\xi,\mu)$ from \eqref{eq:tildemubjm}, thus obtaining, with the notation \eqref{eq:phi_bjm},
\begin{multline*}
(\det S_{\bj})^{-1} I[q](1,\bx) = (2\pi)^{-d} \left(\prod_{\jr \in E_{\bj}^c} \pT_{\bj,\jr}^{-d_2^{(\jr)}} \right) 
\sum_{\bm \in \bM_{\bj}} \int e^{i \phi_{\bj,\bm}(1,S_{\bj} \bx,\bxi)} \\
\times q(1,S_{\bj} (\xi,\tilde\mu_{\bj,\bm}(\bxi)) ) \, \Den_\phi(1,S_{\bj} (\xi,\tilde\mu_{\bj,\bm}(\bxi))) 
\prod_{\jr \in E_{\bj}^c} \chi_{+,\jr}\left(\frac{\mu^{(\jr)}}{\varkappa\|\xi\|_j}\right) \,d\bxi.
\end{multline*}
In other words, the decomposition \eqref{eq:chvar_dec} holds true, provided we set
\begin{multline}\label{eq:new_symbol_qm}
q_{\bm}(\bxi) \defeq (2\pi)^{-d} \frac{\# \bM_{\bj}}{\prod_{\jr \in E_{\bj}^c} \pT_{\bj,\jr}^{d_2^{(\jr)}}} q(1,S_{\bj} (\xi,\tilde\mu_{\bj,\bm}(\bxi)) ) \, \frac{\Den_\phi(1,S_{\bj} (\xi,\tilde\mu_{\bj,\bm}(\bxi)))}{D_{\bj}} \\
\times \prod_{\jr \in E_{\bj}^c} \chi_{+,\jr} \left(\frac{\mu^{(\jr)}}{\varkappa\|\xi\|_j}\right) .
\end{multline}
As we already know that $q(1,S_{\bj}\cdot)$ is supported in $W_{\bj^*}$, from \eqref{eq:tildemubjm}, \eqref{eq:Vbj_def} and \eqref{eq:new_symbol_qm} we see that, for $\bxi \in \supp q_{\bm}$,
\[
\begin{gathered}
|\xi^{(\jr)}| \in 2^{j_*} \cdot [1/2,2] \ \forall \jr \in \tN_0, \qquad \|\xi\|_j \in 2^{j_*} \cdot [1/2,2\sqrt{\# \tN_0}],\\
|\mu^{(\jr)}| \in 2^{j_*} \cdot [1/2,2] \ \forall \jr \in E_{\bj}, \qquad |\tilde\mu_{\bj,\bm}^{(\jr)}(\bxi)| \in 2^{j_*} \cdot [1/2,2] \ \forall \jr \in E_{\bj}^c,\\
|\mu^{(\jr)}| \leq \varkappa \|\xi\|_j \ \forall \jr \in E_{\bj}^c,
\end{gathered}
\]
From \eqref{eq:tWbj_def} and \eqref{eq:dWbj_def} we then see that $\supp q_{\bm} \subseteq \widetilde W_{\bj} \Subset \dddot W_{\bj}$, so it only remains to check that the $q_{\bm}$ for $\bm \in \bM_{\bj}$ and $q \in \cQ_{\bj}$ form a bounded set of symbols in $S^0(\RR^d)$. We point out that, as $\bj \in \tZ^+$, we have $j_* \geq 0$.

Notice that, by \eqref{eq:Mjr_prop}, $\# \bM_{\bj} \simeq_\varkappa \prod_{\jr \in E_{\bj}^c} \pT_{\bj,\jr}^{d_2^{(\jr)}}$, so the first quotient in the right-hand side of \eqref{eq:new_symbol_qm} is uniformly bounded.

In addition, from \eqref{eq:thetajr_scaled} and \eqref{eq:tildemubjm} we have
\begin{equation}\label{eq:tth_def}
\tilde\vartheta_{\jr,\bj,\bm}(\bxi) \defeq \vartheta_\jr(S_{\bj}(\xi,\tilde\mu_{\bj,\bm}(\bxi))) = \begin{cases}
\pT_{\bj,\jr} \frac{\mu^{(\jr)}}{\|\xi\|_{j}} &\text{if } \jr \in E_{\bj},\\[.5em]
\bm_\jr + \frac{\mu^{(\jr)}}{\|\xi\|_j} &\text{if } \jr \in E_{\bj}^c.
\end{cases}
\end{equation}
So, by \eqref{eq:Mbj_prop}, \eqref{eq:dWbj_def} and \eqref{eq:scaled_norm_xij_ders},
\begin{equation}\label{eq:tth_bds}
|\tilde\vartheta_{\jr,\bj,\bm}(\bxi)| \simeq \pT_{\bj,\jr}, \quad 
 |\partial_{\bxi}^\alpha \tilde\vartheta_{\jr,\bj,\bm}(\bxi)| \lesssim_{\alpha} |\bxi|^{-|\alpha|} \ \forall\alpha\neq 0 \quad\text{for } \bxi \in \dddot W_{\bj},
\end{equation}
uniformly in $\jr,\bj,\bm$ (with implicit constants independent of $\varkappa$); for the derivative bound, we also took into consideration that, by \eqref{eq:Ebj_def}, $\pT_{\bj,\jr} \lesssim 1$ when $\jr \in E_{\bj}$.
Thus, from \eqref{eq:den_prod} we see that
\begin{multline*}
\Den_\phi(1,S_{\bj} (\xi,\tilde\mu_{\bj,m}(\bxi))) 
= \exp\left(-\frac{i}{4} \sum_{\jr\in\tN} \tr \left|J^{(\jr)}_{\tilde\vartheta_{\jr,\bj,\bm}(\bxi)}\right| \right) \\
\times \sqrt{1+\frac{i}{2} \sum_{\jr\in\tN} \pD_{j,\jr}^2 \left\langle \left|J^{(\jr)}_{\tilde\vartheta_{\jr,\bj,\bm}(\bxi)}\right| \frac{\xi^{(\jr)}}{|\xi^{(\jr)}|},\frac{\xi^{(\jr)}}{|\xi^{(\jr)}|} \right\rangle \frac{|\xi^{(\jr)}|^2}{\|\xi\|_j^2}} ,
\end{multline*}
whence it follows, by also taking \eqref{eq:Dbj_def}, \eqref{eq:dWbj_def}, \eqref{eq:scaled_norm_xij_ders}, \eqref{eq:tth_bds} and the M\'etivier condition into consideration, that
\begin{equation}\label{eq:Denphi_size}
|\Den_\phi(1,S_{\bj} (\xi,\tilde\mu_{\bj,\bm}(\bxi)))| \simeq D_{\bj} \qquad\text{for } \bxi \in \dddot W_{\bj},
\end{equation}
and (by also taking Lemma \ref{lem:der_modJmu}\ref{en:der_modJmu_mod}
into consideration) that, for all $\alpha \in \NN^d$,
\[
|\partial_{\bxi}^\alpha \Den_\phi(1,S_{\bj} (\xi,\tilde\mu_{\bj,\bm}(\bxi)))| \lesssim_\alpha |\bxi|^{-|\alpha|} D_{\bj}, \qquad\text{for } \bxi \in \dddot W_{\bj},
\]
uniformly in $\bj \in \tZ^+$ and in $\bm \in \bM_{\bj}$. From the above estimates and \eqref{eq:size_bxi} we see that the function
 $\bxi \mapsto D_{\bj}^{-1} \Den_\phi(1,S_{\bj} (\xi,\tilde\mu_{\bj,\bm}(\bxi)))$ behaves on $\widetilde W_{\bj}$ like a symbol in $S^0(\RR^d)$, uniformly in $\bj \in \tZ^+$ and in $\bm \in \bM_{\bj}$.

In a similar way, as $q \in \Symb^0(1)$ by assumption, we have that $q(1,S_{\bj} \cdot) \in \Symb^0(1)$ too; since the latter is supported in $W_{\bj^*}$, see \eqref{eq:Vbj_def}, and moreover $j_* \geq 0$, we conclude that $q(1,S_{\bj} \cdot)$ is a symbol in $S^0(\RR^d)$. On the other hand, from \eqref{eq:Mbj_prop}, \eqref{eq:tildemubjm}, \eqref{eq:dWbj_def} and \eqref{eq:scaled_norm_xij_ders}, one easily sees that, for $\bxi \in \dddot W_{\bj}$,
\begin{equation}\label{eq:tildemu_symb}
\begin{gathered}
|\tilde\mu_{\bj,\bm}^{(\jr)}(\bxi)| = |\mu^{(\jr)}| \simeq |\bxi| \quad \forall \jr \in E_{\bj}, \\
|\tilde\mu_{\bj,\bm}^{(\jr)}(\bxi)| \simeq \left|\frac{\bm_\jr}{|\bm_{\jr}|} \cdot \tilde\mu_{\bj,\bm}^{(\jr)}(\bxi)\right| \simeq |\bxi| \quad \forall \jr \in E_{\bj}^c, \\
|\partial_{\bxi}^\alpha \tilde\mu_{\bj,\bm}(\bxi)| \lesssim_{\alpha} |\bxi|^{1-|\alpha|} \quad \forall \alpha \in \NN^d, 
\end{gathered}
\end{equation}
with implicit constants independent of $\varkappa$. From this we may deduce that the function $\bxi \mapsto q(1,S_{\bj} (\xi,\tilde\mu_{\bj,\bm}(\bxi)))$ behaves on $\widetilde W_{\bj}$ like a symbol in $S^0(\RR^d)$, uniformly in $\bj \in \tZ^+$, $q \in \cQ_{\bj}$, $\bm \in \bM_{\bj}$.

Finally, by \eqref{eq:scaled_norm_xij_ders}, each function $\bxi \mapsto \chi_{+,\jr}(\mu^{(\jr)}/(\varkappa\|\xi\|_j))$ clearly behaves like a symbol in $S^0(\RR^d)$ on $\widetilde W_{\bj}$, uniformly in $\bj \in \tZ^+$ and $\jr \in E_{\bj}^c$; 

The above discussion thus shows that each factor in the right-hand side of \eqref{eq:new_symbol_qm} behaves on $\widetilde W_{\bj}$ like a symbol in $S^0(\RR^d)$, and moreover $\supp q_{\bm} \subseteq \widetilde W_{\bj}$, so indeed $q_{\bm} \in S^0(\RR^d)$, with bounds that are uniform in $\bj \in \tZ^+$, $q \in \cQ_{\bj}$, $\bm \in \bM_{\bj}$.
\end{proof}

Let us introduce an analogue of Definition \ref{df:properclassSmF} in order to describe the boundedness and support properties of the class of symbols obtained after an application of Proposition \ref{prp:chvar}.

\begin{df}
Let us call a \emph{proper class of symbols in $S^0(\RR^d)$} an indexed collection $\cQ = (\cQ_{\bj})_{\bj \in \tZ^+}$ of families $\cQ_{\bj} \subseteq S^0(\RR^d)$ of symbols such that:
\begin{itemize}
\item $\bigcup_{\bj \in \tZ^+} \cQ_{\bj}$ is a bounded subset of $S^0(\RR^d)$;
\item $\supp q \subseteq \widetilde W_{\bj}$ for all $\bj \in \tZ^+$ and $q \in \cQ_{\bj}$, where $\widetilde W_{\bj}$ is as in \eqref{eq:tWbj_def}.
\end{itemize}
\end{df}

We can now state an immediate consequence of Proposition \ref{prp:chvar}.

\begin{cor}
Let $\cQ = (\cQ_{\bj})_{\bj \in \tZ^+}$ be a proper class of symbols in $\Symb^0(1)$.
If $q \in \cQ_{\bj}$ for some $\bj \in \tZ^+$, then, with the notation of Proposition \ref{prp:chvar},
\[
\left\|\chr_{\overline{B}(0,4)} I[q](1,\cdot)\right\|_1 
\leq D_{\bj} \max_{\bm \in \bM_{\bj}} \left\|\chr_{B_{\bj}} I_{\bj,\bm}[q_{\bm}] \right\|_1 ,
\]
where
\begin{equation}\label{eq:Bbj_def}
B_{\bj} \defeq \{ \bx \in G \tc |x^{(\jr)}| \lesssim \pD_{j,\jr} \ \forall\jr\in\tN_0, \ |u^{(\jr)}| \lesssim \pT_{\bj,\jr} \ \forall\jr\in\tN \}.
\end{equation}
In addition, the indexed collection
\[
(\{ q_{\bm} \tc q \in \cQ_{\bj}, \ \bm \in \bM_{\bj} \})_{\bj \in \tZ^+}
\]
is a proper class of symbols in $S^0(\RR^d)$.
\end{cor}

The implicit constants in \eqref{eq:Bbj_def} are independent of $\bj \in \tZ^+$ and determined by those for which the inclusion
\[
\overline{B}(0,4) \subseteq \{ \bx \in G \tc |x^{(\jr)}| \lesssim 1 \ \forall \jr \in \tN_0, \ |u^{(\jr)}| \lesssim 1 \ \forall \jr \in \tN \}
\]
holds; their precise values are not important in the following discussion.

\smallskip

So, in place of \eqref{eq:est_FIOkernel}, we are effectively reduced to proving, for all $\vec\epsilon \in (0,1/2)^4$, bounds of the form
\begin{equation}\label{eq:est_FIOkernel_chv}
 D_{\bj} \left\|\chr_{B_{\bj}} I_{\bj,\bm}[q] \right\|_1 \lesssim_{\cQ,\vec\epsilon}
\lambda^{(d-1)/2 + \smallo(\vec\epsilon)}
\end{equation}
for all $\lambda \gg 1$ and $\bj \in \tZ(\lambda,\vec\epsilon)$, for all $\bm \in \bM_{\bj}$, and for all $q \in \cQ_{\bj}$, where $\cQ = (\cQ_{\bj})_{\bj \in \tZ^+}$ is a proper class of symbols in $S^0(\RR^d)$.

\subsection{Analysis of the phase function and its mixed Hessian}

Recall the notation \eqref{eq:flow_def} for the geodesic flow, and (with the notation from \eqref{eq:Sbj_chv} and \eqref{eq:tildemubjm}) set, for all $\bj \in \tZ^+$ and $\bm \in \bM_{\bj}$,
\begin{equation}\label{eq:new_flow}
\begin{aligned}
\invbreve \bx_{\bj,\bm}(\bxi) = (\invbreve x_{\bj,\bm}(\bxi),\invbreve u_{\bj,\bm}(\bxi)) &\defeq S_{\bj} \bx^t|_{t=1}(S_{\bj}(\xi,\tilde\mu_{\bj,\bm}(\bxi))),\\
\invbreve \bxi_{\bj,\bm}(\bxi) = (\invbreve \xi_{\bj,\bm}(\bxi),\invbreve \mu_{\bj,\bm}(\bxi)) &\defeq S_{\bj}^{-1} \bxi^t|_{t=1}(S_{\bj}(\xi,\tilde\mu_{\bj,\bm}(\bxi)));
\end{aligned}
\end{equation}
notice that
\[
\invbreve \mu_{\bj,\bm}(\bxi) = \tilde \mu_{\bj,\bm}(\bxi).
\]
Then, by \eqref{eq:phi_sum}, the phase functions $\phi_{\bj,\bm}$ from \eqref{eq:phi_bjm} can be written as
\begin{equation}\label{eq:phi_bjm_dec}
\phi_{\bj,\bm}(\bx,\bxi) = \sum_{\jr\in\tN_0} \phi_{\bj,\bm,\jr}(\bx,\bxi),
\end{equation}
where (if $d^{(0)} > 0$)
\[
\phi_{\bj,\bm,0}(\bx,\bxi) = (x^{(0)}-\invbreve x_{\bj,\bm}^{(0)}(\bxi)) \cdot \invbreve \xi_{\bj,\bm}^{(0)}(\bxi)
\]
and, for all $\jr\in\tN$,
\begin{equation}\label{eq:phi_bjm_comp}
\begin{split}
\phi_{\bj,\bm,\jr}(\bx,\bxi) &= (x^{(\jr)}- \invbreve x_{\bj,\bm}^{(\jr)}(\bxi)) \cdot \invbreve\xi_{\bj,\bm}^{(\jr)}(\bxi) + (u^{(\jr)} - \invbreve u_{\bj,\bm}^{(\jr)}(\bxi)) \cdot \tilde\mu_{\bj,\bm}^{(\jr)}(\bxi) \\
&\quad+ \frac{i}{4} \frac{\pT_{\bj,\jr}}{\pD_{j,\jr}^{2}} \left\langle \left|J^{(\jr)}_{\tilde \mu_{\bj,\bm}^{(\jr)}(\bxi)}\right| (x^{(\jr)}- \invbreve x_{\bj,\bm}^{(\jr)}(\bxi)), x^{(\jr)}- \invbreve x_{\bj,\bm}^{(\jr)}(\bxi) \right\rangle.
\end{split}
\end{equation}
Moreover, from \eqref{eq:symplectic_preservation} and \eqref{eq:new_flow}, it is not difficult to see that
\[
(\partial_{\bxi} \invbreve\bx_{\bj,\bm}(\bxi))^{\trn} \, \invbreve\bxi_{\bj,\bm}(\bxi) = 0,
\]
and therefore
\begin{equation}\label{eq:derbxi_phi_bjm}
\begin{split}
&\partial_{\bxi} \Re\phi_{\bj,\bm}(\bx,\bxi) \\
&= (\bx - \invbreve\bx_{\bj,\bm}(\bxi))^\trn \partial_{\bxi} \invbreve\bxi_{\bj,\bm}(\bxi) \\
&=\sum_{\jr \in \tN_0} (x^{(\jr)}- \invbreve x_{\bj,\bm}^{(\jr)}(\bxi))^\trn \partial_{\bxi} \invbreve\xi_{\bj,\bm}^{(\jr)}(\bxi) 
+ \sum_{\jr \in \tN} (u^{(\jr)} - \invbreve u_{\bj,\bm}^{(\jr)}(\bxi))^\trn \, \partial_{\bxi} \tilde\mu_{\bj,\bm}^{(\jr)}(\bxi) .
\end{split}
\end{equation}

It was already established in \eqref{eq:tildemu_symb} that the functions $\tilde\mu_{\bj,\bm}^{(\jr)}$ behave on $\widetilde W_{\bj}$ as symbols in $S^1(\RR^d)$. We shall now establish similar properties for the other quantities $\invbreve x_{\bj,\bm}^{(\jr)},\tilde \mu_{\bj,\bm}^{(\jr)} \cdot \invbreve u_{\bj,\bm}^{(\jr)},\invbreve \xi_{\bj,\bm}^{(\jr)}$ that appear in the expression for the phase function $\phi_{\bj,\bm}$. To this purpose, it is convenient to introduce, beside \eqref{eq:Ebj_def}, the notation
\[
E_{\bj}^+ \defeq \tN_0 \setminus E_{\bj}^c = \begin{cases}
E_{\bj} &\text{if } d^{(0)} = 0,\\
\{0\} \cup E_{\bj} &\text{if } d^{(0)} > 0.
\end{cases}
\]

\begin{prp}\label{prp:new_flow_symbprop}
With the notation from \eqref{eq:jstar_max}, Proposition \ref{prp:chvar} and \eqref{eq:new_flow}, for all $\bj \in \tZ^+$, for all $\bm \in \bM_{\bj}$, $\alpha \in \NN^{d}$ and $\bxi \in \dddot W_{\bj}$,
\begin{equation}\label{eq:new_flow_symbprop}
\begin{aligned}
\left|\partial_{\bxi}^\alpha \invbreve x_{\bj,\bm}^{(\jr)}(\bxi)\right| &\lesssim_{\alpha} \pD_{j,\jr}^2 |\bxi|^{-|\alpha|} &&\forall \jr \in E_{\bj}^+,\\
\left|\partial_{\bxi}^\alpha \invbreve x_{\bj,\bm}^{(\jr)}(\bxi)\right| &\lesssim_{\alpha,\varkappa} \frac{\pD_{j,\jr}^2}{\pT_{\bj,\jr}} |\bxi|^{-|\alpha|} &&\forall \jr \in E_{\bj}^c,\\
\left|\partial_{\bxi}^\alpha (\tilde\mu^{(\jr)}_{\bj,\bm}(\bxi) \cdot \invbreve u_{\bj,\bm}^{(\jr)}(\bxi))\right| &\lesssim_{\alpha,\varkappa} \pD_{j,\jr}^2 |\bxi|^{1-|\alpha|} &&\forall \jr \in \tN,\\
\left|\partial_{\bxi}^\alpha \invbreve \xi_{\bj,\bm}^{(\jr)}(\bxi)\right| &\lesssim_{\alpha} |\bxi|^{1-|\alpha|} &&\forall \jr \in \tN_0.
\end{aligned}
\end{equation}
where the implicit constants are uniform in $\bj,\bm$.
\end{prp}
\begin{proof}
From the expressions in \eqref{eq:flow_2step_prod} for the components of the geodesic flow, together with those in \eqref{eq:new_flow}, \eqref{eq:Sbj_chv}, \eqref{eq:scaled_norm_xij} and \eqref{eq:tildemubjm} for the change of variables, we see that (if $d^{(0)} > 0$)
\begin{equation}\label{eq:newflow_0}
\invbreve x_{\bj,\bm}^{(0)}(\bxi) = \pD_{j,0}^2 \frac{\xi^{(0)}}{\|\xi\|_j}, \qquad \invbreve\xi_{\bj,\bm}^{(0)}(\bxi) = \xi^{(0)};
\end{equation}
moreover, with the notation $\tilde\vartheta_{\jr,\bj,\bm}(\bxi)$ from \eqref{eq:tth_def} and
\begin{equation}\label{eq:invbrevetheta}
\invbreve J_{\jr,\bj,\bm}(\bxi) \defeq J^{(\jr)}_{\tilde\vartheta_{\jr,\bj,\bm}(\bxi)} = \begin{cases}
\pT_{\bj,\jr} \, J^{(\jr)}_{\mu^{(\jr)}/\|\xi\|_{j}} &\text{if } \jr \in E_{\bj},\\[.5em]
J^{(\jr)}_{\bm_\jr +\mu^{(\jr)}/\|\xi\|_j} &\text{if } \jr \in E_{\bj}^c,
\end{cases}
\end{equation}
we can write, for all $\jr \in \tN$,
\begin{equation}\label{eq:newflow_E}
\begin{aligned}
\invbreve x_{\bj,\bm}^{(\jr)}(\bxi) &= \pD_{j,\jr}^2 \frac{\exp( \invbreve J_{\jr,\bj,\bm}(\bxi)) - I}{\invbreve J_{\jr,\bj,\bm}(\bxi)} \frac{\xi^{(\jr)}}{\|\xi\|_j}, \\
\invbreve\xi_{\bj,\bm}^{(\jr)}(\bxi) &= \frac{1}{2}(\exp(\invbreve J_{\jr,\bj,\bm}(\bxi))+I) \xi^{(\jr)} ,\\
\tilde\mu_{\bj,\bm}^{(\jr)}(\bxi) \cdot \invbreve u_{\bj,\bm}^{(\jr)}(\bxi) &= \pD_{j,\jr}^2 \frac{|\xi^{(\jr)}|^2}{2 \|\xi\|_j} \left[ 1 - \left\langle \frac{\sinh(\invbreve J_{\jr,\bj,\bm}(\bxi) )}{\invbreve J_{\jr,\bj,\bm}(\bxi)} \frac{ \xi^{(\jr)}}{|\xi^{(\jr)}|}, \frac{ \xi^{(\jr)}}{|\xi^{(\jr)}|} \right\rangle \right] .
\end{aligned}
\end{equation}

From the above expressions for $\invbreve x_{\bj,\bm}^{(\jr)},\tilde\mu^{(\jr)}_{\bj,\bm} \cdot \invbreve u_{\bj,\bm}^{(\jr)},\invbreve \xi_{\bj,\bm}^{(\jr)}$, by using the derivative bounds for $\bxi \mapsto \|\xi\|_j$, $\tilde\vartheta_{\jr,\bj,\bm}$, $\tilde\mu_{\bj,\bm}^{(\jr)}$ from \eqref{eq:scaled_norm_xij_ders}, \eqref{eq:tth_bds} and \eqref{eq:tildemu_symb}, one readily derives the bounds \eqref{eq:new_flow_symbprop}; in the case $\jr \in E_{\bj}^c$, one also needs to exploit that, by the M\'etivier condition,
\begin{equation}\label{eq:invbreveJ_bnd}
\|\invbreve J_{\jr,\bj,\bm}(\bxi)\| \simeq |\tilde\vartheta_{\jr,\bj,\bm}(\bxi)| \simeq \pT_{\bj,\jr} \gtrsim_\varkappa 1,
\end{equation}
as well as the almost-periodicity property from Lemma \ref{lem:der_modJmu}\ref{en:der_modJmu_nonmod}
in order to obtain uniform estimates.
\end{proof}

Notice from \eqref{eq:derbxi_phi_bjm} that the mixed (space-frequency) Hessian of the real part of the phase function $\phi_{\bj,\bm}$ is given by
\begin{equation}\label{eq:mixedhessian_real}
\partial_{\bxi} \nabla_{\bx} \Re \phi_{\bj,\bm}(\bx,\bxi) = \partial_{\bxi} \invbreve\bxi_{\bj,\bm}(\bxi).
\end{equation}
We now discuss certain nondegeneracy properties of submatrices of $\partial_{\bxi} \invbreve\bxi_{\bj,\bm}(\bxi)$, which will be crucial in what follows; this discussion will also allow us to fix the constant $\varkappa \in (0,1]$ from \eqref{eq:Ebj_def}.

For convenience, for $\xi \in \RR^{d_1} = \prod_{\jr \in \tN_0} \RR^{d_1^{(\jr)}}$ and $\bj \in \tZ^+$, we introduce the notation
\begin{equation}\label{eq:Exi_coord_split}
\xi^{[E_{\bj}^+]} \defeq (\xi^{(\jr)})_{\jr \in E_{\bj}^+}, \qquad \xi^{[E_{\bj}^c]} \defeq (\xi^{(\jr)})_{\jr \in E_{\bj}^c}.
\end{equation}
In other words, for any $\xi \in \RR^{d_1}$, the pair $(\xi^{[E_{\bj}^+]},\xi^{[E_{\bj}^c]})$ is simply a regrouping and reordering of the components of $\xi$. Correspondingly, we shall write, for all $\bj \in \tZ^+$ and $\bm \in \bM_{\bj}$,
\begin{equation}\label{eq:hatxiEt}
\invbreve\xi_{\bj,\bm}^{[E]}(\bxi) \defeq (\invbreve\xi_{\bj,\bm}^{(\jr)}(\bxi))_{\jr \in E_{\bj}^+}.
\end{equation}
Further, recall the definition of $\tau_{\bj,\jr}$ for $\jr \in \tN$ from \eqref{eq:jstar_max}, and set
\begin{equation}\label{eq:taubj0}
\tau_{\jr,0} \defeq 0 \qquad\text{when } d^{(0)}>0,
\end{equation}
so that $\tau_{\bj,\jr}$ is defined for all $\jr \in \tN_0$ and $\bj \in \tZ^+$.

\begin{lem}
For all $\bj \in \tZ^+$ and all $\bm \in \bM_{\bj}$,
for all $\jr \in E_{\bj}^+$, for all $\bxi \in \dddot W_{\bj}$,
\begin{equation}\label{eq:der_newflowxi}
\begin{aligned}
\partial_{\xi^{(\jr)}} \invbreve\xi_{\bj,\bm}^{(\jr)}(\bxi) &= I + O(\pT_{\bj,\jr}), \\
 \partial_{\xi^{(\jr')}} \invbreve\xi_{\bj,\bm}^{(\jr)}(\bxi) &= O(\pT_{\bj,\jr}) \quad \forall \jr' \in \tN_0 \setminus \{\jr\},
\end{aligned}
\end{equation}
with implicit constants uniform in $\bj,\bm$ and independent of $\varkappa$.
As a consequence, with the notation \eqref{eq:Exi_coord_split}-\eqref{eq:hatxiEt}, we also have
\begin{equation}\label{eq:der_newflowxi_EEc}
\begin{aligned}
\partial_{\xi^{[E_{\bj}^+]}} \invbreve\xi_{\bj,\bm}^{[E]}(\bxi) &= I + O\left(\max_{\jr \in E_{\bj}}\pT_{\bj,\jr}\right),\\ 
\partial_{\xi^{[E_{\bj}^c]}} \invbreve\xi_{\bj,\bm}^{[E]}(\bxi) &= O\left(\max_{\jr \in E_{\bj}}\pT_{\bj,\jr}\right),
\end{aligned}
\end{equation}
with implicit constants uniform in $\bj,\bm$ and independent of $\varkappa$.
In addition,
\begin{equation}\label{eq:der_newflowxi_mu}
\partial_{\mu^{(\jr')}} \invbreve\xi_{\bj,\bm}^{(\jr)}(\bxi) = 0 \qquad\forall \jr' \in \tN \setminus \{\jr\}.
\end{equation}
\end{lem}
\begin{proof}
Recall that, by \eqref{eq:invbrevetheta}-\eqref{eq:newflow_E}, for all $\jr \in E_{\bj}$,
\begin{equation}\label{eq:newflow_E_recap}
\invbreve\xi_{\bj,\bm}^{(\jr)}(\bxi) = \frac{1}{2}(\exp(\invbreve J_{\jr,\bj}(\bxi))+I) \xi^{(\jr)} , \qquad \invbreve J_{\jr,\bj}(\bxi) \defeq \pT_{\bj,\jr} J^{(\jr)}_{\mu^{(\jr)}/\|\xi\|_{j}}
\end{equation}
Thus, by \eqref{eq:scaled_norm_xij_ders} and homogeneity considerations,
\begin{equation}\label{eq:newflow_E_recap_der}
\begin{split}
\partial_{\xi^{(\jr)}}\invbreve\xi_{\bj,\bm}^{(\jr)}(\bxi) 
&= \frac{1}{2}(\exp(\invbreve J_{\jr,\bj}(\bxi))+I) 
+ \frac{\pT_{\bj,\jr}}{2} \exp(\invbreve J_{\jr,\bj}(\bxi)) J^{(\jr)}_{\mu^{(\jr)}} \xi^{(\jr)} \partial_{\xi^{(\jr)}} (\|\xi\|_j^{-1}) \\
&= I + O(\pT_{\bj,\jr}), \\[.5em]
\partial_{\xi^{(\jr')}}\invbreve\xi_{\bj,\bm}^{(\jr)}(\bxi) 
&= \frac{\pT_{\bj,\jr}}{2} \exp(\invbreve J_{\jr,\bj}(\bxi)) J^{(\jr)}_{\mu^{(\jr)}} \xi^{(\jr)} \partial_{\xi^{(\jr')}} (\|\xi\|_j^{-1}) 
= O(\pT_{\bj,\jr}) \ \ \forall \jr' \in \tN_0 \setminus \{ \jr \}.
\end{split}
\end{equation}
On the other hand, if $d^{(0)} > 0$ and $\jr = 0$, by \eqref{eq:newflow_0},
\[
\invbreve\xi_{\bj,\bm}^{(0)}(\bxi) = \xi^{(0)}, \qquad\partial_{\xi^{(0)}} \invbreve\xi_{\bj,\bm}^{(0)}(\bxi) = I, \qquad \partial_{\xi^{(\jr')}} \invbreve\xi_{\bj,\bm}^{(0)}(\bxi) = 0 \ \ \forall \jr' \in \tN.
\]
In light of \eqref{eq:taubj0}, this proves \eqref{eq:der_newflowxi}, and \eqref{eq:der_newflowxi_EEc} is an immediate consequence.

Finally, \eqref{eq:der_newflowxi_mu} immediately follows from the above expressions for $\invbreve\xi_{\bj,\bm}^{(\jr)}$, which show that $\invbreve\xi_{\bj,\bm}^{(\jr)}$ is independent of $\mu^{(\jr')}$ if $\jr \neq \jr'$.
\end{proof}

Let $S^{d-1}$ denote the unit sphere in $\RR^d$.
We define, for all $\bj \in \tZ^+$ and $\bm \in \bM_{\bj}$,
\begin{equation}\label{eq:invbrevebxibjmE}
\invbreve\bxi_{\bj,\bm}^{[E]}(\bxi) \defeq (\invbreve\xi_{\bj,\bm}^{[E]}(\bxi),\tilde \mu_{\bj,\bm}(\bxi))
\end{equation}
and, for all $\breve\bxi \in S^{d-1}$,
\begin{equation}\label{eq:suitableVsets}
\cV_{\bj,\breve\bxi} \defeq \left\{ V \subseteq S^{d-1} \tc \# V = \sum_{\jr \in E_{\bj}^+} d_1^{(\jr)} + d_2,\ \breve\bxi \in V \right\} .
\end{equation}
Notice that, for all $V \in \cV_{\bj,\breve\bxi}$, up to ordering the elements of $V$, we can think of 
\[
(\partial_{\bxi}\invbreve\bxi_{\bj,\bm}^{[E]}(\breve\bxi) \omega)_{\omega \in V} 
= ((\omega\cdot \nabla_{\bxi})\invbreve\bxi_{\bj,\bm}^{[E]}(\breve\bxi))_{\omega \in V}
\]
as a square matrix of size $\sum_{\jr \in E_{\bj}^+} d_1^{(\jr)} + d_2$; the absolute value of the determinant
\begin{equation}\label{eq:absdetV}
\left|\det\left(\partial_{\bxi}\invbreve\bxi_{\bj,\bm}^{[E]}(\breve\bxi) \omega\right)_{\omega \in V}\right|
\end{equation}
of such matrix does not depend on the ordering of $V$, and is therefore a well-defined quantity.
\smallskip

In the following Proposition \ref{prp:lowerbd_det} we shall establish some lower bounds for the determinants \eqref{eq:absdetV}, which will become crucial for the estimation of the oscillatory integrals $I_{\bj,\bm}[A](\bx)$ defined in \eqref{eq:Ibjm_def} and appearing in our target estimate \eqref{eq:est_FIOkernel_chv}. 
Namely, as discussed in Section \ref{ss:multiscale_SSS} below, after a frequency decomposition and subsequent linearisation of the phase function, the bounds \eqref{eq:lowerbd_det} and \eqref{eq:lowerbd_det_2} will allow us to choose a suitable set $V$ of directions for the integrations by parts in the integrals \eqref{eq:Ibjm_def}; the Jacobian determinant \eqref{eq:absdetV} arising from the subsequent change of variables will then have the right size compared to the quantity $D_{\bj}$ from \eqref{eq:Dbj_def}, which also appears in the target estimate \eqref{eq:est_FIOkernel_chv}.

The proof of the determinant bounds in Proposition \ref{prp:lowerbd_det} will also determine how small we have to choose the constant $\varkappa$ from \eqref{eq:Ebj_def}, which sets the threshold between ``elliptic'' and ``nonelliptic'' factors. Indeed, formulas \eqref{eq:der_newflowxi}-\eqref{eq:der_newflowxi_EEc} already indicate that the quantity $\max_{\jr \in E_{\bj}} \pT_{\bj,\jr}$ must be sufficiently small to ensure that certain matrices appearing in \eqref{eq:absdetV} are nondegenerate, and $\max_{\jr \in E_{\bj}} \pT_{\bj,\jr} \lesssim \varkappa$ by \eqref{eq:Ebj_def}.

Notice that the set of directions $V \subseteq S^{d-1}$ in \eqref{eq:absdetV} need not span the whole $\RR^d$; this constitutes an important difference from the basic method of \cite{SSS} for the estimate of oscillatory integrals with real phase functions, where the directions chosen for the integrations by parts form a basis of $\RR^d$.
Thus, while in \cite{SSS} the focus is on the nondegeneracy of the full mixed Hessian of the phase function, here instead we focus on the determinants \eqref{eq:absdetV}, which only involve certain square submatrices of the mixed Hessian \eqref{eq:mixedhessian_real} of the real part of the phase function $\phi_{\bj,\bm}$ appearing in our oscillatory integrals \eqref{eq:Ibjm_def}.

More precisely, recall from \eqref{eq:mixedhessian_real} that $\partial_{\bxi} \nabla_{\bx} \Re \phi_{\bj,\bm} = \partial_{\bxi}\invbreve\bxi_{\bj,\bm}$, where $\invbreve\bxi_{\bj,\bm}$ is defined in \eqref{eq:new_flow}. On the other hand, from \eqref{eq:hatxiEt} and \eqref{eq:invbrevebxibjmE}, we see that the expression $\invbreve\bxi_{\bj,\bm}^{[E]}$ appearing in \eqref{eq:absdetV} includes all the second-layer components of $\invbreve\bxi_{\bj,\bm}$, but only those first-layer components $\invbreve\xi_{\bj,\bm}^{(\jr)}$ with $\jr \in E_{\bj}^+$ (i.e., the components along the ``elliptic'' factors, including $\jr=0$ when $d^{(0)}>0$). Correspondingly, in the proof of Proposition \ref{prp:SSS_est_JacDet} below, integrations by parts shall be used only to control the size of the oscillatory integrals \eqref{eq:Ibjm_def} in the entire second-layer space variable $u$ and in the first-layer space variables $x^{(\jr)}$ with $\jr \in E_{\bj}^+$.

Instead, the size in the remaining first-layer space variables $x^{(\jr)}$ for $\jr\in E_{\bj}^c$ (corresponding to the ``nonelliptic'' factors) shall be controlled via the ``Gaussian decay'' of the term $e^{i\phi_{\bj,\bm}(\bx,\bxi)}$ in \eqref{eq:Ibjm_def}, due to the imaginary part of the phase function $\phi_{\bj,\bm}$. Namely, in light of \eqref{eq:phi_bjm_dec}-\eqref{eq:phi_bjm_comp} and the M\'etivier condition,
\[
|e^{i\phi_{\bj,\bm}(\bx,\bxi)}| \leq e^{-\Im\phi_{\bj,\bm,\jr}(\bx,\bxi)} \leq \exp\left(-c \frac{\pT_{\bj,\jr}}{\pD_{j,\jr}^{2}} | \tilde \mu_{\bj,\bm}^{(\jr)}(\bxi) | | x^{(\jr)} - \invbreve x_{\bj,\bm}^{(\jr)}(\bxi) |^2 \right)
\]
for an appropriate constant $c \in \Rpos$. After the linearisation of the phase function, this estimate will provide an effective localisation in $x^{(\jr)}$, because $\pT_{\bj,\jr} \gtrsim_\varkappa 1$ for $\jr \in E_{\bj}^c$; see Proposition \ref{prp:second_gaussian_loc} below for details.

Interestingly enough, while the full mixed Hessian $\partial_{\bxi} \nabla_{\bx} \phi_{\bj,\bm}$ of the phase function will not play a direct role in our later estimates, Proposition \ref{prp:lowerbd_det} effectively identifies a square submatrix of $\partial_{\bxi} \nabla_{\bx} \Re \phi_{\bj,\bm}$ whose determinant is comparable in modulus to that of the whole $\partial_{\bxi} \nabla_{\bx} \phi_{\bj,\bm}$; see Remark \ref{rem:mixedhessian} on this.

\begin{prp}\label{prp:lowerbd_det}
Provided the constant $\varkappa \in (0,1]$ from \eqref{eq:Ebj_def} is chosen sufficiently small, the following estimates hold.
For all $\bj \in \tZ^+$, all $\bm \in \bM_{\bj}$ and all unit vectors $\breve\bxi \in \dddot W_{\bj}$,
\begin{equation}\label{eq:lowerbd_det}
\sup_{V \in \cV_{\bj,\breve\bxi}} \left| \det\left(\partial_{\bxi} \invbreve\bxi_{\bj,\bm}^{[E]}(\breve\bxi)\omega\right)_{\omega \in V}\right|
 \gtrsim \frac{1+\sum_{\jr \in E_{\bj}^c} \pT_{\bj,\jr} \sum_{\jr \in E_{\bj}^c} \pD_{j,\jr}^2}{\prod_{\jr \in E_{\bj}^c} \pT_{\bj,\jr}^{d_2^{(\jr)}}}
\end{equation}
and
\begin{multline}\label{eq:lowerbd_det_2}
\sup_{V \in \cV_{\bj,\breve\bxi}}
\prod_{\jr \in E_{\bj}^c} \left(\frac{\pD_{j,\jr}}{\pT_{\bj,\jr}^{1/2}}\right)^{d_2^{(\jr)}-\#(V \cap \lie{g}_2^{(\jr)})}
\left| \det\left(\partial_{\bxi} \invbreve\bxi_{\bj,\bm}^{[E]}(\breve\bxi)\omega\right)_{\omega \in V}\right|\\
 \gtrsim_{\varkappa} \frac{1+\sum_{\jr \in E_{\bj}^c} \pD_{j,\jr} \pT_{\bj,\jr}^{1/2} \sum_{\jr \in E_{\bj}^c} \pD_{j,\jr}^2}{\prod_{\jr \in E_{\bj}^c} \pT_{\bj,\jr}^{d_2^{(\jr)}}}.
\end{multline}
\end{prp}
\begin{proof}
Let $\bj \in \tZ^+$, $\bm \in \bM_{\bj}$ and $\breve\bxi \in S^{d-1} \cap \dddot W_{\bj}$ be fixed throughout.

Notice that, by \eqref{eq:tildemubjm}, for all $\jr,\bar\jr \in \tN$,
\begin{equation}\label{eq:der_tildemu_mu}
\partial_{\mu^{(\bar\jr)}} \tilde\mu_{\bj,\bm}^{(\jr)}(\bxi) =
\begin{cases}
I &\text{if } \jr = \bar\jr \in E_{\bj},\\
\pT_{\bj,\jr}^{-1} I &\text{if } \jr=\bar\jr \in E_{\bj}^c,\\
0 &\text{otherwise.}
\end{cases}
\end{equation}
Set moreover 
\[
\lie{g}_1^{[E_{\bj}^+]} \defeq \bigoplus_{\jr \in E_{\bj}^+} \lie{g}_1^{(\jr)}, 
\quad \lie{g}_1^{[E_{\bj}^c]} \defeq \bigoplus_{\jr \in E_{\bj}^c} \lie{g}_1^{(\jr)},
\quad \lie{g}_2^{[E_{\bj}]} \defeq \bigoplus_{\jr \in E_{\bj}} \lie{g}_2^{(\jr)},
\quad \lie{g}_2^{[E_{\bj}^c]} \defeq \bigoplus_{\jr \in E_{\bj}^c} \lie{g}_2^{(\jr)};
\]
we shall think of $\lie{g}_1^{[E_{\bj}^+]},\lie{g}_1^{[E_{\bj}^c]},\lie{g}_2^{[E_{\bj}]},\lie{g}_2^{[E_{\bj}^c]}$ as subspaces of $\lie{g} = \RR^d$.
For convenience, we also split the $\mu$ coordinates, by setting
\begin{equation}\label{eq:mu_Ebj}
\mu^{[E_{\bj}]} \defeq (\mu^{(\jr)})_{\jr \in E_{\bj}}, \qquad \mu^{[E_{\bj}^c]} \defeq (\mu^{(\jr)})_{\jr \in E_{\bj}^c},
\end{equation}
and correspondingly
\[
\tilde\mu_{\bj,\bm}^{[E]}(\bxi) \defeq (\tilde\mu_{\bj,\bm}^{(\jr)}(\bxi))_{\jr \in E_{\bj}}, \qquad \tilde\mu_{\bj,\bm}^{[E^c]}(\bxi) \defeq (\tilde\mu_{\bj,\bm}^{(\jr)}(\bxi))_{\jr \in E_{\bj}^c}.
\]
Notice that $\tilde\mu_{\bj,\bm}^{[E]}(\bxi) = \mu^{[E_{\bj}]}$ by \eqref{eq:tildemubjm}.

\smallskip

Assume first that $E_{\bj}^+ \neq \emptyset$.
Let us choose a set of unit vectors $V_0 \subseteq \RR^d$ obtained by combining $\breve\bxi = (\breve\xi,\breve\mu)$ with an orthonormal basis of $\breve\bxi^\perp \cap \lie{g}_1^{[E_{\bj}^+]}$ and one of $\lie{g}_2^{(\jr)}$ for each $\jr \in \tN$.
Notice that, since the unit vector $\breve\bxi \in \dddot W_{\bj}$ has a nonzero component along $\lie{g}_1^{[E_{\bj}^+]}$ by \eqref{eq:dWbj_def}, the space $\breve\bxi^\perp \cap \lie{g}_1^{[E_{\bj}^+]}$ has codimension $1$ in $\lie{g}_1^{[E_{\bj}^+]}$, thus
$V_0 \in \cV_{\bj,\breve\bxi}$ by \eqref{eq:suitableVsets}.
As a matter of fact, $\breve\bxi^\perp \cap \lie{g}_1^{[E_{\bj}^+]} = (\breve\xi,0)^\perp \cap \lie{g}_1^{[E_{\bj}^+]}$, because $\lie{g}_1^{[E_{\bj}^+]} \subseteq \lie{g}_1 \perp \lie{g}_2$.
In addition, $\RR \breve\bxi + \lie{g}_2 = \RR (\breve\xi,0) + \lie{g}_2$, and the determinant $\left| \det\left(\partial_{\bxi} \invbreve\bxi_{\bj,\bm}^{[E]}(\breve\bxi)\omega\right)_{\omega \in V_{0}}\right|$ does not change if we modify our set $V_0$ by replacing the vector $\breve\bxi$ in it with $(\breve\xi,0)$.
Then
\[
\Span V_0 = \left((\breve\xi,0)^\perp \cap \lie{g}_1^{[E_{\bj}^+]}\right) + \RR (\breve\xi,0) + \lie{g}_2^{[E_{\bj}^c]} + \lie{g}_2^{[E_{\bj}]},
\]
and, making also use of the notation from \eqref{eq:Exi_coord_split}, applied to $\breve\xi$, we see that
\[\begin{split}
&\left| \det(\partial_{\bxi} \invbreve\bxi_{\bj,\bm}^{[E]}(\breve\bxi)\omega)_{\omega \in V_0})\right| \\
&=
\left|\det\left( \begin{array}{c|c|c|c} 
\rule[-3ex]{0pt}{6ex}\left.\partial_{\xi^{[E_{\bj}^+]}} \invbreve\xi_{\bj,\bm}^{[E]}(\breve\bxi)\right|_{(\breve\xi^{[E_{\bj}^+]})^\perp} & \partial_{\xi} \invbreve\xi_{\bj,\bm}^{[E]}(\breve\bxi) \breve\xi & \partial_{\mu^{[E_{\bj}^c]}} \invbreve\xi_{\bj,\bm}^{[E]}(\breve\bxi) & \partial_{\mu^{[E_{\bj}]}} \invbreve\xi_{\bj,\bm}^{[E]}(\breve\bxi) \\\hline
\rule[-3ex]{0pt}{7ex}\left.\partial_{\xi^{[E_{\bj}^+]}} \tilde\mu_{\bj,\bm}^{[E^c]}(\breve\bxi)\right|_{(\breve\xi^{[E_{\bj}^+]})^\perp} & \partial_{\xi} \tilde\mu_{\bj,\bm}^{[E^c]}(\breve\bxi) \breve\xi & \partial_{\mu^{[E_{\bj}^c]}} \tilde\mu_{\bj,\bm}^{[E^c]}(\breve\bxi) & \partial_{\mu^{[E_{\bj}]}} \tilde\mu_{\bj,\bm}^{[E^c]}(\breve\bxi) \\\hline
\rule{0pt}{4ex}\left.\partial_{\xi^{[E_{\bj}^+]}} \tilde\mu_{\bj,\bm}^{[E]}(\breve\bxi)\right|_{(\breve\xi^{[E_{\bj}^+]})^\perp} & \partial_{\xi} \tilde\mu_{\bj,\bm}^{[E]}(\breve\bxi) \breve\xi & \partial_{\mu^{[E_{\bj}^c]}} \tilde\mu_{\bj,\bm}^{[E]}(\breve\bxi) & \partial_{\mu^{[E_{\bj}]}} \tilde\mu_{\bj,\bm}^{[E]}(\breve\bxi)
\end{array} \right) \right| \\
&=
\left|\det\left( \begin{array}{c|c|c|c} 
\rule[-3ex]{0pt}{6ex}\left.\partial_{\xi^{[E_{\bj}^+]}} \invbreve\xi_{\bj,\bm}^{[E]}(\breve\bxi)\right|_{(\breve\xi^{[E_{\bj}^+]})^\perp} & \partial_{\xi} \invbreve\xi_{\bj,\bm}^{[E]}(\breve\bxi) \breve\xi & 0 & * \\\hline
\rule[-1.8ex]{0pt}{4.4ex}* & * & \partial_{\mu^{[E_{\bj}^c]}} \tilde\mu_{\bj,\bm}^{[E^c]}(\breve\bxi) & 0 \\\hline
0 & 0 & 0 & I
\end{array} \right) \right| \\
&= \prod_{\jr \in E_{\bj}^c} \pT_{\bj,\jr}^{-d_2^{(\jr)}}
\left|\det\left( \begin{array}{c|c} 
\left.\partial_{\xi^{[E_{\bj}^+]}} \invbreve\xi_{\bj,\bm}^{[E]}(\breve\bxi)\right|_{(\breve\xi^{[E_{\bj}^+]})^\perp} & \partial_{\xi} \invbreve\xi_{\bj,\bm}^{[E]}(\breve\bxi) \breve\xi
\end{array} \right) \right|,
\end{split}\]
where we also used \eqref{eq:tildemubjm}, \eqref{eq:der_newflowxi_mu} and \eqref{eq:der_tildemu_mu}.
Now,
\[
\partial_{\xi} \invbreve\xi_{\bj,\bm}^{[E]}(\breve\bxi) \breve\xi = \partial_{\xi^{[E_{\bj}^+]}} \invbreve\xi_{\bj,\bm}^{[E]}(\breve\bxi) \breve\xi^{[E_{\bj}^+]} + \partial_{\xi^{[E_{\bj}^c]}} \invbreve\xi_{\bj,\bm}^{[E]}(\breve\bxi) \breve\xi^{[E_{\bj}^c]},
\]
and therefore, by \eqref{eq:der_newflowxi_EEc},
\[\begin{split}
&\left|\det\left( \begin{array}{c|c} 
\partial_{\xi^{[E_{\bj}^+]}} \invbreve\xi_{\bj,\bm}^{[E]}(\breve\bxi)|_{(\breve\xi^{[E_{\bj}]})^\perp} & \partial_{\xi} \invbreve\xi_{\bj,\bm}^{[E]}(\breve\bxi) \breve\xi
\end{array} \right)\right| \\
&= \left|\det\left( \begin{array}{c|c} 
\partial_{\xi^{[E_{\bj}^+]}} \invbreve\xi_{\bj,\bm}^{[E]}(\breve\bxi)|_{(\breve\xi^{[E_{\bj}^+]})^\perp} & \partial_{\xi^{[E_{\bj}^+]}} \invbreve\xi_{\bj,\bm}^{[E]}(\breve\bxi) \breve\xi^{[E_{\bj}^+]}
\end{array} \right) + O\left(\max_{\jr \in E_{\bj}}\pT_{\bj,\jr}\right)\right|\\
&= |\breve\xi^{[E_{\bj}^+]}| \left|\det\left( \partial_{\xi^{[E_{\bj}^+]}} \invbreve\xi_{\bj,\bm}^{[E]}(\breve\bxi) \right)\right| + O\left(\max_{\jr \in E_{\bj}}\pT_{\bj,\jr}\right) \\
&\simeq 1 + O\left(\max_{\jr \in E_{\bj}}\pT_{\bj,\jr}\right),
\end{split}\]
where we also used that $|\breve\xi^{[E_{\bj}^+]}| \simeq 1$ by Remark \ref{rem:Wtripledot}, and all the implicit constants are independent of $\varkappa$. Recall that in \eqref{eq:Ebj_def} we assumed that
\begin{equation}\label{eq:elliptic_small}
\max_{\jr \in E_{\bj}}\pT_{\bj,\jr} \leq 16 \varkappa \sqrt{\# \tN_0}.
\end{equation}
So, if $\varkappa$ is chosen sufficiently small, we may conclude that
\begin{multline}\label{eq:lowerbd_det_V0}
\prod_{\jr \in E_{\bj}^c} \left(\frac{\pD_{j,\jr}}{\pT_{\bj,\jr}^{1/2}}\right)^{d_2^{(\jr)}-\#(V_0 \cap \lie{g}_2^{(\jr)})}
\left| \det\left(\partial_{\bxi} \invbreve\bxi_{\bj,\bm}^{[E]}(\breve\bxi)\omega\right)_{\omega\in V_0}\right| \\
=
\left| \det\left(\partial_{\bxi} \invbreve\bxi_{\bj,\bm}^{[E]}(\breve\bxi)\omega\right)_{\omega\in V_0}\right| \simeq 
\frac{1}{\prod_{\jr \in E_{\bj}^c} \pT_{\bj,\jr}^{d_2^{(\jr)}}} ;
\end{multline}
the first equality in \eqref{eq:lowerbd_det_V0} is simply due to the fact that, by construction,
\[
\#(V_{0} \cap \lie{g}_2^{(\jr)}) = d_2^{(\jr)} \ \forall \jr \in E_{\bj}^c.
\]

In light of \eqref{eq:lowerbd_det_V0}, in order to conclude the proof of \eqref{eq:lowerbd_det} and \eqref{eq:lowerbd_det_2} in the case $E_{\bj}^+ \neq \emptyset$, it will be enough to show that, for any $\bar\jr \in E_{\bj}^c$, there exists $V_{\bar\jr} \in \cV_{\bj,\breve\bxi}$ such that
\begin{equation}\label{eq:lowerbd_det_ellbarjr}
\left| \det\left(\partial_{\bxi} \invbreve\bxi_{\bj,\bm}^{[E]}(\breve\bxi)\omega\right)_{\omega \in V_{\bar\jr}}\right|
 \gtrsim \frac{\pT_{\bj,\bar\jr} \sum_{\jr \in E_{\bj}^c} \pD_{j,\jr}^2}{\prod_{\jr \in E_{\bj}^c} \pT_{\bj,\jr}^{d_2^{(\jr)}}}
\end{equation}
and
\begin{equation}\label{eq:lowerbd_det_2_jr}
\prod_{\jr \in E_{\bj}^c} \left(\frac{\pD_{j,\jr}}{\pT_{\bj,\jr}^{1/2}}\right)^{d_2^{(\jr)}-\#(V_{\bar\jr} \cap \lie{g}_2^{(\jr)})}
\left| \det\left(\partial_{\bxi} \invbreve\bxi_{\bj,\bm}^{[E]}(\breve\bxi)\omega\right)_{\omega \in V_{\bar\jr}}\right|\\
 \gtrsim_{\varkappa} \frac{\pD_{j,\bar\jr} \pT_{\bj,\bar\jr}^{1/2} \sum_{\jr \in E_{\bj}^c} \pD_{j,\jr}^2}{\prod_{\jr \in E_{\bj}^c} \pT_{\bj,\jr}^{d_2^{(\jr)}}}.
\end{equation}

Now, the estimate in \eqref{eq:lowerbd_det_V0} already implies \eqref{eq:lowerbd_det_ellbarjr} and \eqref{eq:lowerbd_det_2_jr}, with $V_{\bar\jr} = V_0$, for those $\bar\jr \in E_{\bj}^c$ such that
\begin{equation}\label{eq:barjr_small_cond}
\pT_{\bj,\bar\jr} \sum_{\jr \in E_{\bj}^c} \pD_{j,\jr}^2 \leq C,
\end{equation}
where $C \in [1,\infty)$ is a suitably large constant to be fixed later. Indeed, for any $\bar\jr \in E_{\bj}^c$, the condition \eqref{eq:barjr_small_cond} implies that
\[
\pD_{j,\bar\jr} \pT_{\bj,\bar\jr}^{1/2} \sum_{\jr \in E_{\bj}^c} \pD_{j,\jr}^2 \lesssim_{\varkappa} \pT_{\bj,\bar\jr} \sum_{\jr \in E_{\bj}^c} \pD_{j,\jr}^2 \lesssim_{C} 1,
\]
because $\pD_{j,\bar\jr} \leq 1$ and $\pT_{\bj,\bar\jr} \gtrsim_\varkappa 1$, see \eqref{eq:jstar_rhoj_prop} and \eqref{eq:Ebj_def}.

So it only remains to consider those $\bar\jr \in E_{\bj}^c$ for which
\begin{equation}\label{eq:barjr_large_cond}
\pT_{\bj,\bar\jr} \sum_{\jr \in E_{\bj}^c} \pD_{j,\jr}^2 > C.
\end{equation}
For any such $\bar\jr$, we shall show that there exists a set $V_{\bar\jr} \in \cV_{\bj,\breve\bxi}$ such that \eqref{eq:lowerbd_det_ellbarjr} holds, and moreover
\begin{equation}\label{eq:Vdim_barjr}
\#(V_{\bar\jr} \cap \lie{g}_2^{(\jr)}) = d_2^{(\jr)} \ \forall \jr \in E_{\bj}^c \setminus \{\bar\jr\}, \qquad \#(V_{\bar\jr} \cap \lie{g}_2^{(\bar\jr)}) = d_2^{(\bar\jr)}-1.
\end{equation}
This will be enough to achieve \eqref{eq:lowerbd_det_2_jr} too, because then
\begin{multline*}
\prod_{\jr \in E_{\bj}^c} \left(\frac{\pD_{j,\jr}}{\pT_{\bj,\jr}^{1/2}}\right)^{d_2^{(\jr)}-\#(V_{\bar\jr} \cap \lie{g}_2^{(\jr)})}
\left| \det\left(\partial_{\bxi} \invbreve\bxi_{\bj,\bm}^{[E]}(\breve\bxi)\omega\right)_{\omega \in V_{\bar\jr}}\right| \\
\gtrsim 
\frac{\pD_{j,\bar\jr}}{\pT_{\bj,\bar\jr}^{1/2}}
\frac{\pT_{\bj,\bar\jr} \sum_{\jr \in E_{\bj}^c} \pD_{j,\jr}^2}{\prod_{\jr \in E_{\bj}^c} \pT_{\bj,\jr}^{d_2^{(\jr)}}}
= 
\frac{\pD_{j,\bar\jr} \pT_{\bj,\bar\jr}^{1/2} \sum_{\jr \in E_{\bj}^c} \pD_{j,\jr}^2}{\prod_{\jr \in E_{\bj}^c} \pT_{\bj,\jr}^{d_2^{(\jr)}}}.
\end{multline*}

So, assume that $\bar\jr \in E_{\bj}^c$ does satisfy the condition \eqref{eq:barjr_large_cond}. Recall that $\bm = (\bm_{\jr})_{\jr \in E_\bj^c}$ has nonzero components by \eqref{eq:Mbj_prop}; so
\[
v_{\bar\jr} \defeq \bm_{\bar\jr}/|\bm_{\bar\jr}| \in \lie{g}_2^{(\bar\jr)}
\]
is a unit vector and we have the orthogonal decomposition
\[
\lie{g}_2^{[E_{\bj}^c]} = \RR v_{\bar\jr} \oplus \lie{g}_2^{\{\bar\jr\}}, \qquad \text{where } \lie{g}_2^{\{\bar\jr\}} \defeq (\lie{g}_2^{(\bar\jr)} \cap v_{\bar\jr}^\perp) \oplus \bigoplus_{\jr \in E_{\bj}^c \setminus \{\bar\jr\}} \lie{g}_2^{(\jr)}.
\]

Let $V_{\bar\jr}$ be obtained by combining 	$\breve\bxi$ with an orthonormal basis of $\lie{g}_1^{[E_{\bj}^+]}$, an orthonormal basis of $\lie{g}_2^{(\bar\jr)} \cap v_{\bar\jr}^\perp$, and an orthonormal basis of $\lie{g}_2^{(\jr)}$ for any $\jr \in \tN \setminus \{\bar\jr\}$.
In this way, we have that
$V_{\bar\jr} \in \cV_{\bj,\breve\bxi}$, that $V_{\bar\jr}$ satisfies \eqref{eq:Vdim_barjr}, and that 
\[
\begin{split}
\Span V_{\bar\jr} 
&= \lie{g}_1^{[E_{\bj}^+]} + \RR \breve\bxi + \lie{g}_2^{\{\bar\jr\}} + \lie{g}_2^{[E_{\bj}]}\\
&= \lie{g}_1^{[E_{\bj}^+]} + \RR P^{[\bar\jr]} \breve\bxi + \lie{g}_2^{\{\bar\jr\}} + \lie{g}_2^{[E_{\bj}]},
\end{split}
\]
where $P^{[\bar\jr]} : \lie{g} \to \lie{g}$ denotes the orthogonal projection onto $\lie{g}^{[\bar\jr]} \defeq \lie{g}_1^{[E_{\bj}^c]} + \lie{g}_2^{(\bar\jr)}$; indeed, notice that $(\lie{g}^{[\bar\jr]})^\perp$ is contained in $\lie{g}_1^{[E_{\bj}^+]}+ \lie{g}_2^{\{\bar\jr\}} + \lie{g}_2^{[E_{\bj}]}$.
It is then also clear that the vectors in $V_{\bar\jr}$ are linearly independent.
Notice also that $\left| \det\left(\partial_{\bxi} \invbreve\bxi_{\bj,\bm}^{[E]}(\breve\bxi)\omega\right)_{\omega \in V_{\bar\jr}}\right|$ does not change if we modify $V_{\bar\jr}$ by replacing $\breve\bxi$ with $P_{\bar\jr}\breve\bxi$.

For all $\bxi = (\xi,\mu) \in \lie{g}$, let us write $\mu^{\{\bar\jr\}}$ for the component of $\mu$ along $\lie{g}_2^{\{\bar\jr\}}$, and $\tilde\mu_{\bj,\bm}^{\{\bar\jr\}}(\bxi)$ for the analogous component of $\tilde\mu_{\bj,\bm}(\bxi)$, and set moreover
\[
\bxi^{[\bar\jr]} \defeq (\xi^{[E_{\bj}^c]},\mu^{(\bar\jr)}), \qquad
\tilde\mu_{\bj,\bm}^{(\bar\jr),\parallel}(\bxi) \defeq v_{\bar \jr} \cdot \tilde\mu_{\bj,\bm}^{(\bar\jr)}(\bxi);
\]
notice that $\bxi^{[\bar\jr]}$ collects the nontrivial components of the orthogonal projection $P^{[\bar\jr]} \bxi$.
Analogous notation will be used with $\breve\bxi$ in place of $\bxi$.
The above considerations then show that
\begin{equation}\label{eq:hess_factoriz1}
\begin{split}
&\left| \det\left(\partial_{\bxi} \invbreve\bxi_{\bj,\bm}^{[E]}(\breve\bxi)\omega\right)_{\omega \in V_{\bar\jr}}\right| \\
&=
\left|\det\left( \begin{array}{c|c|c|c} 
\rule[-2.5ex]{0pt}{5ex}
\partial_{\xi^{[E_{\bj}^+]}} \invbreve\xi_{\bj,\bm}^{[E]}(\breve\bxi) & \partial_{\bxi^{[\bar\jr]}} \invbreve\xi_{\bj,\bm}^{[E]}(\breve\bxi) \breve\bxi^{[\bar\jr]} & \partial_{\mu^{\{\bar\jr\}}} \invbreve\xi_{\bj,\bm}^{[E]}(\breve\bxi) & \partial_{\mu^{[E_{\bj}]}} \invbreve\xi_{\bj,\bm}^{[E]}(\breve\bxi) 
\\\hline
\rule[-2.5ex]{0pt}{5.8ex}
\partial_{\xi^{[E_{\bj}^+]}} \tilde\mu_{\bj,\bm}^{(\bar\jr),\parallel}(\breve\bxi) & \partial_{\bxi^{[\bar\jr]}} \tilde\mu_{\bj,\bm}^{(\bar\jr),\parallel}(\breve\bxi) \breve\bxi^{[\bar\jr]} & \partial_{\mu^{\{\bar\jr\}}} \tilde\mu_{\bj,\bm}^{(\bar\jr),\parallel}(\breve\bxi) & \partial_{\mu^{[E_{\bj}]}} \tilde\mu_{\bj,\bm}^{(\bar\jr),\parallel}(\breve\bxi) \\\hline
\rule[-2.5ex]{0pt}{5.8ex}
\partial_{\xi^{[E_{\bj}^+]}} \tilde\mu_{\bj,\bm}^{\{\bar\jr\}}(\breve\bxi) & \partial_{\bxi^{[\bar\jr]}} \tilde\mu_{\bj,\bm}^{\{\bar\jr\}}(\breve\bxi) \breve\bxi^{[\bar\jr]} & \partial_{\mu^{\{\bar\jr\}}} \tilde\mu_{\bj,\bm}^{\{\bar\jr\}}(\breve\bxi) & \partial_{\mu^{[E_{\bj}]}} \tilde\mu_{\bj,\bm}^{\{\bar\jr\}}(\breve\bxi)
\\\hline
\rule[-1.8ex]{0pt}{5.1ex}
\partial_{\xi^{[E_{\bj}^+]}} \tilde\mu_{\bj,\bm}^{[E]}(\breve\bxi) & \partial_{\bxi^{[\bar\jr]}} \tilde\mu_{\bj,\bm}^{[E]}(\breve\bxi) \breve\bxi^{[\bar\jr]} & \partial_{\mu^{\{\bar\jr\}}} \tilde\mu_{\bj,\bm}^{[E]}(\breve\bxi) & \partial_{\mu^{[E_{\bj}]}} \tilde\mu_{\bj,\bm}^{[E]}(\breve\bxi)
\end{array} \right) \right| \\
&=
\left|\det\left( \begin{array}{c|c|c|c} 
\rule[-2.5ex]{0pt}{4ex}\partial_{\xi^{[E_{\bj}^+]}} \invbreve\xi_{\bj,\bm}^{[E]}(\breve\bxi) & \partial_{(\xi^{[E_{\bj}^c]},\mu^{(\bar\jr)})} \invbreve\xi_{\bj,\bm}^{[E]}(\breve\bxi) (\breve\xi^{[E_{\bj}^c]},\breve\mu^{(\bar\jr)}) & 0 & * \\\hline
\rule[-2.5ex]{0pt}{5.5ex}\partial_{\xi^{[E_{\bj}^+]}} \tilde\mu_{\bj,\bm}^{(\bar\jr),\parallel}(\breve\bxi) & \partial_{(\xi^{[E_{\bj}^c]},\mu^{(\bar\jr)})} \tilde\mu_{\bj,\bm}^{(\bar\jr),\parallel}(\breve\bxi) (\breve\xi^{[E_{\bj}^c]},\breve\mu^{(\bar\jr)}) & 0 & 0 \\\hline
\rule[-1.8ex]{0pt}{5ex}* & * & \partial_{\mu^{\{\bar\jr\}}} \tilde\mu_{\bj,\bm}^{\{\bar\jr\}}(\breve\bxi) & 0 \\\hline
0 & 0 & 0 & I
\end{array} \right) \right| \\
&= \pT_{\bj,\bar\jr}^{1-d_2^{(\bar\jr)}} \prod_{\jr \in E_{\bj}^c \setminus \{\bar\jr\}} \pT_{\bj,\jr}^{-d_2^{(\jr)}} \\
&\qquad\times \left|\det\left( \begin{array}{c|c} 
\rule[-2.5ex]{0pt}{4ex}\partial_{\xi^{[E_{\bj}^+]}} \invbreve\xi_{\bj,\bm}^{[E]}(\breve\bxi) & \partial_{\xi^{[E_{\bj}^c]}} \invbreve\xi_{\bj,\bm}^{[E]}(\breve\bxi) \breve\xi^{[E_{\bj}^c]} \\\hline
\rule[0ex]{0pt}{3ex}\partial_{\xi^{[E_{\bj}^+]}} \tilde\mu_{\bj,\bm}^{(\bar\jr),\parallel}(\breve\bxi) & \partial_{\xi^{[E_{\bj}^c]}} \tilde\mu_{\bj,\bm}^{(\bar\jr),\parallel}(\breve\bxi) \breve\xi^{[E_{\bj}^c]} + \partial_{\mu^{(\bar\jr)}} \tilde\mu_{\bj,\bm}^{(\bar\jr),\parallel}(\breve\bxi) \breve\mu^{(\bar\jr)} 
\end{array} \right) \right| ,
\end{split}
\end{equation}
where we again used \eqref{eq:der_newflowxi_mu} and \eqref{eq:der_tildemu_mu}.

Notice now that
\begin{equation}\label{eq:hess_factoriz2}
\begin{split}
&\left|\det\left( \begin{array}{c|c} 
\rule[-2.5ex]{0pt}{4ex}\partial_{\xi^{[E_{\bj}^+]}} \invbreve\xi_{\bj,\bm}^{[E]}(\breve\bxi) & \partial_{\xi^{[E_{\bj}^c]}} \invbreve\xi_{\bj,\bm}^{[E]}(\breve\bxi) \breve\xi^{[E_{\bj}^c]} \\\hline
\rule[0ex]{0pt}{3ex}\partial_{\xi^{[E_{\bj}^+]}} \tilde\mu_{\bj,\bm}^{(\bar\jr),\parallel}(\breve\bxi) & \partial_{\xi^{[E_{\bj}^c]}} \tilde\mu_{\bj,\bm}^{(\bar\jr),\parallel}(\breve\bxi) \breve\xi^{[E_{\bj}^c]} + \partial_{\mu^{(\bar\jr)}} \tilde\mu_{\bj,\bm}^{(\bar\jr),\parallel}(\breve\bxi) \breve\mu^{(\bar\jr)} 
\end{array} \right) \right| \\
&= \left|\partial_{\xi^{[E_{\bj}^c]}} \tilde\mu_{\bj,\bm}^{(\bar\jr),\parallel}(\breve\bxi) \breve\xi^{[E_{\bj}^c]} + \partial_{\mu^{(\bar\jr)}} \tilde\mu_{\bj,\bm}^{(\bar\jr),\parallel}(\breve\bxi) \breve\mu^{(\bar\jr)}\right| \\
&\quad\times \left|\det\left( \partial_{\xi^{[E_{\bj}^+]}} \invbreve\xi_{\bj,\bm}^{[E]}(\breve\bxi) - \frac{\partial_{\xi^{[E_{\bj}^c]}} \invbreve\xi_{\bj,\bm}^{[E]}(\breve\bxi) \breve\xi^{[E_{\bj}^c]} \partial_{\xi^{[E_{\bj}^+]}} \tilde\mu_{\bj,\bm}^{(\bar\jr),\parallel}(\breve\bxi)}{\partial_{\xi^{[E_{\bj}^c]}} \tilde\mu_{\bj,\bm}^{(\bar\jr),\parallel}(\breve\bxi) \breve\xi^{[E_{\bj}^c]} + \partial_{\mu^{(\bar\jr)}} \tilde\mu_{\bj,\bm}^{(\bar\jr),\parallel}(\breve\bxi) \breve\mu^{(\bar\jr)}} \right) \right|.
\end{split}
\end{equation}
Moreover, by \eqref{eq:tildemubjm}, \eqref{eq:Mbj_prop} and \eqref{eq:scaled_norm_xij},
\begin{equation}\label{eq:der_mujparall}
\begin{aligned}
\left|\partial_{\xi^{[E_{\bj}^c]}} \tilde\mu_{\bj,\bm}^{(\bar\jr),\parallel}(\bxi) \xi^{[E_{\bj}^c]}\right| 
&\simeq \left(\partial_{\xi^{[E_{\bj}^c]}} \|\xi\|_j \right) \xi^{[E_{\bj}^c]} 
= \frac{\sum_{\jr \in E_{\bj}^c} \pD_{j,\jr}^2 |\xi^{(\jr)}|^2}{\|\xi\|_j},\\
\left|\partial_{\mu^{(\bar\jr)}} \tilde\mu_{\bj,\bm}^{(\bar\jr),\parallel}(\bxi) \mu^{(\bar\jr)}\right| &= \frac{|v_{\bar\jr} \cdot \mu^{(\bar\jr)}|}{\pT_{\bj,\bar\jr}},
\end{aligned}
\end{equation}
while, by \eqref{eq:newflow_E_recap} and \eqref{eq:newflow_E_recap_der}, for all $\jr \in E_{\bj}$,
\[
\left|\partial_{\xi^{[E_{\bj}^c]}} \invbreve\xi_{\bj,\bm}^{(\jr)}(\bxi) \xi^{[E_{\bj}^c]}\right| 
\lesssim 
 |\xi^{(\jr)}| \frac{\pT_{\bj,\jr} |\mu^{(\jr)}|}{\|\xi\|_j^2} \left(\partial_{\xi^{[E_{\bj}^c]}} \|\xi\|_j \right) \xi^{[E_{\bj}^c]},
\]
whence also (notice that $\partial_{\xi^{[E_{\bj}^c]}} \invbreve\xi^{(0)}_{\bj,\bm}(\bxi) = 0$ in the case $d^{(0)}>0$)
\begin{equation}\label{eq:der_xiell_offdiag}
\left|\partial_{\xi^{[E_{\bj}^c]}} \invbreve\xi_{\bj,\bm}^{[E]}(\bxi) \xi^{[E_{\bj}^c]}\right| 
\lesssim 
 \left( \max_{\jr \in E_{\bj}} \pT_{\bj,\jr} \right) \frac{ \sum_{\jr \in E_{\bj}} |\xi^{(\jr)}| |\mu^{(\jr)}|}{\|\xi\|_j^2} \frac{\sum_{\jr \in E_{\bj}^c} \pD_{j,\jr}^2 |\xi^{(\jr)}|^2}{\|\xi\|_j};
\end{equation}
all the implicit constants are independent of $\varkappa$.

\smallskip

Now, as $\breve\bxi \in S^{d-1} \cap \dddot W_{\bj}$, we have $\|\breve\xi\|_j \simeq |\breve\bxi|=1$ by Remark \ref{rem:Wtripledot}.
Thus, evaluation of \eqref{eq:der_mujparall} at $\bxi=\breve\bxi$ gives
\begin{equation}\label{eq:der_mujparall_eval}
\left|\partial_{\xi^{[E_{\bj}^c]}} \tilde\mu_{\bj,\bm}^{(\bar\jr),\parallel}(\breve\bxi) \breve\xi^{[E_{\bj}^c]} \right|
\simeq \sum_{\jr \in E_{\bj}^c} \pD_{j,\jr}^2
\qquad\text{and}\qquad 
\left|\partial_{\mu^{(\bar\jr)}} \tilde\mu_{\bj,\bm}^{(\bar\jr),\parallel}(\breve\bxi) \breve\mu^{(\bar\jr)}\right| \leq \frac{1}{\pT_{\bj,\bar\jr}}.
\end{equation}
Recall that $\bar\jr$ here satisfies the condition \eqref{eq:barjr_large_cond}.
So, up to choosing a sufficiently large $C \in [1,\infty)$ in \eqref{eq:barjr_large_cond}, from \eqref{eq:der_mujparall_eval} we deduce that
\begin{equation}\label{eq:der_mujparall2}
\left|\partial_{\xi^{[E_{\bj}^c]}} \tilde\mu_{\bj,\bm}^{(\bar\jr),\parallel}(\breve\bxi) \breve\xi^{[E_{\bj}^c]} + \partial_{\mu^{(\bar\jr)}} \tilde\mu_{\bj,\bm}^{(\bar\jr),\parallel}(\breve\bxi) \breve\mu^{(\bar\jr)}\right|
\simeq \sum_{\jr \in E_{\bj}^c} \pD_{j,\jr}^2.
\end{equation}
Similarly, by \eqref{eq:tildemu_symb} and \eqref{eq:der_xiell_offdiag}, evaluated at $\bxi =\breve\bxi$, we see that
\[
\left|\partial_{\xi^{[E_{\bj}^c]}} \invbreve\xi_{\bj,\bm}^{[E]}(\breve\bxi) \breve\xi^{[E_{\bj}^c]} \partial_{\xi^{[E_{\bj}^+]}} \tilde\mu_{\bj,\bm}^{(\bar\jr),\parallel}(\breve\bxi)\right| 
\lesssim \left|\partial_{\xi^{[E_{\bj}^c]}} \invbreve\xi_{\bj,\bm}^{[E]}(\breve\bxi) \breve\xi^{[E_{\bj}^c]}\right| \\
\lesssim \left(\max_{\jr \in E_{\bj}} \pT_{\bj,\jr}\right) \sum_{\jr \in E_{\bj}^c} \pD_{j,\jr}^2 ;
\]
together with \eqref{eq:der_mujparall2}, this shows that
\[
\frac{\partial_{\xi^{[E_{\bj}^c]}} \invbreve\xi_{\bj,\bm}^{[E]}(\breve\bxi) \breve\xi^{[E_{\bj}^c]} \partial_{\xi^{[E_{\bj}^+]}} \tilde\mu_{\bj,\bm}^{(\bar\jr),\parallel}(\breve\bxi)}{\partial_{\xi^{[E_{\bj}^c]}} \tilde\mu_{\bj,\bm}^{(\bar\jr),\parallel}(\breve\bxi) \breve\xi^{[E_{\bj}^c]} + \partial_{\mu^{(\bar\jr)}} \tilde\mu_{\bj,\bm}^{(\bar\jr),\parallel}(\breve\bxi) \breve\mu^{(\bar\jr)}} = O\left(\max_{\jr \in E_{\bj}} \pT_{\bj,\jr}\right),
\]
with implicit constants independent of $\varkappa$. Combined with \eqref{eq:der_newflowxi_EEc}, this allows us to conclude that
\begin{equation}\label{eq:hess_minor_BigOpert}
\det\left( \partial_{\xi^{[E_{\bj}^+]}} \invbreve\xi_{\bj,\bm}^{[E]}(\breve\bxi) - \frac{\partial_{\xi^{[E_{\bj}^c]}} \invbreve\xi_{\bj,\bm}^{[E]}(\breve\bxi) \breve\xi^{[E_{\bj}^c]} \partial_{\xi^{[E_{\bj}^+]}} \tilde\mu_{\bj,\bm}^{(\bar\jr),\parallel}(\breve\bxi)}{\partial_{\xi^{[E_{\bj}^c]}} \tilde\mu_{\bj,\bm}^{(\bar\jr),\parallel}(\breve\bxi) \breve\xi^{[E_{\bj}^c]} + \partial_{\mu^{(\bar\jr)}} \tilde\mu_{\bj,\bm}^{(\bar\jr),\parallel}(\breve\bxi) \breve\mu^{(\bar\jr)}} \right) 
= 1 + O\left(\max_{\jr \in E_{\bj}} \pT_{\bj,\jr}\right)
\end{equation}
with implicit constants independent of $\varkappa$.

Now, thanks to \eqref{eq:elliptic_small}, assuming that $\varkappa$ is chosen sufficiently small, 
we see that $\max_{\jr \in E_{\bj}} \pT_{\bj,\jr}\ll 1$; therefore \eqref{eq:hess_factoriz1}, \eqref{eq:hess_factoriz2}, \eqref{eq:der_mujparall2} and \eqref{eq:hess_minor_BigOpert} imply that
\[
\left| \det\left(\partial_{\bxi} \invbreve\bxi_{\bj,\bm}^{[E]}(\breve\bxi)\omega\right)_{\omega \in V_{\bar\jr}}\right|
\simeq 
 \frac{\pT_{\bj,\bar\jr}\sum_{\jr \in E_{\bj}^c} \pD_{j,\jr}^2}{\prod_{\jr \in E_{\bj}^c} \pT_{\bj,\jr}^{d_2^{(\jr)}}},
\]
thus proving \eqref{eq:lowerbd_det_ellbarjr} as required.

\smallskip

It only remains to treat the case where $E_{\bj}^+ = \emptyset$ (which implies $d^{(0)} = 0$). In this case $\invbreve\bxi_{\bj,\bm}^{[E]} = \tilde\mu_{\bj,\bm}$. 
Much as before, for any $\bar\jr \in \tN = E_{\bj}^c$, 
let $V_{\bar\jr}$ be obtained by combining $\breve\bxi$ with an orthonormal basis of $\lie{g}_2^{(\bar\jr)} \cap v_{\bar\jr}^\perp$ and an orthonormal basis of $\lie{g}_2^{(\jr)}$ for each $\jr \in \tN \setminus \{\bar\jr\}$.
Thus $V_{\bar\jr} \in \cV_{\bj,\breve\bxi}$ and it satisfies the conditions \eqref{eq:Vdim_barjr}, and moreover
$\Span V_{\bar\jr} = \RR \breve\bxi + \lie{g}_2^{\{\bar\jr\}}$.
Then, by using the fact that $\partial_{\bxi} \tilde\mu_{\bj,\bm}^{(\bar\jr),\parallel}(\breve\bxi)\breve\bxi = \tilde\mu_{\bj,\bm}^{(\bar\jr),\parallel}(\breve\bxi)$ by homogeneity and Euler's identity, we see that
\begin{multline*}
\left|\det\left( \partial_{\bxi} \invbreve\bxi_{\bj,\bm}^{[E]}(\breve\bxi) \omega \right)_{\omega \in V_{\bar\jr}} \right| 
= \left|\det \left( \begin{array}{c|c}
\rule[-1.5ex]{0pt}{3ex}\tilde\mu_{\bj,\bm}^{(\bar\jr),\parallel}(\breve\bxi) & 0 \\\hline
\rule[0ex]{0pt}{3ex}* & \partial_{\mu^{\{\bar\jr\}}} \tilde\mu_{\bj,\bm}^{\{\bar\jr\}}(\breve\bxi) 
\end{array} \right)\right| \\
= |\tilde\mu_{\bj,\bm}^{(\bar\jr),\parallel}(\breve\bxi)| \, \pT_{\bj,\bar\jr}^{1-d_2^{(\bar\jr)}} \prod_{\jr \in \tN \setminus \{\bar\jr\}} \pT_{\bj,\jr}^{-d_2^{(\jr)}}
\simeq 
\frac{\pT_{\bj,\bar\jr}}{\prod_{\jr \in \tN} \pT_{\bj,\jr}^{d_2^{(\jr)}}},
\end{multline*}
where we also used that $|\tilde\mu_{\bj,\bm}^{(\bar\jr),\parallel}(\breve\bxi)| \simeq |\breve\bxi| = 1$ by \eqref{eq:tildemu_symb}.
Consequently, by \eqref{eq:Vdim_barjr},
\begin{multline*}
\prod_{\jr \in \tN} \left(\frac{\pD_{j,\jr}}{\pT_{\bj,\jr}^{1/2}}\right)^{d_2^{(\jr)}-\#(V_{\bar\jr} \cap \lie{g}_2^{(\jr)})}
\left|\det\left( \partial_{\bxi} \invbreve\bxi_{\bj,\bm}^{[E]}(\breve\bxi) \omega \right)_{\omega \in V_{\bar\jr}} \right| 
\\
\simeq \frac{\pD_{j,\bar\jr}}{\pT_{\bj,\bar\jr}^{1/2}}
\frac{\pT_{\bj,\bar\jr}}{\prod_{\jr \in \tN} \pT_{\bj,\jr}^{d_2^{(\jr)}}}
=
\frac{\pD_{j,\bar\jr} \pT_{\bj,\bar\jr}^{1/2}}{\prod_{\jr \in \tN} \pT_{\bj,\jr}^{d_2^{(\jr)}}}.
\end{multline*}
As $\max_{\jr \in E_{\bj}^c} \pD_{j,\jr} = \max_{\jr \in \tN_0} \pD_{j,\jr} = 1$ in the case $E_{\bj}^+ = \emptyset$ (see \eqref{eq:jstar_rhoj_prop}), the above estimates prove \eqref{eq:lowerbd_det} and \eqref{eq:lowerbd_det_2} in this case too.
\end{proof}

\begin{rem}\label{rem:mixedhessian}
The estimate \eqref{eq:lowerbd_det} from Proposition \ref{prp:lowerbd_det} shows in particular that, for $\bxi \in \dddot W_{\bj}$,
\[
\sup_{V \in \cV_{\bj,\bxi/|\bxi|}} \left| \det\left(\partial_{\bxi} \invbreve\bxi_{\bj,\bm}^{[E]}(\bxi) \omega\right)_{\omega \in V} \right| \gtrsim \frac{D_{\bj}^2}{\prod_{\jr \in E_{\bj}^c} \pT_{\bj,\jr}^{d_2^{(\jr)}}},
\]
see \eqref{eq:Dbj_def}. 

Let us compare the lower bound in this estimate with the size of the full mixed Hessian determinant of $\phi_{\bj,\bm}$. By \eqref{eq:phi_bjm}, \eqref{eq:den}, \eqref{eq:tildemubjm} and \eqref{eq:Denphi_size},
\begin{multline*}
\left|\det \partial_{\bxi} \nabla_{\bx} \phi_{\bj,\bm}(\bx,\bxi)\right| 
= \left|(\det \partial_{\bxi} \nabla_{\bx} \phi)(1,S_\bj^{-1}\bx,S_\bj,(\xi,\tilde\mu_{\bj,\bm}(\bxi)))\right| \left|\det \partial_{\mu} \tilde \mu_{\bj,\bm}(\bxi)\right|\\
= |\Den_\phi(S_\bj(\xi,\tilde\mu_{\bj,\bm}(\bxi)))|^2 \prod_{\jr \in E_{\bj}^c} \pT_{\bj,\jr}^{-d_2^{(\jr)}}
\simeq \frac{D_{\bj}^2}{\prod_{\jr \in E_{\bj}^c} \pT_{\bj,\jr}^{d_2^{(\jr)}}}
\end{multline*}
for $\bxi \in \dddot W_{\bj}$. 

By taking \eqref{eq:mixedhessian_real} into consideration and comparing these estimates, we see that Proposition \ref{prp:lowerbd_det} implies that the size of the determinant of an appropriate submatrix $\left(\partial_{\bxi} \invbreve\bxi_{\bj,\bm}^{[E]}(\bxi)\omega\right)_{\omega \in V}$ of the real part of the mixed Hessian of the phase function $\phi_{\bj,\bm}$ is not smaller than the size of the determinant of the whole mixed Hessian.
\end{rem}

From now on, we shall assume that the constant $\varkappa \in (0,1]$ from \eqref{eq:Ebj_def} has been fixed as discussed in Proposition \ref{prp:lowerbd_det}. Thus, we shall no longer keep track of the dependence on $\varkappa$ of the following estimates.

\subsection{Preliminary spatial localisations}
Recall from \eqref{eq:Bbj_def} the set
\[
B_{\bj} = \{ \bx \in G \tc |x^{(\jr)}| \lesssim \pD_{j,\jr} \ \forall\jr\in\tN_0, \ |u^{(\jr)}| \lesssim \pT_{\bj,\jr} \ \forall\jr\in\tN \},
\]
and notice that, by \eqref{eq:jstar_rhoj_prop},
\begin{equation}\label{eq:Bbj_vol}
|B_{\bj}| \lesssim \prod_{\jr \in \tN} \pT_{\bj,\jr}^{d_2^{(\jr)}}
\end{equation}
uniformly in $\bj \in \tZ^+$.

Moreover, by \eqref{eq:new_flow_symbprop}, for all $\bj \in \tZ^+$, $\bm \in \bM_{\bj}$, $\alpha \in \NN^d$ and $\jr \in \tN_0$,
\begin{equation}\label{eq:xbrevex_symb}
|\partial_{\bxi}^\alpha (x^{(\jr)}- \invbreve x_{\bj,\bm}^{(\jr)}(\bxi))| \lesssim_{\alpha} \pD_{j,\jr} |\bxi|^{-|\alpha|} \qquad\text{for } \bxi \in \dddot W_{\bj}, \ \bx \in B_{\bj},
\end{equation}
where we used that $\pD_{j,\jr} \leq 1$ for all $\jr \in \tN_0$, and also $\pT_{\bj,\jr} \gtrsim 1$ for $\jr \in E_{\bj}^c$. Thus, by \eqref{eq:tildemu_symb}, \eqref{eq:phi_bjm_comp} and Lemma \ref{lem:der_modJmu}\ref{en:der_modJmu_mod}, for all $\jr \in \tN$,
\begin{equation}\label{eq:Imphi_ell_symb}
|\partial_{\bxi}^\alpha \Im \phi_{\bj,\bm,\jr}(\bx,\bxi)| \lesssim_{\alpha} \pT_{\bj,\jr} |\bxi|^{1-|\alpha|} \qquad\text{for } \bxi \in \dddot W_{\bj}, \ \bx \in B_{\bj}.
\end{equation}

Now, for $\jr \in E_{\bj}$, we have $\pT_{\bj,\jr} \lesssim 1$; in this case, \eqref{eq:Imphi_ell_symb} shows that $\partial_{\bxi}^\alpha \Im \phi_{\bj,\bm,\jr}(\bx,\cdot)$ behaves on $\widetilde W_{\bj}$ like a symbol in $S^1(\RR^d)$, with uniform bounds, whenever $\bx \in B_{\bj}$. If instead $\jr \in E_{\bj}^c$, the above estimate \eqref{eq:Imphi_ell_symb} for $\Im \phi_{\bj,\bm,\jr}(\bx,\bxi)$ contains a potentially very large factor $\pT_{\bj,\jr}$.

On the other hand, if we restrict the space variable to the set
\begin{equation}\label{eq:tBbj_def}
\widetilde B_{\bj} \defeq \left\{ \bx \in B_{\bj} \tc 
 |x^{(\jr)}| \lesssim \frac{\pD_{j,\jr}^2}{\pT_{\bj,\jr}} \ \forall\jr\in E_{\bj}^c
\right\},
\end{equation}
then, by also taking advantage of the improved estimate for $\invbreve x_{\bj,\bm}^{(\jr)}$ when $\jr \in E_{\bj}^c$ from \eqref{eq:new_flow_symbprop}, we see that, for all $\jr \in E_{\bj}^c$ and $\alpha \in \NN^d$,
\begin{equation}\label{eq:flowxxi_nonell_symb}
|\partial_{\bxi}^\alpha (x^{(\jr)}- \invbreve x_{\bj,\bm}^{(\jr)}(\bxi))| \lesssim_{\alpha} \frac{\pD_{j,\jr}^2}{\pT_{\bj,\jr}} |\bxi|^{-|\alpha|} \qquad\text{for } \bxi \in \dddot W_{\bj}, \ \bx \in \widetilde B_{\bj},
\end{equation}
and therefore, again by \eqref{eq:tildemu_symb}, \eqref{eq:phi_bjm_comp} and Lemma \ref{lem:der_modJmu}\ref{en:der_modJmu_mod},
\begin{equation}\label{eq:Imphijr_nonell_symb}
|\partial_{\bxi}^\alpha \Im \phi_{\bj,\bm,\jr}(\bx,\bxi)| \lesssim_{\alpha} \frac{\pD_{j,\jr}^2}{\pT_{\bj,\jr}} |\bxi|^{1-|\alpha|} \qquad\text{for } \bxi \in \dddot W_{\bj}, \ \bx \in \widetilde B_{\bj}.
\end{equation}
This shows in particular that, with this additional restriction on the space variable, we can achieve that
\begin{equation}\label{eq:Imphi_symb}
|\partial_{\bxi}^\alpha \Im \phi_{\bj,\bm}(\bx,\bxi)| \lesssim_{\alpha} |\bxi|^{1-|\alpha|} \qquad\text{for } \bxi \in \dddot W_{\bj}, \ \bx \in \widetilde B_{\bj},
\end{equation}
i.e., 
$\Im \phi_{\bj,\bm}(\bx,\cdot)$ behaves on $\widetilde W_{\bj}$ like a symbol in $S^1(\RR^d)$, whenever $\bx \in \widetilde B_{\bj}$, with uniform bounds.

\smallskip

We shall now show that the contribution from the remaining space region 
\begin{equation}\label{eq:tBbj_def_compl}
B_{\bj} \setminus \widetilde B_{\bj} = \left\{ \bx \in B_{\bj} \tc 
 |x^{(\jr)}| \gg \frac{\pD_{j,\jr}^2}{\pT_{\bj,\jr}} \ \text{for some } \jr\in E_{\bj}^c, 
\right\}
\end{equation}
is negligible, by exploiting the ``Gaussian decay'' from by $e^{-\Im \phi_{\bj,\bm}}$. 
The key observation is that, by \eqref{eq:phi_bjm_comp}, \eqref{eq:tildemu_symb} and the M\'etivier condition \eqref{eq:metivier_J}, for all $\jr \in E_{\bj}$,
\begin{equation}\label{eq:Imphase_est}
\Im \phi_{\bj,\bm,\jr}(\bx,\bxi) \simeq
\frac{\pT_{\bj,\jr}}{\pD_{j,\jr}^{2}} |\bxi| |x^{(\jr)}- \invbreve x_{\bj,\bm}^{(\jr)}(\bxi)|^2 \qquad\text{for } \bxi \in \dddot W_{\bj}, \ \bx \in G.
\end{equation}
The value of the implicit constants in \eqref{eq:tBbj_def} and \eqref{eq:tBbj_def_compl} shall be determined in the proof of Proposition \ref{prp:first_gaussianloc} below and will not be relevant in the later discussion.

\smallskip 
Recall from \eqref{eq:lastjkrange}-\eqref{eq:tZplus_def} the definition of the sets $\tZ(\vec\epsilon,\lambda)$ and $\tZ^+$.

\begin{prp}\label{prp:first_gaussianloc}
Let $\cQ = (\cQ_{\bj})_{\bj \in \tZ^+}$ be a proper class of symbols in $S^0(\RR^d)$. There exists $c \in \Rpos$ such that, for all $\bj \in \tZ^+$, $q \in \cQ_{\bj}$, $\bm \in \bM_{\bj}$, 
\begin{equation}\label{eq:Ibjm_gaussian_negligible}
\left\|\chr_{B_{\bj} \setminus \widetilde B_{\bj}} I_{\bj,\bm}[q]\right\|_1 \lesssim_{\cQ} \exp\left(-c \min_{\jr \in E_{\bj}^c} 2^{2j_\jr-k_r}\right) \, 2^{d j_*} \prod_{\jr \in \tN} \pT_{\bj,\jr}^{d_2^{(\jr)}}.
\end{equation}
In particular, for all $\vec\epsilon \in (0,1/2)^4$ and $\lambda \geq 1$, if $\bj \in \tZ(\vec\epsilon,\lambda)$, then, for all $q \in \cQ_{\bj}$ and $\bm \in \bM_{\bj}$,
\begin{equation}\label{eq:Ibjm_gaussian_negligible_lambda}
D_{\bj} \left\|\chr_{B_{\bj} \setminus \widetilde B_{\bj}} I_{\bj,\bm}[q] \right\|_1 \lesssim_{\vec\epsilon,\cQ,N} \lambda^{-N}
\end{equation}
for all $N \in \NN$.
\end{prp}
\begin{proof}
Let $\bj \in \tZ^+$ and $\bm \in \bM_{\bj}$.

If $\bx \in B_{\bj} \setminus \widetilde B_{\bj}$, then by \eqref{eq:tBbj_def_compl} there exists $\jr \in E_{\bj}^c$ such that $|x^{(\jr)}| \gg \pD_{j,\jr}^2/\pT_{\bj,\jr}$; combined with the estimate 
for $\invbreve x_{\bj,\bm}^{(\jr)}(\bxi)$ from \eqref{eq:new_flow_symbprop}, 
provided the implicit constants in \eqref{eq:tBbj_def} and \eqref{eq:tBbj_def_compl} are chosen large enough,
this shows that, for $\bxi \in \widetilde W_{\bj}$,
\[
|x^{(\jr)}-\invbreve x_{\bj,\bm}^{(\jr)}(\bxi)| \gtrsim \frac{\pD_{j,\jr}^2}{\pT_{\bj,\jr}}
\]
and therefore, by \eqref{eq:Imphase_est}, \eqref{eq:tildemu_symb} and \eqref{eq:jstar_max},
\begin{equation}\label{eq:Imphibjmjr_lowerbd}
\Im \phi_{\bj,\bm,\jr}(\bx,\bxi) 
\gtrsim 2^{j_*} \frac{\pD_{j,\jr}^2}{\pT_{\bj,\jr}} = 2^{2j_r - k_r}.
\end{equation}
where we also used that $|\bxi| \simeq 2^{j_*}$ for $\bxi \in \widetilde W_{\bj}$ by \eqref{eq:size_bxi}.

From \eqref{eq:phi_bjm_dec} and \eqref{eq:Imphibjmjr_lowerbd}, we thus see that
\[
\Im \phi_{\bj,\bm}(\bx,\bxi) \geq c \min_{\jr \in E_{\bj}^c} 2^{2j_\jr-k_r} \qquad\text{for } \bxi \in \widetilde W_{\bj}, \ \bx \in B_{\bj} \setminus \widetilde B_{\bj}
\]
for some $c \in \Rpos$.
Therefore, by \eqref{eq:Ibjm_def} and \eqref{eq:size_bxi}, we deduce that, for $q \in \cQ_{\bj}$,
\[
|I_{\bj,\bm}[q](\bx)| \leq \int_{\widetilde W_{\bj}} e^{-\Im\phi_{\bj,\bm}(\bx,\bxi)} |q(\bxi)| \,d\bxi \lesssim_{\cQ} 2^{dj_*} \exp\left(-c\min_{\jr \in E_{\bj}^c} 2^{2j_\jr-k_r}\right)
\]
for $\bx \in B_{\bj} \setminus \widetilde B_{\bj}$, and the bound \eqref{eq:Ibjm_gaussian_negligible} follows by \eqref{eq:Bbj_vol}.

Finally, for all $\lambda \geq 1$ and $\vec\epsilon \in (0,1/2)^4$, from \eqref{eq:lastjkrange}, \eqref{eq:jstar_max} and \eqref{eq:Dbj_def} we see that
\begin{equation}\label{eq:bds_Zepsilonlambda}
\min_{\jr \in \tN_0} 2^{2j_\jr-k_r} \geq \lambda^{2\epsilon_4}
\quad\text{and}\quad
D_{\bj}, 2^{j_*}, \max_{\jr \in \tN} \pT_{\bj,\jr} \lesssim \lambda^2
\quad\text{ when } \bj \in \tZ(\vec\epsilon,\lambda),
\end{equation}
thus \eqref{eq:Ibjm_gaussian_negligible_lambda} follows from \eqref{eq:Ibjm_gaussian_negligible}.
\end{proof}

Thanks to Proposition \ref{prp:first_gaussianloc}, in place of \eqref{eq:est_FIOkernel_chv}, we are reduced to proving, for all $\vec\epsilon \in (0,1/2)^4$, that
\begin{equation}\label{eq:est_FIOkernel_chv_1stgaussred}
 D_{\bj} \left\|\chr_{\widetilde B_{\bj}} I_{\bj,\bm}[q] \right\|_1 \lesssim_{\vec\epsilon} 
\lambda^{(d-1)/2 + \smallo(\vec\epsilon)}
\end{equation}
for all $\lambda \gg 1$ and $\bj \in \tZ(\lambda,\vec\epsilon)$, for all $\bm \in \bM_{\bj}$, and for all $q \in \cQ_{\bj}$, where $\cQ = (\cQ_{\bj})_{\bj \in \tZ^+}$ is a proper class of symbols in $S^0(\RR^d)$.

In addition, in light of \eqref{eq:Imphi_symb}, the imaginary parts $\Im\phi_{\bj,\bm}$ of the phase functions in the oscillatory integrals $I_{\bj,\bm}[q]$ in \eqref{eq:est_FIOkernel_chv_1stgaussred} behave like symbols in $S^1(\RR^d)$ under the relevant space and frequency localisations ($\bx \in \widetilde B_{\bj}$, $\bxi \in \widetilde W_{\bj})$. 

\smallskip

We would now like to obtain a similar property for the whole phases $\phi_{\bj,\bm}$.
From \eqref{eq:phi_bjm_dec} and \eqref{eq:tildemubjm} we see that
\begin{equation}\label{eq:dec_phi_psi}
\phi_{\bj,\bm}(\bx,\bxi) = \|\xi\|_j \sum_{\jr \in E_{\bj}^c} \pT_{\bj,\jr}^{-1} \bm_\jr \cdot u^{(\jr)} + \psi_{\bj,\bm}(\bx,\bxi)
\end{equation}
where
\begin{equation}\label{eq:def_psibjbm}
\begin{split}
\psi_{\bj,\bm}(\bx,\bxi) &\defeq
 \sum_{\jr \in \tN_0} (x^{(\jr)}- \invbreve x_{\bj,\bm}^{(\jr)}(\bxi)) \cdot \invbreve\xi_{\bj,\bm}^{(\jr)}(\bxi) \\
&+ \sum_{\jr \in E_{\bj}} (u^{(\jr)} - \invbreve u_{\bj,\bm}^{(\jr)}(\bxi)) \cdot \tilde\mu_{\bj,\bm}^{(\jr)}(\bxi) \\
&+ \sum_{\jr \in E_{\bj}^c} (\pT_{\bj,\jr}^{-1} u^{(\jr)} \cdot \mu^{(\jr)} - \invbreve u_{\bj,\bm}^{(\jr)}(\bxi) \cdot \tilde\mu_{\bj,\bm}^{(\jr)}(\bxi) )\\
&+ i\Im\phi_{\bj,\bm}(\bx,\bxi).
\end{split}
\end{equation}
Moreover, from \eqref{eq:new_flow_symbprop} and \eqref{eq:xbrevex_symb}, we immediately see that, for all $\jr \in \tN_0$ and $\alpha \in \NN^d$,
\begin{equation}\label{eq:flowxxi_symb}
|\partial_{\bxi}^\alpha( (x^{(\jr)}- \invbreve x_{\bj,\bm}^{(\jr)}(\bxi)) \cdot \invbreve\xi_{\bj,\bm}^{(\jr)}(\bxi))| \lesssim_{\alpha} |\bxi|^{1-|\alpha|} \qquad\text{for } \bxi \in \dddot W_{\bj}, \ \bx \in B_{\bj}.
\end{equation}
A similar argument, using \eqref{eq:tildemu_symb}, \eqref{eq:new_flow_symbprop}, and the fact that, by \eqref{eq:Bbj_def} and \eqref{eq:Ebj_def}, $|u^{(\jr)}| \lesssim \pT_{\bj,\jr} \lesssim 1$ for $\jr \in E_{\bj}$ and $\bx \in B_{\bj}$, allows us to conclude that, for all $\jr \in E_{\bj}$ and $\alpha \in \NN^d$,
\begin{equation}\label{eq:flowumu_ell_symb}
|\partial_{\bxi}^\alpha((u^{(\jr)} - \invbreve u_{\bj,\bm}^{(\jr)}(\bxi)) \cdot \tilde\mu_{\bj,\bm}^{(\jr)}(\bxi))| \lesssim_{\alpha} |\bxi|^{1-|\alpha|} \qquad\text{for } \bxi \in \dddot W_{\bj}, \ \bx \in B_{\bj}.
\end{equation}
The same estimate need not hold for $\jr \in E_{\bj}^c$, as here it is still the case that $|u^{(\jr)}| \lesssim \pT_{\bj,\jr}$ for $\bx \in B_{\bj}$, but $\pT_{\bj,\jr}$ may be large; nevertheless, we can still obtain, using \eqref{eq:tildemu_symb} and \eqref{eq:new_flow_symbprop}, that, for all $\jr \in E_{\bj}^c$ and $\alpha \in \NN^d$,
\[
|\partial_{\bxi}^\alpha (\pT_{\bj,\jr}^{-1} u^{(\jr)} \cdot \mu^{(\jr)} - \invbreve u_{\bj,\bm}^{(\jr)}(\bxi) \cdot \tilde\mu_{\bj,\bm}^{(\jr)}(\bxi) )| \lesssim_{\alpha} |\bxi|^{1-|\alpha|} \quad\text{for } \bxi \in \dddot W_{\bj}, \ \bx \in B_{\bj}.
\]
Combining the above estimates with \eqref{eq:Imphi_symb} and \eqref{eq:def_psibjbm}, we conclude that,
for all $\alpha \in \NN^d$,
\begin{equation}\label{eq:psibjm_symb}
|\partial_{\bxi}^\alpha \psi_{\bj,\bm}(\bx,\bxi)| \lesssim_{\alpha} |\bxi|^{1-|\alpha|} \qquad\text{for } \bxi \in \dddot W_{\bj}, \ \bx \in \widetilde B_{\bj},
\end{equation}
uniformly in $\bj,\bm$. So, in order to obtain similar estimates for the whole $\phi_{\bj,\bm}$, it only remains to control the first summand in the right-hand side of \eqref{eq:dec_phi_psi}.
\smallskip

Let us now define, for $\lambda \geq 1$ and $\delta \in (0,1)$,
\begin{equation}\label{eq:Bbjmlambda_def}
\widetilde B_{\bj,\bm,\lambda^\delta} \defeq \left\{ \bx\in \widetilde B_{\bj} \tc \left|\sum_{\jr \in E_{\bj}^c} \pT_{\bj,\jr}^{-1} \bm_\jr \cdot u^{(\jr)} \right| \leq \lambda^\delta \right\}.
\end{equation}
From \eqref{eq:scaled_norm_xij_ders}, \eqref{eq:dec_phi_psi} and \eqref{eq:psibjm_symb} we then see that, 
for all $\alpha \in \NN^d$,
\begin{equation}\label{eq:phibjm_symb}
|\partial_{\bxi}^\alpha \phi_{\bj,\bm}(\bx,\bxi)| \lesssim_{\alpha} \lambda^\delta |\bxi|^{1-|\alpha|} \qquad\text{for } \bxi \in \dddot W_{\bj}, \ \bx \in \widetilde B_{\bj,\bm,\lambda^\delta},
\end{equation}
i.e., under the spatial localisation $\bx \in \widetilde B_{\bj,\bm,\lambda^\delta}$, the phase function $\phi_{\bj,\bm}(\bx,\cdot)$ does behave on $\widetilde W_{\bj}$ like a symbol in $S^1(\RR^d)$, though with a $\lambda^\delta$-loss in the estimates. 

\smallskip

We shall now show that the contribution from the complementary space region $\widetilde B_{\bj} \setminus \widetilde B_{\bj,\bm,\lambda^\delta}$ is negligible.

\begin{prp}\label{prp:intparts_loc}
Let $\cQ = (\cQ_{\bj})_{\bj \in \tZ^+}$ be a proper class of symbols in $S^0(\RR^d)$. Let $\delta \in (0,1)$ and $\vec\epsilon \in (0,1/2)^4$.
If $\lambda \geq 1$ and $\bj \in \tZ(\vec\epsilon,\lambda)$, then, for all $q \in \cQ_{\bj}$ and $\bm \in \bM_{\bj}$,
\begin{equation}\label{eq:Ibjm_intparts_negligible_lambda}
D_{\bj} \left\|\chr_{\widetilde B_{\bj} \setminus \widetilde B_{\bj,\bm,\lambda^\delta}} I_{\bj,\bm}[q] \right\|_1 \lesssim_{\vec\epsilon,\cQ,N,\delta} \lambda^{-N}
\end{equation}
for all $N \in \NN$.
\end{prp}
\begin{proof}
Let $\bj \in \tZ^+$, $\bm \in \bM_{\bj}$, and $q \in \cQ_{\bj}$.
By \eqref{eq:Ibjm_def} and \eqref{eq:dec_phi_psi} we can write
\begin{equation}\label{eq:stphase_normxi_red}
I_{\bj,\bm}[q](\bx) = \tilde I_j[q e^{i \psi_{\bj,\bm}(\bx,\cdot)}]\left(\sum_{\jr \in E_{\bj}^c} \pT_{\bj,\jr}^{-1} \bm_\jr \cdot u^{(\jr)}\right)
\end{equation}
where
\[
\tilde I_{j}[A](s) \defeq \int_{\RR^d} e^{is \|\xi\|_j} A(\bxi) \,d\bxi, \qquad s\in \RR.
\]
Moreover, from \eqref{eq:scaled_norm_xij} we see that
\[
\partial_{\xi^{(\jr)}} \|\xi\|_j = \frac{\pD_{j,\jr}^2 \xi^{(\jr)}}{\|\xi\|_j} \qquad\text{for } \jr \in \tN_0,
\]
whence also (by considering the component $\jr$ such that $j_\jr = j_*$)
\[
|\partial_{\bxi} \|\xi\|_j| \simeq |\partial_{\xi} \|\xi\|_j| \simeq 1 \qquad\text{for } \bxi \in \widetilde W_{\bj}
\]
uniformly in $\bj$. Combined with \eqref{eq:scaled_norm_xij_ders}, this shows that, by repeated integration by parts (see Proposition \ref{prp:intbyparts}),
whenever $\supp A \subseteq \widetilde W_{\bj}$, for all $s \in \RR$
 and $N \in \NN$,
\begin{equation}\label{eq:stphase_normxi}
|\tilde I_{j}[A](s)| \lesssim_N (1+|s|)^{-N} \, |\widetilde W_{\bj}| \, \max_{|\alpha| \leq N} \|\partial_{\xi}^\alpha A\|_\infty 
\end{equation}
where the estimate is uniform in $\bj$.

Crucially, from the bounds \eqref{eq:psibjm_symb}, together with the fact that $\Im \psi_{\bj,\bm} \geq 0$, we deduce that, for all $\alpha \in \NN^d$,
\[
|\partial_{\bxi}^\alpha e^{i\psi_{\bj,\bm}(\bx,\bxi)}| \lesssim_\alpha 1 \qquad\text{for } \bxi \in \widetilde W_{\bj}, \ \bx \in \widetilde B_{\bj},
\]
and therefore, as $\cQ$ is a proper class of symbols in $S^0(\RR^d)$, for all $\alpha \in \NN^d$,
\[
|\partial_{\bxi}^\alpha (q(\bxi) e^{i\psi_{\bj,\bm}(\bx,\bxi)})| \lesssim_{\cQ,\alpha} 1 \qquad\text{for } \bxi \in \RR^d, \ \bx \in \widetilde B_{\bj},
\]
uniformly in $\bj \in \tZ^+$, $\bm \in \bM_{\bj}$ and $q \in \cQ_{\bj}$.

From \eqref{eq:size_bxi}, \eqref{eq:stphase_normxi_red} and \eqref{eq:stphase_normxi}, we thus deduce that, for all $N \in \NN$,
\[
|I_{\bj,\bm}[q](\bx)| \lesssim_{\cQ,N} 2^{d j_*} \left(1 + \left|\sum_{\jr \in E_{\bj}^c} \pT_{\bj,\jr}^{-1} \bm_\jr \cdot u^{(\jr)}\right|\right)^{-N} \qquad\text{for } \bx \in \widetilde B_{\bj},
\]
uniformly in $\bj \in \tZ^+$, $\bm \in \bM_{\bj}$ and $q \in \cQ_{\bj}$.

Hence, for all $\lambda \geq 1$ and $\delta \in (0,1)$, by \eqref{eq:Bbjmlambda_def}, we also have, for all $N \in \NN$,
\[
|I_{\bj,\bm}[q](\bx)| \lesssim_{\cQ,N,\delta} 2^{d j_*} \lambda^{-N} \qquad\text{for } \bx \in \widetilde B_{\bj} \setminus \widetilde B_{\bj,\bm,\lambda^\delta},
\]
and, since $\widetilde B_{\bj} \setminus \widetilde B_{\bj,\bm,\lambda^\delta}\subset B_{\bj}$ by \eqref{eq:tBbj_def}, from \eqref{eq:Bbj_vol} we deduce that
\[
D_{\bj} \left\|\chr_{\widetilde B_{\bj} \setminus \widetilde B_{\bj,\bm,\lambda^\delta}} I_{\bj,\bm}[q]\right\|_1 \lesssim_{\cQ,N,\delta} D_{\bj} \, 2^{d j_*} \lambda^{-N} \prod_{\jr \in E_{\bj}^c} \pT_{\bj,\jr}^{d_2^{(\jr)}}
\]
uniformly in $\bj \in \tZ^+$, $\bm \in \bM_{\bj}$ and $q \in \cQ_{\bj}$. 
 By \eqref{eq:bds_Zepsilonlambda}, this implies the desired bound \eqref{eq:Ibjm_intparts_negligible_lambda} when $\bj \in \tZ(\vec\epsilon,\lambda)$.
\end{proof}

\subsection{Frequency decomposition into multi-scale L-boxes}\label{ss:multiscale_SSS}

Thanks to Proposition \ref{prp:intparts_loc}, in place of \eqref{eq:est_FIOkernel_chv_1stgaussred}, we are reduced to proving, for all $\delta \in (0,1)$ and $\vec\epsilon \in (0,1/2)^4$, that
\begin{equation}\label{eq:est_FIOkernel_phisymb}
 D_{\bj} \left\|\chr_{\widetilde B_{\bj,\bm,\lambda^\delta}} I_{\bj,\bm}[q] \right\|_1 \lesssim_{\cQ,\delta,\vec\epsilon} 
\lambda^{(d-1)/2 + \smallo(\delta,\vec\epsilon)}
\end{equation}
for all $\lambda \gg 1$ and $\bj \in \tZ(\vec\epsilon,\lambda)$, for all $\bm \in \bM_{\bj}$, and for all $q \in \cQ_{\bj}$, where $\cQ = (\cQ_{\bj})_{\bj \in \tZ^+}$ is a proper class of symbols in $S^0(\RR^d)$.

In addition, in light of \eqref{eq:phibjm_symb}, under the localisations $\bx \in \widetilde B_{\bj,\bm,\lambda^\delta}$ and $\bxi \in \widetilde W_{\bj}$, the phase function $\phi_{\bj,\bm}$ appearing in the oscillatory integral $I_{\bj,\bm}[q]$ essentially behaves like a symbol in $S^1(\RR^d)$, up to a $\lambda^\delta$ loss.
This suggests the possibility to study the oscillatory integral $I_{\bj,\bm}[q]$ in \eqref{eq:est_FIOkernel_phisymb} by implementing, much as in \cite{SSS}, a further frequency decomposition into tube-shaped boxes, which would allow one to linearise the phase function in each of the resulting pieces.

As it turns out, in order to prove \eqref{eq:est_FIOkernel_phisymb} in full generality, we shall need to exploit finer structural properties of the phase function $\phi_{\bj,\bm}$, including the fact that certain parts of $\phi_{\bj,\bm}$ satisfy even sharper estimates than \eqref{eq:phibjm_symb}.

\begin{prp}\label{prp:phi_ABC}
For all $\bj \in \tZ^+$ and $\bm \in \bM_{\bj}$, we can decompose the phase function from \eqref{eq:phi_bjm} as
\begin{equation}\label{eq:phi_ABC}
\phi_{\bj,\bm} = \phi_{\bj,\bm}^{A} + \phi_{\bj,\bm}^{B} + \sum_{\jr \in E_{\bj}^c} \phi_{\bj,\bm,\jr}^{C},
\end{equation}
where:
\begin{enumerate}[label=(\roman*)]
\item $\phi_{\bj,\bm}^A(\bx,\bxi)$ is a linear function of $\bxi$;
\item\label{en:phi_ABC_B} $\phi_{\bj,\bm}^B(\bx,\bxi)$ only depends on the components $(\xi,(\mu^{(\jr)})_{\jr \in E_\bj})$ of $\bxi$, i.e., it does not depend on $(\mu^{(\jr)})_{\jr \in E_{\bj}^c}$, and satisfies, for all $\alpha \in \NN^d$, the estimate
\begin{equation}\label{eq:psiB_symb}
|\partial_{\bxi}^\alpha \phi_{\bj,\bm}^B(\bx,\bxi)| \lesssim_{\alpha} \lambda^\delta |\bxi|^{1-|\alpha|} \qquad\text{for } \bxi \in \dddot W_{\bj}, \ \bx \in \widetilde B_{\bj,\bm,\lambda^\delta};
\end{equation}
\item\label{en:phi_ABC_C} for all $\jr \in E_{\bj}^c$, $\phi_{\bj,\bm,\jr}^C(\bx,\bxi)$ only depends on the components $(\xi,\mu^{(\jr)})$ of $\bxi$ and satisfies, for all $\alpha \in \NN^d$, the estimate
\begin{equation}\label{eq:psiC_symb}
|\partial_{\bxi}^\alpha \phi_{\bj,\bm,\jr}^C(\bx,\bxi)| \lesssim_{\alpha} \frac{\pD_{j,\jr}^2}{\pT_{\bj,\jr}} |\bxi|^{1-|\alpha|} \qquad\text{for } \bxi \in \dddot W_{\bj}, \ \bx \in \widetilde B_{\bj}.
\end{equation}
\end{enumerate}
\end{prp}
\begin{proof}
From \eqref{eq:tildemubjm}, \eqref{eq:phi_bjm_dec}, \eqref{eq:newflow_E}, \eqref{eq:dec_phi_psi} and \eqref{eq:def_psibjbm}, we see that the decomposition \eqref{eq:phi_ABC} holds, if we set
\begin{equation}
\label{eq:phi_ABC_expr}
\begin{aligned}
\phi_{\bj,\bm}^A(\bx,\bxi) &\defeq \sum_{\jr \in E_{\bj}^c} \pT_{\bj,\jr}^{-1} u^{(\jr)} \cdot \mu^{(\jr)}, \\
\phi_{\bj,\bm}^B(\bx,\bxi) &\defeq \|\xi\|_j \sum_{\jr \in E_{\bj}^c} \left[ \pT_{\bj,\jr}^{-1} \bm_\jr \cdot u^{(\jr)} - \pD_{j,\jr}^2 \frac{|\xi^{(\jr)}|^2}{2 \|\xi\|_j^2} \right] + \sum_{\jr \in E_{\bj}^+} \phi_{\bj,\bm,\jr}(\bx,\bxi), \\
\phi_{\bj,\bm,\jr}^C(\bx,\bxi) &\defeq (x^{(\jr)} - \invbreve x_{\bj,\bm}^{(\jr)}(\bxi)) \cdot \invbreve\xi_{\bj,\bm}^{(\jr)}(\bxi) \\
&\quad+ 
\pD_{j,\jr}^2 \frac{|\xi^{(\jr)}|^2}{2 \|\xi\|_j} \left\langle \frac{\sinh(\invbreve J_{\jr,\bj,\bm}(\bxi) )}{\invbreve J_{\jr,\bj,\bm}(\bxi)} \frac{ \xi^{(\jr)}}{|\xi^{(\jr)}|}, \frac{ \xi^{(\jr)}}{|\xi^{(\jr)}|} \right\rangle +
\Im \phi_{\bj,\bm,\jr}(\bx,\bxi).
\end{aligned}
\end{equation}
From the above expressions it is clear that $\phi_{\bj,\bm}^A(\bx,\bxi)$ is linear in $\bxi$, and that $\phi_{\bj,\bm}^B(\bx,\bxi)$ is independent of $(\mu^{(\jr)})_{\jr \in E_{\bj}^c}$, while $\phi_{\bj,\bm,\jr}^C(\bx,\bxi)$ only depends on the components $(\xi,\mu^{(\jr)})$ of $\bxi$; indeed, the $\jr$th components $\invbreve\bx_{\bj,\bm}^{(\jr)}(\bxi)$ and $\invbreve\bxi_{\bj,\bm}^{(\jr)}(\bxi)$ of the flow are independent of the components $\mu^{(\jr')}$ of $\mu$ with $\jr' \neq \jr$, see also \eqref{eq:new_flow} and Corollary \ref{cor:flow_prod}.

Moreover, from \eqref{eq:flowxxi_symb}, \eqref{eq:flowumu_ell_symb} and \eqref{eq:Imphi_ell_symb} it is clear that, for all $\jr \in E_\bj^+$ and $\alpha \in \NN^d$,
\[
|\partial_{\bxi}^\alpha \phi_{\bj,\bm,\jr}(\bxi)| \lesssim_{\alpha} |\bxi|^{1-|\alpha|} \qquad\text{for } \bxi \in \dddot W_{\bj}, \ \bx \in B_{\bj}.
\]
Combined with \eqref{eq:scaled_norm_xij_ders} and \eqref{eq:Bbjmlambda_def}, this proves the estimate \eqref{eq:psiB_symb}.
\smallskip

Finally, 
from \eqref{eq:new_flow_symbprop} and \eqref{eq:flowxxi_nonell_symb} we see that, for all $\jr \in E_{\bj}^c$ and $\alpha \in \NN^d$,
\[
|\partial_{\bxi}^\alpha ((x^{(\jr)}- \invbreve x_{\bj,\bm}^{(\jr)}(\bxi)) \cdot \invbreve\xi_{\bj,\bm}^{(\jr)}(\bxi))| \lesssim_{\alpha} \frac{\pD_{j,\jr}^2}{\pT_{\bj,\jr}} |\bxi|^{1-|\alpha|} \qquad\text{for } \bxi \in \dddot W_{\bj}, \ \bx \in \widetilde B_{\bj},
\]
and a similar estimate is true for $\Im\phi_{\bj,\bm,\jr}$, see \eqref{eq:Imphijr_nonell_symb}. Moreover, by arguing much as in the proof of Proposition \ref{prp:new_flow_symbprop}, using the bound \eqref{eq:invbreveJ_bnd}, one can also see that, for all $\jr \in E_{\bj}^c$ and $\alpha \in \NN^d$,
\[
\left| \partial_{\bxi}^\alpha\left\langle \frac{\sinh(\invbreve J_{\jr,\bj,\bm}(\bxi) )}{\invbreve J_{\jr,\bj,\bm}(\bxi)} \frac{ \xi^{(\jr)}}{|\xi^{(\jr)}|}, \frac{ \xi^{(\jr)}}{|\xi^{(\jr)}|} \right\rangle \right| \lesssim_{\alpha} \frac{1}{\pT_{\bj,\jr}} |\bxi|^{-|\alpha|} \qquad\text{for } \bxi \in \dddot W_{\bj},
\]
and eventually conclude from \eqref{eq:phi_ABC_expr} that the bound \eqref{eq:psiC_symb} holds.
\end{proof}

To estimate the oscillatory integral $I_{\bj,\bm}[q]$ in \eqref{eq:est_FIOkernel_phisymb}, we shall now implement a multi-scale variant of the frequency decomposition from \cite{SSS}, taking into consideration the properties of the phase function shown in Proposition \ref{prp:phi_ABC}.

Namely, as $\supp q \subseteq \widetilde W_{\bj}$ for $q \in \cQ_{\bj}$, and $|\bxi| \simeq 2^{j_*}$ for $\bxi \in \widetilde W_{\bj}$, the basic method of \cite{SSS} would suggest to implement a decomposition into tube-shaped frequency boxes, with one longer side of size $2^{j_*}$ in the radial direction, and $d-1$ shorter sides of size $2^{j_*/2}$ in transversal directions. However, the estimates \eqref{eq:psiC_symb} show that, if one focuses on the dependence of $\phi_{\bj,\bm}$ on the variable $\mu^{(\jr)}$ for $\jr \in E_{\bj}^c$, then one obtains improved bounds by a factor $\pD_{j,\jr}^2/\pT_{\bj,\jr}$; this suggests enlarging the $\mu^{(\jr)}$-transversal size of the frequency boxes by a factor
\begin{equation}\label{eq:pX_def}
\pX_{\bj,\jr} \defeq \frac{\pT_{\bj,\jr}^{1/2}}{\pD_{j,\jr}}.
\end{equation}

Indeed, notice that, for all $\bj\in\tZ^+$ and $\jr \in E_{\bj}^c$, by \eqref{eq:tZplus_def}, \eqref{eq:jstar_max} and \eqref{eq:Ebj_def},
\begin{equation}\label{eq:newscale_bd}
a \, 2^{-j_*/2} \leq 2^{-j_*/2} \pX_{\bj,\jr} = 2^{k_\jr/2-j_\jr} \leq 1.
\end{equation}
for a sufficiently small constant $a \in (0,1]$.
Thus, by applying Proposition \ref{prp:noniso_hompartunity} with
\[
\varepsilon_\jr
=
\begin{cases}
c \, a \, 2^{-j_*/2} &\text{for } \jr \in \{0\} \cup E_{\bj}, \\
c \, 2^{-j_*/2} \pX_{\bj,\jr} &\text{for } \jr \in E_{\bj}^c,
\end{cases}
\]
where $c \in (0,1]$ is a small parameter to be fixed below,
we can find a finite set $Z_{\bj} \subseteq \RR^d$ of unit vectors such that
\begin{equation}\label{eq:card_Zj}
\# Z_{\bj} \simeq 2^{j_*(d-1)/2} \prod_{\jr \in E_{\bj}^c} \pX_{\bj,\jr}^{-d_2^{(\jr)}}
\end{equation}
and a family $\{\chi_{\bj,\breve\bxi}\}_{\breve\bxi \in Z_{\bj}}$ of nonnegative $0$-homogeneous smooth functions on $\dot\RR^d$ such that
\[
\sum_{\breve\bxi \in Z_{\bj}} \chi_{\bj,\breve\bxi}(\bxi) = 1 \qquad\text{for } \bxi \in \Rpos \widetilde W_{\bj}
\]
and moreover, for all $\breve\bxi \in Z_{\bj}$, 
\[
\supp \chi_{\bj,\breve\bxi} \subseteq C_{\bj,\breve\bxi} 
\]
where $C_{\bj,\breve\bxi}$ denotes the conic set
\begin{equation}\label{eq:SSS_cutoffs_supp}
\begin{split}
C_{\bj,\breve\bxi} \defeq \biggl\{ \bxi \in \dot\RR^{d_1} \times \RR^{d_2} \tc &\left|\xi/|\xi| - \breve\xi/|\breve\xi| \right| \leq c \, 2^{-j_*/2}, \\
& \left|\mu^{(\jr)}/|\xi| - \breve\mu^{(\jr)}/|\breve\xi| \right| \leq c \, 2^{-j_*/2} \ \forall \jr \in E_{\bj}, \\
& \left|\mu^{(\jr)}/|\xi| - \breve\mu^{(\jr)}/|\breve\xi| \right| \leq c \, 2^{-j_*/2} \pX_{\bj,\jr} \ \forall \jr \in E_{\bj}^c \biggr\}
\end{split}
\end{equation}
and
\begin{equation}\label{eq:SSS_cutoffs_derbds}
|\partial_{\xi}^\alpha \partial_{\mu}^{\vec\beta} (\breve\bxi \cdot\nabla_{\bxi})^N \chi_{\bj,\breve\bxi}(\bxi)|\lesssim_{N,\alpha,\beta} |\bxi|^{-N-|\alpha|-|\beta|} 2^{j_* (|\alpha|+|\beta|)/2} \prod_{\jr \in E_{\bj}^c} \pX_{j,\jr}^{-\beta_\jr}
\end{equation}
for all $\alpha \in \NN^{d_1}$, $\vec\beta \in \NN^{\vec d_2}$ and $N \in \NN$, where the implicit constants do not depend on $\bj$ or $\breve\bxi$.

Accordingly, for $q \in \cQ_{\bj}$, we shall split
\begin{equation}\label{eq:SSS_dec}
I_{\bj,\bm}[q] = \sum_{\breve\bxi \in \tilde Z_{\bj}} I_{\bj,\bm}[q \chi_{\bj,\breve\bxi}],
\end{equation}
where, as $\supp q \subseteq \widetilde W_{\bj}$, the sum is restricted to
\begin{equation}\label{eq:tZbj_def}
\widetilde Z_{\bj} \defeq \{ \breve\bxi \in Z_{\bj} \tc C_{\bj,\breve\bxi} \cap \widetilde W_{\bj} \neq \emptyset \}.
\end{equation}
As $\dddot W_{\bj}$ is a conic neighbourhood of $\widetilde W_{\bj}$ (see Remark \ref{rem:Wtripledot}) and $j_* \geq 0$ (see \eqref{eq:jstar_rhoj_prop}),
from \eqref{eq:SSS_cutoffs_supp} and \eqref{eq:tZbj_def} we see that, up to choosing $c \in (0,1]$ sufficiently small, we may assume that
\begin{equation}\label{eq:Cjbxi_containment}
C_{\bj,\breve\bxi} \subseteq \dddot W_{\bj} \qquad\forall \breve\bxi \in \widetilde Z_{\bj},
\end{equation}
and in particular, for all $\breve\bxi = (\breve\xi,\breve\mu) \in \widetilde Z_{\bj}$,
\begin{equation}\label{eq:brevebxi_size}
|\breve\xi^{(\jr)}| \simeq 1 \ \forall \jr \in \tN_0, 
\qquad |\breve\mu^{(\jr)}| \simeq 1 \ \forall \jr \in E_{\bj}, 
\qquad |\breve\mu^{(\jr)}| \lesssim 1 \ \forall \jr \in E_{\bj}^c.
\end{equation}

Now, for all $q \in \cQ_{\bj}$ and $\breve\bxi \in \tilde Z_{\bj}$,
\begin{equation}\label{eq:qinLbox}
\supp (q \chi_{\bj,\breve\bxi}) \subseteq \widetilde W_{\bj} \cap C_{\bj,\breve\bxi}.
\end{equation}
Moreover, by \eqref{eq:tWbj_def} and \eqref{eq:SSS_cutoffs_supp}, $\widetilde W_{\bj} \cap C_{\bj,\breve\bxi}$ is contained in a rectangular box whose dimensions are given, up to a fixed positive factor, by:
\begin{itemize}
\item $2^{j_*}$ for its longest side, 
\item $2^{j_*/2}$ for $d_1-1+\sum_{\jr\in E_{\bj}}d_2^{(\jr)}$ further sides,
\item $2^{j_*/2} \pX_{\bj,\jr}$ for $d_2^{(\jr)}$ sides, for each $\jr\in E_{\bj}^c$.
\end{itemize}
Notice that by \eqref{eq:newscale_bd}, we have $2^{j_*/2}\lesssim 2^{j_*/2} \pX_{\bj,\jr} \leq 2^{j_*}$ for every $\jr\in E_{\bj}^c$; in other words, in addition to the scales $2^{j_*}$ and $2^{j_*/2}$, which match those of the tube-shaped boxes used in \cite{SSS}, here we also use intermediate scales.
In particular,
\begin{equation}\label{eq:meas_tWbj_SSSsupp}
|\widetilde W_{\bj} \cap C_{\bj,\breve\bxi}| 
 \lesssim 2^{(d+1)j_*/2} \prod_{\jr \in E_{\bj}^c} \pX_{\bj,\jr}^{d_2^{(\jr)}}.
\end{equation}
We may therefore think of the sets $\widetilde W_{\bj} \cap C_{\bj,\breve\bxi}$ as ``multi-scale frequency boxes'', in each of which, as we shall see, the phase functions $\phi_{\bj,\bm}$ can effectively be linearised. In analogy with \cite{BDIM_FIOcone}, we shall refer to the sets $\widetilde W_{\bj} \cap C_{\bj,\breve\bxi}$ as \emph{L-boxes}.

\smallskip

Thanks to the sharper frequency localisation $\bxi \in \widetilde W_{\bj} \cap C_{\bj,\breve\bxi}$ in each summand in \eqref{eq:SSS_dec}, 
we can once again exploit the ``Gaussian decay'' from $e^{-\Im \phi_{\bj,\bm}}$, 
in order to show that part of the space region $\widetilde B_{\bj,\bm,\lambda^\delta}$ appearing in our target estimate \eqref{eq:est_FIOkernel_phisymb} gives a negligible contribution.

\begin{prp}\label{prp:second_gaussian_loc}
Let $\cQ = (\cQ_{\bj})_{\bj \in \tZ^+}$ be a proper class of symbols in $S^0(\RR^d)$. Let $\delta \in (0,1)$ and $\vec\epsilon \in (0,1/2)^4$.
If $\lambda \geq 1$ and $\bj \in \tZ(\vec\epsilon,\lambda)$, then, for all $q \in \cQ_{\bj}$ and $\bm \in \bM_{\bj}$, and for all $N \in \NN$,
\begin{equation}\label{eq:second_gaussian_loc}
\sum_{\breve\bxi \in \widetilde Z_{\bj}} D_{\bj} \left\| \chr_{\widetilde B_{\bj,\bm,\lambda^\delta} \setminus \widetilde B_{\bj,\bm,\lambda^\delta,\breve\bxi}} I_{\bj,\bm}[q \chi_{\bj,\breve\bxi}]\right\|_1 \lesssim_{\cQ,\delta,N} \lambda^{-N} 
\end{equation}
uniformly in $\bj$ and $q \in \cQ_{\bj}$, where
\begin{equation}\label{eq:tBbjmlbxi_def}
\widetilde B_{\bj,\bm,\lambda^\delta,\breve\bxi} \defeq \left\{ \bx \in \widetilde B_{\bj,\bm,\lambda^\delta} \tc |x^{(\jr)}-\invbreve x_{\bj,\bm}^{(\jr)}(\breve\bxi)| \leq 2\kappa \lambda^\delta 2^{-j_*/2} \pX_{\bj,\jr}^{-1} \ \forall \jr \in E_{\bj}^c \right\}
\end{equation}
and $\kappa \in \Rpos$ is an appropriate constant.
\end{prp}
\begin{proof}
Let $\bj \in \tZ^+$ and $\bm \in \bM_{\bj}$.
Recall from \eqref{eq:Imphase_est} and \eqref{eq:size_bxi} that, for all $\jr \in \tN$,
\begin{equation}\label{eq:imphibjm_lowerbd}
\Im \phi_{\bj,\bm,\jr}(\bx,\bxi) \simeq 
\pX_{\bj,\jr}^2 \, 2^{j_*} |x^{(\jr)}- \invbreve x_{\bj,\bm}^{(\jr)}(\bxi)|^2 \quad \text{for } \bxi \in \widetilde W_{\bj}, \ \bx \in G,
\end{equation}
where we also used that $\pX_{\bj,\jr} = \pT_{\bj,\jr}^{1/2}/\pD_{j,\jr}$ by \eqref{eq:pX_def}.

Suppose now that $\jr \in E_{\bj}^c$. Then, by \eqref{eq:new_flow_symbprop} and \eqref{eq:scaled_norm_xij_ders},
\[
|\partial_{\bxi} \invbreve x_{\bj,\bm}^{(\jr)}(\bxi)| \lesssim \pX_{\bj,\jr}^{-2} |\xi|^{-1} \quad\text{for } \bxi \in \dddot W_{\bj};
\]
moreover, from \eqref{eq:newflow_E} we see that the $0$-homogeneous function $\invbreve x_{\bj,\bm}^{(\jr)}(\bxi)$ only depends on $(\xi,\mu^{(\jr)})$, and
in addition, by \eqref{eq:newscale_bd}, \eqref{eq:SSS_cutoffs_supp} and \eqref{eq:Cjbxi_containment}, for any $\breve\bxi \in \widetilde Z_{\bj}$,
\[
C_{\bj,\breve\bxi} \subseteq \dddot W_{\bj} \cap \left\{ \bxi \in \dot\RR^{d_1} \times \RR^{d_2} \tc \left| (\xi,\mu^{(\jr)})/|\xi| - (\breve\xi,\breve\mu^{(\jr)})/|\breve\xi| \right| \lesssim 2^{-j_*/2} \pX_{\bj,\jr} \right\}.
\]
Thus, there exists $\kappa \in \Rpos$ such that, for any $\jr \in E_{\bj}^c$ and $\breve\bxi \in \widetilde Z_{\bj}$,
\begin{equation}\label{eq:xflow_lip}
|\invbreve x_{\bj,\bm}^{(\jr)}(\bxi)-\invbreve x_{\bj,\bm}^{(\jr)}(\bxi')| 
\leq \kappa 2^{-j_*/2} \pX_{\bj,\jr}^{-1} \quad\text{for } \bxi,\bxi' \in C_{\bj,\breve\bxi}.
\end{equation}

Let now $\lambda \geq 1$ and $\breve\bxi \in \widetilde Z_\bj$. As $\breve\bxi \in C_{\bj,\breve\bxi}$, if $\widetilde B_{\bj,\bm,\lambda^\delta,\breve\bxi}$ is defined as in \eqref{eq:tBbjmlbxi_def},
then, by \eqref{eq:xflow_lip}, for all $\bx \in \widetilde B_{\bj,\bm,\lambda^\delta} \setminus \widetilde B_{\bj,\bm,\lambda^\delta,\breve\bxi}$, there exists $\jr \in E_{\bj}^c$ such that
\[
|x^{(\jr)}-\invbreve x_{\bj,\bm}^{(\jr)}(\bxi)| \geq \kappa \lambda^\delta 2^{-j_*/2} \pX_{\bj,\jr}^{-1}  \quad\text{for } \bxi \in C_{\bj,\breve\bxi},
\]
and therefore, by \eqref{eq:phi_bjm_dec} and \eqref{eq:imphibjm_lowerbd}, there exists $\tilde\kappa \in \Rpos$ such that
\[
\Im \phi_{\bj,\bm}(\bx,\bxi) 
\geq \tilde \kappa \lambda^{2\delta}
\qquad \text{for } \bx \in \widetilde B_{\bj,\bm,\lambda^\delta} \setminus \widetilde B_{\bj,\bm,\lambda^\delta,\breve\bxi}, \ \bxi \in \widetilde W_{\bj} \cap C_{\bj,\breve\bxi}.
\]
This means, by \eqref{eq:Ibjm_def} and \eqref{eq:meas_tWbj_SSSsupp}, that, for all $q \in \cQ_\bj$,
\[
|I_{\bj,\bm}[q \chi_{\bj,\breve\bxi}](\bx)| 
\lesssim_{\cQ} e^{-\tilde\kappa \lambda^{2\delta}} 2^{(d+1)j_*/2} \prod_{\jr \in E_{\bj}^c} \pX_{\bj,\jr}^{d_2^{(\jr)}}
\quad\text{for } \bx \in \widetilde B_{\bj,\bm,\lambda^\delta} \setminus \widetilde B_{\bj,\bm,\lambda^\delta,\breve\bxi}.
\]

Notice that $\widetilde B_{\bj,\bm,\lambda^\delta} \setminus \widetilde B_{\bj,\bm,\lambda^\delta,\breve\bxi} \subseteq B_{\bj}$ by \eqref{eq:tBbj_def} and \eqref{eq:Bbjmlambda_def}.
By integrating the previous estimate in $\bx$ and then summing over $\breve\bxi \in \widetilde Z_{\bj}$, we obtain that, for all $\lambda \geq 1$ and $q \in \cQ_{\bj}$,
\begin{equation}\label{eq:second_gaussian_loc_prelim}
\sum_{\breve\bxi \in \widetilde Z_{\bj}} D_{\bj} \left\| \chr_{\widetilde B_{\bj,\bm,\lambda^\delta} \setminus \widetilde B_{\bj,\bm,\lambda^\delta,\breve\bxi}} I_{\bj,\bm}[q \chi_{\bj,\breve\bxi}] \right\|_1 
\lesssim_{\cQ} D_{\bj} e^{-\tilde\kappa \lambda^{2\delta}} 2^{dj_*} \prod_{\jr \in \tN} \pT_{\bj,\jr}^{d_2^{(\jr)}},
\end{equation}
where we also used \eqref{eq:Bbj_vol} and \eqref{eq:card_Zj}.

The desired bound \eqref{eq:second_gaussian_loc} for $\bj \in \tZ(\vec\epsilon,\lambda)$ then follows from \eqref{eq:second_gaussian_loc_prelim} by taking \eqref{eq:bds_Zepsilonlambda} into consideration.
\end{proof}

Thanks to the decomposition \eqref{eq:SSS_dec} and Proposition \ref{prp:second_gaussian_loc}, in place of \eqref{eq:est_FIOkernel_phisymb}, we are reduced to proving, for all $\delta \in (0,1)$ and $\vec\epsilon \in (0,1/2)^4$, that
\begin{equation}\label{eq:est_FIOkernel_2ndgaussloc}
\sum_{\breve\bxi \in \widetilde Z_{\bj}} D_{\bj} \left\|\chr_{\widetilde B_{\bj,\bm,\lambda^\delta,\breve\bxi}} I_{\bj,\bm}[q \chi_{\bj,\breve\bxi}] \right\|_1 \lesssim_{\cQ,\delta,\vec\epsilon} 
\lambda^{(d-1)/2 + \smallo(\delta,\vec\epsilon)}
\end{equation}
for all $\lambda \gg 1$ and $\bj \in \tZ(\vec\epsilon,\lambda)$, for all $\bm \in \bM_{\bj}$, and for all $q \in \cQ_{\bj}$, where $\cQ = (\cQ_{\bj})_{\bj \in \tZ^+}$ is a proper class of symbols in $S^0(\RR^d)$.

It is for the proof of \eqref{eq:est_FIOkernel_2ndgaussloc} that we shall use a variant of the classical approach from \cite{SSS}, where $L^1$-bounds for certain classes of Fourier integral operators with real phase functions are proved. As already mentioned, in the classical approach, the $L^1$-estimate is obtained by a decomposition into tube-shaped frequency boxes, in each of which the phase function can effectively be linearised, and for each piece one can then obtain a pointwise estimate by means of repeated integration by parts. The corresponding $L^1$-bound eventually involves a change of variables depending on the linearised phase function; thus one needs to ensure that the differential of this change of variables, i.e., the mixed (space-frequency) Hessian of the phase function, is nondegenerate and satisfies suitable bounds.

In our case, instead of tube-shaped boxes, the decomposition implemented in the left-hand side of \eqref{eq:est_FIOkernel_2ndgaussloc} is based on the multi-scale L-boxes $\widetilde W_{\bj} \cap C_{\bj,\breve\bxi}$ discussed above (compare \eqref{eq:qinLbox}).
Moreover, the phase function $\phi_{\bj,\bm}$ is complex-valued, and the mixed Hessian $\partial_{\bxi} \nabla_{\bx} \Re \phi_{\bj,\bm}$ of its real part is given by \eqref{eq:mixedhessian_real}; see also Remark \ref{rem:mixedhessian}.
Compared with the classical approach of \cite{SSS} (and this is perhaps the most important difference to that approach), we shall take advantage of the sharper spatial localization in the components $x^{(\jr)}$ with $\jr \in E_{\bj}^c$ from \eqref{eq:tBbjmlbxi_def}, which we derived in Proposition \ref{prp:second_gaussian_loc} by making use of the ``Gaussian decay'' $e^{-\Im\phi_{\bj,\bm}}$ due to the imaginary part of the phase.

As a consequence, we may and shall not use integration by parts in all transversal directions, but just in some of them; correspondingly, instead of looking at the full mixed Hessian $\partial_{\bxi} \nabla_{\bx} \Re \phi_{\bj,\bm}$, we shall consider certain square submatrices thereof (effectively ignoring the rows of the matrix \eqref{eq:mixedhessian_real} that correspond to the components $x^{(\jr)}$ with $\jr \in E_{\bj}^c$, for which we already have a good localisation). The expression appearing in the right-hand side of \eqref{eq:SSS_est_JacDet_new} below explains the need for the bound \eqref{eq:lowerbd_det_2} from Proposition \ref{prp:lowerbd_det}.

\begin{prp}\label{prp:SSS_est_JacDet}
Let $\cQ = (\cQ_{\bj})_{\bj \in \tZ^+}$ be a proper class of symbols in $S^0(\RR^d)$. Let $\delta \in (0,1)$, $\bj \in \tZ^+$, $\bm \in \bM_{\bj}$, $\breve\bxi \in \widetilde Z_{\bj}$.
Then,
for all $\lambda \geq 1$ and $q \in \cQ_{\bj}$, 
\begin{multline}\label{eq:SSS_est_JacDet_new}
\left\|\chr_{\widetilde B_{\bj,\bm,\lambda^\delta,\breve\bxi}} I_{\bj,\bm}[q \chi_{\bj,\breve\bxi}] \right\|_1 \\
\lesssim_{\cQ,\delta} \lambda^{3d \delta} 
\inf_{V \in \cV_{\bj,\breve\bxi}}
\prod_{\jr \in E_{\bj}^c} \pX_{\bj,\jr}^{d_2^{(\jr)}-\#(V \cap \lie{g}_2^{(\jr)})-d_1^{(\jr)}}
\left|\det \left( \partial_{\bxi} \invbreve\bxi_{\bj,\bm}^{[E]}(\breve\bxi) \omega \right)_{\omega \in V} \right|^{-1}.
\end{multline}
where $\cV_{\bj,\breve\bxi}$ is defined in \eqref{eq:suitableVsets}, while $\pX_{\bj,\jr} = \pT_{\bj,\jr}^{1/2}/\pD_{j,\jr}$ as in \eqref{eq:pX_def}.
\end{prp}
\begin{proof}
Let us fix a direction $\breve\bxi \in \widetilde Z_{\bj}$ and proceed with linearising the phase function:
\begin{equation}\label{eq:phase_linearisation}
\phi_{\bj,\bm}(\bx,\bxi) = \partial_{\bxi} \phi_{\bj,\bm}(\bx,\bxi/|\bxi|) \bxi \eqdef \partial_{\bxi} \phi_{\bj,\bm}(\bx,\breve\bxi) \bxi + h_{\bj,\bm,\breve\bxi}(\bx,\bxi).
\end{equation}
We now want to show that, in the frequency cone $C_{\bj,\breve\bxi}$ from \eqref{eq:SSS_cutoffs_supp}, the remainder $h_{\bj,\bm,\breve\bxi}$ satisfies suitable estimates, compatible with those satisfied by the cutoff $\chi_{\bj,\breve\bxi}$ that localises to this cone, see \eqref{eq:SSS_cutoffs_derbds}; once those estimates are established, we shall include the contribution $e^{ih_{\bj,\bm,\breve\bxi}}$ of the remainder in the amplitude and then integrate by parts using the linearised phase $\partial_{\bxi} \phi_{\bj,\bm}(\bx,\breve\bxi) \bxi$.

Due to the multi-scale nature of the frequency cone, we shall actually need to exploit the finer structure of the phase function $\phi_{\bj,\bm}$ highlighted in Proposition \ref{prp:phi_ABC} in order to prove suitable bounds for the remainder $h_{\bj,\bm,\breve\bxi}$.
Namely, in light of the decomposition \eqref{eq:phi_ABC} and the linearity of $\phi_{\bj,\bm}^A$, we see that
\begin{equation}\label{eq:h_BC}
h_{\bj,\bm,\breve\bxi}(\bx,\bxi) = h^B_{\bj,\bm,\breve\bxi}(\bx,\bxi) + \sum_{\jr \in E_\bj^c} h^C_{\bj,\bm,\jr,\breve\bxi}(\bx,\bxi),
\end{equation}
where
\begin{align*}
h^B_{\bj,\bm,\breve\bxi}(\bx,\bxi) &\defeq \phi_{\bj,\bm}^B(\bx,\bxi) - \partial_{\bxi} \phi_{\bj,\bm}^B(\bx,\breve\bxi) \bxi,\\
h^C_{\bj,\bm,\jr,\breve\bxi}(\bx,\bxi) &\defeq \phi_{\bj,\bm,\jr}^C(\bx,\bxi) - \partial_{\bxi} \phi_{\bj,\bm,\jr}^C(\bx,\breve\bxi) \bxi.
\end{align*}
Thus, $h^B_{\bj,\bm,\breve\bxi}(\bx,\cdot)$ is $1$-homogeneous and vanishes of second order on $\RR^+\breve\bxi$, as
\[
\partial_{\bxi} h^B_{\bj,\bm,\breve\bxi}(\bx,\bxi) = \partial_{\bxi} \phi^B_{\bj,\bm}(\bx,\bxi/|\bxi|) - \partial_{\bxi} \phi^B_{\bj,\bm}(\bx,\breve\bxi);
\]
notice also that the latter function is 0-homogeneous and vanishes on $\RR^+\breve\bxi$.
Analogous properties hold for the functions $h^C_{\bj,\bm,\jr,\breve\bxi}(\bx,\cdot)$.

Recall that $\breve\bxi \in C_{\bj,\breve\bxi} \subseteq \dddot W_{\bj}$ by \eqref{eq:Cjbxi_containment}.
Thus, from the mentioned homogeneity and second-order vanishing, together with the bounds \eqref{eq:psiB_symb}, and the fact that, with the notation \eqref{eq:mu_Ebj}, the term $h^B_{\bj,\bm,\breve\bxi}(\bx,\bxi)$ only depends on the components $(\xi,\mu^{[E_\bj]})$ of $\bxi$ (see Proposition \ref{prp:phi_ABC}\ref{en:phi_ABC_B}), we deduce
that, for all $N \in \NN$ and $\alpha \in \NN^d$,
\begin{align*}
|(\breve\bxi \cdot \nabla_{\bxi})^N h^B_{\bj,\bm,\breve\bxi}(\bx,\bxi)| &\lesssim_N \lambda^\delta \left|(\xi,\mu^{[E_\bj]})/|\xi| - (\breve\xi,\breve \mu^{[E_{\bj}]})/|\breve\xi|\right|^2 \, |\xi|^{1-N},\\
|\partial_{\bxi} (\breve\bxi \cdot \nabla_{\bxi})^N h^B_{\bj,\bm,\breve\bxi}(\bx,\bxi)| &\lesssim_N \lambda^\delta \left|(\xi,\mu^{[E_\bj]})/|\xi| - (\breve\xi,\breve \mu^{[E_{\bj}]})/|\breve\xi|\right| \, |\xi|^{-N},\\
|\partial_{\bxi}^\alpha h^B_{\bj,\bm,\breve\bxi}(\bx,\bxi)| &\lesssim_\alpha \lambda^\delta |\xi|^{1-|\alpha|},
\end{align*}
whenever $\bxi \in \dddot W_{\bj}$ and $\bx \in \widetilde B_{\bj,\bm,\lambda}$. In particular, if $\bx \in \widetilde B_{\bj,\bm,\lambda}$ and $\bxi \in C_{\bj,\breve\bxi} \cap \widetilde W_{\bj}$, then, by \eqref{eq:SSS_cutoffs_supp} and \eqref{eq:tWbj_def}, for all $N \in \NN$ and $\alpha \in \NN^d$,
\begin{equation}\label{eq:h_phi_B_derbds2}
\begin{aligned}
|(\breve\bxi \cdot \nabla_{\bxi})^N h_{\bj,\bm,\breve\bxi}^B(\bx,\bxi)| &\lesssim_N \lambda^\delta 2^{-j_* N},\\
|\partial_{\bxi}^\alpha h_{\bj,\bm,\breve\bxi}^B(\bx,\bxi)| &\lesssim_\alpha \lambda^\delta 2^{-j_* |\alpha|/2}.
\end{aligned}
\end{equation}

In much a similar way, for all $\jr \in E_{\bj}^c$, from the bounds \eqref{eq:psiC_symb} and the fact that $h^C_{\bj,\bm,\jr,\breve\bxi}(\bx,\bxi)$ only depends on the components $(\xi,\mu^{(\jr)})$ of $\bxi$ (see Proposition \ref{prp:phi_ABC}\ref{en:phi_ABC_C}), we deduce that, for all $N \in \NN$ and $\alpha \in \NN^d$,
\begin{equation}\label{eq:h_phi_C_derbds}
\begin{aligned}
|(\breve\bxi \cdot \nabla_{\bxi})^N h^C_{\bj,\bm,\jr,\breve\bxi}(\bx,\bxi)| 
&\lesssim_N \pX_{\bj,\jr}^{-2} \left|(\xi,\mu^{(\jr)})/|\xi| - (\breve\xi,\breve \mu^{(\jr)})/|\breve\xi|\right|^2 \, |\xi|^{1-N},\\
|\partial_{\bxi} (\breve\bxi \cdot \nabla_{\bxi})^N h^C_{\bj,\bm,\jr,\breve\bxi}(\bx,\bxi)| 
&\lesssim_N \pX_{\bj,\jr}^{-2} \left|(\xi,\mu^{(\jr)})/|\xi| - (\breve\xi,\breve \mu^{(\jr)})/|\breve\xi|\right| \, |\xi|^{-N},\\
|\partial_{\bxi}^\alpha h^C_{\bj,\bm,\jr,\breve\bxi}(\bx,\bxi)| 
&\lesssim_\alpha \pX_{\bj,\jr}^{-2} \, |\xi|^{1-|\alpha|},
\end{aligned}
\end{equation}
whenever $\bxi \in \dddot W_{\bj}$ and $\bx \in \widetilde B_{\bj}$; recall that $\pX_{\bj,\jr} = \pT_{\bj,\jr}^{1/2}/\pD_{j,\jr}$ by \eqref{eq:pX_def}.
In particular, if $\bx \in \widetilde B_{\bj}$ and $\bxi \in C_{\bj,\breve\bxi} \cap \widetilde W_{\bj}$, then, by \eqref{eq:SSS_cutoffs_supp} and \eqref{eq:tWbj_def}, for all $N \in \NN$ and $\alpha \in \NN^d$,
\begin{equation}\label{eq:h_phi_C_derbds2}
\begin{aligned}
|(\breve\bxi \cdot \nabla_{\bxi})^N h^C_{\bj,\bm,\jr,\breve\bxi}(\bx,\bxi)| &\lesssim_N 2^{-j_* N},\\
|\partial_{\bxi}^\alpha h^C_{\bj,\bm,\jr,\breve\bxi}(\bx,\bxi)| &\lesssim_\alpha \pX_{\bj,\jr}^{-|\alpha|} \, 2^{-j_* |\alpha|/2}.
\end{aligned}
\end{equation}
Indeed, for $|\alpha|\leq 1$, the second estimate in \eqref{eq:h_phi_C_derbds2} follows from the case $N=0$ in the first two estimates in \eqref{eq:h_phi_C_derbds}; for $|\alpha| \geq 2$, instead, it follows from the last estimate in \eqref{eq:h_phi_C_derbds}, due to the fact that, by \eqref{eq:newscale_bd},
\[
\pX_{\bj,\jr}^{-2} \, (2^{j_*})^{1-|\alpha|} 
= \pX_{\bj,\jr}^{-|\alpha|} \, (\pX_{\bj,\jr} \, 2^{-j_*/2})^{|\alpha|-2} \, 2^{-j_* |\alpha|/2} \\
\leq \pX_{\bj,\jr}^{-|\alpha|} \, 2^{-j_* |\alpha|/2}.
\]

By combining the estimates \eqref{eq:h_phi_B_derbds2} and \eqref{eq:h_phi_C_derbds2}, while taking into consideration that $h^B_{\bj,\bm,\breve\bxi}$ only depends on $(\xi,\mu^{[E_\bj]})$, whereas $h^C_{\bj,\bm,\jr,\breve\bxi}$ only depends on $(\xi,\mu^{(\jr)})$ for $\jr \in E_{\bj}^c$, from \eqref{eq:h_BC} we deduce that, for all $N \in \NN$, $\alpha \in \NN^{d}$, $\vec\beta \in \NN^{\vec d_2}$ and $\jr \in E_{\bj}^c$,
\[
\begin{aligned}
|(\breve\bxi \cdot \nabla_{\bxi})^N h_{\bj,\bm,\breve\bxi}(\bx,\bxi)| 
&\lesssim_N \lambda^\delta \, 2^{-j_* N},\\
|\partial_{\bxi}^\alpha h_{\bj,\bm,\breve\bxi}(\bx,\bxi)| 
&\lesssim_\alpha \lambda^\delta \, 2^{-j_* |\alpha|/2},\\
|\partial_{\mu^{(\jr)}}^{\beta_\jr} h_{\bj,\bm,\breve\bxi}(\bx,\bxi)| 
&\lesssim_{\beta_\jr} \pX_{\bj,\jr}^{-|\beta_\jr|} \,2^{-j_* |\beta_\jr|/2}
\end{aligned}
\]
whenever $\bxi \in C_{\bj,\breve\bxi} \cap \widetilde W_{\bj}$ and $\bx \in \widetilde B_{\bj,\bm,\lambda}$. 

From these estimates and \eqref{eq:SSS_cutoffs_derbds}, together with the fact that $\cQ$ is a proper class of symbols in $S^0(\RR^d)$, we readily deduce that, for $\bx \in \widetilde B_{\bj,\bm,\lambda}$,
\begin{equation}\label{eq:SSS_expremainder_cutoff_derbds}
\begin{aligned}
|e^{-ih_{\bj,\bm,\breve\bxi}(\bx,\bxi)} (\breve\bxi \cdot \nabla_{\bxi})^N (e^{ih_{\bj,\bm,\breve\bxi}(\bx,\bxi)} q(\bxi) \chi_{\bj,\breve\bxi}(\bxi))| &\lesssim_{\cQ,N} \lambda^{N\delta} \, 2^{-j_* N},\\
|e^{-ih_{\bj,\bm,\breve\bxi}(\bx,\bxi)} \partial_{\bxi}^\alpha (e^{ih_{\bj,\bm,\breve\bxi}(\bx,\bxi)} q(\bxi) \chi_{\bj,\breve\bxi}(\bxi))| &\lesssim_{\cQ,\alpha} \lambda^{|\alpha|\delta} \, 2^{-j_* |\alpha|/2}, \\
|e^{-ih_{\bj,\bm,\breve\bxi}(\bx,\bxi)} \partial_{\mu^{(\jr)}}^{\beta_\jr} (e^{ih_{\bj,\bm,\breve\bxi}(\bx,\bxi)} q(\bxi) \chi_{\bj,\breve\bxi}(\bxi))| &\lesssim_{\cQ,\alpha} \pX_{\bj,\jr}^{-|\beta_\jr|} \, 2^{-j_* |\beta_\jr|/2},
\end{aligned}
\end{equation}
whenever $q \in \cQ_{\bj}$.

Let $\omega \in \RR^d$ be a unit vector and $A \in C^\infty_c(\ddot\RR^{\vec d_1} \times \ddot\RR^{\vec d_2})$. From \eqref{eq:Ibjm_def} and \eqref{eq:phase_linearisation}, by repeatedly integrating by parts in the direction $\omega$, we obtain, for all $N \in \NN$,
\[\begin{split}
&I_{\bj,\bm}[A](\bx) \\
&= \int_{\RR^d} e^{i\partial_{\bxi} \phi_{\bj,\bm}(\bx,\breve\bxi) \bxi} e^{ih_{\bj,\bm,\breve\bxi}(\bx,\bxi)} A(\bxi) \,d\bxi \\
&= (-i \partial_{\bxi} \phi_{\bj,\bm}(\bx,\breve\bxi) \omega)^{-N} \int_{\RR^d} e^{i\partial_{\bxi} \phi_{\bj,\bm}(\bx,\breve\bxi) \bxi} (\omega\cdot\nabla_{\bxi})^N [e^{ih_{\bj,\bm,\breve\bxi}(\bx,\bxi)} A(\bxi)] \,d\bxi \\
&= (-i \partial_{\bxi} \phi_{\bj,\bm}(\bx,\breve\bxi) \omega)^{-N} \int_{\RR^d} e^{i\phi_{\bj,\bm}(\bx,\bxi) } e^{-ih_{\bj,\bm,\breve\bxi}(\bx,\bxi)} (\omega\cdot\nabla_{\bxi})^N [e^{ih_{\bj,\bm,\breve\bxi}(\bx,\bxi)} A(\bxi)] \,d\bxi ,
\end{split}\]
and therefore, as $\Im\phi_{\bj,\bm} \geq 0$,
\[\begin{split}
|I_{\bj,\bm}[A](\bx)| 
&\leq |\partial_{\bxi} \phi_{\bj,\bm}(\bx,\breve\bxi) \omega|^{-N} \| e^{-ih_{\bj,\bm,\breve\bxi}(\bx,\cdot)} (\omega\cdot\nabla_{\bxi})^N [e^{ih_{\bj,\bm,\breve\bxi}(\bx,\cdot)} A] \|_1 \\
&\leq |\partial_{\bxi} \phi_{\bj,\bm}(\bx,\breve\bxi) \omega|^{-N} \left|\supp A\right| \| e^{-ih_{\bj,\bm,\breve\bxi}(\bx,\cdot)} (\omega\cdot\nabla_{\bxi})^N [e^{ih_{\bj,\bm,\breve\bxi}(\bx,\cdot)} A] \|_\infty.
\end{split}\]
In particular, when $A = q \chi_{\bj,\breve\bxi}$, 
from \eqref{eq:meas_tWbj_SSSsupp} and \eqref{eq:SSS_expremainder_cutoff_derbds} we deduce that, for $\bx \in \widetilde B_{\bj,\bm,\lambda}$, for any unit vector $\omega \in \RR^d$ and any $N \in \NN$,
\[
|I_{\bj,\bm}[q \chi_{\bj,\breve\bxi}](\bx)| \lesssim_{\cQ,N} 2^{(d+1)j_*/2} 
\prod_{\jr \in E_{\bj}^c} \pX_{\bj,\jr}^{d_2^{(\jr)}}
\lambda^{N\delta} \left|\alpha_{\bj,\breve\bxi}(\omega) \partial_{\bxi} \phi_{\bj,\bm}(\bx,\breve\bxi) \omega\right|^{-N} ,
\]
where
\begin{equation}\label{eq:alphabjbxiv}
\alpha_{\bj,\breve\bxi}(\omega) \defeq \begin{cases}
2^{j_*} &\text{if } \omega = \breve\bxi,\\
2^{j_*/2} \pX_{\bj,\jr} &\text{if } \omega \in \lie{g}_2^{(\jr)} \text{ for some } \jr \in E_{\bj}^c,\\
2^{j_*/2} &\text{otherwise}.
\end{cases}
\end{equation}

By combining the above estimates for $N \in \NN$ with those for $N = 0$, we finally obtain that, for all $N \in \NN$ and all unit vectors $\omega \in \RR^d$, if $\bx \in \widetilde B_{\bj,\bm,\lambda}$, then
\begin{multline}\label{eq:est_SSSintparts_single}
|I_{\bj,\bm}[q \chi_{\bj,\breve\bxi}](\bx)| \\
\lesssim_{\cQ,N} 2^{(d+1)j_*/2} 
\prod_{\jr \in E_{\bj}^c} \pX_{\bj,\jr}^{d_2^{(\jr)}}
\lambda^{N\delta} \left(1+\left|\alpha_{\bj,\breve\bxi}(\omega) \partial_{\bxi}\phi_{\bj,\bm}(\bx,\breve\bxi)\omega\right|\right)^{-N} .
\end{multline}

Assume now that $V \in \cV_{\bj,\breve\bxi}$, so in particular $\# V \leq d$ by \eqref{eq:suitableVsets}.
Then, by interpolating the estimates \eqref{eq:est_SSSintparts_single} we also obtain that, for all $N \in \NN$, if $\bx \in \widetilde B_{\bj,\bm,\lambda}$,
\begin{equation}\label{eq:Ibjm_est_prod_V}
\begin{split}
&|I_{\bj,\bm}[q \chi_{\bj,\breve\bxi}](\bx)| \\
&\lesssim_{\cQ,N} \lambda^{d N\delta} \, 2^{(d+1)j_*/2} \prod_{\jr \in E_{\bj}^c} \pX_{\bj,\jr}^{d_2^{(\jr)}} 
\prod_{\omega \in V} \left(1+ \left|\alpha_{\bj,\breve\bxi}(\omega) \partial_{\bxi} \phi_{\bj,\bm}(\bx,\breve\bxi) \omega\right|\right)^{-N} \\
&\leq \lambda^{d N\delta} \, 2^{(d+1)j_*/2} \prod_{\jr \in E_{\bj}^c} \pX_{\bj,\jr}^{d_2^{(\jr)}} 
\prod_{\omega \in V} \left(1+ \left|\alpha_{\bj,\breve\bxi}(\omega) \partial_{\bxi} \Re \phi_{\bj,\bm}(\bx,\breve\bxi) \omega\right|\right)^{-N}.
\end{split}
\end{equation}
Recall the notation $x^{[E_{\bj}^+]}$ and $x^{[E_{\bj}^c]}$ for $x \in \RR^{d_1}$ introduced in \eqref{eq:Exi_coord_split}.
Integrating \eqref{eq:Ibjm_est_prod_V} over the region $\widetilde B_{\bj,\bm,\lambda^\delta,\breve\bxi}$ defined in \eqref{eq:tBbjmlbxi_def} thus leads to
\begin{equation}\label{eq:L1est_SSSpiece_prelim}
\begin{split}
&\left\|\chr_{\widetilde B_{\bj,\bm,\lambda^\delta,\breve\bxi}} I_{\bj,\bm}[q \chi_{\bj,\breve\bxi}]\right\|_1 \\
&\lesssim \prod_{\jr \in E_{\bj}^c} \left(\lambda^\delta 2^{-j_*/2} \pX_{\bj,\jr}^{-1} \right)^{d_1^{(\jr)}} 
 \sup_{x^{[E_{\bj}^c]}} \iint \chr_{\widetilde B_{\bj,\bm,\lambda^\delta}}(\bx)\, |I_{\bj,\bm}[q \chi_{\bj,\breve\bxi}](\bx)| \,dx^{[E_{\bj}^+]} \,du \\
&\lesssim_{\cQ,\delta,N} \lambda^{d (N+1)\delta} \, 2^{(d+1)j_*/2}
\prod_{\jr \in E_{\bj}^c} \left[ \left( 2^{j_*/2} \pX_{\bj,\jr} \right)^{-d_1^{(\jr)}} 
 \pX_{\bj,\jr}^{d_2^{(\jr)}} \right]\\
&\qquad\times \sup_{x^{[E_{\bj}^c]}} \iint \chr_{\widetilde B_{\bj,\bm,\lambda}}(\bx)
\prod_{\omega \in V} \left(1+ \left|\alpha_{\bj,\breve\bxi}(\omega) \Re\partial_{\bxi} \phi_{\bj,\bm}(\bx,\breve\bxi) \omega\right|\right)^{-N} \,dx^{[E_{\bj}^+]} \,du.
\end{split}
\end{equation}
To estimate the last integral, we shall consider the expressions $\Re \partial_{\bxi} \phi_{\bj,\bm}(\bx,\breve\bxi) \omega$ in the right-hand side of \eqref{eq:L1est_SSSpiece_prelim} as the components of a certain affine-linear map.

Notice that $(x^{[E_{\bj}^c]},(x^{[E_{\bj}^+]},u))$ is simply a reordering and regrouping of the components of $\bx = (x,u) \in \RR^d$. Define
\[
\Psi_{\bj,\bm,\breve\bxi,V} : \prod_{\jr \in E_{\bj}^c} \RR^{d_1^{(\jr)}} \times \left(\prod_{\jr \in E_{\bj}^+} \RR^{d_1^{(\jr)}} \times \RR^{d_2}\right) \to \RR^V
\]
by setting
\begin{equation}\label{eq:affinePsi}
\Psi_{\bj,\bm,\breve\bxi,V}(x^{[E_{\bj}^c]},(x^{[E_{\bj}^+]},u)) \defeq \left(\Re\partial_{\bxi}\phi_{\bj,\bm}(\bx,\breve\bxi) \omega \right)_{\omega \in V}.
\end{equation}
From the expression \eqref{eq:derbxi_phi_bjm}, it is clear that $\Psi_{\bj,\bm,\breve\bxi,V}$ is an affine-linear map. Moreover, as $V \in \cV_{\bj,\breve\bxi}$, from \eqref{eq:suitableVsets} we see that the map 
\[
\Psi_{\bj,\bm,\breve\bxi,V}(x^{[E_{\bj}^c]},\cdot) : \prod_{\jr \in E_{\bj}^+} \RR^{d_1^{(\jr)}} \times \RR^{d_2} \to \RR^V
\]
has domain and codomain of the same dimension; therefore, it is bijective if and only if its differential (which is independent of $\bx$) is, i.e., if and only if its Jacobian determinant
\begin{equation}\label{eq:affinePsiJacobian}
J\Psi_{\bj,\bm,\breve\bxi,V} \defeq \left|\det \frac{\partial \Psi_{\bj,\bm,\breve\bxi,V}}{\partial(x^{[E_{\bj}^+]},u)}\right|
= \left|\det \left( \partial_{\bxi} \invbreve\bxi_{\bj,\bm}^{[E]}(\breve\bxi)\omega \right)_{\omega \in V} \right| 
\end{equation}
is nonzero; the last equality in \eqref{eq:affinePsiJacobian} is 
an easy consequence of \eqref{eq:derbxi_phi_bjm}, \eqref{eq:invbrevebxibjmE} and \eqref{eq:affinePsi}.

Now, if we assume that $J\Psi_{\bj,\bm,\breve\bxi,V} \neq 0$, 
then we can use the estimate \eqref{eq:L1est_SSSpiece_prelim} with $N=2$, together with the ($x^{[E_{\bj}^c]}$-dependent) change of variables 
\[
(x^{[E_{\bj}^+]},u)\mapsto y = (y_\omega)_{\omega\in V}
\defeq \Psi_{\bj,\bm,\breve\bxi,V}(x^{[E_{\bj}^c]},(x^{[E_{\bj}^+]},u))
\]
and \eqref{eq:affinePsiJacobian}, to deduce that
\begin{equation}\label{eq:L1est_SSSpiece}
\begin{split}
&\left|\det \left( \partial_{\bxi} \invbreve\bxi_{\bj,\bm}^{[E]}(\breve\bxi) \omega \right)_{\omega \in V} \right| \,
\left\|\chr_{\widetilde B_{\bj,\bm,\lambda^\delta,\breve\bxi}} I_{\bj,\bm}[q \chi_{\bj,\breve\bxi}]\right\|_1 \\
&\lesssim_{\cQ,\delta} \lambda^{3d \delta} \, 2^{(d+1)j_*/2}
\prod_{\jr \in E_{\bj}^c} \left[\left( 2^{j_*/2} \pX_{\bj,\jr} \right)^{-d_1^{(\jr)}} 
\pX_{\bj,\jr}^{d_2^{(\jr)}}\right]
\int_{\RR^V} \prod_{\omega \in V} \left(1+ \left|\alpha_{\bj,\breve\bxi}(\omega) y_\omega \right|\right)^{-2} \,dy\\
&\simeq \lambda^{3d \delta} \, 2^{(d+1)j_*/2}
\prod_{\jr \in E_{\bj}^c} \pX_{\bj,\jr}^{d_2^{(\jr)}-d_1^{(\jr)}}
\prod_{\jr \in E_{\bj}^c} \left(2^{-j_*/2}\right)^{d_1^{(\jr)}} 
\prod_{\omega \in V} \alpha_{\bj,\breve\bxi}(\omega)^{-1}.
\end{split}
\end{equation}
On the other hand, from \eqref{eq:alphabjbxiv} and \eqref{eq:suitableVsets}, we see that
\[
\prod_{\omega \in V} \alpha_{\bj,\breve\bxi}(\omega)^{-1} = 2^{-j_* \left( \sum_{\jr \in E_{\bj}^+} d_1^{(\jr)}+d_2+1\right)/2} \prod_{\jr \in E_{\bj}^c} \pX_{\bj,\jr}^{-\# (V \cap \lie{g}_2^{(\jr)})};
\]
by plugging this expression into \eqref{eq:L1est_SSSpiece}, we see that the powers of $2^{j_*/2}$ cancel and the estimate \eqref{eq:SSS_est_JacDet_new} follows.
\end{proof}

\subsection{Conclusion of the proof of the main theorem}
We now have all the tools to complete the proof of the key estimate \eqref{eq:target_est} and thus of Theorem \ref{thm:main}.

Let $\cQ = (\cQ_{\bj})_{\bj \in \tZ^+}$ be a proper class of symbols in $S^0(\RR^d)$ and $\delta \in (0,1)$.
Then, by Proposition \ref{prp:SSS_est_JacDet} and estimate \eqref{eq:lowerbd_det_2},for all $\bj \in \tZ^+$, $\bm \in \bM_{\bj}$, $\lambda \geq 1$, $q \in \cQ_{\bj}$, and $\breve\bxi \in \widetilde Z_{\bj}$,
\begin{equation}\label{eq:final_computation_pre}
\left\|\chr_{\widetilde B_{\bj,\bm,\lambda^\delta,\breve\bxi}} I_{\bj,\bm}[q \chi_{\bj,\breve\bxi}] \right\|_1 
\lesssim_{\cQ,\delta} 
\lambda^{3d\delta} \prod_{\jr \in E_{\bj}^c} \left(\frac{\pT_{\bj,\jr}^{1/2}}{\pD_{j,\jr}}\right)^{-d_1^{(\jr)}} \frac{\prod_{\jr \in E_{\bj}^c} \pT_{\bj,\jr}^{d_2^{(\jr)}}}{1+\sum_{\jr \in E_{\bj}^c} \pD_{j,\jr}\pT_{\bj,\jr}^{1/2} \sum_{\jr \in E_{\bj}^c} \pD_{j,\jr}^2},
\end{equation}
where we also used that $\pX_{\bj,\jr} = \pT_{\bj,\jr}^{1/2}/\pD_{j,\jr}$ by \eqref{eq:pX_def}.

By combining this with \eqref{eq:Dbj_def} and \eqref{eq:card_Zj}, 
we see that
\begin{equation}\label{eq:final_computation}
\begin{split}
&\sum_{\breve\bxi \in \widetilde Z_{\bj}} D_{\bj} \left\|\chr_{\widetilde B_{\bj,\bm,\lambda^\delta,\breve\bxi}} I_{\bj,\bm}[q \chi_{\bj,\breve\bxi}] \right\|_1 \\
&\lesssim_{\cQ,\delta} 
2^{j_*(d-1)/2} \prod_{\jr \in E_{\bj}^c} \left(\frac{\pD_{j,\jr}}{\pT_{\bj,\jr}^{1/2}}\right)^{d_2^{(\jr)}}
\left( 1+\sum_{\jr \in E_{\bj}^c} \pD_{j,\jr} \pT_{\bj,\jr}^{1/2} \right)
\\
&\quad\times \lambda^{3d\delta} \prod_{\jr \in E_{\bj}^c} \left(\frac{\pT_{\bj,\jr}^{1/2}}{\pD_{j,\jr}}\right)^{-d_1^{(\jr)}} \frac{\prod_{\jr \in E_{\bj}^c} \pT_{\bj,\jr}^{d_2^{(\jr)}}}{1+\sum_{\jr \in E_{\bj}^c} \pD_{j,\jr}\pT_{\bj,\jr}^{1/2}  \sum_{\jr \in E_{\bj}^c} \pD_{j,\jr}^2} \\
&= \lambda^{3d\delta} \, 2^{j_*(d-1)/2} 
\prod_{\jr \in E_{\bj}^c} \pT_{\bj,\jr}^{(d_2^{(\jr)}-d_1^{(\jr)})/2} 
\frac{\left( 1 + \sum_{\jr \in E_{\bj}^c} \pD_{j,\jr} \pT_{\bj,\jr}^{1/2} \right) \prod_{\jr \in E_{\bj}^c} \pD_{j,\jr}^{d^{(\jr)}}}{1+\sum_{\jr \in E_{\bj}^c} \pD_{j,\jr} \pT_{\bj,\jr}^{1/2} \sum_{\jr \in E_{\bj}^c} \pD_{j,\jr}^2} \\
&\lesssim \lambda^{3d\delta} \, 2^{j_*(d-1)/2} \\
\end{split}
\end{equation}
where we also used the facts that $d_2^{(\jr)} \leq d_1^{(\jr)}$ and $d^{(\jr)} \geq 2$ (true as $G^{(\jr)}$ is M\'etivier, see \eqref{eq:metivier_dim}) and $\pD_{j,\jr} \leq 1$ (see \eqref{eq:jstar_rhoj_prop}) for all $\jr \in \tN$, while $\pT_{\bj,\jr} \gtrsim 1$ for $\jr \in E_{\bj}^c$ (see \eqref{eq:Ebj_def}).

Consequently, for all $\vec\epsilon \in (0,1/2)^4$, if $\bj \in \tZ(\vec\epsilon,\lambda)$, from \eqref{eq:final_computation} and \eqref{eq:lastjkrange} we obtain that
\[
\sum_{\breve\bxi \in \widetilde Z_{\bj}} D_{\bj} \left\|\chr_{\widetilde B_{\bj,\bm,\lambda^\delta,\breve\bxi}} I_{\bj,\bm}[q \chi_{\bj,\breve\bxi}] \right\|_1 
\lesssim_{\cQ,\delta} \lambda^{3d\delta+\epsilon_2(d-1)/2} \, \lambda^{(d-1)/2} 
\]
This proves \eqref{eq:est_FIOkernel_2ndgaussloc}, as required.

\smallskip

Due to the various reductions throughout the paper, this completes the proof of the fundamental estimate \eqref{eq:target_est}, and therefore of Theorem \ref{thm:main}.

\begin{rem}\label{rem:final_computation_analysis}
Recall that $\pX_{\bj,\jr} = \pT_{\bj,\jr}^{1/2}/\pD_{j,\jr}$ by \eqref{eq:pX_def}.
By examining the estimates \eqref{eq:final_computation_pre}-\eqref{eq:final_computation}, we see that the potentially large factor $\prod_{\jr \in E_{\bj}^c} \pT_{\bj,\jr}^{d_2^{(\jr)}}$ coming from the the reciprocal of the mixed Hessian determinant (see Proposition \ref{prp:lowerbd_det} and Remark \ref{rem:mixedhessian}) is compensated by the factor $\prod_{\jr \in E_{\bj}^c} \pT_{\bj,\jr}^{-d_1^{(\jr)}/2}$ coming from the ``Gaussian localisation'' (see \eqref{eq:tBbjmlbxi_def}), together with the factor $\prod_{\jr \in E_{\bj}^c} \pT_{\bj,\jr}^{-d_2^{(\jr)}/2}$ coming from the number of L-boxes (see \eqref{eq:card_Zj}); the compensation succeeds thanks to the dimensional inequality $d_2^{(\jr)} \leq d_1^{(\jr)}$ valid on M\'etivier groups, see \eqref{eq:metivier_dim}.

This shows that both the Gaussian localisation and the use of larger, multi-scale frequency boxes play a crucial role in proving the desired estimate. In particular, if in the decomposition \eqref{eq:SSS_dec} one used standard tube-shaped frequency boxes with uniform transversal size $2^{j_*/2}$, then the small factor $\prod_{\jr \in E_{\bj}^c} \pT_{\bj,\jr}^{-d_2^{(\jr)}/2}$ would disappear; thus, the balancing of the remaining factors would only be guaranteed under the dimensional restriction $d_2^{(\jr)} \leq d_1^{(\jr)}/2$, which would rule out some M\'etivier groups (see, e.g., \cite[Lemma 5.1]{Nie}).
\end{rem}

\end{document}